\documentclass[11pt]{amsart}
\usepackage{amssymb,amsmath,amsthm,mathtools,mathrsfs,bm}
\usepackage{enumitem}
\usepackage[pdfusetitle]{hyperref}

\allowdisplaybreaks
\numberwithin{equation}{section}

\newtheorem{theorem}{Theorem}[section]
\newtheorem{lemma}[theorem]{Lemma}
\newtheorem{proposition}[theorem]{Proposition}
\newtheorem{corollary}[theorem]{Corollary}
\theoremstyle{definition}
\newtheorem{definition}[theorem]{Definition}
\theoremstyle{remark}
\newtheorem{remark}[theorem]{Remark}

\newcommand{\R}{\mathbb R}
\newcommand{\T}{\mathbb T}

\newcommand{\Div}{\operatorname{div}}
\newcommand{\Curl}{\operatorname{curl}}
\newcommand{\tr}{\operatorname{tr}}
\newcommand{\supp}{\operatorname{supp}}
\newcommand{\id}{\operatorname{id}}
\newcommand{\dd}{\,\mathrm d}
\newcommand{\lp}{\lambda_{\max}^{+}}
\newcommand{\Res}{\operatorname{Res}}

\begin{document}

\title[Finite-time blow-up for axisymmetric Euler with swirl]
{Finite-time blow-up for axisymmetric Euler equations with swirl}
\author[F. Shao]{Feng Shao}
\address[F. Shao]{Academy of Mathematics \& Systems Science and Hua Loo-Keng Center for Mathematical Sciences, Chinese Academy of Sciences, Beijing 100190, China}
\email{fshao@amss.ac.cn}

\author[D. Wei]{Dongyi Wei}
\address[D. Wei]{School of Mathematical Sciences, Peking University, Beijing 100871,  China}
\email{jnwdyi@pku.edu.cn}

\author[Z. Zhang]{Zhifei Zhang}
\address[Z. Zhang]{School of Mathematical Sciences, Peking University, Beijing 100871, China}
\email{zfzhang@math.pku.edu.cn}

\date{\today}

\begin{abstract}
We consider the (unforced) 3-D incompressible Euler equations on $\mathbb R^3$. For any smooth divergence-free axisymmetric velocity $u_b\in H^\infty(\mathbb R^3)$ without swirl, we construct a circulation $\Gamma_0\in C_c^\infty(\mathbb R^3)$ supported away from the symmetry axis, such that the Euler solution with initial velocity $u_0:=u_b+(\Gamma_0/r)e_\theta$ blows up in finite time. We can choose $\Gamma_0$ such that $\|\Gamma_0/r\|_{L^\infty}$ is arbitrarily small and the blow-up time is arbitrarily short. The proof follows a multi-scale cascade scheme.
\end{abstract}

\maketitle

\setcounter{tocdepth}{2}
\tableofcontents

\section{Introduction}\label{Sec1}

In this paper, we consider the three-dimensional incompressible Euler equations
\begin{equation}\label{Eq1.1}
	\begin{cases}
		\partial_tu+u\cdot\nabla u+\nabla p=0,\\
		\Div u=0,\\
		u|_{t=0}=u_0,
	\end{cases}
		\qquad (t,x)\in[0,T)\times\R^3,
\end{equation}
where $u=u(t,x)$ denotes the velocity field and $p=p(t,x)$ denotes the pressure. The classical local existence and uniqueness theory goes back to Lichtenstein \cite{Lichtenstein1925} and G\"unther \cite{Gunther1927}. See also \cite{MB2002}. We write $\omega:=\Curl u$ for the vorticity. Beale, Kato and Majda \cite{BKM1984} showed that a classical solution to the Euler system \eqref{Eq1.1} blows up at time $T_*$ if and only if
\[\int_0^{T_*}\|\omega(t)\|_{L^\infty}\dd t=+\infty.\]

In the present paper, we focus on axisymmetric solutions to \eqref{Eq1.1}. For $x=(x_1,x_2,x_3)$, we define $r:=\sqrt{x_1^2+x_2^2}$ and $z:=x_3$. For $r>0$, we define
\[e_r:=\frac{1}{r}(x_1,x_2,0),\qquad e_\theta:=\frac{1}{r}(-x_2,x_1,0),\qquad e_z:=(0,0,1).\]
An axisymmetric velocity field takes the form
\[u=u^r(r,z)e_r+u^\theta(r,z)e_\theta+u^z(r,z)e_z.\]
We call $u^\theta$ the swirl velocity and define the circulation $\Gamma:=ru^\theta$. Denote $D_t:=\partial_t+u^r\partial_r+u^z\partial_z$. In the cylindrical coordinates, \eqref{Eq1.1} reads
\begin{equation}\label{Eq1.2}
	\begin{cases}
		D_tu^r+\partial_r p=\frac{\Gamma^2}{r^3},\quad
		D_tu^z+\partial_z p=0,\quad
		D_t\Gamma=0,\\
		\partial_r(ru^r)+\partial_z(ru^z)=0.
	\end{cases}
\end{equation}
In particular, the circulation $\Gamma$ is transported by the meridional velocity $u^re_r+u^ze_z$. We write $\omega^\theta:=\partial_z u^r-\partial_r u^z$. Differentiating the first two equations in \eqref{Eq1.2}, we obtain
\[D_t\omega^\theta=\partial_z(\Gamma^2/r^3) -(\partial_r u^r+\partial_z u^z)\omega^\theta .\]
Since $\partial_r u^r+\partial_z u^z=-u^r/r$ and $D_t r=u^r$, we have
\begin{equation}\label{Eq.relative-vorticity-swirl}
	D_t\left(\frac{\omega^\theta}{r}\right)=\frac{1}{r^4}\partial_z(\Gamma^2).
\end{equation}

When $u^\theta=0$,  \eqref{Eq.relative-vorticity-swirl} is a transport equation, and $\omega=\omega^\theta e_\theta$ is purely azimuthal. This structure underlies the global regularity theory for smooth three-dimensional flows without swirl. Ukhovskii and Yudovich \cite{UY1968} proved global well-posedness for initial data satisfying $u_0\in L^2(\mathbb R^3)$, $\omega_0\in (L^2\cap L^\infty)(\R^3)$ and $\omega_0/r\in (L^2\cap L^\infty)(\R^3)$. Danchin \cite{Danchin2007} subsequently relaxed the Ukhovskii-Yudovich conditions to $\omega_0\in(L^{3,1}\cap L^\infty)(\R^3)$ and $\omega_0/r\in L^{3,1}(\R^3)$. In particular, Danchin's result yields global regularity for three-dimensional axisymmetric swirl-free Euler flows with initial velocity $u_0\in \left(C^{1,\alpha}\cap L^2\right)(\R^3)$ for any $\alpha>1/3$. The endpoint case $\alpha=1/3$ was solved recently by Shao, Wei and Zhang \cite[Remark 1.4]{SWZ2026}, where the authors also investigated the analogous higher dimensional problems, and proved the threshold $\alpha_d=1-2/d$ for each dimension $d\geq 3$.

On the other hand, in his breakthrough work \cite{Elgindi2021},  Elgindi  established the existence of $C^{1,\alpha}(\R^3)$ self-similar blow-up solutions to the three-dimensional axisymmetric swirl-free Euler equations for sufficiently small $\alpha>0$. The self-similar profiles constructed in \cite{Elgindi2021} are stable in an appropriate sense, which allows cutoff procedures to yield finite-energy blow-up solutions and further motivated extensions to flows with nonzero swirl in \cite{Chen-Hou2021, EGM2022}. Such blow-up solutions remain smooth away from the symmetry axis but only have $C^{1,\alpha}$ regularity near the axis. Using distinct analytical approaches, the authors in \cite{CMZ2023,Chen2023} constructed finite-energy blow-up solutions to the three-dimensional incompressible Euler equations belonging to the class $C^\infty(\mathbb R^3\setminus\{0\})\cap \bigl(C^{1,\alpha}\cap L^2\bigr)(\R^3)$ for sufficiently small $\alpha$.

In \cite{Shkoller2026}, Shkoller introduced a Lagrangian framework and established finite-time blow-up for the three-dimensional axisymmetric swirl-free Euler equations. Shkoller’s result applies to initial velocities $u_0\in \bigl(C^{1,\alpha}\cap L^2\bigr)(\R^3)$ and covers the full range $\alpha\in(0,1/3)$. The solutions constructed therein are dynamically stable but not self-similar. Subsequently, based on the numerical simulation by Hou and Zhang, Chen \cite{Chen2026-1,Chen2026-2} constructed finite-time self-similar blow-up solutions within the same regularity class. Chen's profile is obtained by lifting a smooth one-dimensional profile, which was rigorously constructed in \cite{Chen2026-1} with computer-assisted verification. In both Shkoller's and Chen's work, the initial velocities of blow-up solutions are non-smooth along the symmetry axis. At the same time, for each dimension $d\geq 3$ and $\alpha\in (0, 1-2/d)$, Shao, Wei, Zhang and Zhang \cite{SWZZ2026} constructed a large class of exactly self-similar profiles with the self-similar velocity profile $u_{\rm s}\in C_{\rm loc}^{1,\alpha}(\mathbb R^d;\R^d)\cap C^\infty(\R^d\setminus\{0\};\R^d)$, using a Schauder's fixed-point framework. The construction in \cite{SWZZ2026} is purely analytic, and the self-similar profiles obtained therein are smooth at every point expect for the origin. In the same paper \cite{SWZZ2026}, the authors also proved the finite-codimensional stability of their self-similar profiles, so they constructed finite-energy blow-up solutions with swirl-free initial velocity $u_0\in C^{1,\alpha}(\mathbb R^d;\R^d)\cap C^\infty(\R^d\setminus\{0\};\R^d)\cap L^2(\mathbb R^d;\R^d)$. We emphasize that, in \cite{Chen2026-1,Chen2026-2,SWZZ2026,Shkoller2026}, the regularity exponent $\alpha$ was fixed before the construction, hence the blow-up solutions depend on each $\alpha$. More recently, Bang and Cheskidov \cite{BangCheskidov2026} used a multiscale construction to obtain a single compactly supported initial vorticity belonging to every $C^\alpha(\R^3)$ with $0<\alpha<1/3$, whose solution blows up in finite time.

For smooth axisymmetric data with swirl, Luo and Hou \cite{LH2014-1,LH2014-2} found numerical evidence of finite-time blow-up at $(r,z)=(1,0)$ on the boundary of an axially periodic cylinder. In the rigorous construction of blow-up solutions to \eqref{Eq1.2}, people usually use the relation of \eqref{Eq1.2} to the two-dimensional inviscid Boussinesq equations
\begin{equation}\label{Eq.Boussinesq}
	\begin{cases}
		\partial_tv+v\cdot\nabla v+\nabla q=\theta e_2,\\
		\partial_t\theta+v\cdot\nabla\theta=0,\\
		\Div v=0,
	\end{cases}
\end{equation}
where $v$ is the velocity, $q$ the pressure, $\theta$ the temperature, and $e_2:=(0,1)$. The correspondence between \eqref{Eq.Boussinesq} and \eqref{Eq1.2} is
\[(x_1,x_2)\longleftrightarrow(z,r),\qquad
(v_1,v_2)\longleftrightarrow(u^z,u^r),\qquad q\longleftrightarrow p,\qquad
\theta\longleftrightarrow\Gamma^2.\]
The transport operator $\partial_t+v\cdot\nabla$ corresponds to $D_t$, and the buoyancy force $\theta e_2$ corresponds to $r^{-3}\Gamma^2e_2$. Taking the curl in \eqref{Eq.Boussinesq}, we obtain
\begin{equation}\label{Eq.Boussinesq-vorticity}
	(\partial_t+v\cdot\nabla)(\partial_1v_2-\partial_2v_1)=\partial_1\theta.
\end{equation}
Following Elgindi's work on axisymmetric Euler without swirl \cite{Elgindi2021}, Chen and Hou \cite{Chen-Hou2021} constructed asymptotically self-similar blow-up solutions for \eqref{Eq.Boussinesq} on the upper half-plane $\R\times(0,\infty)$ from $C^{1,\alpha}$ initial velocity and temperature, with finite kinetic energy. Using the relation between \eqref{Eq1.2} and \eqref{Eq.Boussinesq}, they also obtained nearly self-similar blow-up at $(r,z)=(1,0)$ in the cylinder $(r,z)\in[0,1)\times(\R/(2\mathbb Z))$, from $C^{1,\alpha}$ initial velocity with finite kinetic energy in each period.
As for smooth blow-up solutions with finite energy in the cylinder, Chen and Hou \cite{Chen-Hou2022,Chen-Hou2025} first used computer-assisted proofs to construct smooth nearly self-similar blow-up solutions of \eqref{Eq.Boussinesq} on the upper half-plane $\R\times(0,\infty)$, with $v_2|_{x_2=0}=0$ and blow-up at $x=0$. Starting from the approximate Boussinesq profile, they then proved blow-up at $(r,z)=(1,0)$ for \eqref{Eq1.2} in the periodic cylinder $(r,z)\in[0,1)\times(\R/(2\mathbb Z))$.

The solid boundary is essential to the constructions of Chen and Hou \cite{Chen-Hou2022,Chen-Hou2025}. On the full plane $\R^2$, Elgindi and Pasqualotto \cite[Theorem 1.1]{ElgindiPasqualotto2023} constructed finite-time blow-up for \eqref{Eq.Boussinesq} from finite-energy $C^{1,\alpha}$ data for some $\alpha>0$, using a mechanism related to the Rayleigh-B\'enard instability. They also used the Taylor-Couette instability to obtain finite-time blow-up away from the symmetry axis for \eqref{Eq1.1} with swirl on $\R^3$ \cite[Theorem 1.3]{ElgindiPasqualotto2023}. The initial velocity in their Euler construction belongs to $C^{1,\alpha_*}(\R^3)\cap L^2(\R^3)$ for some $\alpha_*>0$ and is smooth away from a circle centered at the origin in the plane $x_3=0$.

\smallskip

A series of recent AI-assisted breakthroughs has demonstrated the power of {\it the multi-scale cascade method} in constructing finite-time blow-up solutions to Euler equations from smooth initial data. In the present paper, we also use a cascade construction to prove our main result. 

Motivated by earlier work on ill-posedness for SQG and loss of Sobolev regularity for two-dimensional Euler \cite{CM2022SQG,CMO2022}, C\'ordoba, Mart\'inez-Zoroa and Zheng \cite{CMZ2023} used a cascade of separated vorticity layers in 2023 to construct finite-time blow-up solutions for the De Gregorio model and for three-dimensional Euler equations. For Euler, the initial velocity is axisymmetric without swirl and belongs to $C^{1,\alpha}(\R^3)\cap C^\infty(\R^3\setminus\{0\})\cap L^2(\R^3)$ for some small $\alpha>0$. They encoded infinitely many layers in a single initial datum, with each layer much closer to the origin than the preceding one. In the swirl-free class, it follows from \eqref{Eq.relative-vorticity-swirl} that $D_t\omega^\theta=(u^r/r)\omega^\theta$. We denote by $u_i$ the velocity generated by the $i$th vorticity layer, with the layers indexed in order of decreasing distance from the origin. In \cite{CMZ2023}, the vorticity is chosen so that $\partial_r u_i^r(t,0,0)>0$. Since the $j$th layer is supported much closer to the origin than the layers with $i<j$, we have
\[\sum_{i<j}\frac{u_i^r}{r}\approx\sum_{i<j}\partial_r u_i^r(t,0,0).\]
The positive stretching amplifies the vorticity in the $j$th layer, whose velocity in turn stretches the layers closer to the origin. C\'ordoba, Mart\'inez-Zoroa and Zheng solve backward from finitely many layers whose amplitudes increase geometrically toward the origin. They control the deformation and separation of the supports uniformly in the number of layers and obtain finite-time blow-up by passing to the limit. The Euler result of \cite{CMZ2023} lies in the same small-$\alpha$ H\"older regime as the self-similar constructions of Elgindi \cite{Elgindi2021} and of Elgindi, Ghoul and Masmoudi \cite{EGM2022}. Nevertheless, subsequent development has nowadays amply demonstrated the power and versatility of the multi-scale cascade method.

In the human-math age, the multi-scale cascade method was mostly used to construct blow-up solutions to Euler-type equations with an external force. C\'ordoba and Mart\'inez-Zoroa \cite{CM2023} constructed blow-up solutions to the forced three-dimensional Euler equations with velocity in $C^{3,\frac12}\cap L^2$ for $t<T$ and a force uniformly bounded in $C^{1,\frac12-\varepsilon}\cap L^2$. Subsequently, C\'ordoba and Mart\'inez-Zoroa \cite{CMIPM2024} constructed blow-up solutions to the forced 2-D incompressible porous media equation with a smooth force. C\'ordoba, Mart\'inez-Zoroa and Zheng \cite{CMZNS2024} constructed blow-up solutions of the 3-D hypodissipative Navier-Stokes equations with dissipation $\nu(-\Delta)^{\sigma/2}$ for $0\leq\sigma<(22-8\sqrt{7})/9$. The velocity belongs to $C^\infty\cap L^2$ for $t<T$, and the force belongs to $L^1([0,T];C^{1,\varepsilon})\cap L^\infty([0,T];L^2)$ for some $\varepsilon>0$. For the forced 2-D incompressible porous media equation, C\'ordoba and Mart\'inez-Zoroa \cite{CMIPM2024} constructed smooth compactly supported blow-up solutions with a smooth force belonging to $L^\infty([0,T];C^m(\mathbb R^2))$ for all $m\in\mathbb Z_{\geq0}$. C\'ordoba, La\'in-Sanclemente and Mart\'inez-Zoroa \cite{CLM2025} constructed smooth compactly supported blow-up solutions for the forced 2-D inviscid Boussinesq equations. We refer readers to \cite{CDLM2026,CLMNonhom2026} for more related results on forced 2-D generalized SQG equation and forced 2-D inhomogeneous Euler equations respectively. See \cite{CFM2026} for a recent exposition of the vortex layer cascade method by C\'ordoba, Fuentes-Mesa and Mart\'inez-Zoroa.

Using the multi-scale cascade method, Alp\"oge and Buckmaster \cite{AlpogeBuckmasterForced2026} constructed a smooth blow-up solutions to 3-D Euler equations with a force smooth in space and time through the singular time. Their solution is axisymmetric with swirl and supported in a fixed solid torus in $\R^3$. They also constructed smooth blow-up solutions for the 2-D Boussinesq equations with smooth forcing \cite{AlpogeBuckmasterBouss2026}. 

A major breakthrough was made in \cite{OpenAI2026}, where finite-time blow-up for the unforced Euler equations on $\R^3$ was established from smooth compactly supported initial data. The main advance over the earlier forced cascade constructions is to select the initial velocity perturbation at each stage by solving a two-point boundary-value problem and to eliminate the nonlinear errors by further corrections rather than by an external force. A key observation is that the coercivity of the boundary-value problem requires only a one-sided upper bound on the pressure Hessian. By suitably choosing the oscillatory profiles, such a bound can be preserved throughout the cascade despite the unbounded growth of the velocity gradients. We refer to Zheng \cite{Zheng2026} for an exposition of the proof. On $\T^3$, Alp\"oge, Buckmaster and Coiculescu \cite{AlpogeBuckmasterCoiculescu2026} constructed smooth blow-up solutions for the unforced Euler equations from smooth periodic initial data. The ideas developed in \cite{OpenAI2026} have also proved useful for other equations in fluid mechanics. For the incompressible porous media equation on $\T^2$, Zheng \cite{ZhengIPM2026} and Dai \cite{DaiIPM2026} constructed finite-time blow-up solutions from smooth initial data without external forcing, extending the earlier forced blow-up constructions of C\'ordoba and Mart\'inez-Zoroa \cite{CMIPM2024}. Recently, Chen, Hou and Xiang \cite{CHX} proved the similar results for the unforced Boussinesq equations on $\T^2$.

\smallskip


Although the existence of smooth blow-up solutions to the 3-D unforced Euler equations has been established in \cite{OpenAI2026}, the solutions constructed therein are not axisymmetric. On the other hand, the axisymmetric blow-up construction of Alp\"oge and Buckmaster \cite{AlpogeBuckmasterForced2026} requires an external force.

In this paper, we address the question of finite-time blow-up for the unforced axisymmetric Euler equations with smooth finite-energy initial data on $\R^3$. More precisely, we show that for any given axisymmetric swirl-free initial velocity in $H^\infty$, one can construct a smooth swirl velocity, arbitrarily small in $L^\infty$, such that the corresponding axisymmetric Euler solution blows up in an arbitrarily short time. We denote
\[H^\infty_\sigma(\R^d) :=\bigcap_{s\in\mathbb Z_{\geq0}}\{v\in H^s(\R^d;\R^d):\Div v=0\}.\]
Our main result reads as follows.

\begin{theorem}\label{Thm1.1}
	Let $u_b\in H^\infty_\sigma(\R^3)$ be axisymmetric without swirl. Given $\varepsilon>0$ and $\tau>0$, there exist $T\in(0,\tau)$ and a nonnegative axisymmetric function $\Gamma_0\in C_c^\infty(\R^3)$ supported away from the symmetry axis, such that for $u_0:=u_b+(\Gamma_0/r)e_\theta$, the unique smooth solution $(u,p)$ to \eqref{Eq1.1} is axisymmetric, has maximal lifespan $T$, and satisfies the following properties.
	\begin{enumerate}[label=\textup{(\roman*)}]
		\item $(u,p)\in C^\infty([0,T);H^s(\R^3;\R^4))$ for all $s\geq0$.
		\item The circulation $\Gamma(t):=ru^\theta(t)$ is compactly supported away from the symmetry axis for every $t<T$, and
		\[\sup_{0\leq t<T}\|u^\theta(t)\|_{L^\infty}<\varepsilon.\]
		\item There exists a particle trajectory $x(t)$ satisfying $\frac{\dd}{\dd t}x(t)=u(t,x(t))$ and
		\[\lim_{t\uparrow T}x(t)=x_*\in\R^3,\qquad r(x_*)>0,\]
		such that
		\begin{equation}\label{Eq.main-gradient}
			\lim_{t\uparrow T}|\nabla\Gamma(t,x(t))|=+\infty.
		\end{equation}
	\end{enumerate}
\end{theorem}

\begin{remark}
	Theorem \ref{Thm1.1} allows $u_b=0$, hence we obtain blow-up solutions with purely azimuthal initial velocity $u_0=(\Gamma_0/r)e_\theta\in C_c^\infty(\R^3;\R^3)$. Moreover, the swirl velocity can be chosen arbitrarily small in $L^\infty$ throughout the evolution, and the blow-up time can be arbitrarily short. We refer to \cite{LiXiaoYang2026} for a lower bound on the lifespan in terms of $\|\Curl((\Gamma_0/r)e_\theta)\|_{L^\infty}$.
	
	By the energy identity and the Beale-Kato-Majda criterion \cite{BKM1984}, the solution in Theorem \ref{Thm1.1} satisfies $\|u(t)\|_{L^2}=\|u_0\|_{L^2}$ for all $0\leq t<T$, and 
	\begin{equation}\label{Eq.main-BKM}
		\int_0^T\|\omega(t)\|_{L^\infty}\dd t=+\infty.
	\end{equation}
\end{remark}

\begin{remark}
	Theorem \ref{Thm1.1} also gives the location of the singularity. Recall that the radial and axial components of the vorticity are given by
	\begin{equation}\label{Eq.vorticity-components}
		\omega^r=-\frac{1}{r}\partial_z\Gamma,\qquad
		\omega^z=\frac{1}{r}\partial_r\Gamma.
	\end{equation}
	By \eqref{Eq.main-gradient} and $r(x_*)>0$, we have
	\[\lim_{t\uparrow T}|\omega(t,x(t))|=+\infty.\]
	Rotating the particle trajectory $x(t)$ around the symmetry axis, we obtain a family of particle trajectories along which the vorticity tends to infinity and whose limiting points fill the circle
	\[\{x\in\R^3:r(x)=r(x_*),\ x_3=(x_*)_3\}.\]
	In particular, the singularity forms away from the symmetry axis.
\end{remark}

\medskip

As in several earlier studies \cite{Chen-Hou2021,Chen-Hou2022,Chen-Hou2025,ElgindiPasqualotto2023} of singularity formation for the axisymmetric Euler equations with swirl, we start with the 2-D inviscid Boussinesq equations. In our companion paper \cite{Prescribed}, we establish the following finite-time blow-up result for \eqref{Eq.Boussinesq} on $\R^2$ with arbitrarily prescribed initial velocity.

\begin{theorem}[\cite{Prescribed}]\label{Thm.prescribed-Boussinesq}
	Let $v_0\in H^\infty_\sigma(\R^2)$ and $\varepsilon,\tau>0$. There are $\theta_0\in C_c^\infty(\R^2)$ and $T\in(0,\tau)$ such that $\|\theta_0\|_{L^\infty}<\varepsilon$, and the solution of \eqref{Eq.Boussinesq} with initial data $(v_0,\theta_0)$ has maximal smooth lifespan $T$ and satisfies $v,\theta,\nabla q\in C^\infty([0,T);H^s(\R^2))$ for all $s\geq0$. Moreover, there is a particle trajectory $x(t)$ with $\lim_{t\uparrow T}x(t)\in\R^2$ such that $\lim_{t\uparrow T}|\nabla\theta(t,x(t))|=+\infty$.
\end{theorem}

Our starting point was the work of Chen, Hou and Xiang \cite{CHX}, who constructed blow-up solutions of the unforced Boussinesq equations on $\T^2$ from smooth initial data. The main idea is to use an accelerating inclined shear to rotate the wave vector, thereby changing the sign of the vorticity production in \eqref{Eq.Boussinesq-vorticity}. When the leading vorticity amplitude first returns to zero, the amplified temperature gradient determines the inclination of the next shear.

In \cite{Prescribed}, we extended the construction of Chen, Hou and Xiang to $\R^2$ and allowed the initial velocity $v_0$ to be prescribed arbitrarily. In Lagrangian coordinates, the condition $v(0)=v_0$ reads $X_t(0,y)=v_0(X(0,y))$. We do not require $X(0)=\id$. To correct an approximate solution, we replace $X$ by $X^+:=X\circ\Phi$, where $\Phi$ is a volume-preserving map satisfying
\[\Phi_t(0)=0,\qquad \Phi(\tau)=\id.\]
Then
\[X_t^+(0)=X_t(0)\circ\Phi(0)=v_0\circ X^+(0),\qquad X^+(\tau)=X(\tau).\]
For the vector field $w$ generating $\Phi$ in an auxiliary parameter, the corresponding boundary conditions are $w_t(0)=0$ and $w(\tau)=0$.

We adapt the construction in \cite{Prescribed} to the axisymmetric Euler equations with swirl. Two additional difficulties arise from the quadratic term $\Gamma^2$ in $D_tu^r+\partial_rp=\Gamma^2/r^3$ and the weighted divergence-free condition $\partial_r(ru^r)+\partial_z(ru^z)=0$. Instead of adding oscillations to $\Gamma$, we add them to $\Gamma^2$. The supports of the oscillations are chosen in a region where $\Gamma^2$ is bounded away from zero, so that we can recover $\Gamma$ by taking the square root. In view of the divergence-free condition $\partial_r(ru^r)+\partial_z(ru^z)=0$, we derive the wave amplitude equations in the $(z,r)$ coordinates with respect to the measure $r\,\dd z\,\dd r$. The correction problem is solved in Cartesian coordinates on $\R^3$.

\medskip
\noindent\textbf{Organization of the paper.} In Section \ref{Sec.road-map}, we reformulate the axisymmetric Euler equations \eqref{Eq1.2} in Lagrangian coordinates using the particle trajectories $X(t,y)$ and the conserved quantity $\vartheta(y):=\Gamma^2(t,X(t,y))$. We introduce the amplification mechanism and the mixed endpoint problem, and reduce the proof of Theorem \ref{Thm1.1} to the construction of a sequence of exact Lagrangian solutions $(X_j,G_{p,j},\vartheta_j)$ satisfying
\[X_{j,t}(0)=P_{B_j}u_b\circ X_j(0),\qquad B_j\to\infty,\]
and
\[t_j\uparrow T<\tau,\qquad \left|(D_yX_j)^{-T}\nabla_y\vartheta_j(t_j,y_0)\right|\to+\infty.\]
Here $P_{B_j}$ denotes the Fourier cutoff at frequency $B_j$. The existence of such a sequence and its smooth convergence on every compact time interval in $[0,T)$ are established in Propositions \ref{Prop.road-sequence} and \ref{Prop.15.2}, respectively. Based on these two propositions, we complete the proof of Theorem \ref{Thm1.1} in Section \ref{Sec.road-map}.

In Section \ref{Sec.rays}, we derive the wave amplitude equations and establish the amplification mechanism. In Section \ref{Sec.mixed}, we solve the mixed endpoint problem and establish the corresponding Gevrey estimates. Section \ref{Sec.waves} is devoted to the construction of exact solutions after adding one localized oscillation. In Section \ref{Sec.sequence}, we carry out the infinite cascade. In Section \ref{Sec.expansion}, we derive high-order expansions in the phase variables, which are used in Section \ref{Sec.convergence} to prove smooth convergence. The Gevrey-2 estimates are collected in Appendix \ref{SecA}.

\medskip
\noindent\textbf{Notations and Conventions.}
\begin{itemize}
	\item Throughout the paper, $c,C$ denote positive constants which may change from line to line. We write $A\asymp B$ if $cB\leq A\leq CB$ for some constants $c,C>0$. We denote the identity map by $\id$.
	\item We use $x$ for the Eulerian position, $y$ for the Lagrangian label, and $\zeta$ for the phase variables. We write $r(x):=\sqrt{x_1^2+x_2^2}$ and use $\varrho$ to denote the Gevrey radius.
	\item We write $\T:=\R/(2\pi\mathbb Z)$ and $\mathcal Y:=\R^n\times\T^j$ (with $\mathcal Y=\R^n$ if $j=0$). All derivatives with respect to $y$ are taken with $\zeta$ fixed, unless otherwise specified. We use the convention
	\[(D_yX)_{ik}:=\partial_{y_k}X_i,\qquad X_t:=\partial_tX,\qquad X_{tt}:=\partial_t^2X.\]
	The time derivatives at the endpoints of a time interval are understood as one-sided derivatives.
	\item For vectors and matrices, $|\cdot|$ denotes the Euclidean norm and the operator norm, respectively, unless otherwise specified. For vectors $v,w$ and a symmetric matrix $H$, we write
	\[(v\otimes w)_{ik}:=v_iw_k,\qquad \lp(H):=\max\{0,\lambda_{\max}(H)\},\]
	where $\lambda_{\max}(H)$ denotes the largest eigenvalue of $H$.
	\item We use the inhomogeneous Sobolev spaces $H^s$. On $\mathcal Y$, we use the Lebesgue measure in $y$ and the normalized measure in $\zeta$. In particular,
	\[\|f\|_{L^2}^2=\int_{\T^j}\int_{\R^n}|f(y,\zeta)|^2\dd y\dd\zeta,\qquad \|f(\cdot,\zeta)\|_{L^2_y}^2=\int_{\R^n}|f(y,\zeta)|^2\dd y.\]
	Unless otherwise specified, uniform pointwise bounds on time-dependent coefficients are taken over the entire time interval and all label and phase variables under consideration.
\end{itemize}

\section{A roadmap of the proof}\label{Sec.road-map}

The purpose of this section is to explain our main ideas on the construction of blow-up solutions and to reduce the proof of Theorem \ref{Thm1.1} to two propositions concerning the existence and convergence of a sequence of exact Lagrangian solutions. By \eqref{Eq1.2} and \eqref{Eq.relative-vorticity-swirl}, we have
\[D_t(\Gamma^2)=0,\qquad D_t\left(\frac{\omega^\theta}{r}\right)=\frac{1}{r^4}\partial_z(\Gamma^2).\]
Differentiating the first equation with respect to $z$, we obtain
\[D_t\partial_z(\Gamma^2)=-(\partial_z u^r)\partial_r(\Gamma^2)-(\partial_z u^z)\partial_z(\Gamma^2).\]
In the construction below, we use the velocity field generated by one oscillation to amplify the gradient of the next one. The gradient obtained at the end of each step is used to choose the next oscillation, and the lengths of the successive time intervals are summable.

For each oscillation, we first determine the leading amplitudes in Lagrangian coordinates and then correct the approximate solution by solving a mixed boundary-value problem. In Propositions \ref{Prop.road-sequence} and \ref{Prop.15.2}, we construct a sequence of exact Lagrangian solutions and establish its convergence in every Sobolev space on compact time intervals before the singular time. Theorem \ref{Thm1.1} is proved at the end of this section.

\subsection{Lagrangian formulation}\label{Subsec.material-road}

Let $v:=u^re_r+u^ze_z$ and $\Theta:=\Gamma^2$ denote the meridional velocity and the squared circulation, respectively. For $r>0$, we define
\[U(x):=\frac{1}{2r^2},\qquad \nabla U(x)=-\frac{e_r}{r^3}.\]
Since $D_t\Theta=2\Gamma D_t\Gamma=0$ and $\frac{\Gamma^2}{r^3}e_r=-\Theta\nabla U$, we can rewrite \eqref{Eq1.2} as
\begin{equation}\label{Eq.eulerian-material-start}
	\partial_tv+v\cdot\nabla v+\nabla p=-\Theta\nabla U,\qquad \partial_t\Theta+v\cdot\nabla\Theta=0,\qquad \Div v=0.
\end{equation}
We shall construct solutions for which $\supp\Theta(t)\subset\{r>2\}$ for all $t$ before the blow-up time. To avoid the singular coefficient in \eqref{Eq.eulerian-material-start}, we fix a Gevrey-2 function $\chi_\sharp$ on $[0,\infty)$ with $\chi_\sharp|_{[0,1]}=0$ and $\chi_\sharp|_{[4,\infty)}=1$, and define
\[U^\sharp(x):=\frac{\chi_\sharp(r^2)}{2r^2}\quad\text{for}\ r>0, \qquad U^\sharp(x):=0\quad\text{for}\ r=0.\]
Since $U^\sharp=U$ on $\{r>2\}$, we have $\Theta\nabla U=\Theta\nabla U^\sharp$ whenever $\supp\Theta\subset\{r>2\}$.

We introduce the particle trajectories $X=X(t,y)$ by solving
\[X_t(t,y)=v(t,X(t,y)),\]
where $X(0)$ is a volume-preserving diffeomorphism of $\R^3$. By the transport equation for $\Theta$ in \eqref{Eq.eulerian-material-start}, we have
\[\partial_t\bigl(\Theta(t,X(t,y))\bigr)=(\partial_t\Theta+v\cdot\nabla\Theta)(t,X(t,y))=0.\]
We thus write $\vartheta(y):=\Theta(t,X(t,y))=\Theta(0,X(0,y))$. Let $F:=D_yX$. Differentiating $X_t=v\circ X$ with respect to $t$ and $y$, respectively, we get
\begin{align*}
	X_{tt}=(\partial_tv+v\cdot\nabla v)\circ X,\quad	F_t=((\nabla v)\circ X)F.
\end{align*}
By the divergence-free condition in \eqref{Eq.eulerian-material-start}, we have
\[\partial_t\det F=(\det F)\tr(F_tF^{-1})=(\det F)(\Div v)\circ X=0.\]
Since $\det F(0)=1$, we have $\det F(t)=1$. We denote by $G_p:=(\nabla p)\circ X$ the pressure gradient in Lagrangian coordinates. From $\nabla_y(p\circ X)=F^TG_p$, we infer that $\Curl_y(F^TG_p)=0$. Using the first equation in \eqref{Eq.eulerian-material-start} with $U$ replaced by $U^\sharp$ under the support condition $\supp\Theta(t)\subset\{r>2\}$, we obtain
\begin{equation}\label{Eq6.2}
	X_{tt}+G_p=-\vartheta(\nabla U^\sharp)(X),\qquad \det F=1,\qquad \Curl_y(F^TG_p)=0.
\end{equation}
Conversely, suppose that $(X,G_p,\vartheta)$ solves \eqref{Eq6.2}, with $\vartheta$ independent of time and $X(t)$ a diffeomorphism of $\R^3$ for each $t$. We define $v:=X_t\circ X^{-1}$, $\Theta:=\vartheta\circ X^{-1}$ and
\[p(t,X(t,y)):=\int_0^1 y\cdot(F^TG_p)(t,\lambda y)\dd\lambda .\]
It follows from the third identity in \eqref{Eq6.2} that
\begin{align*}
	\partial_{y_i}(p\circ X)
	&=\int_0^1\left((F^TG_p)_i+
		\lambda\sum_k y_k\partial_{y_i}(F^TG_p)_k\right)(t,\lambda y)\dd\lambda\\
	&=\int_0^1\frac{\dd}{\dd\lambda}\big[\lambda(F^TG_p)_i(t,\lambda y)\big]\dd\lambda
		=(F^TG_p)_i(t,y).
\end{align*}
It follows that $\nabla p=G_p\circ X^{-1}$. Moreover, by differentiating $X_t=v\circ X$, $\Theta\circ X=\vartheta$ and $\det F=1$ with respect to $t$, we see that $(v,p,\Theta)$ solves \eqref{Eq.eulerian-material-start} with $U^\sharp$ in place of $U$.

We emphasize that for a given field $v_{\rm in}$, the condition $v(0)=v_{\rm in}$ in Eulerian coordinates is equivalent to
\begin{equation}\label{Eq.initial-velocity-condition}
	X_t(0)=v_{\rm in}\circ X(0).
\end{equation}
In particular, to prescribe $v(0)$, it suffices to impose \eqref{Eq.initial-velocity-condition} without fixing $X(0)$.

We call a triple $(X,G_p,\vartheta)$ satisfying \eqref{Eq6.2} an exact Lagrangian solution. In the construction below, $(X,G_p,\vartheta)$ also depends on $j$ phase variables $\zeta\in\T^j$, and \eqref{Eq6.2} is satisfied for each fixed $\zeta$. We shall take $\zeta=0$ to recover the solution in Theorem \ref{Thm1.1}.

To specify the phases and the supports of the oscillations, we define
\begin{equation}\label{Eq.road-label-chart}
	\alpha(y):=(y_3,r(y)^2/2),\qquad \alpha_0:=(0,8),\qquad y_h:=(y_1,y_2,0).
\end{equation}
For a frequency vector $m_i\in\R^2$, the corresponding phase is $m_i\cdot(\alpha(y)-\alpha_0)+\zeta_i$. For $s>0$, we denote by $D_s$ the open disk of radius $s$ centered at $\alpha_0$, and by $\mathcal D_s:=\alpha^{-1}(D_s)$ its preimage. All oscillations added to $\vartheta$ will be supported in a fixed compact subset of $\mathcal D_1$.

In order to take the square root of $\vartheta$ after adding the oscillations, for $\gamma_0>0$, we take $\vartheta_{\rm fl}:=\gamma_0^2\chi^2$ with $\chi:=\chi^\flat\circ\alpha$, where $\chi^\flat$ is of Gevrey class $2$, is supported in $D_2$, equals one on $D_1$ and satisfies $0\leq\chi^\flat\leq1$. We shall use the following lemma to recover $\Gamma$.

\begin{lemma}\label{Lem.2.3}
	Let $\vartheta=\vartheta_{\rm fl}+\vartheta_{\rm osc}$, where $\vartheta_{\rm osc}\in C_c^\infty(\mathcal D_1)$ satisfies $\|\vartheta_{\rm osc}\|_{L^\infty}\leq\gamma_0^2/2$. Then $\sqrt{\vartheta}\in C_c^\infty(\mathcal D_2)$ and
	\[\|\sqrt{\vartheta}\|_{L^\infty}\leq\sqrt{3/2}\,\gamma_0.\]
	Moreover, on $\mathcal D_1$, we have
	\[\sqrt{\vartheta}\geq\frac{\gamma_0}{\sqrt2},\qquad \nabla_y\sqrt{\vartheta}=\frac{\nabla_y\vartheta}{2\sqrt{\vartheta}}.\]
\end{lemma}

\begin{proof}
	Recall that $\vartheta_{\rm fl}=\gamma_0^2\chi^2$ and $\chi=1$ on $\mathcal D_1$. Since $\supp\vartheta_{\rm osc}\subset\mathcal D_1$, we have
	\[\sqrt{\vartheta}=\gamma_0\chi+\sqrt{\gamma_0^2+\vartheta_{\rm osc}}-\gamma_0.\]
	By the assumption on $\vartheta_{\rm osc}$, we have
	$\frac{\gamma_0^2}{2}\leq\gamma_0^2+\vartheta_{\rm osc}\leq\frac{3\gamma_0^2}{2}.$
	Hence $\sqrt{\vartheta}\in C_c^\infty(\mathcal D_2)$ and
	\[\|\sqrt{\vartheta}\|_{L^\infty}\leq\sqrt{3/2}\,\gamma_0,\qquad \sqrt{\vartheta}\geq\frac{\gamma_0}{\sqrt2}\quad\text{on }\mathcal D_1.\]
	Differentiating the identity $(\sqrt{\vartheta})^2=\vartheta$ on $\mathcal D_1$ yields the desired formula for $\nabla_y\sqrt{\vartheta}$.
\end{proof}

We write $M:=F_tF^{-1}=(\nabla v)\circ X$. In order to derive the wave amplitude equations below, we first derive the equation for $F$. Differentiating the first equation in \eqref{Eq6.2} with respect to $y$, we obtain
\[F_{tt}+D_yG_p+\vartheta(\nabla^2U^\sharp)(X)F=-(\nabla U^\sharp)(X)\otimes\nabla_y\vartheta.\]
For convenience, we write
\[g:=\nabla_y\vartheta,\qquad \Pi:=(D_yG_p)F^{-1},\qquad \widetilde\Pi:=\Pi+\vartheta(\nabla^2 U^\sharp)(X).\]
Then the equation for $F$ reads
\begin{equation}\label{Eq.material-derivative-road}
	F_{tt}+\widetilde\Pi F=-(\nabla U^\sharp)(X)\otimes g.
\end{equation}
Notice that both $\Pi$ and $\widetilde\Pi$ are symmetric. Indeed, for $1\leq i,j\leq3$, by the curl-free condition in \eqref{Eq6.2}, we have
\[(F^T\Pi F)_{ij}-(F^T\Pi F)_{ji}=\partial_{y_j}(\partial_{y_i}X\cdot G_p)-\partial_{y_i}(\partial_{y_j}X\cdot G_p)=0.\]
Since $F$ is invertible, we infer that $\Pi=\Pi^T$, which along with the definition of $\widetilde\Pi$ yields $\widetilde\Pi=\widetilde\Pi^T$.
On the support of $\vartheta$, $\nabla U^\sharp(X)=-r(X)^{-3}e_r(X)$ and
\begin{equation}\label{Eq6.3}
	\nabla^2U(X)=3r(X)^{-4}e_r(X)\otimes e_r(X)
		-r(X)^{-4}e_\theta(X)\otimes e_\theta(X).
\end{equation}
Let
$\mathcal O:=\left\{\begin{pmatrix}A&0\\0&1\end{pmatrix}:A\in O(2)\right\}.$ Throughout the construction, we impose
\[X(t,Oy)=OX(t,y),\qquad G_p(t,Oy)=OG_p(t,y),\qquad \vartheta(Oy)=\vartheta(y),\qquad \forall\ O\in\mathcal O,\]
for each fixed $\zeta$. The rotational symmetry implies that $\Theta$ and $v$ are axisymmetric, while the reflection symmetry yields $v^\theta=0$.

\subsection{Amplification and return}\label{Subsec.amplification-road}

Given an exact Lagrangian solution $(X,G_p,\vartheta)$ of \eqref{Eq6.2}, we investigate how to add an oscillation to $\vartheta$ so that the gradient of $\Theta$ is amplified, while the leading increment of the velocity gradient vanishes at the end of the amplification interval. The latter condition will be used to construct the next oscillation.

Fix $y_0$ with $\alpha(y_0)=\alpha_0$. For $y\in\mathcal D_5$, we denote by $\beta:=\alpha(y)$ the two-dimensional label. If $X$ is $\mathcal O$-equivariant and $\|X-y\|_{L^\infty}\leq1/8$, reflection in the plane containing $y$ and the axis implies $e_\theta(y)\cdot X=0$, and $e_r(y)\cdot X\geq r(y)-1/8>0$. Hence $\theta(X)=\theta(y)$. We define $r_X:=r(X)$, $X^\flat:=(X_3,r_X)$ and $F^\flat:=D_\beta X^\flat$. From
\[F e_3=\partial_{\beta_1}X,\qquad F e_r(y)=r(y)\partial_{\beta_2}X,\qquad F e_\theta(y)=\frac{r_X}{r(y)}e_\theta(X),\]
we get
\begin{equation}\label{Eq.cartesian-F}
	(e_3,e_r(X),e_\theta(X))^T F(e_3,e_r(y),e_\theta(y))
		=\operatorname{diag}\!\left(F^\flat\operatorname{diag}(1,r(y)),\,\frac{r_X}{r(y)}\right).
\end{equation}
Taking the determinant of both sides of \eqref{Eq.cartesian-F} and using $\det F=1$ in \eqref{Eq6.2}, we obtain
\begin{equation}\label{Eq.road-stokes-det}
	r_X\det F^\flat=1.
\end{equation}
Let $J(\xi_1,\xi_2):=(-\xi_2,\xi_1)$. Given a direction $n\in\R^2\setminus\{0\}$ in the label coordinates, we introduce the wave vector $k$ and its perpendicular direction $K$ by
\begin{equation}\label{Eq.road-wave-vectors}
	k:=(F^\flat)^{-T}n,\qquad K:=F^\flat Jn=r_X^{-1}Jk,\qquad
		K\cdot k=0 .
\end{equation}
The second equality in the definition of $K$ follows from $F^\flat J=(\det F^\flat)J(F^\flat)^{-T}$ and \eqref{Eq.road-stokes-det}.

For a smooth periodic function $\psi$ with mean zero and a frequency parameter $N\geq1$, we add the oscillation $N^{-1}b\psi(z_+)$ to $\vartheta$, where $b$ depends only on the labels and the preceding phases, and $z_+:=Nn\cdot(\beta-\alpha_0)+\zeta_+$. At fixed phase offsets, we have
\begin{equation}\label{Eq.road-wave-scalar}
	\nabla_\beta\bigl(\vartheta+N^{-1}b\psi(z_+)\bigr)
		=\nabla_\beta\vartheta+b\psi'(z_+)n+N^{-1}\psi(z_+)\nabla_\beta b.
\end{equation}
By choosing $N$ sufficiently large, we can make the oscillation small without making its gradient small. To determine the velocity generated by the oscillation, we consider a perturbation of $X^\flat$ with leading term $N^{-1}\psi(z_+)cK$, where the amplitude $c$ is to be determined. At the leading order, the derivative with respect to $\beta$ of the perturbed Lagrangian map is given by
\begin{equation}\label{Eq.road-plane-deformation}
	F^{\flat,*}:=F^\flat+c\psi'(z_+)K\otimes n
		=F^\flat(I+c\psi'(z_+)Jn\otimes n).
\end{equation}
The determinant of the second factor is one because $Jn\cdot n=0$.

For $A\in\{M,\Pi,\widetilde\Pi\}$, we define
\begin{equation}\label{Eq.flat-matrices}
	A^\flat:=
	\begin{pmatrix}
		e_3^T A e_3 & e_3^T A e_r(X)\\
		e_r(X)^T A e_3 & e_r(X)^T A e_r(X)
	\end{pmatrix}.
\end{equation}
Since $\partial_t e_r(X)=0$, we infer from \eqref{Eq.cartesian-F} that $M^\flat=F^\flat_t(F^\flat)^{-1}$. Let $\beta_{\rm ray}:=-\nabla_\beta\vartheta\cdot Jn$. By the definition of $K$ and \eqref{Eq.material-derivative-road}, we have
\[K_t=M^\flat K,\qquad K_{tt}+\widetilde\Pi^\flat K =-\beta_{\rm ray}r_X^{-3}e_2.\]
We take the leading pressure-gradient increment to be $N^{-1}\psi(z_+)(\Pi^\flat cK+qk)$. To determine $c$ and $q$, we substitute the leading increments into the first equation in \eqref{Eq6.2} and require the terms of order $N^{-1}$ to cancel. Using the above equation for $K$, we obtain
\begin{align*}
	0&=(cK)_{tt}+\widetilde\Pi^\flat(cK)+qk-r_X^{-3}be_2\\
	&=c_{tt}K+2c_t M^\flat K+qk-r_X^{-3}(b+\beta_{\rm ray}c)e_2 .
\end{align*}
Taking the inner products of the above equation with $K$ and $k$, respectively, and imposing $c(0)=c_t(0)=0$, we arrive at the following system for the wave amplitudes:
\begin{equation}\label{Eq.road-ray-amplitudes}
	\begin{gathered}
		B:=b+\beta_{\rm ray}c,\qquad Z:=|K|^2c_t,\qquad
			Z_t=r_X^{-3}K_2B,\qquad B_t=\beta_{\rm ray}\frac{Z}{|K|^2},\\
		q|k|^2=r_X^{-3}Bk_2-2c_t\, k\cdot M^\flat K,\qquad
			c(0)=c_t(0)=0 .
	\end{gathered}
\end{equation}
By the initial conditions in \eqref{Eq.road-ray-amplitudes}, we have
\[(cK)(0)=(cK)_t(0)=0.\]
We next compute the leading increments of $(F^\flat)^{-T}\nabla_\beta\vartheta$ and $M^\flat$. Since $(Jn\otimes n)^2=0$, we infer from \eqref{Eq.road-plane-deformation} that
\[(F^{\flat,*})^{-1}=(I-c\psi'Jn\otimes n)(F^\flat)^{-1},\]
where $\psi'=\psi'(z_+)$. Using the definitions of $B$ and $k$, we obtain
\begin{align*}
	(F^{\flat,*})^{-T}\bigl(\nabla_\beta\vartheta+b\psi'n\bigr)=(F^\flat)^{-T}\bigl(\nabla_\beta\vartheta+\psi'(b-c\,Jn\cdot\nabla_\beta\vartheta)n\bigr)=(F^\flat)^{-T}\nabla_\beta\vartheta+\psi'Bk.
\end{align*}
On the other hand, since $z_+$ is independent of $t$, by \eqref{Eq.road-plane-deformation}, we have
\begin{align*}
	F^{\flat,*}_t(F^{\flat,*})^{-1}=F^\flat_t(F^\flat)^{-1}+c_t\psi' F^\flat(Jn\otimes n)(F^\flat)^{-1}=M^\flat+\psi'c_tK\otimes k.
\end{align*}
For convenience, we write
\[\mathbf g^\flat:=r_X^{-3}(F^\flat)^{-T}\nabla_\beta\vartheta,\qquad \mathfrak B:=r_X^{-3}B,\qquad \mathfrak Z:=r_XZ,\qquad \widehat k:=\frac{k}{|k|}.\]
We also denote
\[\mathbf g^{\flat,*}:=r_X^{-3}(F^{\flat,*})^{-T}(\nabla_\beta\vartheta+b\psi'n),\qquad M^{\flat,*}:=F^{\flat,*}_t(F^{\flat,*})^{-1}.\]
By \eqref{Eq.road-wave-vectors} and the definition of $Z$, we have
\[c_tK\otimes k=\frac{Z}{|K|^2}K\otimes k=r_XZJ\widehat k\otimes\widehat k.\]
At $y=y_0$ and $\zeta_+=0$, we have $z_+=0$. Taking $\psi'(0)=1$, we obtain
\begin{equation}\label{Eq.road-ray-changes}
	\mathbf g^{\flat,*}-\mathbf g^\flat=\mathfrak B k,\qquad M^{\flat,*}-M^\flat=\mathfrak ZJ\widehat k\otimes\widehat k.
\end{equation}
In the $(z,r)$ coordinates, $\omega^\theta=M^\flat_{21}-M^\flat_{12}$. By \eqref{Eq.road-ray-changes},
\[(M^{\flat,*}_{21}-M^{\flat,*}_{12})-(M^\flat_{21}-M^\flat_{12}) =\mathfrak Z(\widehat k_1^2+\widehat k_2^2)=\mathfrak Z .\]
In view of \eqref{Eq.road-ray-changes}, our goal is to find a time $t_R$ such that $Z(t_R)=0$ and $\mathfrak B(t_R)|k(t_R)|$ is large.

For this purpose, we consider the following class of background solutions. Let $G>0$ and let $\nu=(\delta,\nu_2)$ be a unit vector with positive components and small $\delta>0$. Given a starting time $t_0$, write
\[s:=\sqrt G(t-t_0),\qquad L:=\frac{3}{\delta\sqrt{G\nu_2}},\qquad U:=t_0+L.\]
We assume that the background solution satisfies the following estimate on $[t_0,U]$:
\begin{equation}\label{Eq.road-comparison}
	\left|\frac{M^\flat}{\sqrt G}+s\delta J\nu\otimes\nu\right|
		+\left|\frac{\mathbf g^\flat}{G}+\nu\right|\leq\delta^{10}
		\quad\text{at }y_0.
\end{equation}
We choose the direction of the new oscillation by taking $n:=(F^\flat(t_0,y_0))^Te_1$. Then $k(t_0,y_0)=e_1$ in the $(z,r)$ frame. By \eqref{Eq.road-wave-vectors} and \eqref{Eq.road-comparison}, we have
\[r_X(t_0,y_0)^{-2}\beta_{\rm ray}(y_0) =-\mathbf g^\flat(t_0,y_0)\cdot Je_1 \geq G(\nu_2-\delta^{10})>0 .\]
By differentiating $k=(F^\flat)^{-T}n$, we have $k_t=-(M^\flat)^Tk$. Replacing $M^\flat$ by $-s\delta\sqrt G\,J\nu\otimes\nu$ in this equation, we obtain
\[\partial_s k=s\delta(\nu\otimes J\nu)k,\qquad k|_{s=0}=e_1.\]
Since $(\nu\otimes J\nu)^2=0$ and $J\nu\cdot e_1=-\nu_2$, the solution to the above equation is given by
\begin{equation}\label{Eq.road-comparison-covector}
	k^*(s):=e_1-\tfrac12s^2\delta\nu_2\nu,\qquad
		k_1^*(s)=1-\tfrac12s^2\delta^2\nu_2 .
\end{equation}
With $K_2=r_X^{-1}k_1$, the equations for $B,Z$ in \eqref{Eq.road-ray-amplitudes} read
\[Z_t=r_X^{-4} k_1 B,\qquad B_t=\frac{\beta_{\rm ray}}{|K|^2}Z .\]
By the first equation, as long as $B>0$, the sign of $Z_t$ is the same as that of $k_1$. On the other hand, since $\beta_{\rm ray}>0$ at the marked label, the second equation implies $B_t>0$ when $Z>0$. Notice from \eqref{Eq.road-comparison-covector} that $k_1^*$ changes its sign from positive to negative at $s=\sqrt{2}/(\delta\sqrt{\nu_2})$. In the following lemma, we show that $Z$ returns to zero and give the estimates of the wave amplitudes which are needed to construct the next oscillation.

\begin{lemma}\label{Lem.road-return}
	Let $(X,G_p,\vartheta)$ be an exact $\mathcal O$-equivariant Lagrangian solution on $[0,U]$ with $\|X-y\|_{L^\infty}\leq1/8$. Suppose that \eqref{Eq.road-comparison} holds and that
	\begin{align}
		U\|M(0)\|_{L^\infty}+\sup_{y,\zeta}\int_0^U(U-t)\lp(\widetilde\Pi(t,y,\zeta))\dd t
		&\leq\tfrac13,\label{Eq.road-cap}\\
		\|M(0)\|_{L^\infty}+\int_0^U\|\lp(\widetilde\Pi(t))\|_{L^\infty}\dd t
		&\leq\delta\sqrt G.\label{Eq.road-history}
	\end{align}
	Take $b=1$ in \eqref{Eq.road-ray-amplitudes} and denote the corresponding amplitude $B$ by $B_1$. We write $d(t):=|K(t)|B_1(t)$ along the marked particle trajectory. Then for sufficiently small $\delta>0$, the first zero $t_R$ of $Z$ after $t_0+G^{-1/2}$ is simple and satisfies
	\[0.66L<t_R-t_0<0.67L.\]
	Moreover, defining $\nu_+:=-\widehat k(t_R)$, we have
	\[\frac25\delta\leq(\nu_+)_1\leq\frac35\delta,\qquad (\nu_+)_2>0.\]
	The function $d$ is positive and there exist two absolute constants $c,C>0$ such that
	\[\sup_{0\leq t\leq t_0+G^{-1/2}}d(t)\leq C\mathrm e^{-c/\sqrt\delta}d(t_R),\qquad \sup_{0\leq t\leq U}d(t)\leq Cd(t_R).\]
\end{lemma}

Lemma \ref{Lem.road-return} is proved in Subsection \ref{Subsec.first-return}. The role of \eqref{Eq.road-cap} and \eqref{Eq.road-history} is to control $d$ and $d_t$ at $t_0$. Indeed, with $\widehat K:=K/|K|$, we shall prove in Section \ref{Sec.rays} that
\begin{align*}
	d_{tt}=\bigl(|\partial_t\widehat K|^2
		-\widehat K\cdot\widetilde\Pi^\flat\widehat K\bigr)d,\quad
	d(t)\geq\tfrac23\max_{0\leq s\leq t}d(s),\quad
		d_t(t_0)\geq-\tfrac32\delta\sqrt G\,d(t_0).
\end{align*}
We now choose the gradient for the next step. Let $G_+>0$ be sufficiently large. By the linearity of \eqref{Eq.road-ray-amplitudes} in $b$ and by \eqref{Eq.road-wave-vectors}, we have $\mathfrak B(t_R)|k(t_R)|=r_X(t_R)^{-2}b\,d(t_R)$. In order to obtain a gradient increment of size $G_+$, we take
\begin{equation}\label{Eq.road-next-size}
	b(y_0)=\frac{r_X(t_R,y_0)^2G_+}{d(t_R)},\qquad
		\mathfrak B(t_R)k(t_R)=-G_+\nu_+ .
\end{equation}
At $t_R$ we have $\mathfrak Z=0$. Thus, by \eqref{Eq.road-ray-changes} and \eqref{Eq.road-next-size}, we obtain
\[M^{\flat,*}(t_R)=M^\flat(t_R),\qquad \mathbf g^{\flat,*}(t_R)=\mathbf g^\flat(t_R)-G_+\nu_+ .\]
In particular, we can make $|M^{\flat,*}(t_R)|/\sqrt{G_+}$ arbitrarily small by increasing $G_+$. Moreover, by \eqref{Eq.road-ray-amplitudes}, we obtain
\[\mathfrak Z_t(t_R)=r_X(t_R)Z_t(t_R)=\mathfrak B(t_R)k_1(t_R) =-G_+(\nu_+)_1 .\]
Thus the time derivative of $M^{\flat,*}-M^\flat$ at $t=t_R$ is $-G_+(\nu_+)_1J\nu_+\otimes\nu_+$. The following lemma will be used to obtain an estimate of the form \eqref{Eq.road-comparison} with $(t_0,G,\nu)$ replaced by $(t_R,G_+,\nu_+)$.

\begin{lemma}\label{Lem.road-after-return}
	Let the wave amplitudes associated with an $\mathcal O$-equivariant Lagrangian triple satisfy $Z(t_0)=0$, $\mathfrak B(t_0)>0$ and $\mathfrak B(t_0)k(t_0)=-G\nu$, where $\nu=(\delta,\nu_2)$, $s=\sqrt G(t-t_0)$ and $L=3/(\delta\sqrt{G\nu_2})$ are as above. Suppose that along the marked particle trajectory, the background satisfies
	\[|M^\flat|\leq\eta\sqrt G,\qquad |\mathbf g^\flat|\leq\eta G\quad\text{on }[t_0,t_0+L],\]
	where $0<\eta\leq c\delta^3$ for a sufficiently small absolute constant $c$. Then the quantities in \eqref{Eq.road-ray-changes} satisfy
	\[\left|\frac{M^{\flat,*}}{\sqrt G}+s\delta J\nu\otimes\nu\right| +\left|\frac{\mathbf g^{\flat,*}}{G}+\nu\right| \leq \frac{C\eta}{\delta^2}.\]
\end{lemma}

We prove the lemma in Subsection \ref{Subsec.first-return}. Let $L_+:=3/(\delta_+\sqrt{G_+(\nu_+)_2})$, where $\delta_+:=(\nu_+)_1$. We take $G_+$ large enough that $L_+\leq L/8$. Since $t_R-t_0<0.67L$, the new interval $[t_R,t_R+L_+]$ lies in $[t_0,t_0+L]$. On the new interval, it follows from \eqref{Eq.road-comparison} that
\[\frac{|M^\flat|}{\sqrt{G_+}}+\frac{|\mathbf g^\flat|}{G_+} \leq C\left(\sqrt{\frac G{G_+}}+\frac G{G_+}\right).\]
We choose $G_+$ sufficiently large so that $\eta:=C(\sqrt{G/G_+}+G/G_+)$ satisfies the smallness condition of Lemma \ref{Lem.road-after-return} and $C\eta/\delta_+^2\leq\delta_+^{10}/2$. Applying Lemma \ref{Lem.road-after-return}, we obtain \eqref{Eq.road-comparison} for the leading terms in \eqref{Eq.road-ray-changes} with the new parameters, with $\delta_+^{10}/2$ in place of $\delta_+^{10}$. It remains to construct an exact Lagrangian solution satisfying the estimates \eqref{Eq.road-comparison} and \eqref{Eq.road-cap} needed in the next step.

\subsection{Localized waves and exact correction}\label{Subsec.correction-road}

We first construct an approximate solution with the leading increments derived in Subsection \ref{Subsec.amplification-road}, and require that the last two equations in \eqref{Eq6.2} hold exactly. We then solve a mixed boundary-value problem to remove the residual in the first equation.

Take $b$ supported in $\mathcal D_1$ and define $\Psi$ by
\[\Psi'=\psi,\qquad \int_\T\Psi(z)\dd z=0.\] For the direction $n\in\R^2\setminus\{0\}$, we define
\begin{equation}\label{Eq10.1}
	\boldsymbol n:=\nabla_y(n\cdot\alpha)=n_1e_3+n_2y_h,\qquad
		\boldsymbol l:=\nabla_y\theta\times\boldsymbol n=-n_2e_3+n_1\frac{y_h}{r(y)^2}.
\end{equation}
Let $\epsilon:=N^{-1}$. In order to preserve $\det D_yX=1$, we take the time-one map $\Phi$ of the following vector field in an auxiliary parameter:
\begin{equation}\label{Eq.road-wave-generator}
	\upsilon:=\nabla_y\theta\times\nabla_y(\epsilon^2c\Psi(z_+))
		=\epsilon c\psi(z_+)\boldsymbol l+\epsilon^2\Psi(z_+)\nabla_y\theta\times\nabla_y c .
\end{equation}
For each fixed $t$ and fixed phase offsets, $\upsilon=-\Curl_y(\epsilon^2c\Psi(z_+)\nabla_y\theta)$ with $\supp c\subset\mathcal D_1$. Hence $\Div_y\upsilon=0$ and $\det D_y\Phi=1$. Notice also from \eqref{Eq.cartesian-F} that the first two components of $F\boldsymbol l$ in the frame $(e_3,e_r(X),e_\theta(X))$ are given by $K=F^\flat Jn$. We construct the approximate solution $(X^a,G_p^a,\vartheta^+)$ by taking
\begin{equation}\label{Eq10.3}
	\begin{gathered}
		X^a:=X\circ\Phi,\qquad F^a:=D_yX^a,\qquad \vartheta^+:=\vartheta+\epsilon b\psi(z_+),\\
		G_p^a:=G_p\circ\Phi+(F^a)^{-T}\nabla_y(\epsilon^2q\Psi(z_+)).
	\end{gathered}
\end{equation}

By \eqref{Eq10.3}, $\det F^a=1$. Moreover, using $F^TG_p=\nabla_y(p\circ X)$, we have
\[(F^a)^TG_p^a=\nabla_y\big((p\circ X)\circ\Phi+\epsilon^2q\Psi(z_+)\big).\]
Hence $(X^a,G_p^a,\vartheta^+)$ satisfies the last two equations in \eqref{Eq6.2}. It remains to estimate the residual in the first equation.

For this purpose, we use two different sets of phase coordinates. With $z_i:=m_i\cdot(\beta-\alpha_0)+\zeta_i$, on the support of the wave we have
\begin{equation}\label{Eq.road-phase-derivative}
	\partial_{\beta_l}\big|_\zeta
		=\partial_{\beta_l}\big|_z+\sum_i(m_i)_l\partial_{z_i},
		\qquad l=1,2 .
\end{equation}
Since $b$ is independent of the new phase, only the preceding frequencies appear when we differentiate $b$ by using \eqref{Eq.road-phase-derivative}. Let $R:=3+\sum_i|m_i|$, where the sum is over the preceding phases, and let $\mu:=R/N$. Then for $l=1,2$, we have
\[N^{-1}\big\|\partial_{\beta_l}b\big|_\zeta\big\|_{L^\infty} \leq \mu\max\left\{\big\|\partial_{\beta_l}b\big|_z\big\|_{L^\infty}, \ \max_i\|\partial_{z_i}b\|_{L^\infty}\right\}.\]
We take $\max_i\|\partial_{z_i}b\|_{L^\infty}:=0$ if there are no preceding phases. To control higher-order derivatives, we use the Gevrey norms $\mathcal A_\varrho$ and $\mathcal I_\varrho$ defined in Subsection \ref{Subsec.covariance}, with weights $\varrho^k/(k!)^2$ for derivatives of order $k$. We write
\[F^*:=F+c\psi'(z_+)(F\boldsymbol l)\otimes\boldsymbol n,\qquad E^a:=X^a_{tt}+G_p^a+\vartheta^+(\nabla U^\sharp)(X^a).\]
The Gevrey estimates for the background solution and the amplitudes of the first oscillation will be established in Lemmas \ref{Lem.9.1} and \ref{Lem.seed-trial}. For the subsequent oscillations, we shall use the induction hypothesis \eqref{Eq.coefficient-radius} and Lemma \ref{Lem.wave-local-cutoff}. Since $\psi$ and $\Psi$ are trigonometric polynomials (see \eqref{Eq11.4}), we can choose $0<\varrho\leq c_*$ and $P\geq2$ before choosing $N$, such that
\begin{align*}
	&\max_{H\in\{F,F^{-1},F_t,F_{tt},\widetilde\Pi,\vartheta,g,b,c,c_t,c_{tt},q\}}\|H\|_{\mathcal A_\varrho}\leq P,\quad \max_{1\leq p\leq3}\|(\nabla^p U^\sharp)(X)\|_{\mathcal A_\varrho}\leq P,\\
	&\qquad\|\psi\|_{A_\varrho(\T)},\ \|\Psi\|_{A_\varrho(\T)},\ \varrho^{-1},\ |n|+|n|^{-1}\leq P.
\end{align*}
Suppose that $\|X-y\|_{L^\infty}\leq1/8-\eta$ for some $0<\eta\leq1/8$. For $\mu P^C\leq c\eta$, we shall prove in Proposition \ref{Prop.10.2} that
\begin{align*}
	\sum_{l=0}^2\|\partial_t^l(F^a-F^*)\|_{\mathcal A_{\varrho/2}}\leq\mu P^C=\frac{RP^C}{N},\quad
	\|E^a\|_{\mathcal I_{\varrho/2}}\leq N^{-1}\mu P^C=\frac{RP^C}{N^2}.
\end{align*}

We next correct $(X,G_p)$ with $\vartheta$ fixed. Suppose that $(X,G_p,\vartheta)$ satisfies
\[\det F=1,\qquad \Curl_y(F^TG_p)=0,\qquad X_t(0)=v_{\rm in}\circ X(0).\]
For a volume-preserving diffeomorphism $\Phi(t,\cdot)$ of $\R^3$ and a scalar function $\pi$, we define
\[X^+:=X\circ\Phi,\qquad F^+:=D_yX^+,\qquad G_p^+:=(G_p+F^{-T}\nabla_y\pi)\circ\Phi.\]
Since $F^+=(F\circ\Phi)D_y\Phi$ and $F^TG_p=\nabla_y(p\circ X)$, we have
\begin{align*}
	\det F^+&=(\det F)\circ\Phi\,\det D_y\Phi=1,\\
	(F^+)^TG_p^+&=(D_y\Phi)^T\big((F^TG_p+\nabla_y\pi)\circ\Phi\big)=\nabla_y\big((p\circ X+\pi)\circ\Phi\big).
\end{align*}
On the other hand, differentiating $X^+=X\circ\Phi$ with respect to $t$, we get
\[X_t^+=X_t\circ\Phi+(F\circ\Phi)\Phi_t.\]
Hence, under the conditions
\[\Phi_t(0)=0,\qquad \Phi(\tau)=\id,\]
we have
\[X_t^+(0)=v_{\rm in}\circ X(0)\circ\Phi(0)=v_{\rm in}\circ X^+(0),\qquad X^+(\tau)=X(\tau).\]

To construct $\Phi$, we take $\Phi:=\Phi_1$, where
\begin{equation}\label{Eq.Phi-lambda-eq}
	\partial_\lambda\Phi_\lambda=w(t,\Phi_\lambda),\qquad \Phi_0(t,y)=y,\qquad \Div_y w=0.
\end{equation}
Let $w$ satisfy
\[w_t(0)=0,\qquad w(\tau)=0.\]
By $\Div_y w=0$, we have $\det D_y\Phi_\lambda=1$. Since $w(\tau)=0$, we also have $\Phi_\lambda(\tau)=\id$ for all $\lambda\in[0,1]$. To verify $\Phi_t(0)=0$, we differentiate \eqref{Eq.Phi-lambda-eq} with respect to $t$, thus
\[\partial_\lambda\partial_t\Phi_\lambda=w_t(t,\Phi_\lambda)+(D_yw)(t,\Phi_\lambda)\partial_t\Phi_\lambda.\]
At $t=0$, by $w_t(0)=0$, we obtain
\[\partial_\lambda\partial_t\Phi_\lambda(0)=(D_yw)(0,\Phi_\lambda(0))\partial_t\Phi_\lambda(0).\]
Since $\partial_t\Phi_0(0)=0$, we get $\partial_t\Phi_\lambda(0)=0$ for all $\lambda\in[0,1]$. In particular, $\Phi_t(0)=0$. To determine $w$ and $\pi$, we consider
\[E_\lambda:=(X\circ\Phi_\lambda)_{tt}+(G_p+\lambda F^{-T}\nabla_y\pi)\circ\Phi_\lambda+\vartheta(\nabla U^\sharp)(X\circ\Phi_\lambda).\]
Since $\Phi_0=\id$, we have $E_0=X_{tt}+G_p+\vartheta(\nabla U^\sharp)(X)=:E$. By $\partial_\lambda\Phi_\lambda|_{\lambda=0}=w$, we obtain
\begin{align*}
	\partial_\lambda E_\lambda\big|_{\lambda=0}
	&=(Fw)_{tt}+D_yG_p\,w+F^{-T}\nabla_y\pi+\vartheta(\nabla^2U^\sharp)(X)Fw\\
	&=(Fw)_{tt}+\big(\Pi+\vartheta(\nabla^2U^\sharp)(X)\big)Fw+F^{-T}\nabla_y\pi\\
	&=(Fw)_{tt}+\widetilde\Pi Fw+F^{-T}\nabla_y\pi.
\end{align*}
Multiplying the last identity by $F^T$, we obtain the following linear problem for $(w,\nabla_y\pi)$:
\begin{equation}\label{Eq6.1}
	Lw+\nabla_y\pi=f,\quad
		Lw:=F^T\big((Fw)_{tt}+\widetilde\Pi Fw\big),\quad
		\Div_y w=0,\quad w_t(0)=0,\quad w(\tau)=0.
\end{equation}
For the correction problem, we take $f:=-F^TE$ so that $\partial_\lambda E_\lambda|_{\lambda=0}=-E$. In order to solve \eqref{Eq6.1}, we need a coercive estimate for the operator $L$. Let $W:=Fw$. Since $W(\tau)=0$ and $W_t(0)=M(0)W(0)$, integrating by parts in $t$ yields
\begin{align*}
	-\int_0^\tau\int_{\mathcal Y} w\cdot Lw\,\dd y\,\dd\zeta\,\dd t
	&=\int_0^\tau\int_{\mathcal Y}\big(|W_t|^2-W\cdot\widetilde\Pi W\big)\dd y\,\dd\zeta\,\dd t\\
	&\quad+\int_{\mathcal Y}W(0)\cdot M(0)W(0)\dd y\,\dd\zeta .
\end{align*}
For the coercive estimate, we only need an upper bound on the largest eigenvalue of $\widetilde\Pi$, in addition to the control of the term at $t=0$. More precisely, for some $0<\kappa\leq1$, we impose
\begin{equation}\label{Eq6.4}
	\tau\|M(0)\|_{L^\infty}+\sup_{(y,\zeta)\in\mathcal Y}\int_0^\tau(\tau-t)\lp(\widetilde\Pi(t,y,\zeta))\dd t\leq1-\kappa .
\end{equation}
Since $W(\tau)=0$, by the Cauchy-Schwarz inequality, for each $(y,\zeta)$ we have
\[|W(t)|^2\leq(\tau-t)\int_t^\tau |W_s(s)|^2\dd s .\]
By the definition of $\lp(\widetilde\Pi)$ and by \eqref{Eq6.4}, we infer that
\[-\int_0^\tau\int_{\mathcal Y}w\cdot Lw\,\dd y\,\dd\zeta\,\dd t \geq\kappa\int_0^\tau\|W_t\|_{L^2}^2\dd t .\]

\begin{lemma}\label{Lem.6.1}
	Let $F,F^{-1},F_t,F_{tt}$ and $\widetilde\Pi$ be bounded and continuous on $[0,\tau]\times\mathcal Y$, with $\widetilde\Pi=\widetilde\Pi^T$. Suppose that \eqref{Eq6.4} holds and that $P\geq2$ satisfies
	\[\max\big\{\|F\|_{L^\infty},\|F^{-1}\|_{L^\infty},\|F_t\|_{L^\infty},\|F_{tt}\|_{L^\infty},\|\widetilde\Pi\|_{L^\infty},\tau,\tau^{-1},\kappa^{-1}\big\}\leq P.\]
	Then for any $f\in C([0,\tau];L^2(\mathcal Y))$, system \eqref{Eq6.1} admits a unique solution $(w,\nabla_y\pi)$ with $w\in C^2([0,\tau];L^2)$ and $\nabla_y\pi\in C([0,\tau];L^2)$. Moreover, there exists an absolute constant $C_{\rm lin}\geq1$ such that
	\begin{equation}\label{Eq6.5}
		\sum_{q=0}^2\sup_t\|\partial_t^qw(t)\|_{L^2}+\sup_t\|\nabla_y\pi(t)\|_{L^2}
			\leq P^{C_{\rm lin}}\sup_t\|f(t)\|_{L^2}.
	\end{equation}
\end{lemma}

Lemma \ref{Lem.6.1} is proved in Subsection \ref{Subsec.linear-inverse} by the Lax-Milgram theorem. The Gevrey estimates in Subsection \ref{Subsec.covariance} allow us to use a Newton iteration. By \eqref{Eq.road-phase-derivative}, a derivative at fixed $\zeta$ introduces a factor $N_*:=3+\sum_i|m_i|$, including the new frequency $Nn$. In Subsection \ref{Subsec.newton} we prove
\[N_*\|E^+\|_{\mathcal I_{\varrho-8e}} \leq Q_e^C \bigl(N_*\|E\|_{\mathcal I_\varrho}\bigr)^2 .\]
Here $0<8e<\varrho$, and $Q_e$ depends on $P$, the number of phases and $e^{-1}$. For the approximate solution in \eqref{Eq10.3}, since $N_*\leq CNP^C$, its residual $E^a$ satisfies $N_*\|E^a\|_{\mathcal I}\leq\mu P^C$. As $\mu=R/N$, the smallness condition for the Newton iteration can be achieved by taking $N$ sufficiently large.

To iterate the above correction, we still need to verify \eqref{Eq6.4} after adding the new oscillation. The leading pressure Hessian increment contains $\psi' qk\otimes k$. Let $Q:=q|k|^2$. We have
\[\lp(\widetilde\Pi+\psi' qk\otimes k) \leq\lp(\widetilde\Pi)+\max(0,\psi'Q).\]
In Subsection \ref{Subsec.first-return}, we shall prove that $Q(t,y_0)\leq0$ for $t_0+G^{-1/2}\leq t\leq t_0+L$. For $t<t_0+G^{-1/2}$, we use the first estimate of $d$ in Lemma \ref{Lem.road-return} to show that $|Q(t,y_0)|\leq\alpha_j/8$ at the $(j+1)$th step, where $\alpha_j:=2^{-j-8}$. In Subsection \ref{Subsec.wave-step}, we choose the support of $b$ so that $\sup_{\supp b}Q^+\leq\alpha_j/4$. We then choose a trigonometric polynomial $\psi$ satisfying $\psi'(0)=1$ and $-1/m\leq\psi'\leq1$. It follows that
\[(\psi'Q)^+\leq\max(Q^+,|Q|/m)\leq \alpha_j/4 \qquad\text{if } m\geq 8\|Q\|_{L^\infty}/\alpha_j .\]
Since $\psi'(0)=1$, the choice of $\psi$ leaves the gradient increment $\mathfrak B k$ in \eqref{Eq.road-ray-changes} unchanged at $(y,\zeta)=(y_0,0)$. Moreover, $\sum_{j\geq0}\alpha_j<\infty$.

Finally, let us specify the parameters for the first oscillation. For $0<\sigma<1$, we define $\nu_0:=(\sigma,\sqrt{1-\sigma^2})$ and $G_0:=\sigma^{-400}$. Before adding the first oscillation, $\vartheta=\vartheta_{\rm fl}=\gamma_0^2$ on $\mathcal D_1$, which implies $\beta_{\rm ray}=0$ and $B=b$ in \eqref{Eq.road-ray-amplitudes}. Taking the initial map to be the identity, we choose $k(0,y_0)=-\nu_0$ and $b(y_0)=4^3G_0$. Then by \eqref{Eq.road-ray-amplitudes}, we have
\[\mathfrak B(0)k(0)=-G_0\nu_0,\qquad \mathfrak Z(0)=0,\qquad \mathfrak Z_t(0)=-G_0(\nu_0)_1\]
at $y_0$. In Subsection \ref{Subsec.seed}, we shall establish \eqref{Eq.road-comparison} for the first exact Lagrangian solution. In Subsection \ref{Subsec.wave-step}, we construct the next exact Lagrangian solution by choosing the amplitude according to \eqref{Eq.road-next-size} and correcting the residual by using \eqref{Eq6.1}.

\subsection{A sequence of exact Lagrangian solutions}\label{Subsec.sequence-road}

Besides the sizes $G_j$ of the amplified gradients and the frequency parameters $N_j$, we need to choose the Fourier cutoff parameters $B_j$ and the numbers $d_j$ of retained phase variables in the construction of the sequence of exact Lagrangian solutions.

Let $u_b\in H^\infty_\sigma(\R^3)$ be axisymmetric without swirl. Since $u_b$ need not be of Gevrey class, we first approximate $u_b$ by its Fourier truncation. We fix a radial function $\chi_{\rm F}\in C_c^\infty(\R^3;[0,1])$ with $\chi_{\rm F}|_{\{|\xi|\leq1\}}=1$ and $\chi_{\rm F}|_{\{|\xi|\geq2\}}=0$, and define
\begin{equation}\label{Eq.road-fourier}
	\widehat{P_Bu_b}(\xi):=\chi_{\rm F}(\xi/B)\widehat u_b(\xi).
\end{equation}
Since $\chi_{\rm F}$ is radial, we have
\[\Div(P_Bu_b)=0,\qquad (P_Bu_b)(Ox)=O(P_Bu_b)(x)\quad(O\in\mathcal O).\]
Moreover, for any multi-index $\gamma$ and $s\geq0$, $\|\partial^\gamma P_Bu_b\|_{H^s}\leq(2B)^{|\gamma|}\|u_b\|_{H^s}$. At the $j$th step, we first add the oscillation $N_j^{-1}b\psi$ without changing the initial velocity $P_{B_{j-1}}u_b$, and then replace $P_{B_{j-1}}u_b$ by $P_{B_j}u_b$. To estimate the additional correction in Section \ref{Sec.sequence}, we shall use
\[\|(P_{B_j}-P_{B_{j-1}})u_b\|_{H^4} \leq 2B_{j-1}^{4-k}\|u_b\|_{H^k}.\]
Here $B_j\geq B_{j-1}\geq1$ and $k\in\mathbb Z_{\geq4}$. Since $u_b\in H^k$ for any $k$, we let $k$ increase with $j$ and choose $B_j\to\infty$ such that $\log B_j=o(\log N_j)$.

At the $j$th step, we retain the $d_j$ most recent phase offsets and set the other offsets equal to zero. Since \eqref{Eq6.2} holds for each fixed $\zeta$, the restriction of an exact Lagrangian solution to $\zeta_1=0$ is still an exact Lagrangian solution. However, under the restriction $\zeta_1=0$, we have $z_1=m_1\cdot(\beta-\alpha_0)$, and hence
\[\partial_{\beta_l}\big(G\big|_{\zeta_1=0}\big)=\big(\partial_{\beta_l}\big|_z G+(m_1)_l\partial_{z_1}G\big)\big|_{\zeta_1=0},\qquad l=1,2,\]
where the derivative on the left-hand side is taken with $z_2,\ldots,z_{d_j}$ fixed. By Lemma \ref{Lem.12.3}, the Gevrey estimates for the restricted functions hold at radius
\[\frac{\varrho}{2(1+|m_{1,1}|+|m_{1,2}|)}.\]
The restriction also introduces a factor $C(1+\varrho^{-1})$ in the estimate in $\mathcal I$. In Section \ref{Sec.sequence}, we shall choose $d_j\to\infty$ together with the frequencies and the Fourier cutoffs so that the accumulated losses in the Gevrey estimates and the trace estimates are of order $N_j^{o(1)}$ (see \eqref{Eq13.3}).

With the initial inclination $\sigma$ introduced in Subsection \ref{Subsec.correction-road}, we take
\begin{equation}\label{Eq.road-frequencies}
	G_j:=\sigma^{-400(11/10)^j},\qquad
		N_j:=\left\lceil \exp\bigl(\Lambda(6/5)^j\bigr)\right\rceil .
\end{equation}
We first take $\sigma$ sufficiently small such that $L_0:=3/(\sigma\sqrt{G_0(\nu_0)_2})<\tau$. With $\sigma$ fixed, it follows from \eqref{Eq.road-frequencies} that $\log G_j=o(\log N_j)$. At the $j$th step, we retain the phase offsets $\zeta_{j-d_j+1},\ldots,\zeta_j$. For $j\geq1$, we define
\[R_{j-1}:=3+\sum_{i=j-d_{j-1}}^{j-1}|m_i|=3+\sum_{i=j-d_{j-1}}^{j-1}N_i|n_i|,\qquad \mu_j:=\frac{R_{j-1}}{N_j}.\] The parameter $\Lambda$ will be chosen sufficiently large to ensure $\mu_jP_{j-1}\leq N_j^{-1/7}$ for all $j\geq1$, where $P_{j-1}$ is the parameter controlling the bounds of the preceding solution and the amplitudes in the single-step construction. The precise choices of $B_j$ and $d_j$ are given in Section \ref{Sec.sequence}.

\begin{proposition}\label{Prop.road-sequence}
	Let $u_b\in H^\infty_\sigma(\R^3)$ be axisymmetric without swirl and let $\tau>0$ and $\gamma_0\in(0,1]$. There exist parameters $\sigma,\Lambda$ in \eqref{Eq.road-frequencies} and a sequence of $\mathcal O$-equivariant solutions $(X_j,G_{p,j},\vartheta_j)$ of \eqref{Eq6.2} on $[0,U_j]$ for $j\in\mathbb Z_{\geq0}$, such that the following properties hold at $\zeta=0$.
	\begin{enumerate}[label=\textup{(\roman*)}]
		\item For each $j\geq0$, the initial velocity satisfies $X_{j,t}(0)=P_{B_j}u_b\circ X_j(0)$ with $B_j\to\infty$ as $j\to\infty$. Moreover, $\supp(\vartheta_j-\vartheta_{\rm fl})$ is contained in a fixed compact subset of $\mathcal D_1$, and
		\[\|X_j-y\|_{L^\infty}\leq c_\sharp\leq1/16,\qquad \|\vartheta_j-\vartheta_{\rm fl}\|_{L^\infty}\leq3\gamma_0^2/8 .\]
		\item There exist times $t_j\uparrow T$ with $0<T<U_0<\tau$ and unit vectors $\nu_j=(\delta_j,(\nu_j)_2)$ with positive components and $\delta_0=\sigma$, such that for $L_j:=3/(\delta_j\sqrt{G_j(\nu_j)_2})$, we have
		\begin{align*}
			t_j<T<t_j+L_j\leq U_j,\quad 0.66L_j<t_{j+1}-t_j<0.67L_j,\quad
			\frac25\delta_j\leq\delta_{j+1}\leq\frac35\delta_j.
		\end{align*}
		\item There exist two constants $C_b,H_*>0$, independent of $j$, such that $U_0C_b+U_0^2H_*/2\leq1/3$ and
		\[\|X_{j,t}\|_{L^\infty}\leq2C_b,\qquad \|M_j(0)\|_{L^\infty}\leq C_b,\qquad \lp(\widetilde\Pi_j)\leq H_*.\]
		\item Let $\mathbf g_j:=r(X_j)^{-3}F_j^{-T}\nabla_y\vartheta_j$. Then $|\mathbf g_j(t_j,y_0)|\geq(1-\delta_j^{10})G_j$ and
		\begin{equation}\label{Eq.road-peak-errors}
			\sum_{i>j}|\mathbf g_i(t_j,y_0)-\mathbf g_{i-1}(t_j,y_0)|\leq 2.
		\end{equation}
	\end{enumerate}
\end{proposition}

Proposition \ref{Prop.road-sequence} is proved in Section \ref{Sec.sequence}. In particular, \eqref{Eq.road-peak-errors} follows from the first estimate of $d$ in Lemma \ref{Lem.road-return} applied to the leading terms of the increments with index $i>j$, together with the estimates of the corrections. Consequently $|\mathbf g_i(t_j,y_0)|\geq(1-\delta_j^{10})G_j-2$ for all $i>j$.

\subsection{Smooth convergence}\label{Subsec.convergence-road}

We now study the convergence of the sequence in Proposition \ref{Prop.road-sequence}. Let $0<S<T$ and $s\in\mathbb Z_{\geq0}$. We need to prove the convergence of
\[X_j-y,\qquad X_{j,t},\qquad X_{j,tt},\qquad G_{p,j}\]
in $C([0,S];H^s)$, and of $\vartheta_j$ in $H^s$ at $\zeta=0$. By \eqref{Eq.road-frequencies}, we have $\log N_{j-1}=(5/6+o(1))\log N_j$. Combining with \eqref{Eq.stage-mu-asymptotic}, we obtain
\[\mu_j=\frac{R_{j-1}}{N_j}=\frac{N_{j-1}^{1+o(1)}}{N_j}=N_j^{-1/6+o(1)},\qquad N_j^{-1}\mu_j=N_j^{-7/6+o(1)}.\]
At the $j$th step, we write
\[\epsilon_j:=N_j^{-1},\qquad z_j:=N_jn_j\cdot(\alpha(y)-\alpha_0)+\zeta_j,\qquad K:=F_{j-1}\boldsymbol l_j,\qquad k:=F_{j-1}^{-T}\boldsymbol n_j,\]
where $\boldsymbol l_j$ and $\boldsymbol n_j$ are given by \eqref{Eq10.1} with $n=n_j$. We define
\begin{align*}
	X_j^*:=X_{j-1}+\epsilon_j\psi_j(z_j)c_jK,\quad
	G_{p,j}^*:=G_{p,j-1}+\epsilon_j\psi_j(z_j)(\Pi_{j-1}c_jK+q_jk).
\end{align*}
Let $(X_j^{(i)},G_{p,j}^{(i)})_{i\geq0}$ be the Newton iterates in Proposition \ref{Prop.8.5} with $(X_j^{(0)},G_{p,j}^{(0)}):=(X_j^a,G_{p,j}^a)$, where $(X_j^a,G_{p,j}^a)$ is given by \eqref{Eq10.3} at the $j$th step. We define $(X_j^w,G_{p,j}^w):=\lim_{i\to\infty}(X_j^{(i)},G_{p,j}^{(i)}).$
For $\diamond\in\{w,*\}$ and $\mathsf X\in\{X,X_t,X_{tt},G_p\}$, we write
\[\mathsf X^\diamond:=\begin{cases}
	X_j^\diamond &\text{if }\mathsf X=X,\\
	\partial_tX_j^\diamond &\text{if }\mathsf X=X_t,\\
	\partial_t^2X_j^\diamond &\text{if }\mathsf X=X_{tt},\\
	G_{p,j}^\diamond &\text{if }\mathsf X=G_p.
\end{cases}\]
On the common phase space, we define
\[\Delta_j^{\rm ord}:=\mathsf X^w-\mathsf X^*.\]
By Proposition \ref{Prop.11.3}\textup{(iv)} and the estimates in Section \ref{Sec.sequence}, on the common phase space we have
\[\|\Delta_j^{\rm ord}\|_{\mathcal I}\leq N_j^{-1}\mu_jN_j^{o(1)}=N_j^{-7/6+o(1)}.\]
On the other hand, by \eqref{Eq.road-phase-derivative} and the trace estimate in Lemma \ref{Lem.15.1}, we only obtain
\begin{align*}
	\|\Delta_j^{\rm ord}(\cdot,0)\|_{C([0,S];H^s)}
	&\leq N_j^{s+o(1)}\|\Delta_j^{\rm ord}\|_{\mathcal I}\leq N_j^{s-7/6+o(1)}.
\end{align*}
In particular, for $s\geq2$, the above estimate does not yield the summability of the increments in $H^s$.

To overcome the above difficulty, we use the smallness of the recent oscillations on $[0,S]$. Fix $m\in\mathbb Z_{\geq0}$ and take $j$ sufficiently large such that $d_j\geq m+1$. For $j-m\leq h\leq j$, we define
\[P_{\rm av}^h f:=\int_\T f\dd\zeta_h.\]
In Lemma \ref{Lem.window-decomposition}, we shall construct a function $V$ satisfying $\|\Delta_j^{\rm ord}-V\|_{\mathcal I}\leq N_j^{-A}$ for any prescribed $A>0$. We define
\begin{align*}
	&\quad V_{\rm base}:=P_{\rm av}^{j-m}\cdots P_{\rm av}^jV,\quad \mathcal R_j:=\Delta_j^{\rm ord}-V,\\
	&V_h:=(I-P_{\rm av}^h)P_{\rm av}^{h+1}\cdots P_{\rm av}^jV,\qquad j-m\leq h\leq j.
\end{align*}
Then
\[\Delta_j^{\rm ord}=V_{\rm base}+\sum_{h=j-m}^jV_h+\mathcal R_j.\]
In particular,
\[\partial_{\zeta_h}V_{\rm base}=0\quad(j-m\leq h\leq j),\qquad \partial_{\zeta_l}V_h=0\quad(h<l\leq j).\] The unweighted bound for $V_{\rm base}$ in $\mathcal I$ is $N_j^{-7/6+o(1)}$. Since the largest frequency in the label derivatives of $V_{\rm base}$ is of order $N_{j-m-1}^{1+o(1)}$, we obtain
\begin{align*}
	\|V_{\rm base}(\cdot,0)\|_{C([0,S];H^s)}&\leq N_j^{-7/6+o(1)}N_{j-m-1}^{s+o(1)}=N_j^{-7/6+s(6/5)^{-(m+1)}+o(1)}.
\end{align*}
We first choose $m$ sufficiently large such that $s(6/5)^{-(m+1)}<1/6$. Then the bound for $V_{\rm base}$ is summable in $j$.

For all sufficiently large $j$, we have $S\leq t_{j-m-2}$. Since $\delta_{h-1}\leq\sigma(3/5)^{h-1}$ by Proposition \ref{Prop.road-sequence}\textup{(ii)}, the first estimate of $d$ in Lemma \ref{Lem.road-return} yields an exponential factor on $[0,S]$. In particular, the time weights used to estimate $V_h$ in Section \ref{Sec.expansion} are bounded on $[0,S]$ by
\[C\exp\bigl(-c\sigma^{-1/2}(5/3)^{(j-m-1)/2}\bigr).\]
Since $\frac{(5/3)^{j/2}}{(6/5)^j}\longrightarrow+\infty$, these terms are still summable in $j$ after multiplication by $N_j^{s+o(1)}$. Finally, taking the order of the expansions sufficiently large, we obtain $\|\mathcal R_j\|_{\mathcal I}\leq CN_j^{-s-4}$, which is sufficient for the summability in $H^s$. The leading increments and the increments due to the change of the Fourier cutoff are estimated separately in Subsection \ref{Subsec.summable}. The increment of $\vartheta$ satisfies
\[\|(\vartheta_j-\vartheta_{j-1})(\cdot,0)\|_{H^s}\leq N_j^{-1+s+o(1)}\exp\{-c\sigma^{-1/2}(5/3)^{(j-1)/2}\},\]
which is also summable. Note that the choice of $m$ and of the order of the expansions for each $s$ does not change the sequence constructed in Proposition \ref{Prop.road-sequence}.

We shall prove the following proposition in Subsection \ref{Subsec.summable}.

\begin{proposition}\label{Prop.15.2}
	Let $(X_j,G_{p,j},\vartheta_j)$ be the sequence of solutions given by Proposition \ref{Prop.road-sequence}. Then
	\[X_0-y,\ X_{0,t},\ X_{0,tt},\ G_{p,0}\in C([0,U_0];H^s(\R^3))\quad\text{for all }s\in\mathbb Z_{\geq0},\qquad \vartheta_0\in C_c^\infty(\R^3).\]
	Moreover, for any $0<S<T$ and $s\geq0$, there holds at $\zeta=0$
	\begin{equation}\label{Eq.road-summability}
		\begin{aligned}
			\sum_{j\geq1}\biggl(&\sum_{q=0}^2\|\partial_t^q(X_j-X_{j-1})\|_{C([0,S];H^s)}
				+\|G_{p,j}-G_{p,j-1}\|_{C([0,S];H^s)}\\
			&+\|\vartheta_j-\vartheta_{j-1}\|_{H^s}\biggr)<+\infty .
		\end{aligned}
	\end{equation}
\end{proposition}

\subsection{Proof of Theorem \ref{Thm1.1}}\label{Subsec.proof-main}

We are now ready to prove Theorem \ref{Thm1.1} by using Propositions \ref{Prop.road-sequence} and \ref{Prop.15.2}. Let $u_b\in H^\infty_\sigma(\R^3)$ be axisymmetric without swirl and let $\varepsilon,\tau>0$. We fix $\gamma_0\in(0,1]$ such that $\sqrt{3/2}\,\gamma_0<3\varepsilon$, and use the sequence constructed in Proposition \ref{Prop.road-sequence} for this choice of $\gamma_0$. We first recover the solution for the meridional velocity and the squared circulation.

\begin{lemma}\label{Lem.main-limit}
	Let $(X_j,G_{p,j},\vartheta_j)$ and $T$ be given by Proposition \ref{Prop.road-sequence}. Then there exists an $\mathcal O$-equivariant solution $(X,G_p,\vartheta)$ of \eqref{Eq6.2} on $[0,T)$ such that $X(t)$ is a volume-preserving diffeomorphism for each $t<T$ and
	\[X_t(0)=u_b\circ X(0),\qquad \|X-y\|_{L^\infty}\leq c_\sharp,\qquad \vartheta\in C_c^\infty(\R^3).\]
	Moreover, $\supp(\vartheta-\vartheta_{\rm fl})\subset\mathcal D_1$ and $\|\vartheta-\vartheta_{\rm fl}\|_{L^\infty}\leq 3\gamma_0^2/8$. Furthermore, defining $v:=X_t\circ X^{-1}$, $\Theta:=\vartheta\circ X^{-1}$ and $\nabla q:=G_p\circ X^{-1}$, we have $v,\Theta,\nabla q\in C^\infty([0,T);H^s)$ for all $s\geq0$, and
	\begin{equation}\label{Eq15.7}
		\partial_tv+v\cdot\nabla v+\nabla q=-\Theta\nabla U^\sharp,\qquad
			\partial_t\Theta+v\cdot\nabla\Theta=0,\qquad
			\Div v=0,\qquad v(0)=u_b.
	\end{equation}
\end{lemma}

Lemma \ref{Lem.main-limit} is proved in Subsection \ref{Subsec.reconstruction} by taking the limits in Proposition \ref{Prop.15.2}. We next use Lemma \ref{Lem.2.3} to recover the circulation $\Gamma$ and hence the full velocity $u$.

\begin{lemma}\label{Lem.main-swirl}
	Let $X,\vartheta,v$ be given by Lemma \ref{Lem.main-limit} and define
	\[\Gamma:=\sqrt{\vartheta}\circ X^{-1},\qquad u:=v+\frac{\Gamma}{r}e_\theta.\]
	Then there exists a pressure $p$ such that $(u,p)$ is a solution of \eqref{Eq1.1} with initial velocity $u_0:=u_b+(\Gamma(0)/r)e_\theta$. Moreover, $(u,p)$ satisfies properties \textup{(i)} and \textup{(ii)} in Theorem \ref{Thm1.1}.
\end{lemma}
\begin{proof}
	By Lemma \ref{Lem.main-limit}, for $y\in\supp\vartheta\subset\mathcal D_2$, we have
	\[r(X(t,y))\geq r(y)-c_\sharp>\sqrt{12}-1/16>3.\]
	Hence $\Theta\nabla U^\sharp=\Theta\nabla U$. Applying Lemma \ref{Lem.2.3}, we obtain $\sqrt{\vartheta}\in C_c^\infty$ and $\|\sqrt{\vartheta}\|_{L^\infty}\leq\sqrt{3/2}\,\gamma_0$. Fix $0<S<T$. Since $X_t=v\circ X$, with $v\in C^\infty([0,S];H^s)$ for all $s\geq0$, both $X$ and $X^{-1}$ are smooth on $[0,S]$. By the definition of $\Gamma$, we have
	\[(\partial_t+v\cdot\nabla)\Gamma=0,\qquad \Gamma(0)=\sqrt{\vartheta}\circ X(0)^{-1},\qquad \Gamma^2=\Theta.\]
	For $0\leq t\leq S$, $\supp\Gamma(t)\subset X([0,S]\times\supp\vartheta)\subset\{r>3\}$. Hence $\Gamma,(\Gamma/r)e_\theta\in C^\infty([0,S];H^s)$ for all $s\geq0$. By \eqref{Eq15.7} with $U$ in place of $U^\sharp$ and the transport equation for $\Gamma$, $(u,q)$ solves \eqref{Eq1.2} on $\{r>0\}$. Since $u=v$ on $\{r<3\}$, $(u,q)$ solves \eqref{Eq1.1} on $\R^3$. Moreover, by the bound on $\sqrt{\vartheta}$ and the support condition on $\Gamma(t)$, we have
	\[\sup_{0\leq t<T}\left\|\frac{\Gamma(t)}r\right\|_{L^\infty} \leq \frac{\sqrt{3/2}\,\gamma_0}{3}<\varepsilon.\]

	To prove the regularity of the pressure, we define $p$ by
	\begin{equation}\label{Eq.euler-pressure-Fourier}
		\widehat p(t,\xi):=-\sum_{i,j=1}^3\frac{\xi_i\xi_j}{|\xi|^2}\widehat{u_i u_j}(t,\xi),
			\qquad \xi\neq0 .
	\end{equation}
	For $s\geq0$ and $n\in\mathbb Z_{\geq0}$, take $m\in\mathbb Z_{\geq0}$ such that $m>\max(s,3/2)$. By \eqref{Eq.euler-pressure-Fourier} and the Sobolev product estimate, we have
	\begin{align*}
		\|\partial_t^n p\|_{H^s}
		&\leq\sum_{i,j=1}^3\sum_{k=0}^n\binom nk
			\|\partial_t^k u_i\,\partial_t^{n-k}u_j\|_{H^s}\leq C_m\sum_{k=0}^n\binom nk
			\|\partial_t^k u\|_{H^m}\|\partial_t^{n-k}u\|_{H^m}.
	\end{align*}
	Consequently $p\in C^\infty([0,T);H^s)$ for all $s\geq0$. Since $(u,q)$ solves \eqref{Eq1.1}, taking the divergence of the momentum equation gives $-\Delta q=\sum_{i,j=1}^3\partial_i\partial_j(u_i u_j)$. By \eqref{Eq.euler-pressure-Fourier}, we have $\Delta(q-p)=0$. Since $\nabla(q-p)\in L^2(\R^3)$, it follows that $\nabla(q-p)=0$. Hence $(u,p)$ solves \eqref{Eq1.1}.
	
	We next prove the energy identity. Since $u\in H^1\cap L^\infty$ and $p\in H^1$, we have $|u|^2/2+p\in H^1$. Taking the $L^2$ inner product of \eqref{Eq1.1} with $u$ and using $\Div u=0$, we obtain
	\begin{align*}
		\frac12\frac{\dd}{\dd t}\|u(t)\|_{L^2}^2
		&=-\int_{\R^3}u\cdot\nabla\left(\frac{|u|^2}{2}+p\right)\dd x=0.
	\end{align*}
	Therefore $\|u(t)\|_{L^2}=\|u_0\|_{L^2}$ for all $t\in[0,T)$.
\end{proof}

By Proposition \ref{Prop.road-sequence}\textup{(iv)}, the gradient of $\Theta$ is large at the times $t_j$. To prove property \textup{(iii)} of Theorem \ref{Thm1.1}, we use Proposition \ref{Prop.road-sequence}\textup{(iii)} to propagate the lower bound to $[t_j,T)$.

\begin{lemma}\label{Lem.main-trajectory}
	Let $\widetilde X$ be the Lagrangian flow map associated with $u$ in Lemma \ref{Lem.main-swirl}, i.e., $\widetilde X_t=u\circ\widetilde X$ and $\widetilde X(0,y)=y$. Let $y_*:=X(0,y_0)$. Then there exists $x_*\in\R^3$ with $r(x_*)\geq3$ such that
	\[\lim_{t\uparrow T}\widetilde X(t,y_*)=x_*, \qquad \lim_{t\uparrow T}|\nabla\Gamma(t,\widetilde X(t,y_*))|=+\infty.\]
\end{lemma}
\begin{proof}
	At the marked label $y_0$, we define
	\[\mathbf g(t,y_0):=r(X(t,y_0))^{-3}F(t,y_0)^{-T}\nabla_y\vartheta(y_0).\]
	By Proposition \ref{Prop.15.2} and Sobolev embedding, we may pass to the limit at $t=t_j$ in \eqref{Eq.road-peak-errors}. Hence by Proposition \ref{Prop.road-sequence}\textup{(iv)}, we have
	\begin{equation}\label{Eq.main-peaks}
		|\mathbf g(t_j,y_0)|\geq(1-\delta_j^{10})G_j-2\geq\tfrac12G_j.
	\end{equation}
	In order to derive a lower bound for $|\mathbf g(t,y_0)|$ for all $t\in[t_j,T)$, we define
	\[g_*:=\nabla_y\vartheta(y_0),\qquad l_*:=\nabla_y\theta(y_0)\times g_*,\qquad W(t):=F(t,y_0)l_*.\]
	By \eqref{Eq.main-peaks}, $g_*\ne0$. By the axisymmetry of $\vartheta$, $e_\theta(y_0)\cdot g_*=0$, so that $l_*\ne0$ and $g_*\cdot l_*=0$. 	Since $g_*\cdot l_*=0$, multiplying \eqref{Eq.material-derivative-road} by $l_*$ at $y=y_0$, we obtain
	\[W_{tt}+\widetilde\Pi(t,y_0)W=0,\qquad W_t(0)=M(0,y_0)W(0).\]
	Let $f(t):=|W(t)|$. Since $l_*\ne0$ and $\det F=1$, we have $f(t)>0$ for all $t<T$. By Proposition \ref{Prop.road-sequence}\textup{(iii)} and Proposition \ref{Prop.15.2}, we have
	\[\lp(\widetilde\Pi(t,y_0))\leq H_*,\qquad |M(0,y_0)|\leq C_b.\]
	By the Cauchy-Schwarz inequality, we obtain
	\begin{align*}
		f_{tt}
		&=\frac{|W_t|^2}{|W|}-\frac{(W\cdot W_t)^2}{|W|^3}-\frac{W\cdot\widetilde\Pi W}{|W|}\geq-H_*f.
	\end{align*}
	Moreover,
	\[f_t(0)=\frac{W(0)\cdot M(0,y_0)W(0)}{|W(0)|}\geq-C_bf(0).\]
	Fix $t<T$ and take $s_0\in[0,t]$ such that $f(s_0)=\max_{0\leq s\leq t}f(s)$. We only need to consider the case $s_0<t$. If $s_0>0$, then $f_t(s_0)=0$. Thus, in both cases $s_0=0$ and $s_0>0$, we have
	\[f_t(s_0)\geq-C_bf(s_0).\]
	Integrating $f_{tt}\geq-H_*f$ twice over $[s_0,t]$ and using $f(s)\leq f(s_0)$ for $s\in[s_0,t]$, we get
	\begin{align*}
		f(t)&\geq f(s_0)+(t-s_0)f_t(s_0)-H_*\int_{s_0}^t(t-s)f(s)\dd s\\
		&\geq\left(1-C_b(t-s_0)-\frac{H_*}{2}(t-s_0)^2\right)f(s_0)\\
		&\geq\left(1-C_bU_0-\frac{H_*}{2}U_0^2\right)f(s_0),
	\end{align*}
	where we used $t<T<U_0$. By Proposition \ref{Prop.road-sequence}\textup{(iii)}, we conclude that
	\begin{equation}\label{Eq.main-no-drop}
		|W(t)|\geq\frac23\max_{0\leq s\leq t}|W(s)|.
	\end{equation}

	For $y$ in a neighborhood of $y_0$, we have $\theta(X(t,y))=\theta(y)$, which yields
	\[F^T\frac{e_\theta(X)}{r(X)}=\nabla_y\theta .\]
	By the identity $F(\xi\times\eta)=(F^{-T}\xi)\times(F^{-T}\eta)$ for $\det F=1$, we deduce that
	\[W=\frac{e_\theta(X)}{r(X)}\times F^{-T}g_*, \qquad |W(t)|=r(X)^{-1}|F^{-T}g_*|=r(X)^2|\mathbf g(t,y_0)|.\]
	where we used $e_\theta(X)\cdot F^{-T}g_*=0$ by axisymmetry. Since $3\leq r(X(t,y_0))\leq5$, combining \eqref{Eq.main-peaks} and \eqref{Eq.main-no-drop}, we get
	\begin{equation}\label{Eq.main-persistent-gradient}
		|F^{-T}g_*|(t)\geq cG_j\qquad (t_j\leq t<T).
	\end{equation}
	By Lemma \ref{Lem.2.3}, $\vartheta(y_0)\geq\gamma_0^2/2$. In view of the identities
	\[(\nabla\Theta)\circ X=F^{-T}\nabla_y\vartheta,\qquad \nabla\Gamma=\frac{\nabla\Theta}{2\Gamma}\]
	along the particle trajectory, and using the upper bound on $\Gamma$, we deduce from \eqref{Eq.main-persistent-gradient} that $|\nabla\Gamma(t,X(t,y_0))|\geq cG_j/\gamma_0$ for $t_j\leq t<T$. On the other hand, by Proposition \ref{Prop.road-sequence}\textup{(iii)} and the convergence in Proposition \ref{Prop.15.2}, we have $\|X_t\|_{L^\infty}\leq2C_b$. Consequently $X(t,y_0)$ has a limit as $t\uparrow T$.

	To finish the proof, we relate the particle trajectories of $v$ to those of the full velocity $u$. Let $(\widetilde r,\widetilde z,\widetilde\theta)$ be the cylindrical coordinates of $\widetilde X(t,y_*)$ at $y_*=X(0,y_0)$. Then
	\[
		\partial_t\widetilde r=u^r(t,\widetilde r,\widetilde z),\qquad
			\partial_t\widetilde z=u^z(t,\widetilde r,\widetilde z),\qquad
			\partial_t\widetilde\theta=\frac{\Gamma(t,\widetilde r,\widetilde z)}{\widetilde r^2}.
	\]
	Since the two trajectories have the same initial position, by the first two equations we have $(\widetilde z,\widetilde r)=X^\flat(t,y_0)$. In particular, $\widetilde r\geq3$, and the last equation yields $|\partial_t\widetilde\theta|\leq\sqrt{3/2}\,\gamma_0/9$. Hence $\widetilde X(t,y_*)$ converges to some $x_*\in\R^3$ with $r(x_*)\geq3$ as $t\uparrow T$. By the axisymmetry of $\Gamma$, we obtain
	\begin{equation}\label{Eq.main-trajectory-bound}
		|\nabla\Gamma(t,\widetilde X(t,y_*))|
			=|\nabla\Gamma(t,X(t,y_0))|\geq cG_j/\gamma_0,\qquad t_j\leq t<T .
	\end{equation}
	Since $t_j\uparrow T$ and $G_j\to\infty$, \eqref{Eq.main-trajectory-bound} yields \eqref{Eq.main-gradient}.
\end{proof}

\begin{proof}[Proof of Theorem \ref{Thm1.1}]
	Properties \textup{(i)} and \textup{(ii)} follow from Lemmas \ref{Lem.main-limit} and \ref{Lem.main-swirl}. By Lemma \ref{Lem.main-trajectory}, property \textup{(iii)} holds with $x(t):=\widetilde X(t,y_*)$. Since $3\leq r(x(t))\leq5$, it follows from \eqref{Eq.vorticity-components} and \eqref{Eq.main-trajectory-bound} that
	\[\|\omega(t)\|_{L^\infty}\geq|\omega(t,x(t))|\geq\frac{|\nabla\Gamma(t,x(t))|}{r(x(t))}\geq\frac{cG_j}{\gamma_0},\qquad t_j\leq t<T.\]
	By Proposition \ref{Prop.road-sequence}\textup{(ii)}, we have
	\begin{align*}
		\int_{t_j}^{t_{j+1}}\|\omega(t)\|_{L^\infty}\dd t
		&\geq\frac{cG_j}{\gamma_0}(t_{j+1}-t_j)\geq\frac{cG_j L_j}{\gamma_0}=\frac{3c\sqrt{G_j}}{\gamma_0\delta_j\sqrt{(\nu_j)_2}}.
	\end{align*}
	Since $G_j\to+\infty$ and $0<\delta_j,(\nu_j)_2\leq1$, letting $j\to\infty$ yields \eqref{Eq.main-BKM}.
	
	To prove uniqueness, suppose that $(\bar u,\bar p)$ is another solution in the class \textup{(i)} with the same initial velocity. Let $d:=u-\bar u$. Then
	\[\partial_t d+u\cdot\nabla d+d\cdot\nabla\bar u+\nabla(p-\bar p)=0,\qquad \Div d=0,\qquad d(0)=0.\]
	Taking the $L^2$ inner product with $d$, we get
	\begin{align*}
		\frac12\frac{\dd}{\dd t}\|d(t)\|_{L^2}^2=-\int_{\R^3}d\cdot(d\cdot\nabla)\bar u\dd x\leq\|\nabla\bar u(t)\|_{L^\infty}\|d(t)\|_{L^2}^2.
	\end{align*}
	By Gronwall's inequality, $d=0$ on the common time interval of existence. By the equation for $d$, we have $\nabla(p-\bar p)=0$. Since $p-\bar p\in L^2(\R^3)$, we also have $p=\bar p$.
	
	Finally, if $(u,p)$ could be extended to $[0,T')$ for some $T'>T$ in the class \textup{(i)}, then by Sobolev embedding, we would have
	\[\int_0^T\|\omega(t)\|_{L^\infty}\dd t\leq T\sup_{0\leq t\leq T}\|\omega(t)\|_{L^\infty}<+\infty,\]
	which contradicts \eqref{Eq.main-BKM}. This completes the proof.
\end{proof}

\section{Amplification of the wave amplitudes}\label{Sec.rays}

In this section, we shall prove Lemmas \ref{Lem.road-return} and \ref{Lem.road-after-return}. We first derive the equations for the amplitudes $B,Z$ in \eqref{Eq.road-ray-amplitudes} in the $(z,r)$ coordinates and estimate the solution to the scalar mixed problem with $W_t(0)=W(\tau)=0$. We then study the first zero $t_R$ of $Z$ on the amplification interval and the evolution of the amplitudes for $t\geq t_R$.

\subsection{The ray equations}\label{Subsec.ray-equations}

Let $I\subset\R$ be an open interval, $\rho\in C^\infty(I;(0,\infty))$ and $h\in C^\infty(I)$. On $\Omega:=\R\times I$, we consider
\begin{equation}\label{Eq2.1}
	\partial_tv+v\cdot\nabla v+\nabla p=\Theta h(x_2)e_2, \quad \partial_t\Theta+v\cdot\nabla\Theta=0, \quad \Div(\rho v)=0.
\end{equation}
The system \eqref{Eq.Boussinesq} corresponds to $(\rho,h)=(1,1)$ in \eqref{Eq2.1}, while \eqref{Eq1.2} in the $(z,r)$ coordinates corresponds to $\rho(x_2)=x_2$, $h(x_2)=x_2^{-3}$ and $\Theta=\Gamma^2$. For $h=\rho'/\rho^3$, we have $\Theta h(x_2)e_2=-\Theta\nabla(1/(2\rho^2))$.

Fix $a\in I$ and define $m(r):=\int_a^r\rho(s)\dd s$ and $L:=\R\times m(I)$. The map $\Xi(y):=(y_1,m^{-1}(y_2))$ satisfies $\rho(\Xi_2)\det D_y\Xi=1$. Let $X_t=v\circ X$ with $\rho(X_2(0))\det D_yX(0)=1$ and set $\vartheta(y):=\Theta(t,X(t,y))$. By the chain rule,
\begin{equation}\label{Eq2.2}
	X_{tt}+G_p=\vartheta h(X_2)e_2,\quad \rho(X_2)\det F=1,\quad X_t(0)=v\circ X(0),\quad F:=DX.
\end{equation}
We use $D:=D_y$. By the chain rule, $F^TG_p=D_y(p\circ X)$. Given the initial velocity $v$, we impose $X_t(0)=v\circ X(0)$ without fixing $X(0)$. We also write
\begin{equation}\label{Eq2.3}
	\begin{gathered}
		M:=F_tF^{-1},\quad g:=D\vartheta,\quad \Pi:=(DG_p)F^{-1},\\
		\widetilde\Pi:=\Pi-\vartheta h'(X_2)e_2\otimes e_2,
			\quad \mathbf g:=h(X_2)F^{-T}g.
	\end{gathered}
\end{equation}
In particular $F^{-T}g=(\nabla\Theta)\circ X$.

\begin{lemma}\label{Lem.2.2}
	Suppose $\rho(X_2)\det F=1$ and $F^TG_p$ is closed. Let $E:=X_{tt}+G_p-\vartheta h(X_2)e_2$ and let $J$ be as in Subsection \ref{Subsec.amplification-road}. Then
	\begin{enumerate}[label=\textup{(\roman*)}]
		\item $\Pi,\widetilde\Pi$ are symmetric and $\tr M=-(\rho'/\rho)(X_2)\partial_tX_2$.
		\item $F_{tt}+\widetilde\Pi F=h(X_2)e_2\otimes g+DE$.
		\item $FJ=(\det F)JF^{-T}=\rho(X_2)^{-1}JF^{-T}$ and $|F^{-1}|=\rho(X_2)|F|$.
		\item For any diffeomorphism $\Phi$ of $L$ satisfying $\det D\Phi=1$, we have $\rho(X_2\circ\Phi)\det D(X\circ\Phi)=1$, and $D(X\circ\Phi)^T(G_p\circ\Phi)$ is closed.
	\end{enumerate}
\end{lemma}
\begin{proof}
	Since $F^TG_p$ is closed, we have
	\begin{align*}
		0=\partial_j(\partial_iX\cdot G_p)-\partial_i(\partial_jX\cdot G_p)=\partial_iX\cdot\partial_jG_p-\partial_jX\cdot\partial_iG_p
			=\big[F^T(\Pi-\Pi^T)F\big]_{ij}.
	\end{align*}
	Thus $\Pi$ and $\widetilde\Pi$ are symmetric. Differentiating $\rho(X_2)\det F=1$ in time, we obtain
	\[\tr M=\partial_t\log\det F=-\partial_t\log\rho(X_2)=-(\rho'/\rho)(X_2)\partial_tX_2.\]
	For (ii), differentiate $E$ in the labels to obtain
	\begin{align*}
		DE&=F_{tt}+\Pi F-D(\vartheta h(X_2)e_2)\\
		&=F_{tt}+\big(\Pi-\vartheta h'(X_2)e_2\otimes e_2\big)F
			-h(X_2)e_2\otimes g\\
		&=F_{tt}+\widetilde\Pi F-h(X_2)e_2\otimes g.
	\end{align*}
	The two-dimensional inverse formula yields
	\begin{align*}
		|F^{-1}|&=(\det F)^{-1}|J^TF^TJ|=\rho(X_2)|F|,\\
		(\det F)JF^{-T}&=JJ^TFJ=FJ.
	\end{align*}
	Finally,
	\begin{align}
		\rho(X_2\circ\Phi)\det D(X\circ\Phi)
		&=\big(\rho(X_2)\det F\big)\circ\Phi\,\det D\Phi=1,\notag\\
		D(X\circ\Phi)^T(G_p\circ\Phi)&=(D\Phi)^T(F^TG_p)\circ\Phi .\label{Eq.pressure-pullback}
	\end{align}
	Since $F^TG_p=D_y(p\circ X)$ on $L$, we obtain $D(X\circ\Phi)^T(G_p\circ\Phi)=D_y(p\circ X\circ\Phi)$ by \eqref{Eq.pressure-pullback}. The identity \eqref{Eq.pressure-pullback} holds in any dimension.
\end{proof}

For $\rho(r)=r$ on $r>0$, we choose the primitive $m(r):=r^2/2$, so that $(m^{-1})'(r^2/2)=1/r$. We use \eqref{Eq2.2} on sets with $\inf r>0$.

Fix a particle label for a Lagrangian solution satisfying \eqref{Eq2.2}. By Lemma \ref{Lem.2.2}(ii) with $E=0$,
\begin{equation}\label{Eq3.1}
	F_{tt}+\widetilde\Pi F=h(X_2)e_2\otimes g.
\end{equation}
Differentiating the initial condition in \eqref{Eq2.2}, we obtain $F_t(0)=(D_xv)(X(0))F(0)$ and $M(0)=(D_xv)(X(0))$.

For a constant nonzero covector $n$, we define
\begin{equation}\label{Eq3.2}
	l:=Jn,\quad k:=F^{-T}n,\quad K:=Fl,\quad \beta_{\rm ray}:=-g\cdot l.
\end{equation}
Given a time-independent $b$, we define $(B,c,Z)$ by
\begin{equation}\label{Eq3.4}
	B:=b+\beta_{\rm ray} c,\quad c(0)=c_t(0)=0,\quad Z:=|K|^2c_t,\quad Z_t=h(X_2)K_2B.
\end{equation}
Thus $B_t=\beta_{\rm ray} Z/|K|^2$. Define the pressure amplitude by
\begin{equation}\label{Eq3.5}
	Q:=h(X_2)Bk_2-2c_t k\cdot MK,\quad q:=Q/|k|^2.
\end{equation}
By linearity, $B=bB_1$, where $B_1:=B|_{b=1}$. By \eqref{Eq3.4}, $B_1(0)=1$ and $(B_1)_t(0)=0$.

\begin{lemma}\label{Lem.3.1}
	For the fields in \eqref{Eq3.2}, \eqref{Eq3.4} and \eqref{Eq3.5}, we have $K=\rho(X_2)^{-1}Jk$,
	\begin{equation}\label{Eq3.3}
		k_t=-M^Tk,\quad K_t=MK,\quad K_{tt}+\widetilde\Pi K=-\beta_{\rm ray}h(X_2)e_2,\quad \rho(X_2)h(X_2)\beta_{\rm ray}=-\mathbf g\cdot Jk,
	\end{equation}
	and
	\begin{equation}\label{Eq3.6}
		(cK)_{tt}+\widetilde\Pi(cK)+qk-bh(X_2)e_2=0.
	\end{equation}
\end{lemma}
\begin{proof}
	By Lemma \ref{Lem.2.2}(iii), $K=FJn=\rho(X_2)^{-1}Jk$. Differentiating \eqref{Eq3.2} and using \eqref{Eq3.1} gives the first three identities in \eqref{Eq3.3}; the last follows from
	\[\rho(X_2)h(X_2)\beta_{\rm ray}=-\rho(X_2)h(X_2)g\cdot F^{-1}K=-\mathbf g\cdot Jk.\]
	By \eqref{Eq3.3},
	\[(cK)_{tt}+\widetilde\Pi(cK)+qk-bh(X_2)e_2=c_{tt}K+2c_tMK-Bh(X_2)e_2+qk.\]
	Since $k\cdot K=0$ and $(|K|^2)_t=2K\cdot MK$, we get
	\begin{align*}
		K\cdot(c_{tt}K+2c_tMK-Bh(X_2)e_2+qk)
		&= (|K|^2c_t)_t-h(X_2)K_2B=0,\\
		k\cdot(c_{tt}K+2c_tMK-Bh(X_2)e_2+qk)
		&=2c_t k\cdot MK-h(X_2)Bk_2+q|k|^2=0,
	\end{align*}
	by \eqref{Eq3.4} and \eqref{Eq3.5}. Since $K,k$ are linearly independent in $\R^2$, we conclude \eqref{Eq3.6}.
\end{proof}
The equation for $k$ in \eqref{Eq3.3} is the wave vector equation of Lifschitz and Hameiri \cite{LifschitzHameiri1991}. The orthogonality $k\cdot K=0$ is also used in the shear waves of Craik and Criminale \cite{CraikCriminale1986}.

For $(\rho,h)=(1,1)$ we have $K=Jk$ and $K_2=k_1$. Equations \eqref{Eq3.4} and \eqref{Eq3.5} then reduce to the system of \cite[Section 4]{Prescribed}.

Let $(X,G_p,\vartheta)$ be an $\mathcal O$-equivariant solution of \eqref{Eq6.2} with $\|X-y\|_{L^\infty}\leq1/8$. For $n\in\R^2\setminus\{0\}$ and $\boldsymbol n,\boldsymbol l$ from \eqref{Eq10.1}, we define
\[k:=F^{-T}\boldsymbol n,\quad K:=F\boldsymbol l,\quad \beta_{\rm ray}:=-g\cdot\boldsymbol l.\]
By \eqref{Eq10.1} and \eqref{Eq.cartesian-F},
\begin{align*}
	(e_3,e_r(X),e_\theta(X))^T K &=\begin{pmatrix}F^\flat Jn\\0\end{pmatrix},\quad
	(e_3,e_r(X),e_\theta(X))^T k =\begin{pmatrix}(F^\flat)^{-T}n\\0\end{pmatrix}.
\end{align*}
By \eqref{Eq6.3} and \eqref{Eq.flat-matrices},
\[\widetilde\Pi^\flat=\Pi^\flat+3\vartheta r(X)^{-4}e_2\otimes e_2 =\Pi^\flat-\vartheta h'(r(X))e_2\otimes e_2 .\]

We define $\mathcal U_1:=(\nabla U^\sharp)(X)$. On $\mathcal D_5$ the displacement bound and $r(y)>\sqrt6$ imply $r(X)>2$, so $\mathcal U_1=(\nabla U)(X)$. In Cartesian notation, \eqref{Eq3.4}, \eqref{Eq3.5}, \eqref{Eq3.3} and \eqref{Eq3.6} become
\begin{equation}\label{Eq10.2}
	\begin{gathered}
		K_t=MK,\quad k_t=-M^Tk,\quad K\cdot k=0,\quad
			K_{tt}+\widetilde\Pi K=\beta_{\rm ray} \mathcal U_1,\\
		B:=b+\beta_{\rm ray} c,\quad c(0)=c_t(0)=0,\quad
			Z:=|K|^2c_t,\quad Z_t=-(K\cdot \mathcal U_1)B,\\
		Q:=-B(k\cdot \mathcal U_1)-2c_tk\cdot MK,\quad q:=Q/|k|^2,\\
		(cK)_{tt}+\widetilde\Pi(cK)+qk+b\mathcal U_1=0.
	\end{gathered}
\end{equation}
For $\mathbf g:=r(X)^{-3}F^{-T}g$, it follows from \eqref{Eq.cartesian-F} that $\mathbf g=(\mathbf g^\flat)_1e_3+(\mathbf g^\flat)_2e_r(X)$.

\subsection{Amplitude estimates}\label{Subsec.envelope}

We first establish a lower bound on $d(t)$ in terms of $d(s)$ for $s\leq t$, where $d:=|K|B_1$ and $B_1=B|_{b=1}$ in \eqref{Eq3.4}.

\begin{lemma}\label{Lem.3.3}
	Suppose that on $[0,U]$,
	\begin{equation}\label{Eq3.7}
		U\|M(0)\|_{L^\infty}+\sup_{y,\zeta}\int_0^U(U-t)\lp(\widetilde\Pi(t,y,\zeta))\dd t \leq\kappa<1.
	\end{equation}
	Then $d=|K|B_1>0$. For $\widehat v:=K/|K|$,
	\begin{equation}\label{Eq3.8}
		\begin{gathered}
			d_{tt}=q_dd,\quad q_d:=|\widehat v_t|^2-\widehat v\cdot\widetilde\Pi\widehat v,\quad
			d_t(0)=\widehat v(0)\cdot M(0)\widehat v(0)d(0).
		\end{gathered}
	\end{equation}
	For $0\leq s\leq t\leq U$,
	\begin{equation}\label{Eq3.9}
		d(s)\leq\frac{d(t)}{1-\kappa},\quad \frac{d_t(t)}{d(t)}\geq -\frac{\|M(0)\|_{L^\infty}+\int_0^t\lp(\widetilde\Pi(v,y,\zeta))\dd v}{1-\kappa}.
	\end{equation}
	If $P\geq2$ and
	\[\max\{\|F\|_{L^\infty},\|F^{-1}\|_{L^\infty},\|M\|_{L^\infty}, \|\widetilde\Pi\|_{L^\infty},U,|n|+|n|^{-1}\}\leq P,\]
	then $|d_t|/d+|(B_1)_t|/B_1\leq P^C$, with $C$ depending on $1-\kappa$.
\end{lemma}
\begin{proof}
	We define $\eta:=|K|$. Differentiating $\eta^2=K\cdot K$ twice and using \eqref{Eq3.3}, we obtain
	\[\frac{\eta_{tt}}\eta =|\widehat v_t|^2+\frac{\widehat v\cdot K_{tt}}\eta =|\widehat v_t|^2-\widehat v\cdot\widetilde\Pi\widehat v -\frac{\beta_{\rm ray} h(X_2)K_2}{|K|^2}.\]
	By \eqref{Eq3.4} and $(B_1)_t(0)=0$,
	\begin{align*}
		d_{tt}
		&=\eta_{tt}B_1+2\eta_t(B_1)_t+\eta(B_1)_{tt}\\
		&=\eta_{tt}B_1+\eta^{-1}(\eta^2(B_1)_t)_t
			=\left(\frac{\eta_{tt}}{\eta}
			+\frac{\beta_{\rm ray}h(X_2)K_2}{|K|^2}\right)d
			=q_dd,\\
		d_t(0)&=\frac{K(0)\cdot M(0)K(0)}{|K(0)|^2}d(0).
	\end{align*}
	Fix $t\leq U$ such that $d>0$ on $[0,t]$, and take $s_0\in[0,t]$ with $d(s_0)=\max_{0\leq s\leq t}d(s)$. If $s_0<t$, we have $d_t(s_0)\geq-\|M(0)\|_{L^\infty}d(s_0)$, since $d_t(s_0)=0$ when $s_0>0$. By $d_{tt}\geq-\lp(\widetilde\Pi)d$ and \eqref{Eq3.7}, we get
	\begin{align*}
		d(t)&=d(s_0)+(t-s_0)d_t(s_0)+\int_{s_0}^t(t-v)d_{tt}(v)\dd v\\
		&\geq d(s_0)\left(1-t\|M(0)\|_{L^\infty}
			-\int_{s_0}^t(t-v)\lp(\widetilde\Pi(v,y,\zeta))\dd v\right)\geq (1-\kappa)d(s_0).
	\end{align*}
	The inequality $d(t)\geq(1-\kappa)d(s_0)$ holds also for $s_0=t$. In particular $d(t)\geq(1-\kappa)d(0)>0$ throughout $[0,U]$ by continuity. Integrating $d_{tt}\geq-\lp(\widetilde\Pi)d$ and using $d(v)\leq d(t)/(1-\kappa)$ for $v\leq t$, we obtain
	\begin{align*}
		\frac{d_t(t)}{d(t)}
		&\geq-\|M(0)\|_{L^\infty}\frac{d(0)}{d(t)}
			-\int_0^t\lp(\widetilde\Pi(v))\frac{d(v)}{d(t)}\dd v\\
		&\geq-\frac{\|M(0)\|_{L^\infty}+\int_0^t\lp(\widetilde\Pi(v))\dd v}{1-\kappa}.
	\end{align*}
	Finally,
	\[\widehat v_t=(I-\widehat v\otimes\widehat v)M\widehat v,\quad |q_d|\leq\|M\|_{L^\infty}^2+\|\widetilde\Pi\|_{L^\infty}.\]
	Integrating \eqref{Eq3.8} and applying \eqref{Eq3.9}, we have
	\begin{align*}
		\frac{|d_t(t)|}{d(t)}
		&\leq\frac{\|M(0)\|_{L^\infty}+\int_0^t|q_d(v)|\dd v}{1-\kappa}\leq P^C,\quad
		\frac{|(B_1)_t(t)|}{B_1(t)}\leq\frac{|d_t(t)|}{d(t)}+|\widehat v\cdot M\widehat v|
			\leq P^C .\qedhere
	\end{align*}
\end{proof}

Let $O\subset\R^n\times\T^j$ be open. We use coordinates $\xi=(\xi_1,\ldots,\xi_{n+j})$ and the normalized measure in the periodic variables. For a field $f(t,\xi)$ on a fixed time interval, define
\begin{equation}\label{Eq.coordinate-gevrey}
	\begin{aligned}
		\|f\|_{A_\varrho}
		&:=\sum_{k\ge0}\frac{\varrho^k}{(k!)^2}
			\max_{|\alpha|=k}\sup_t
			\|\partial_\xi^\alpha f(t)\|_{L^\infty(O)},\\
		\|f\|_{H_\varrho}
		&:=\sum_{k\ge0}\frac{\varrho^k}{(k!)^2}
			\max_{|\alpha|=k}\sup_t
			\|\partial_\xi^\alpha f(t)\|_{L^2(O)},
			\quad \|f\|_{I_\varrho}:=\|f\|_{A_\varrho}+\|f\|_{H_\varrho}.
	\end{aligned}
\end{equation}
We also define
\[[f]_{A_\varrho}:=\sum_{k\geq1}\frac{\varrho^k}{(k!)^2}\max_{|\alpha|=k}\sup_t\|\partial_\xi^\alpha f(t)\|_{L^\infty(O)},\quad P_{K,\varrho}[f]:=\sum_{k=0}^K\frac{\varrho^k}{(k!)^2}\max_{|\alpha|=k}\sup_t\|\partial_\xi^\alpha f(t)\|_{L^\infty(O)}.\]

Write $\xi$ for the label and phase coordinates. To compare $d(t,\xi)$ with its value along a single particle trajectory we bound the relative derivatives. For $f(t,\xi)>0$ we use the series
\begin{equation}\label{Eq.relative-series}
	\sum_{k\geq0}\frac{\varrho^k}{(k!)^2} \max_{|\alpha|=k}\sup_{t,\xi}\frac{|\partial_\xi^\alpha f|}{f}.
\end{equation}

\begin{lemma}\label{Lem.3.4}
	Assume \eqref{Eq3.7} and
	\[\max\left\{\max_{T\in\{F,F^{-1},M,\widetilde\Pi,\rho(X_2)^{\pm1}\}} \|T\|_{A_{\varrho_0}},1+U,|n|+|n|^{-1}\right\}\leq P,\quad P\geq2.\]
	For a constant $C$ depending only on $1-\kappa$, let $\varrho:=\varrho_0/P^C$ and $b_*:=(|K|^2 B_1^2)^{-1}$. Then, for $f\in\{d,B_1,b_*\}$,
	\[\sum_{k\geq0}\frac{\varrho^k}{(k!)^2}\max_{|\alpha|=k}\sup_{t,\xi}\frac{|\partial_\xi^\alpha f|}{f}\leq P^C.\]
	For $f\in\{d,B_1\}$, we also have $\sum_{k\geq0}\frac{\varrho^k}{(k!)^2}\max_{|\alpha|=k}\sup_{t,\xi}|\partial_\xi^\alpha f_t|/f\leq P^C$. The constants are independent of the number of phase variables.
\end{lemma}
\begin{proof}
	By the product estimate the norm of $|K|^2=|Fl|^2$ is at most $P^C$. Moreover,
	\[|K|=\frac{|k|}{\rho(X_2)} \geq\frac{|n|}{\|F\|\rho(X_2)}\geq P^{-3}.\]
	Decrease the radius to $\varrho_0/P^C$ so that the positive-order sum of $|K|^2$ is smaller than half its lower bound. Lemma \ref{LemA.1} with powers $1/2$ and $-1/2$ then bounds $|K|^{\pm1}$. By \eqref{Eq3.8}, the formula for $\widehat v_t$, and the product estimate, we obtain bounds for $\widehat v,\widehat v_t,q_d$ and $L_0:=\widehat v(0)\cdot M(0)\widehat v(0)$ at this radius.

	For $\alpha\ne0$, let $Y_\alpha:=(\partial_\xi^\alpha d)/d$, and put $Y_0:=1$. By \eqref{Eq3.8},
	\begin{align}
		(d^2\partial_tY_\alpha)_t
		&=d\,\partial_\xi^\alpha(q_dd)-d_{tt}\partial_\xi^\alpha d
			=d^2\sum_{0<\gamma\leq\alpha}\binom\alpha\gamma
			(\partial_\xi^\gamma q_d)Y_{\alpha-\gamma},\notag\\
		Y_\alpha(0)&=\frac{\partial_\xi^\alpha|K(0)|}{|K(0)|},\qquad
		\partial_tY_\alpha(0)
			=\sum_{0<\gamma\leq\alpha}\binom\alpha\gamma
			(\partial_\xi^\gamma L_0)Y_{\alpha-\gamma}(0).
			\label{Eq.rev16.relative-equation}
	\end{align}
	Integrating \eqref{Eq.rev16.relative-equation}, we get
	\begin{equation}\label{Eq3.relative-derivative}
		\begin{aligned}
			\partial_tY_\alpha(t)
			&=\frac{d(0)^2}{d(t)^2}\partial_tY_\alpha(0)+\int_0^t\frac{d(s)^2}{d(t)^2}
				\sum_{0<\gamma\leq\alpha}\binom\alpha\gamma
				(\partial_\xi^\gamma q_d)(s)Y_{\alpha-\gamma}(s)\dd s .
		\end{aligned}
	\end{equation}
	By \eqref{Eq3.9} and \eqref{Eq3.relative-derivative},
	\begin{align*}
		\sup_{t,\xi}|\partial_tY_\alpha|
		&\leq(1-\kappa)^{-2}\left(\sup_\xi|\partial_tY_\alpha(0)|
			+U\sum_{0<\gamma\leq\alpha}\binom\alpha\gamma
			\|\partial_\xi^\gamma q_d\|_{L^\infty}
			\|Y_{\alpha-\gamma}\|_{L^\infty}\right),\\
		\sup_{t,\xi}|Y_\alpha|
		&\leq\sup_\xi|Y_\alpha(0)|+U\sup_{t,\xi}|\partial_tY_\alpha|<\infty,
	\end{align*}
	where the last inequality follows by induction in $|\alpha|$, starting from $Y_0=1$.

	We define
	\[D_K(\varrho):=\sum_{k=0}^K\frac{\varrho^k}{(k!)^2} \max_{|\alpha|=k}\sup_{t,\xi}|Y_\alpha(t,\xi)|.\]
	To sum \eqref{Eq3.relative-derivative}, we use
	\[\sum_{|\gamma|=l,\ \gamma\leq\alpha}\binom\alpha\gamma=\binom kl \quad(|\alpha|=k).\]
	Integrating \eqref{Eq3.relative-derivative} in time, we thus have
	\begin{align*}
		D_K(\varrho)&\leq
			\|\,|K(0)|^{-1}\|_{L^\infty}\||K(0)|\|_{A_\varrho}
			(1+C_\kappa U[L_0]_{A_\varrho})\\
		&\quad+C_\kappa U^2\sum_{k=1}^K\sum_{l=1}^k
			\frac{\varrho^k\binom{k}{l}}{(k!)^2}
			\max_{|\gamma|=l}\|\partial_\xi^\gamma q_d\|_{L^\infty}
			\max_{|\alpha|=k-l}\|Y_\alpha\|_{L^\infty}\\
		&\leq P^C+C_\kappa U^2[q_d]_{A_\varrho}D_K(\varrho),
	\end{align*}
	Here $\binom{k}{l}/(k!)^2\leq 1/((l!)^2((k-l)!)^2)$. Decrease $\varrho$ by a fixed power of $P$ to get $C_\kappa U^2[q_d]_{A_\varrho}\leq1/2$. Then $D_K(\varrho)\leq2P^C$ uniformly in $K$. Applying the same sum to \eqref{Eq3.relative-derivative}, we obtain the series estimate for $\partial_tY_\alpha$. Since
	\[\frac{\partial_\xi^\alpha d_t}{d} =(Y_\alpha)_t+\frac{d_t}{d}Y_\alpha,\]
	The assertion for $d_t$ follows from Lemma \ref{Lem.3.3}. For $B_1$ and $(B_1)_t$, apply the product rule to $B_1=d/|K|$ and use
	\[\partial_t(|K|^{-1})=-|K|^{-1}\widehat v\cdot M\widehat v.\]

	Finally, we decrease $\varrho$ by a fixed power of $P$ so that $D_K(\varrho)-1\leq1/2$ for all $K$. We define
	\[J_K(\varrho):=\sum_{k=0}^K\frac{\varrho^k}{(k!)^2}\max_{|\alpha|=k}\sup_{t,\xi}\frac{|\partial_\xi^\alpha(d^{-1})|}{d^{-1}}.\]
	For $\alpha\ne0$, differentiating $d\,d^{-1}=1$ gives
	\[\frac{\partial_\xi^\alpha(d^{-1})}{d^{-1}}=-\sum_{0<\gamma\leq\alpha}\binom\alpha\gamma\frac{\partial_\xi^\gamma d}{d}\frac{\partial_\xi^{\alpha-\gamma}(d^{-1})}{d^{-1}}.\]
	In particular, $J_K(\varrho)<\infty$ by induction in $K$. Using $\binom{k}{l}/(k!)^2\leq(l!)^{-2}((k-l)!)^{-2}$, we obtain
	\[J_K(\varrho)\leq1+(D_K(\varrho)-1)J_K(\varrho)\leq1+\frac12J_K(\varrho),\quad J_K(\varrho)\leq2.\]
	By the Leibniz rule applied to $b_*=d^{-1}d^{-1}$,
	\[\sum_{k=0}^K\frac{\varrho^k}{(k!)^2}\max_{|\alpha|=k}\sup_{t,\xi}\frac{|\partial_\xi^\alpha b_*|}{b_*}\leq J_K(\varrho)^2\leq4.\]
	Letting $K\to\infty$ proves the assertion for $b_*$. All the radius reductions can be taken in the form $\varrho=\varrho_0/P^C$.
\end{proof}

\begin{lemma}\label{Lem.3.5}
	Under the hypotheses of Lemma \ref{Lem.3.3}, for $0<\tau\leq U$ the operator
	\[\mathcal DW:=-(|K|^2W_t)_t+\beta_{\rm ray}h(X_2)K_2W,\quad W_t(0)=0,\quad W(\tau)=0\]
	has Green kernel
	\begin{equation}\label{Eq3.10}
		\mathcal G(t,s):=B_1(t)B_1(s)\int_{\max(t,s)}^\tau b_*(v)\dd v,\quad b_*:=d^{-2}.
	\end{equation}
	If the value bounds in Lemma \ref{Lem.3.3} hold, then, for $t\ne s$,
	\[|\mathcal G(t,s)|+|\partial_t\mathcal G(t,s)|\leq P^C\frac{B_1(\min(t,s))}{B_1(\max(t,s))}.\]
	Suppose in addition that the series in Lemma \ref{Lem.3.4} for $B_1,(B_1)_t,b_*$ are at most $P^C$ at radius $\varrho_*>0$. For each multi-index $\alpha$ with $|\alpha|=k$ and $t\ne s$, we have
	\begin{equation}\label{Eq14.green-spatial}
		|\partial_\xi^\alpha\mathcal G(t,s;\xi)|+|\partial_\xi^\alpha\partial_t\mathcal G(t,s;\xi)|\leq P^C(k!)^2\varrho_*^{-k}\frac{d(\min(t,s),\xi)}{d(\max(t,s),\xi)}.
	\end{equation}
\end{lemma}
\begin{proof}
	By \eqref{Eq3.4}, $\mathcal DB_1=0$ and $(B_1,(B_1)_t)(0)=(1,0)$. Put $W=B_1u$.
	\[\mathcal D(B_1u)=-B_1^{-1}(d^2u_t)_t.\]
	Since $B_1>0$ by Lemma \ref{Lem.3.3}, the equation $\mathcal DW=f$ with the prescribed boundary conditions is equivalent to
	\[(d^2u_t)_t=-B_1f,\quad u_t(0)=0,\quad u(\tau)=0.\]
	Integrating twice, we obtain the unique solution
	\[W(t)=B_1(t)\int_t^\tau d(v)^{-2}\int_0^v B_1(s)f(s)\dd s\dd v=\int_0^\tau\mathcal G(t,s)f(s)\dd s.\]
	By \eqref{Eq3.9},
	\[\int_{\max(t,s)}^\tau b_*(v)\dd v\leq C_\kappa\tau d(\max(t,s))^{-2}.\]
	Differentiating \eqref{Eq3.10}, for $t\ne s$ we have
	\begin{equation}\label{Eq.scalar-green-derivative}
		\partial_t\mathcal G(t,s)=(B_1)_t(t)B_1(s)\int_{\max(t,s)}^\tau b_*(v)\dd v-\mathbf1_{\{s<t\}}B_1(t)B_1(s)b_*(t).
	\end{equation}
	By \eqref{Eq3.10}, \eqref{Eq.scalar-green-derivative}, Lemma \ref{Lem.3.3} and $d=|K|B_1$, we obtain
	\[|\mathcal G(t,s)|+|\partial_t\mathcal G(t,s)|\leq P^C\frac{B_1(\min(t,s))}{B_1(\max(t,s))}.\]
	The relative derivative bounds imply, for $|\alpha|=k$,
	\[\left|\partial_\xi^\alpha\int_{\max(t,s)}^\tau b_*(v,\xi)\dd v\right|\leq P^C(k!)^2\varrho_*^{-k}\int_{\max(t,s)}^\tau b_*(v,\xi)\dd v.\]
	The Leibniz rule for \eqref{Eq3.10} and \eqref{Eq.scalar-green-derivative}, together with the relative series bounds for $B_1,(B_1)_t,b_*$, gives
	\begin{align*}
		|\partial_\xi^\alpha\mathcal G(t,s)|+|\partial_\xi^\alpha\partial_t\mathcal G(t,s)|
		&\leq P^C(k!)^2\varrho_*^{-k}B_1(t)B_1(s)\left(\int_{\max(t,s)}^\tau b_*(v)\dd v+\mathbf1_{\{s<t\}}b_*(t)\right)\\
		&\leq P^C(k!)^2\varrho_*^{-k}\frac{d(\min(t,s))}{d(\max(t,s))},
	\end{align*}
	where we have used $B_1=d/|K|$, $|K|^{-1}\leq P^C$ and \eqref{Eq3.9}. This proves \eqref{Eq14.green-spatial}.
\end{proof}

\subsection{First return to zero}\label{Subsec.first-return}

The amplitudes in \eqref{Eq.road-ray-changes} take the form
\begin{equation}\label{Eq3.11}
	\mathfrak B:=h(X_2)B,\quad \mathfrak Z:=\rho(X_2)Z=\frac{|k|^2c_t}{\rho(X_2)},\quad \beta_{\rm ph}:=\rho(X_2)h(X_2)\beta_{\rm ray}=-\mathbf g\cdot Jk.
\end{equation}
\begin{lemma}\label{Lem.3.6}
	Along a particle trajectory on which $h(X_2)\neq0$, we define $\dot\lambda_\rho:=\partial_t\log\rho(X_2)$ and $\dot\lambda_h:=\partial_t\log|h(X_2)|$. Then
	\begin{equation}\label{Eq3.12}
		\mathfrak Z_t=k_1\mathfrak B+\dot\lambda_\rho\mathfrak Z,\quad
			\mathfrak B_t=\frac{\beta_{\rm ph}\mathfrak Z}{|k|^2}+\dot\lambda_h\mathfrak B,\quad
			(\beta_{\rm ph})_t=(\dot\lambda_\rho+\dot\lambda_h)\beta_{\rm ph}.
	\end{equation}
	Moreover,
	\begin{equation}\label{Eq3.13}
		Q=\mathfrak Bk_2-\frac{2\mathfrak Z}{|k|^2}k\cdot MJk,\quad c_tK\otimes k=\mathfrak ZJ\widehat k\otimes\widehat k,\quad \widehat k:=k/|k|.
	\end{equation}
	For a fixed $t_0$, we define
	\[\rho_0:=\rho(X_2(t_0)),\quad h_0:=h(X_2(t_0)),\quad E_\rho:=\rho(X_2)/\rho_0,\quad E_h:=h(X_2)/h_0.\]
	\[\widehat B:=h_0B,\quad \widehat Z:=\rho_0Z.\]
	Then
	\begin{equation}\label{Eq3.14}
		\widehat Z_t=\frac{E_h}{E_\rho}k_1\widehat B,\quad \widehat B_t=E_\rho^2\frac{\beta_0\widehat Z}{|k|^2},\quad \beta_0:=\beta_{\rm ph}(t_0).
	\end{equation}
	If $(\rho(x_2),h(x_2))=(x_2,x_2^{-3})$, then $(\dot\lambda_\rho,\dot\lambda_h)=(-\tr M,3\tr M)$.
\end{lemma}
\begin{proof}
	Since $K_2=k_1/\rho(X_2)$ and $|K|=|k|/\rho(X_2)$, \eqref{Eq3.4} becomes
	\[Z_t=(h/\rho)(X_2)k_1B,\quad B_t=\beta_{\rm ray}\rho(X_2)^2Z/|k|^2.\]
	Differentiating \eqref{Eq3.11}, we obtain
	\begin{align*}
		\mathfrak Z_t&=\dot\lambda_\rho\mathfrak Z+\rho(X_2)Z_t
			=\dot\lambda_\rho\mathfrak Z+k_1\mathfrak B,\\
		\mathfrak B_t&=\dot\lambda_h\mathfrak B+h(X_2)B_t
			=\dot\lambda_h\mathfrak B+\frac{\beta_{\rm ph}\mathfrak Z}{|k|^2},\\
		(\beta_{\rm ph})_t&=\big(\rho(X_2)h(X_2)\big)_t\beta_{\rm ray}
			=(\dot\lambda_\rho+\dot\lambda_h)\beta_{\rm ph},
	\end{align*}
	where $\beta_{\rm ray}$ is independent of time. Using $c_t=\rho(X_2)\mathfrak Z/|k|^2$ and $K=Jk/\rho(X_2)$ in \eqref{Eq3.5} yields \eqref{Eq3.13}. For the equations with the coefficients frozen at $t_0$,
	\begin{align*}
		\widehat Z_t&=\frac{\rho_0 h(X_2)}{\rho(X_2)h_0}k_1\widehat B
			=\frac{E_h}{E_\rho}k_1\widehat B,\\
		\widehat B_t&=\frac{h_0\beta_{\rm ray}\rho(X_2)^2}{\rho_0}
			\frac{\widehat Z}{|k|^2}
			=E_\rho^2\frac{\beta_0\widehat Z}{|k|^2}.
	\end{align*}
	This proves \eqref{Eq3.14}. For $\rho(x_2)=x_2$ and $h(x_2)=x_2^{-3}$, Lemma \ref{Lem.2.2}(i) yields $\dot\lambda_\rho=-\tr M$ and $\dot\lambda_h=-3\dot\lambda_\rho=3\tr M$.
\end{proof}
When $\rho=h=1$, \eqref{Eq3.14} is the normalized system in \cite{Prescribed}. For $t\geq t_0$,
\begin{align*}
	|\log(E_h/E_\rho)|\leq \int_{t_0}^t(|\dot\lambda_\rho|+|\dot\lambda_h|)\dd v,\quad
	|\log E_\rho^2|\leq2\int_{t_0}^t|\dot\lambda_\rho|\dd v.
\end{align*}

Fix a particle label and a physical fiber for the rest of this subsection. Let $G>0$, $0<\delta<1$, and $\nu=(\delta,\nu_2)$ with $\nu_2:=\sqrt{1-\delta^2}$. For a starting time $t_0\geq0$, we define
\begin{equation}\label{Eq4.1}
	s:=\sqrt G(t-t_0),\quad \gamma:=\delta\sqrt{\nu_2}\,s,\quad L:=\frac3{\delta\sqrt{G\nu_2}}.
\end{equation}

Along the marked particle trajectory, we impose the following two conditions for $t\in[t_0,t_0+L]$:
\begin{equation}\label{Eq4.2}
	\left|\frac M{\sqrt G}+s\delta J\nu\otimes\nu\right| +\left|\frac{\mathbf g}G+\nu\right|\leq\delta^{10},
\end{equation}
\begin{equation}\label{Eq4.3}
	|\partial_t\log\rho(X_2)|+|\partial_t\log h(X_2)| \leq8\delta^{10}\sqrt G,
\end{equation}
On the interval $[0,t_0+L]$, the additional condition is
\begin{equation}\label{Eq4.4}
	\|M(0)\|_{L^\infty}+\int_0^{t_0+L}\lp(\widetilde\Pi(t))\,dt \leq\delta\sqrt G.
\end{equation}

\begin{proposition}\label{Prop.4.1}
	Let an exact Lagrangian solution on $[0,t_0+L]$ satisfy \eqref{Eq4.2}--\eqref{Eq4.4}, with $h(X_2)>0$ along the marked particle trajectory and \eqref{Eq3.7} for $\kappa\leq1/3$ and $U=t_0+L$. Choose $n$ so that $k(t_0)=e_1$ and take $b=1$ in \eqref{Eq3.4}. For all sufficiently small $\delta>0$, the first zero $t_R$ of $Z$ after $t_0+G^{-1/2}$ satisfies $Z_t(t_R)<0$ and
	\begin{equation}\label{Eq4.5}
		\begin{gathered}
			1.99<\gamma(t_R)<2.01,\quad |k(t_R)|\asymp\delta^{-1},\\
			\nu_+:=-\frac{k(t_R)}{|k(t_R)|},\quad
				\frac25\delta\leq(\nu_+)_1\leq\frac35\delta,
				\quad (\nu_+)_2>0.
		\end{gathered}
	\end{equation}
	The amplitude $d=|K|B_1$ satisfies
	\begin{equation}\label{Eq4.6}
		\sup_{0\leq t\leq t_0+G^{-1/2}}d(t) \leq C\mathrm e^{-c/\sqrt\delta}d(t_R),\quad \sup_{0\leq t\leq t_0+L}d(t)\leq Cd(t_R),
	\end{equation}
	and
	\begin{equation}\label{Eq4.7}
		Q(t)\leq0\quad(t_0+G^{-1/2}\leq t\leq t_0+L).
	\end{equation}
	For the axisymmetric coefficients $\rho(x_2)=x_2$, $h(x_2)=x_2^{-3}$, \eqref{Eq4.2} implies \eqref{Eq4.3}.
\end{proposition}

We now prove Proposition \ref{Prop.4.1}. Set $a_1:=E_h/E_\rho$, $a_2:=E_\rho^2$ and $\widehat H:=\beta_0\widehat Z/\sqrt G$, where $E_h,E_\rho,\beta_0,\widehat Z$ are given in Lemma \ref{Lem.3.6}. In the next three lemmas, we assume the hypotheses of Proposition \ref{Prop.4.1}.

\begin{lemma}\label{Lem.return-covector}
	Let $k^*(s):=e_1-\gamma^2\nu/(2\delta)$. Then $|k-k^*|\leq C\delta^7$ and $\delta^2|k|^2\asymp\delta^2+\gamma^4$ for $0\leq\gamma\leq3$.
\end{lemma}
\begin{proof}
	Integrating \eqref{Eq4.3} over an interval of length at most $L$, we obtain
	\[|\log E_\rho|+|\log E_h|\leq24\delta^9/\sqrt{\nu_2}, \quad |a_i-1|\leq C\delta^9.\]
	Here $a_i=1$ at $t_0$. The amplitude $\widehat B=h_0B_1$ is positive by Lemma \ref{Lem.3.3}. Equation \eqref{Eq3.14} in the variable $s$ yields
	\begin{equation}\label{Eq4.8}
		k_s=-G^{-1/2}M^Tk,\quad \widehat B_s=a_2\frac{\widehat H}{|k|^2},\quad \widehat H_s=a_1\frac{\beta_0}G k_1\widehat B,\quad \beta_0=G\bigl(\nu_2+O(\delta^{10})\bigr).
	\end{equation}

	By \eqref{Eq4.2}, $-G^{-1/2}M^T=s\delta\nu\otimes J\nu+O(\delta^{10})$. Since $(\nu\otimes J\nu)^2=0$, the solution to $k^*_s=s\delta(\nu\otimes J\nu)k^*$ with $k^*(0)=e_1$ and the corresponding propagator are given by
	\[k^*(s)=e_1-\frac{\gamma^2}{2\delta}\nu,\quad P(s,s'):=I+\frac{\delta(s^2-(s')^2)}2\nu\otimes J\nu.\]
	The $s$-interval has length at most $C/\delta$, and $|P|+|k^*|\leq C/\delta$ on it. By the variation-of-constants formula, we have
	\[k(s)-k^*(s)=\int_0^sP(s,s') \big(-G^{-1/2}M(t_0+s'/\sqrt G)^T-s'\delta\,\nu\otimes J\nu\big)k(s')\dd s' .\]
	Using \eqref{Eq4.2}, we get
	\begin{align*}
		\sup|k-k^*|&\leq (C/\delta)(C/\delta)\delta^{10}\sup|k|
			\leq C\delta^8\sup|k|,\\
		(1-C\delta^8)\sup|k|&\leq\sup|k^*|\leq C/\delta.
	\end{align*}
	Since $\sup|k|\leq C/\delta$ for sufficiently small $\delta$, we get
	\begin{equation}\label{Eq4.9}
		|k-k^*|\leq C\delta^7,\quad q_0:=\frac{\beta_0k_1}{G\nu_2}=1-\frac{\gamma^2}2+O(\delta^7),\quad k\cdot J\nu=-\nu_2+O(\delta^7).
	\end{equation}
	We next estimate $|k|^2$ in \eqref{Eq4.8}. By the definition of $k^*$,
	\[\delta^2|k^*|^2=\frac{\gamma^4}4+\delta^2(1-\gamma^2) =\delta^2(1-\gamma^2/2)^2+\frac{\nu_2^2\gamma^4}4.\]
	For $0\leq\gamma\leq3$, we have $\delta^2(1-\gamma^2/2)^2+\nu_2^2\gamma^4/4\asymp\delta^2+\gamma^4$. By \eqref{Eq4.9}, $\delta^2|k|^2\asymp\delta^2+\gamma^4$. Moreover, for any fixed $\zeta>0$, $\delta^2|k|^2\to\gamma^4/4$ uniformly on $[\zeta,3]$ as $\delta\to0$.
\end{proof}

\begin{lemma}\label{Lem.return-growth}
	Under the hypotheses of Proposition \ref{Prop.4.1}, $\widehat B(s)>0$ and $\widehat H(s)>0$ for $1\leq s\leq1/(\delta\sqrt{\nu_2})$. Moreover, there exist absolute constants $c,c_0>0$ and $C\geq1$ such that $d(s=c_0/\sqrt\delta)\geq C^{-1}\mathrm e^{c/\sqrt\delta}d(s=1)$.
\end{lemma}
\begin{proof}
	We first estimate the amplitudes at $t=t_0$. By \eqref{Eq3.9}, \eqref{Eq4.2} and \eqref{Eq4.4},
	\[\frac{d_t(t_0)}{d(t_0)}\geq-\frac32\delta\sqrt G, \quad \left|\partial_t\log|K|\right|_{t=t_0}\leq\delta^{10}\sqrt G.\]
	Since $B_1=d/|K|$, we have $(B_1)_s(0)/B_1(0)\geq-2\delta$. By $|k(0)|=a_2(0)=1$ and \eqref{Eq4.8}, $\widehat H(0)=\widehat B_s(0)$. Define
	\[V(s):=\frac{(\widehat B(s),\widehat H(s))^T}{\widehat B(0)+\max(0,\widehat H(0))}.\]
	Then
	\begin{equation}\label{Eq.revision.return-init}
		\sum_{i=1}^2\max(V_i(0),0)=1,\quad \sum_{i=1}^2\max(-V_i(0),0)\leq2\delta.
	\end{equation}

	For $s\in[0,1]$, define
	\[A(s):=\begin{pmatrix}0&a_2/|k|^2\\ a_1\beta_0k_1/G&0\end{pmatrix},\quad A_0:=\begin{pmatrix}0&1\\1&0\end{pmatrix}.\]
	By \eqref{Eq4.8}, $V_s=A(s)V$. From \eqref{Eq4.9}, $k=e_1+O(\delta)$, $\beta_0/G=1+O(\delta^2)$ and $a_i=1+O(\delta^9)$, so $|A-A_0|\leq C\delta$. By the variation-of-constants formula,
	\[
		V(s)=\mathrm e^{sA_0}V(0)+\int_0^s \mathrm e^{(s-r)A_0}(A(r)-A_0)V(r)\dd r,\quad
		\mathrm e^{sA_0}=\begin{pmatrix}\cosh s&\sinh s\\ \sinh s&\cosh s\end{pmatrix}.
	\]
	Since $|A-A_0|\leq C\delta$ on $[0,1]$, Gronwall's inequality gives $\sup_{0\leq s\leq1}|V(s)|\leq C$. By \eqref{Eq.revision.return-init}, we get
	\begin{align*}
		|V(1)-\mathrm e^{A_0}V(0)|&\leq C\delta\int_0^1|V(r)|\dd r\leq C\delta,\\
		\min_{i=1,2}V_i(1)&\geq\sinh 1-2\delta\cosh 1-C\delta>0.
	\end{align*}
	In particular, $\widehat B(1),\widehat H(1)>0$.

	We take an absolute constant $c_0>0$ sufficiently small. For $1\leq s\leq c_0/\sqrt\delta$, by \eqref{Eq4.9},
	\[|k|^2\leq C,\quad (\beta_0/G)k_1\geq1/4,\quad a_i\geq1/2\quad(i=1,2).\]
	By \eqref{Eq4.8}, $\widehat B,\widehat H>0$ on $[1,c_0/\sqrt\delta]$. Integrating \eqref{Eq4.8} in $s$, we get
	\[\widehat B(s)\geq\widehat B(1) +c\int_1^s\int_1^r\widehat B(v)\,dv\,dr.\]
	Iterating the integral inequality and using $\int_1^s\int_1^r(v-1)^{2i}\dd v\dd r=(s-1)^{2i+2}/((2i+1)(2i+2))$, we obtain
	\[\widehat B(s)\geq\widehat B(1)\sum_{i=0}^l\frac{c^i(s-1)^{2i}}{(2i)!} \ \xrightarrow{l\to\infty}\ \widehat B(1)\cosh\big(\sqrt c(s-1)\big).\]
	Since $|K|\asymp\rho_0^{-1}$ at $s=1$ and $s=c_0/\sqrt\delta$, by $d=|K|\widehat B/h_0$, the lower bound for $\widehat B$ and \eqref{Eq3.9} yield
	\begin{align}\label{Eq.return-initial-growth}
		d(s=c_0/\sqrt\delta)\geq C^{-1}\mathrm e^{c/\sqrt\delta}d(s=1),\quad
		\sup_{t\leq t_0+G^{-1/2}}d(t)\leq\tfrac32d(s=1).
	\end{align}
	By \eqref{Eq4.9}, $(\beta_0/G)k_1\geq c$ when $s\geq1$ and $\gamma\leq1$. The two equations in \eqref{Eq4.8} therefore preserve positivity up to $\gamma=1$.
\end{proof}

\begin{lemma}\label{Lem.return-limit}
	Define $\widehat W:=\delta\widehat H/\sqrt{\nu_2}$ and divide $(\widehat B,\widehat W)$ by the positive value $\widehat B(1)$ in the $\gamma$ variable. Retaining the same notation, we have $(\widehat B,\widehat W)\to(B^0,W^0)$ uniformly on $[1,3]$ as $\delta\to0$, where
	\begin{equation}\label{Eq4.11}
		B^0(\gamma):=\gamma^{-1}\mathrm e^{2-2/\gamma},\quad W^0(\gamma):=\frac{\gamma^2(2-\gamma)}4B^0(\gamma).
	\end{equation}
	The first zero of $Z$ after $s=1$ lies in $1.99<\gamma<2.01$ and satisfies $Z_t<0$.
\end{lemma}
\begin{proof}
	We define $\widehat W:=\delta\widehat H/\sqrt{\nu_2}$. In the variable $\gamma$,
	\begin{equation}\label{Eq4.10}
		\widehat B_\gamma=a_2\frac{\widehat W}{\delta^2|k|^2},\quad \widehat W_\gamma=a_1q_0\widehat B.
	\end{equation}
	By Lemma \ref{Lem.return-growth}, $\widehat B(1)>0$. Dividing both amplitudes in \eqref{Eq4.10} by this value, we take $\widehat B(1)=1$. The same lemma and \eqref{Eq4.10} give, for small $\delta$,
	\[0<\widehat B(\gamma)\leq1,\quad \widehat B_\gamma(\gamma),\widehat W_\gamma(\gamma)\geq0\quad(1/3\leq\gamma\leq1).\]
	Since $\int_{1/3}^{1/2}\widehat B_\gamma\dd\gamma\leq1$, we can find $\gamma_1\in[1/3,1/2]$ with $\widehat B_\gamma(\gamma_1)\leq6$. By \eqref{Eq4.10},
	\[0<\widehat W(\gamma_1)=a_2(\gamma_1)^{-1}\delta^2|k(\gamma_1)|^2\widehat B_\gamma(\gamma_1)\leq C,\quad 0<\widehat W(1)=\widehat W(\gamma_1)+\int_{\gamma_1}^1a_1q_0\widehat B\dd\gamma\leq C.\]

	From any sequence $\delta\to0$, choose a subsequence such that $\widehat W(1)\to w_*$. By \eqref{Eq4.9}, Lemma \ref{Lem.return-covector} and Gronwall's inequality applied to \eqref{Eq4.10},
	\begin{equation}\label{Eq.revision.return-limit}
		\begin{gathered}
			(\widehat B,\widehat W)\longrightarrow(B^*,W^*)
				\quad\text{in }C([\zeta,3])\quad(\zeta>0),\\
			B^*_\gamma=\frac{4W^*}{\gamma^4},\quad
			W^*_\gamma=(1-\gamma^2/2)B^*,\quad
			(B^*,W^*)(1)=(1,w_*).
		\end{gathered}
	\end{equation}
	Lemma \ref{Lem.return-growth} gives
	\[
		0<\widehat B(\gamma)\leq1
			\quad(\delta\sqrt{\nu_2}\leq\gamma\leq1),
		\qquad 0\leq B^*(\gamma)\leq1\quad(0<\gamma\leq1).
	\]
	Let $x:=\gamma^{-1}$ and $Y(x):=x^{-1}B^*(x^{-1})$. By \eqref{Eq.revision.return-limit}, we compute
	\begin{align}
		W^*&=-\tfrac14(x^{-2}Y+x^{-1}Y'),\notag\\
		W^*_\gamma&=\tfrac14xY''-\tfrac1{2x}Y
			=(x-\tfrac1{2x})Y,\qquad Y''=4Y.
			\label{Eq.rev16.return-scalar}
	\end{align}
	Using \eqref{Eq.rev16.return-scalar}, the bound on $B^*$ and $B^*(1)=1$, we get
	\[
		B^*(\gamma)=\gamma^{-1}(c_-\mathrm e^{-2/\gamma}+c_+\mathrm e^{2/\gamma}),
		\quad c_+=0,\quad c_-=\mathrm e^2,\quad
		W^*=\frac{\gamma^4}{4}B^*_\gamma .
	\]
	Thus every convergent subsequence has the limit \eqref{Eq4.11}, and the whole family converges on $[1,3]$. By \eqref{Eq4.9}, \eqref{Eq4.10} and \eqref{Eq4.11}, for small $\delta$,
	\begin{align*}
		\min_{[1,1.99]}\widehat W>0,\qquad
			\max_{[2.01,3]}\widehat W<0,\qquad
		\widehat W_\gamma=a_1q_0\widehat B<0
			\quad(1.99\leq\gamma\leq2.01),
	\end{align*}
	where $q_0<-1/2$, $a_1>0$ and $\widehat B>0$ on $[1.99,2.01]$. Hence there is exactly one zero $\gamma_R$ in this interval, with $\widehat W_\gamma(\gamma_R)<0$. Lemma \ref{Lem.return-growth} and
	\[
		Z=C_\delta\widehat W,\qquad C_\delta>0,\qquad
		\partial_t\gamma=\delta\sqrt{G\nu_2}>0
	\]
	show that this is the first zero after $s=1$, that $Z_t(t_R)<0$, and that $Z\geq0$ between $s=1$ and $t_R$. Here $C_\delta$ includes the positive normalization factor and is independent of $t$.
\end{proof}

\begin{proof}[Proof of Proposition \ref{Prop.4.1}]
	For $(\rho(x_2),h(x_2))=(x_2,x_2^{-3})$, Lemma \ref{Lem.3.6}, \eqref{Eq4.2} and $\tr(J\nu\otimes\nu)=0$ give
	\[
		|\dot\lambda_\rho|+|\dot\lambda_h|
		=4|\tr M|
		=4|\tr(M+s\delta\sqrt GJ\nu\otimes\nu)|
		\leq8\delta^{10}\sqrt G .
	\]
	Let $t_R$ be given by Lemma \ref{Lem.return-limit}, and put $\gamma_R:=\gamma(t_R)$, $k_R:=k(t_R)$. By \eqref{Eq4.9}, $|k_R|\asymp\delta^{-1}$, $k_{R,2}<0$, and
	\[\frac{(-k_R/|k_R|)_1}{\delta} =1-\frac2{\gamma_R^2}+O(\delta^2)\in[2/5,3/5].\]
	This proves \eqref{Eq4.5}. By \eqref{Eq3.9}, $d(t)\leq3d(t_R)/2$ for $t\leq t_R$. For $t\geq t_R$, the comparison with \eqref{Eq4.11} and the second component of $k$ in \eqref{Eq4.9} yield
	\begin{align*}
		\frac{d(t)}{d(t_R)}
		&=\frac{\widehat B(t)}{\widehat B(t_R)}
			\frac{|k(t)|}{|k(t_R)|}\frac{\rho(X_2(t_R))}{\rho(X_2(t))}
			\leq C,\\
		\sup_{t\leq t_0+G^{-1/2}}d(t)
		&\leq C\mathrm e^{-c/\sqrt\delta}d\bigl(t_0+c_0/\sqrt{G\delta}\bigr)
			\leq C\mathrm e^{-c/\sqrt\delta}d(t_R).
	\end{align*}
	By \eqref{Eq.return-initial-growth} and \eqref{Eq3.9}, we obtain \eqref{Eq4.6}.

	By \eqref{Eq3.13},
	\[Q=\mathfrak Bk_2-\frac{2\mathfrak Z}{|k|^2}k\cdot MJk,\quad \mathfrak B=E_h\widehat B>0,\quad \mathfrak Z=E_\rho\widehat Z.\]
	For $s\geq1$, it follows from \eqref{Eq4.9} that $k_2<0$, and from \eqref{Eq4.2} that
	\[\frac{k\cdot MJk}{\sqrt G} \geq s\delta(k\cdot J\nu)^2-C\delta^{10}|k|^2 \geq c\delta-C\delta^8>0 .\]
	For $s\geq1$ and $t\leq t_R$, we have $\mathfrak Z\geq0$ and hence $Q\leq0$. For $t\geq t_R$ we use
	\[
		|\mathfrak Z|\leq\frac{C\widehat B(t_R)}{\delta\sqrt G},\quad
			\left|\frac{2\mathfrak Z}{|k|^2}k\cdot MJk\right|
			\leq C\delta\widehat B(t_R),\quad
			\mathfrak Bk_2\leq-\frac{c\widehat B(t_R)}\delta.
	\]
	Thus $Q\leq(-c/\delta+C\delta)\widehat B(t_R)\leq0$, which proves \eqref{Eq4.7}.
\end{proof}

\begin{proof}[Proof of Lemma~\ref{Lem.road-return}]
	For $(\rho,h)=(r,r^{-3})$, \eqref{Eq.road-comparison}, \eqref{Eq.road-cap} and \eqref{Eq.road-history} give \eqref{Eq4.2}, \eqref{Eq3.7} and \eqref{Eq4.4}, since $\lp(\widetilde\Pi^\flat)\leq\lp(\widetilde\Pi)$. Proposition \ref{Prop.4.1} gives \eqref{Eq4.5} and \eqref{Eq4.6}. By $\gamma(t)=3(t-t_0)/L$, $0.66L<t_R-t_0<0.67L$.
\end{proof}

By \eqref{Eq4.5}, the return leaves $Z=0$ and $k/|k|=-\nu_+$. To start the next interval, we need the evolution of \eqref{Eq.road-ray-changes} from such data. We write $t_0$ for the return time and estimate \eqref{Eq.road-ray-changes} on $[t_0,t_0+L]$ when $\mathfrak B(t_0)k(t_0)=-G\nu$.

\begin{lemma}\label{Lem.4.2}
	Suppose that at $t_0$ we have $\mathfrak Z(t_0)=0$, $\mathfrak B(t_0)>0$ and $\mathfrak B(t_0)k(t_0)=-G\nu$. On the interval \eqref{Eq4.1}, suppose that $h(X_2)>0$ and the background satisfies
	\begin{equation}\label{Eq4.12}
		|M|\leq\eta\sqrt G,\quad |\mathbf g|\leq\eta G,\quad |\partial_t\log\rho(X_2)|+|\partial_t\log h(X_2)|\leq\eta\sqrt G,\quad 0<\eta\leq c\delta^3.
	\end{equation}
	Then $M^*:=M+\mathfrak ZJ\widehat k\otimes\widehat k$ and $\mathbf g^*:=\mathbf g+\mathfrak Bk$ satisfy
	\begin{equation}\label{Eq4.13}
		\left|\frac{M^*}{\sqrt G}+s\delta J\nu\otimes\nu\right| +\left|\frac{\mathbf g^*}G+\nu\right|\leq\frac{C\eta}{\delta^2}.
	\end{equation}
	For $\rho(x_2)=x_2$, $h(x_2)=x_2^{-3}$, we have $|\partial_t\log\rho(X_2)|+|\partial_t\log h(X_2)|\leq8|M|\leq8\eta\sqrt G$. In the axisymmetric case, the conclusion \eqref{Eq4.13} thus holds with a larger constant $C$.
\end{lemma}
\begin{proof}
	Let $k_R:=k(t_0)$ and $\mathfrak B_R:=G/|k_R|$. By $k_t=-M^Tk$ and \eqref{Eq4.12},
	\begin{align*}
		|k(t)-k_R|
		&\leq |k_R|\left(\exp\left(\int_{t_0}^t|M(v)|\dd v\right)-1\right)
			\leq C\eta|k_R|/\delta,\\
		|k_1(t)|&\leq \delta|k_R|+C\eta|k_R|/\delta\leq2\delta|k_R|.
	\end{align*}
	In particular $|k|\asymp|k_R|$ on the interval. By \eqref{Eq3.11}, $|\beta_{\rm ph}|\leq C\eta G|k_R|$. As long as $|\mathfrak B|\leq2\mathfrak B_R$, the first equation in \eqref{Eq3.12} yields
	\[\mathfrak Z(t)=\int_{t_0}^t \frac{\rho(X_2(t))}{\rho(X_2(v))}\,k_1(v)\mathfrak B(v)\dd v,\quad |\mathfrak Z(t)|\leq 4\mathrm e^{C\eta/\delta}(t-t_0)\delta G\leq C\sqrt G .\]
	The second equation in \eqref{Eq3.12} then yields
	\[|\mathfrak B_t|\leq C\eta\sqrt G\,\mathfrak B_R,\quad \left|\frac{\mathfrak B}{\mathfrak B_R}-1\right|\leq C\eta/\delta.\]
	For sufficiently small $c$ in \eqref{Eq4.12}, $|\mathfrak B/\mathfrak B_R-1|\leq C\eta/\delta\leq1/2$, so $|\mathfrak B|\leq2\mathfrak B_R$ on $[t_0,t_0+L]$ by continuity. Inserting $k=k_R+O(\eta|k_R|/\delta)$ and $\mathfrak B=\mathfrak B_R(1+O(\eta/\delta))$ into \eqref{Eq3.12}, we obtain
	\[
		\begin{aligned}
			\mathfrak Bk/G&=-\nu+O(\eta/\delta),&
				\mathfrak Z_t/G&=-\delta+O(\eta/\delta),\\
			\mathfrak Z/\sqrt G&=-s\delta+O(\eta/\delta^2),&
				\widehat k&=-\nu+O(\eta/\delta).
		\end{aligned}
	\]
	By $s\delta\leq C$ and $\widehat k=-\nu+O(\eta/\delta)$, we get
	\begin{align*}
		\left|\frac{\mathbf g^*}{G}+\nu\right|
		&\leq \frac{|\mathbf g|}{G}+\left|\frac{\mathfrak Bk}{G}+\nu\right|
			\leq C\eta/\delta,\\
		\left|\frac{M^*}{\sqrt G}+s\delta J\nu\otimes\nu\right|
		&\leq \frac{|M|}{\sqrt G}+
			\left|\frac{\mathfrak Z}{\sqrt G}+s\delta\right|
			+s\delta |J\widehat k\otimes\widehat k-J\nu\otimes\nu|
			\leq C\eta/\delta^2.
	\end{align*}
	For $\rho(x_2)=x_2$ and $h(x_2)=x_2^{-3}$, the logarithmic derivative bound follows from Lemma \ref{Lem.3.6} and $|\tr M|\leq2|M|$.
\end{proof}

\begin{proof}[Proof of Lemma~\ref{Lem.road-after-return}]
	By Lemma \ref{Lem.3.6}, for $(\rho(x_2),h(x_2))=(x_2,x_2^{-3})$,
	\[|\partial_t\log\rho(X_2)|+|\partial_t\log h(X_2)|=4|\tr M^\flat|\leq8\eta\sqrt G,\quad \mathfrak Z(t_0)=r(X(t_0))Z(t_0)=0.\]
	Taking the constant in $\eta\leq c\delta^3$ sufficiently small, we can apply Lemma \ref{Lem.4.2} with $8\eta$ in place of $\eta$. By \eqref{Eq4.13} and \eqref{Eq.road-ray-changes}, the required bound is $C\eta/\delta^2$.
\end{proof}

\section{The mixed endpoint problem}\label{Sec.mixed}

We shall solve \eqref{Eq6.1} under \eqref{Eq6.4} and establish estimates in Gevrey-2 spaces. Notice that \eqref{Eq6.4} contains $\lp(\widetilde\Pi)$ instead of $|\widetilde\Pi|$. The estimate of $\lp(\widetilde\Pi)$ will allow us to apply the mixed inverse at every step of the Newton iteration in Subsection \ref{Subsec.newton}.

\subsection{The linear mixed problem}\label{Subsec.linear-inverse}

Let
\[H_\sigma:=\{w\in L^2(\mathcal Y;\R^n):\Div_y w=0\},\quad \mathbb P:=\operatorname{proj}_{H_\sigma}.\]
By the Helmholtz decomposition, $H_\sigma=L^2(\T^j;L^2_\sigma(\R^n))$ and $\ker\mathbb P=\{g\in L^2(\mathcal Y;\R^n):g(\cdot,\zeta)\text{ is a gradient for a.e. }\zeta\}$. We define
\[H:=\{w\in H^1([0,\tau];H_\sigma):w(\tau)=0\},\quad \|w\|_H:=\|w_t\|_{L^2_tL^2(\mathcal Y)}.\]
For $w,v\in H$, we define $Y_1:=Fw$, $Z_1:=Fv$ and $M_0:=M(0)$. Define
\begin{equation}\label{Eq.mixed-form}
	B(w,v):=\int_0^\tau \big(\langle \partial_tY_1,\partial_tZ_1\rangle- \langle Y_1,\widetilde\Pi Z_1\rangle\big)\dd t +\langle M_0Y_1(0),Z_1(0)\rangle ,
\end{equation}
where $\langle f,g\rangle:=\int_{\mathcal Y}f\cdot g\dd y\dd\zeta$.

\begin{lemma}\label{Lem.linear-weak}
	Under the hypotheses of Lemma \ref{Lem.6.1} there is a unique $w\in H$ with $\|w\|_H\leq P^C\sup_t\|f(t)\|_{L^2}$ such that
	\begin{equation}\label{Eq6.6}
		B(w,v)=-\int_0^\tau\langle f,v\rangle\dd t\quad(v\in H).
	\end{equation}
\end{lemma}
\begin{proof}
	If $w$ solves \eqref{Eq6.1}, then $\partial_tY_1(0)=M_0Y_1(0)$. Pairing the equation with $v\in H$ and integrating by parts, we obtain \eqref{Eq6.6}. Since $Y_1(\tau)=0$, by the Cauchy-Schwarz inequality, we have
	\begin{equation}\label{Eq.style.mixed-trace}
		|Y_1(t,y,\zeta)|^2\le(\tau-t)\int_0^\tau|\partial_tY_1(s,y,\zeta)|^2\dd s .
	\end{equation}
	By \eqref{Eq.style.mixed-trace}, we obtain
	\begin{align*}
		B(w,w)
		&\geq\|\partial_tY_1\|_{L^2_tL^2}^2
			-\int_{\mathcal Y}\int_0^\tau\lp(\widetilde\Pi)|Y_1|^2
			\dd t\,\dd y\,\dd\zeta-\|M_0\|_{L^\infty}\|Y_1(0)\|_{L^2}^2\geq \kappa\|\partial_tY_1\|_{L^2_tL^2}^2,
	\end{align*}
	by \eqref{Eq6.4}. Since $Y_1(\tau)=0$, we also have
	\begin{align*}
		\|w\|_H
		&=\|F^{-1}\partial_tY_1-F^{-1}F_tF^{-1}Y_1\|_{L^2_tL^2}\\
		&\leq(P+P^3\tau)\|\partial_tY_1\|_{L^2_tL^2}.
	\end{align*}
	Thus, by \eqref{Eq.mixed-form} and $\|w(0)\|_{L^2}\leq\tau^{1/2}\|w\|_H$,
	\[B(w,w)\geq P^{-C}\|w\|_H^2,\quad |B(w,v)|\leq P^C\|w\|_H\|v\|_H.\]
	Applying the Lax-Milgram theorem to \eqref{Eq6.6}, we obtain a unique $w\in H$ satisfying
	\[\|w\|_H\leq P^C\sup_{\|v\|_H\leq1}\left|\int_0^\tau\langle f,v\rangle\dd t\right|\leq P^C\sup_t\|f(t)\|_{L^2}.\qedhere\]
\end{proof}

\begin{proof}[Proof of Lemma \ref{Lem.6.1}]
	Let $w$ be given by Lemma \ref{Lem.linear-weak}. In order to derive the equation for $w_t$, we write
	\[p:=\mathbb P(F^T\partial_tY_1),\quad h:=\mathbb P(F_t^T\partial_tY_1-F^T\widetilde\Pi Y_1+f).\]
	Equation \eqref{Eq6.6} reads
	\[\int_0^\tau(\langle p,v_t\rangle+\langle h,v\rangle)\dd t +\langle\mathbb P(F(0)^TM_0Y_1(0)),v(0)\rangle=0.\]
	Testing with $v$ supported in $(0,\tau)$, we obtain $p_t=h$ and $p\in H^1([0,\tau];L^2(\mathcal Y))$. For general $v\in H$, we integrate by parts to obtain
	\begin{align*}
		\left\langle p(0),v(0)\right\rangle
		&=-\int_0^\tau\big(\langle p,v_t\rangle+\langle p_t,v\rangle\big)\dd t=\left\langle\mathbb P(F(0)^TM_0Y_1(0)),v(0)\right\rangle .
	\end{align*}
	Hence $p(0)=\mathbb P(F^TF_tw)(0)$. We define $A(t):H_\sigma\to H_\sigma$ by $A(t)v:=\mathbb P(F^TFv)$. Since
	\[A(t)^*=A(t),\quad \langle A(t)v,v\rangle=\|Fv\|_{L^2}^2\geq P^{-2}\|v\|_{L^2}^2,\]
	we have $\|A(t)^{-1}\|_{\mathcal B(H_\sigma)}\leq P^2$. By the bounds on $F_t,F_{tt}$, $A,A^{-1}$ are $C^1$ in the operator norm. We obtain
	\begin{equation}\label{Eq.revision.linear-Awt}
		Aw_t=p-\mathbb P(F^TF_tw).
	\end{equation}
	By $p,w\in C_tL^2$ and \eqref{Eq.revision.linear-Awt}, we have $w_t\in C_tL^2$ and $w_t(0)=0$. Differentiating \eqref{Eq.revision.linear-Awt} in time, we obtain
	\begin{equation}\label{Eq.revision.linear-Awtt}
		Aw_{tt}=h-\mathbb P\big((F_t^TF_t+F^TF_{tt})w+F^TF_tw_t\big)-A_tw_t.
	\end{equation}
	Using $p_t=h$ and the continuity and uniform boundedness of the coefficients, we have $Aw_{tt}\in C_tL^2$. Indeed, for a coefficient $B$ and $a\in C_tL^2$,
	\[\|B(t)a(t)-B(t')a(t')\|_{L^2}\leq\|B(t)\|_{L^\infty}\|a(t)-a(t')\|_{L^2}+\|(B(t)-B(t'))a(t')\|_{L^2}\to0\]
	as $t\to t'$ by dominated convergence. Since $\|A^{-1}\|\leq P^2$, $w\in C_t^2 L^2$. Substituting the definitions of $p,h$ into $p_t=h$, we obtain
	\[\mathbb P\big(F^T(\partial_t^2Y_1+\widetilde\Pi Y_1)-f\big)=0.\]
	Therefore $\nabla_y\pi:=f-Lw\in\ker\mathbb P$ is a continuous $L^2$ gradient on almost every fiber.
	Since $w(\tau)=0$, Lemma \ref{Lem.linear-weak} gives $\|w\|_{C_tL^2}\leq\tau^{1/2}\|w\|_H\leq P^C\|f\|_{C_tL^2}$. Using $p_t=h$ and the definitions of $p,h$, we get
	\begin{align*}
		\|p\|_{L^2_tL^2}+\|p_t\|_{L^2_tL^2}&\leq P^C(\|w_t\|_{L^2_tL^2}+\|w\|_{L^2_tL^2}+\|f\|_{L^2_tL^2})\leq P^C\|f\|_{C_tL^2},\\
		\|p\|_{C_tL^2}&\leq C(\tau^{-1/2}\|p\|_{L^2_tL^2}+\tau^{1/2}\|p_t\|_{L^2_tL^2})\leq P^C\|f\|_{C_tL^2}.
	\end{align*}
	By \eqref{Eq.revision.linear-Awt}, \eqref{Eq.revision.linear-Awtt} and $\|A^{-1}\|\leq P^2$, we have
	\[\|w_t\|_{C_tL^2}+\|w_{tt}\|_{C_tL^2}\leq P^C(\|p\|_{C_tL^2}+\|w\|_{C_tL^2}+\|f\|_{C_tL^2})\leq P^C\|f\|_{C_tL^2}.\]
	By \eqref{Eq6.1}, $\|\nabla_y\pi\|_{C_tL^2}\leq\|f\|_{C_tL^2}+P^C\sum_{q=0}^2\|\partial_t^qw\|_{C_tL^2}\leq P^C\|f\|_{C_tL^2}$. This proves \eqref{Eq6.5}.
\end{proof}
Write $\mathcal R[F,\widetilde\Pi]f:=w$ for the solution in Lemma \ref{Lem.6.1}. Let $L,\widehat L$ satisfy that lemma on the same interval, and put $w:=\mathcal Rf$, $\widehat w:=\widehat{\mathcal R}f$. Subtracting \eqref{Eq6.1}, we have
\[
\begin{gathered}
    \widehat L(\widehat w-w)+\nabla_y(\widehat\pi-\pi)=(L-\widehat L)w,\quad \Div_y(\widehat w-w)=0,\\
    (\widehat w-w)_t(0)=0,\quad (\widehat w-w)(\tau)=0.
\end{gathered}
\]
By uniqueness in Lemma \ref{Lem.6.1},
\begin{equation}\label{Eq.mixed-resolvent}
	(\widehat{\mathcal R}-\mathcal R)f=\widehat{\mathcal R}(L-\widehat L)\mathcal Rf.
\end{equation}

\subsection{Gevrey estimates}\label{Subsec.covariance}

To differentiate \eqref{Eq6.1}, we use measure-preserving maps in $y$ and translations in $\zeta$.

\begin{lemma}\label{Lem.6.2}
	Let $\Psi$ be a smooth Lebesgue-measure-preserving diffeomorphism of $\R^n$, with $D\Psi$ and $(D\Psi)^{-1}$ bounded. Let $c\in\R^j$ and $O\in O(n)$, and define $TG(y,\zeta):=G(\Psi(y),\zeta+c)$. Define
	\[T^\sharp w:=(D\Psi)^{-1}Tw,\quad T^\flat f:=(D\Psi)^TTf,\quad T^*F:=O^T(TF)D\Psi,\quad T^*\widetilde\Pi:=O^T(T\widetilde\Pi)O.\]
	If $(w,\nabla_y\pi)$ solves \eqref{Eq6.1}, then
	\[L[T^*F,T^*\widetilde\Pi](T^\sharp w)+\nabla_y(T\pi)=T^\flat f,\quad \Div_y(T^\sharp w)=0,\quad (T^\sharp w)_t(0)=0,\quad T^\sharp w(\tau)=0.\]
	The quantity in \eqref{Eq6.4} is invariant under the transformation $(F,\widetilde\Pi)\mapsto(T^*F,T^*\widetilde\Pi)$. Moreover,
	\begin{equation}\label{Eq6.7}
		\mathcal R[T^*F,T^*\widetilde\Pi]T^\flat f =T^\sharp\mathcal R[F,\widetilde\Pi]f.
	\end{equation}
\end{lemma}
\begin{proof}
	Since $(T^*F)(T^\sharp w)=O^TT(Fw)$, the transformed operator satisfies
	\begin{align*}
		L[T^*F,T^*\widetilde\Pi](T^\sharp w)
		&=(D\Psi)^T(TF)^T T\big((Fw)_{tt}+\widetilde\Pi Fw\big)=T^\flat(L[F,\widetilde\Pi]w).
	\end{align*}
	By the Piola identity ($\det D\Psi=1$ or $-1$ on $\R^n$) and the chain rule,
	\[\Div_y(T^\sharp w)=T(\Div_y w)=0,\quad \nabla_y(T\pi)=T^\flat(\nabla_y\pi).\]
	Since $\partial_tD\Psi=0$, $(T^\sharp w)_t(0)=T^\sharp w_t(0)=0$ and $T^\sharp w(\tau)=0$. We have
	\begin{align*}
		(T^*F)_t(T^*F)^{-1}&=O^T(TM)O,\quad \lp(T^*\widetilde\Pi)=T\lp(\widetilde\Pi),\\
		\|((T^*F)_t(T^*F)^{-1})(0)\|_{L^\infty}&=\|M(0)\|_{L^\infty},\\
		\sup_{y,\zeta}\int_0^\tau(\tau-t)\lp(T^*\widetilde\Pi)\dd t&=\sup_{y,\zeta}\int_0^\tau(\tau-t)\lp(\widetilde\Pi)\dd t.
	\end{align*}
	Thus \eqref{Eq6.4} holds for $(T^*F,T^*\widetilde\Pi)$, and \eqref{Eq6.7} follows from the uniqueness in Lemma \ref{Lem.6.1}.
\end{proof}

\begin{corollary}[Symmetry]\label{Cor.6.3}
	Let $n=3$ and $\mathcal O=\{\operatorname{diag}(A,1):A\in O(2)\}$. Suppose that for all $O\in\mathcal O$,
	\[O^TF(Oy,\zeta)O=F(y,\zeta),\quad O^T\widetilde\Pi(Oy,\zeta)O=\widetilde\Pi(y,\zeta),\quad O^Tf(Oy,\zeta)=f(y,\zeta).\]
	Then the solution of \eqref{Eq6.1} satisfies
	\[O^Tw(Oy,\zeta)=w(y,\zeta),\quad O^T(\nabla_y\pi)(Oy,\zeta)=\nabla_y\pi(y,\zeta)\quad(O\in\mathcal O),\]
	and $w\cdot e_\theta(y)=\nabla_y\pi\cdot e_\theta(y)=0$ for $r(y)>0$.
\end{corollary}
\begin{proof}
	In Lemma \ref{Lem.6.2}, take $\Psi(y)=Oy$ and $c=0$, with the matrix in $T^*$ equal to $O$. We have $T^*F=F$, $T^*\widetilde\Pi=\widetilde\Pi$ and $T^\flat f=f$. By \eqref{Eq6.7} and $\nabla_y\pi=f-Lw$, we get
	\[T^\sharp w=\mathcal R[F,\widetilde\Pi]f=w,\quad T^\flat\nabla_y\pi=f-Lw=\nabla_y\pi.\]
	For $r(y)>0$, choose $O=I-2e_\theta(y)\otimes e_\theta(y)$. Since $Oy=y$, we obtain $2e_\theta(y)(e_\theta(y)\cdot w)=2e_\theta(y)(e_\theta(y)\cdot\nabla_y\pi)=0$.
\end{proof}
For $\beta=\alpha(y)$, we define $w^\beta:=(w_3,y_h\cdot w)$ and $r_y:=r(y)$. Since $w\cdot e_\theta(y)=0$,
\[\Div_yw=\partial_{y_3}w_3+r_y^{-1}\partial_{r_y}\big(r_y\,w\cdot e_r(y)\big) =\partial_{\beta_1}w^\beta_1+\partial_{\beta_2}w^\beta_2 .\]
In particular $w^\beta_t(0)=0$ and $w^\beta(\tau)=0$ if $w_t(0)=0$ and $w(\tau)=0$.

\begin{definition}\label{Def.6.4}
	A triple $V=(v,c,\omega)$ is called a generator if
	\[v\in C^\infty(\R^n;\R^n),\quad \Div_yv=0,\quad \|D_y^kv\|_{L^\infty}<\infty\ (k\geq1),\quad c\in\R^j,\quad \omega^T=-\omega\in\R^{n\times n}.\]
	Let
	\[\partial_s\Psi_s=v\circ\Psi_s,\quad \Psi_0=\id,\quad VG:=v\cdot\nabla_yG+c\cdot\partial_\zeta G.
	\]
	We differentiate the actions in Lemma \ref{Lem.6.2} with $(\Psi,O,c)=(\Psi_s,\mathrm e^{s\omega},sc)$ at $s=0$. For a scalar $G$, a label vector $w$, a label covector $f$, a two-point tensor $F$, and physical and label bilinear forms $\widetilde\Pi,C$, respectively, this gives
	\begin{equation}\label{Eq6.8}
		\begin{aligned}
			\mathcal L_VG&=VG,&
				\mathcal L_Vw&=Vw-(\nabla v)w,&
				\mathcal L_Vf&=Vf+(\nabla v)^Tf,\\
			\mathcal L_VF&=VF+F\nabla v-\omega F,&
				\mathcal L_V\widetilde\Pi&=V\widetilde\Pi-\omega\widetilde\Pi+\widetilde\Pi\omega,&
				\mathcal L_VC&=VC+(\nabla v)^TC+C\nabla v.
		\end{aligned}
	\end{equation}
	For a physical vector $Y_1$, $\mathcal L_VY_1:=VY_1-\omega Y_1$. Given a finite family $\mathcal V$, $k\geq0$ and $m=(V_1,\ldots,V_k)\in\mathcal V^k$, we set
	\[
	\begin{gathered}
	|m|:=k,\quad \mathcal L_m:=\mathcal L_{V_1}\cdots\mathcal L_{V_k},\quad \mathcal L_\emptyset:=I,\\
	m_A:=(V_{i_1},\ldots,V_{i_l})\quad\big(A=\{i_1<\cdots<i_l\}\subset\{1,\ldots,k\}\big).
	\end{gathered}
	\]
\end{definition}
Differentiating the identities of Lemma \ref{Lem.6.2}, we obtain
\begin{equation}\label{Eq.generator-identities}
	[\partial_t,\mathcal L_V]=0,\quad \mathcal L_V\nabla_y\pi=\nabla_y(V\pi),\quad \Div_y(\mathcal L_Vw)=V(\Div_yw).
\end{equation}
For compatible tensor contractions, $\mathcal L_V(S\cdot T)=(\mathcal L_VS)\cdot T+S\cdot\mathcal L_VT$. Iterating the Leibniz rule in the order $V_1,\ldots,V_k$ (without commuting the operators), we obtain
\begin{equation}\label{Eq6.9}
	\mathcal L_m(S\cdot T)=\sum_{A\subset\{1,\ldots,|m|\}} (\mathcal L_{m_A}S)\cdot(\mathcal L_{m_{A^c}}T).
\end{equation}
We define
\begin{equation}\label{Eq6.10}
	\|T\|_{\mathcal A_\varrho}:=\sum_{k\ge0}\frac{\varrho^k}{(k!)^2}
		\max_{|m|=k}\sup_t\|\mathcal L_mT(t)\|_{L^\infty},
		\quad
		\|T\|_{\mathcal H_\varrho}:=\sum_{k\ge0}\frac{\varrho^k}{(k!)^2}
		\max_{|m|=k}\sup_t\|\mathcal L_mT(t)\|_{L^2}.
\end{equation}
We also define
\[[T]_{\mathcal A_\varrho}:=\sum_{k\geq1}\frac{\varrho^k}{(k!)^2}\max_{|m|=k}\sup_t\|\mathcal L_m T(t)\|_{L^\infty}.\]
We require the word derivatives to be continuous in time in the spaces in \eqref{Eq6.10} at every smaller radius. The tensor type is fixed in each estimate.

Let $0<\varrho'<\varrho$ and $x:=\varrho'/\varrho$. Since
\[(k+1)x^{k/2}\leq\sum_{l=0}^k x^{l/2}\leq(1-\sqrt x)^{-1}\leq2(1-x)^{-1},\]
for every sequence $\tau_k\geq0$ we have
\begin{equation}\label{EqA.2}
	\begin{aligned}
		\sum_{k\ge0}\frac{\varrho'^k\tau_{k+1}}{(k!)^2}
		&=\sum_{k\ge0}\frac{(k+1)^2}{\varrho}
			\left(\frac \varrho'\varrho\right)^k
			\frac{\varrho^{k+1}\tau_{k+1}}{((k+1)!)^2}\le\frac{4\varrho}{(\varrho-\varrho')^2}
			\sum_{k\ge1}\frac{\varrho^k\tau_k}{(k!)^2}.
	\end{aligned}
\end{equation}

\begin{lemma}\label{Lem.6.5}
	For $0<\varrho'<\varrho\le1$, $L\ge1$ and $V\in\mathcal V$,
	\[
		\|S\cdot T\|_{\mathcal A_\varrho}\le\|S\|_{\mathcal A_\varrho}\|T\|_{\mathcal A_\varrho},\quad
			\|S\cdot T\|_{\mathcal H_\varrho}\le\|S\|_{\mathcal A_\varrho}\|T\|_{\mathcal H_\varrho},\quad
			[T]_{\mathcal A_{\varrho/L}}\le L^{-1}[T]_{\mathcal A_\varrho},
	\]
	and $\|\mathcal L_VT\|_{\mathcal A_{\varrho'}}\le C\varrho(\varrho-\varrho')^{-2}\|T\|_{\mathcal A_\varrho}$, with the same derivative bound in $\mathcal H$.
\end{lemma}
\begin{proof}
	For $p=2,\infty$, we define $T_k^{(p)}:=\max_{|m|=k}\sup_t\|\mathcal L_mT(t)\|_{L^p}$, and use the same notation for $S$ and $S\cdot T$. By \eqref{Eq6.9},
	\begin{align*}
		\sum_{k\geq0}\frac{\varrho^k(S\cdot T)_k^{(p)}}{(k!)^2}
		&\leq\sum_{k\geq0}\sum_{i=0}^k\frac{\varrho^k\binom{k}{i}}{(k!)^2}
			S_i^{(\infty)}T_{k-i}^{(p)}\leq\left(\sum_{i\geq0}\frac{\varrho^i S_i^{(\infty)}}{(i!)^2}\right)
			\left(\sum_{i\geq0}\frac{\varrho^i T_i^{(p)}}{(i!)^2}\right).
	\end{align*}
	Also, $[T]_{\mathcal A_{\varrho/L}}\leq L^{-1}[T]_{\mathcal A_\varrho}$ since $L^{-k}\leq L^{-1}$ for $k\geq1$. For the derivative use $(\mathcal L_VT)_k^{(p)}\leq T_{k+1}^{(p)}$ and \eqref{EqA.2}.
\end{proof}

\begin{definition}\label{Def.6.6}
	We say that $\mathcal V$ has the Sobolev property with constants $(d_S,C_S)$ if
	\begin{equation}\label{Eq.word-sobolev}
		\|T\|_{L^\infty}\le C_S\sum_{|m|\le d_S}\|\mathcal L_mT\|_{L^2}
	\end{equation}
	for label vector and covector fields for which the right side is finite.
\end{definition}

\begin{proposition}\label{Prop.6.7}
	Suppose that the smooth coefficients satisfy Lemma~\ref{Lem.6.1} and, for $0<\varrho_0\le1$,
	\[[F]_{\mathcal A_{\varrho_0}}+[F_t]_{\mathcal A_{\varrho_0}}+[F_{tt}]_{\mathcal A_{\varrho_0}} +[\widetilde\Pi]_{\mathcal A_{\varrho_0}}\le P.\]
	There is $\varrho_1:=\varrho_0/P^C$ such that
	\begin{equation}\label{Eq6.11}
		\sum_{q=0}^2\|\partial_t^qw\|_{\mathcal H_{\varrho_1}} +\|\nabla_y\pi\|_{\mathcal H_{\varrho_1}} \le P^C\|f\|_{\mathcal H_{\varrho_1}}.
	\end{equation}
	The constants are independent of the family, $j$ and $n$. If the family has the Sobolev property, then, for $0<e<\varrho_1/2$,
	\begin{equation}\label{Eq6.12}
		\sum_{q=0}^2\|\partial_t^qw\|_{\mathcal A_{\varrho_1-e}} +\|\nabla_y\pi\|_{\mathcal A_{\varrho_1-e}} \le P^CC_S\left(\frac{C|\mathcal V|d_S}{e}\right)^{2d_S} \|f\|_{\mathcal H_{\varrho_1}}.
	\end{equation}
\end{proposition}
\begin{proof}
	Write $Lw=C_2w_{tt}+C_1w_t+C_0w$, where
	\begin{equation}\label{Eq.mixed-coefficients}
		C_2:=F^TF,\quad C_1:=2F^TF_t,\quad C_0:=F^T(F_{tt}+\widetilde\Pi F).
	\end{equation}
	Fix $V\in\mathcal V$. Let $L_s:=L[T_s^*F,T_s^*\widetilde\Pi]$ and $\mathcal R_s:=\mathcal R[T_s^*F,T_s^*\widetilde\Pi]$. For sufficiently small $|s|$, Lemma \ref{Lem.6.1} applies with $2P$ in place of $P$. Since $\mathcal R_s\nabla_y\pi=0$, \eqref{Eq6.7} gives
	\[\frac{T_s^\sharp w-w}{s} =\mathcal R_s\left(\frac{T_s^\flat f-f}{s}-\frac{L_s-L}{s}w\right).\]
	In $C([0,\tau];L^2)$, we have
	\[s^{-1}(T_s^\flat f-f)\to\mathcal L_Vf,\quad s^{-1}(L_s-L)w\to(\mathcal L_VL)w.\]
	The coefficient difference quotients converge locally uniformly and are uniformly bounded. Since the ranges of $\partial_t^qw\in C_tL^2$, $0\leq q\leq2$, are compact in $L^2$, the convergence of $s^{-1}(L_s-L)w$ holds in $C_tL^2$. For $f_0\in C_tL^2$, \eqref{Eq.mixed-resolvent} and Lemma \ref{Lem.6.1} give
	\[\|\mathcal R_sf_0-\mathcal R f_0\|_{C_t^2L^2}\leq (2P)^{C_{\rm lin}}\|(L_s-L)\mathcal R f_0\|_{C_tL^2}\to0.\]
	Taking the limit in the difference quotient equation, we get, for $0\leq q\leq2$,
	\[\mathcal L_V\partial_t^qw=\lim_{s\to0}\frac{T_s^\sharp\partial_t^qw-\partial_t^qw}{s}=\partial_t^q\mathcal R\big(\mathcal L_Vf-(\mathcal L_VL)w\big)\quad\text{in }C_tL^2.\]
	Here $\mathcal L_V\partial_t^qw$ is initially defined in the sense of distributions. Applying the difference quotient argument successively and using \eqref{Eq.generator-identities}, \eqref{Eq6.9}, we obtain, without commuting the generators,
	\begin{equation}\label{Eq6.13}
		\mathcal L_mw=\mathcal R\left(\mathcal L_mf-\sum_{\emptyset\ne A\subset\{1,\ldots,|m|\}}(\mathcal L_{m_A}L)\mathcal L_{m_{A^c}}w\right).
	\end{equation}
	For $A\ne\emptyset$, $|m_{A^c}|<|m|$. Induction in $|m|$ thus justifies \eqref{Eq6.13} in $C_t^2L^2$ at every order.

	For $K\in\mathbb Z_{\geq0}$, we define
	\[W_K:=\sum_{q=0}^2\sum_{k=0}^K\frac{\varrho^k}{(k!)^2}\max_{|m|=k}\sup_t\|\mathcal L_m\partial_t^qw(t)\|_{L^2}.\]
	By \eqref{Eq6.5}, \eqref{Eq6.13} and Lemma \ref{Lem.6.5},
	\begin{align*}
		W_K\le P^{C_{\rm lin}}\|f\|_{\mathcal H_\varrho}
			+P^{C_{\rm lin}}\sum_{i=0}^2[C_i]_{\mathcal A_\varrho}W_K.
	\end{align*}
	Take $\varrho_1:=\varrho_0/P^{C'}$. By \eqref{Eq.mixed-coefficients} and Lemma~\ref{Lem.6.5},
	\[P^{C_{\rm lin}}\sum_{i=0}^2[C_i]_{\mathcal A_{\varrho_1}} \leq P^{C_{\rm lin}-C'}\sum_{i=0}^2[C_i]_{\mathcal A_{\varrho_0}} \leq CP^{C_{\rm lin}+3-C'}\leq\tfrac12\]
	for sufficiently large $C'$. We obtain $W_K\leq2P^{C_{\rm lin}}\|f\|_{\mathcal H_{\varrho_1}}$ and let $K\to\infty$. By $\nabla_y\pi=f-Lw$,
	\[\|\nabla_y\pi\|_{\mathcal H_{\varrho_1}} \leq\|f\|_{\mathcal H_{\varrho_1}} +\sum_{i=0}^2\|C_i\|_{\mathcal A_{\varrho_1}}\|\partial_t^iw\|_{\mathcal H_{\varrho_1}}.\]

	Let $\tau_k:=\max_{|m|=k}\sup_t\|\mathcal L_m T(t)\|_{L^2}$. By \eqref{Eq.word-sobolev},
	\[\max_{|m|=k}\sup_t\|\mathcal L_m T(t)\|_{L^\infty}\leq C_S\sum_{l\leq d_S}|\mathcal V|^l\tau_{k+l}.\]
	Summing with Gevrey weights and using
	\[((k+l)!/k!)^2\le(k+l)^{2l},\quad (k+l)^{2l}(1-e/\varrho)^k\le(Cl \varrho/e)^{2l},\]
	we obtain $\|T\|_{\mathcal A_{\varrho-e}}\leq C_S(C|\mathcal V|d_S/e)^{2d_S}\|T\|_{\mathcal H_\varrho}$ for $\varrho\leq1$. Combining with \eqref{Eq6.11} gives \eqref{Eq6.12}.
\end{proof}

\begin{remark}[The working radius]\label{Rmk.6.8}
	By the proof of Proposition \ref{Prop.6.7}, \eqref{Eq6.11} holds at any $\varrho\leq\varrho_0$ satisfying
	\begin{equation}\label{Eq6.14}
		P^{C_{\rm lin}}\sum_{i=0}^2[C_i]_{\mathcal A_\varrho}\le\frac12.
	\end{equation}
	If $\max_{T\in\{F,F_t,F_{tt},\widetilde\Pi\}}\|T\|_{\mathcal A_{\varrho_0}}\leq P$, then by \eqref{Eq.mixed-coefficients} and Lemma \ref{Lem.6.5}, for $0<\varrho_1\leq c\varrho_0P^{-C}$,
	\begin{equation}\label{Eq.rev14.working-radius}
		(2P)^{C_{\rm lin}}\sum_{i=0}^2[C_i]_{\mathcal A_{\varrho_1}}\leq(2P)^{C_{\rm lin}}(\varrho_1/\varrho_0)CP^3\leq\tfrac14.
	\end{equation}
	In the Newton iteration we use the reserve in \eqref{Eq.rev14.working-radius} to preserve \eqref{Eq6.14}.
\end{remark}
Let $\alpha$ be given by \eqref{Eq.road-label-chart}. We shall construct generators equal to $\partial_{\beta_l}|_z$ on $\mathcal D_2$ and to Cartesian derivatives at fixed $\zeta$ outside $\mathcal D_3$. We take Gevrey-2 cutoffs $\chi_1,\chi_2$ satisfying
\[\chi_1|_{D_4}=1,\quad \supp\chi_1\subset D_5,\quad \chi_2|_{D_2}=1,\quad \supp\chi_2\subset D_3.\]
Write $y_h=r(y)(\cos\theta,\sin\theta,0)$. For $1\leq i\leq j$ and $m_i\in\R^2$, define the coordinates $z_i$ and the vectors $\nu^{(l)}$ ($l=1,2$) by
\[\varphi_i(y):=m_i\cdot(\alpha(y)-\alpha_0),\quad \nu^{(l)}:=(m_{i,l})_{1\leq i\leq j},\quad (\beta,\theta,z):=(\alpha(y),\theta,\zeta+\varphi(y)).\]
On $\mathcal D_5\times\T^j$, $\sqrt6<r(y)<\sqrt{26}$ and $\dd y\dd\zeta=\dd\beta\dd\theta\dd z$ (with the fixed angular normalization).

\begin{definition}\label{Def.6.10}
	We define
	\[\mathcal V_{\rm ax}:=\{V_1,V_2,V_\theta,V_{[1]},V_{[2]},V_{[3]},Z_1,\ldots,Z_j\},\]
	where
	\begin{align*}
		V_1&:=(e_3,-\nu^{(1)},0),\quad V_2:=(v^{(2)},-\nu^{(2)},0),\quad V_\theta:=(e_3\times y,0,\omega_\theta),\\
		v^{(2)}&:=\nabla\theta\times\nabla(\alpha_1\chi_1(\alpha)),\quad \omega_\theta x:=e_3\times x,\\
		V_{[k]}&:=(\Curl((1-\chi_2\circ\alpha)A_k),0,0)\ (1\leq k\leq3),\quad Z_i:=(0,e_i,0)\ (1\leq i\leq j),\\
		A_1&:=-y_3e_2,\quad A_2:=y_3e_1,\quad A_3:=\tfrac12e_3\times y.
	\end{align*}
	In the definition of $v^{(2)}$ we set $v^{(2)}=0$ for $y\notin\mathcal D_5$.
\end{definition}
By $\Curl_y A_k=e_k$, the spatial field of $V_{[k]}$ satisfies
\[\Curl_y((1-\chi_2\circ\alpha)A_k)=\begin{cases}0&y\in\mathcal D_2,\\e_k&y\notin\mathcal D_3.\end{cases}\]
Moreover,
\[v^{(2)}=-\Curl_y\big(\alpha_1\chi_1(\alpha)\nabla_y\theta\big),\quad v^{(2)}=\frac{e_3\times y}{r(y)^2}\times e_3 =\frac{y_h}{r(y)^2}\quad\text{on }\mathcal D_4.\]

\begin{lemma}\label{Lem.6.11}
	Let $\mathcal V_{\rm ax}$ be given by Definition \ref{Def.6.10}.
	\begin{enumerate}[label=(\alph*)]
		\item $\mathcal V_{\rm ax}$ is a family of generators. Its spatial vector fields and matrices do not depend on the carriers.
		\item On $\mathcal D_4\times\T^j$, as operators on scalars,
		\[(V_1,V_2,V_\theta,Z_i)=(\partial_{\beta_1}|_z,\partial_{\beta_2}|_z,\partial_\theta,\partial_{z_i}).\]
		For tensor components, the identities hold with $\mathcal L_V$ in place of $V$ in the frames
		\[E:=(e_3,y_h/r(y)^2,e_3\times y),\quad Q:=(e_3,e_r(y),e_\theta(y)).\]
		On $\mathcal D_2$, $V_{[k]}=0$ for $1\leq k\leq3$.
		\item For scalar functions on $\R^3\setminus\mathcal D_3$,
		\[V_{[k]}=\partial_{y_k}|_\zeta,\quad V_1=V_{[3]}-\nu^{(1)}\cdot\partial_\zeta,\quad V_2=\sum_{k=1}^3v_k^{(2)}V_{[k]}-\nu^{(2)}\cdot\partial_\zeta.\]
		Moreover, $Z_i=\partial_{\zeta_i}|_y$ on $\mathcal Y$.
		\item We have
		\[[\mathcal L_{V_\theta},\mathcal L_{V_{[1]}}]=-\mathcal L_{V_{[2]}},\quad [\mathcal L_{V_\theta},\mathcal L_{V_{[2]}}]=\mathcal L_{V_{[1]}},\]
		\[[\mathcal L_{V_\theta},\mathcal L_V]=0\quad(V\in\mathcal V_{\rm ax}\setminus\{V_{[1]},V_{[2]}\}).\]
		\item The estimate \eqref{Eq.word-sobolev} holds with $d_S=j+3$, $C_S\leq C^{j+3}$, where $C$ depends only on the cutoffs.
	\end{enumerate}
\end{lemma}
\begin{proof}
	By Definition \ref{Def.6.10}, $\Div_yv=0$ and $D_y^kv\in L^\infty$ for all $k\geq1$ for each $V=(v,c,\omega)\in\mathcal V_{\rm ax}$. For $y\notin\mathcal D_5$, $v$ is constant except for the rotation field $e_3\times y$. On $\mathcal D_4$,
	\[V_1=\partial_{y_3}|_\zeta-\nu^{(1)}\cdot\partial_z=\partial_{\beta_1}|_z,\quad V_2=r(y)^{-2}y_h\cdot\nabla_y|_\zeta-\nu^{(2)}\cdot\partial_z=\partial_{\beta_2}|_z.\]
	For $V=V_1,V_2,V_\theta,Z_i$, let $\xi_V$ be $\beta_1,\beta_2,\theta,z_i$, respectively. By $E=(\partial_{\beta_1}y,\partial_{\beta_2}y,\partial_\theta y)$, we have
	\[VE=(\nabla v)E,\quad VQ=\omega Q.\]
	By \eqref{Eq6.8}, for column vectors $a$ and a matrix $A$ of frame components,
	\begin{align*}
		\mathcal L_V(Ea)&=E\partial_{\xi_V}a,\quad \mathcal L_V(E^{-T}a)=E^{-T}\partial_{\xi_V}a,\quad \mathcal L_V(Qa)=Q\partial_{\xi_V}a,\\
		\mathcal L_V(QAE^{-1})&=Q(\partial_{\xi_V}A)E^{-1},\quad \mathcal L_V(QAQ^T)=Q(\partial_{\xi_V}A)Q^T,\\
		\mathcal L_V(E^{-T}AE^{-1})&=E^{-T}(\partial_{\xi_V}A)E^{-1}.
	\end{align*}
	Part (c) follows from Definition \ref{Def.6.10}. For $O_s=\mathrm e^{s\omega_\theta}$, the same definition yields
	\[O_s^Tv_{[k]}(O_sy)=\sum_l(O_s^T)_{lk}v_{[l]}(y),\quad O_s^Tv(O_sy)=v(y)\quad(V\in\{V_1,V_2,V_{[3]},Z_i\}).\]
	Differentiation at $s=0$ gives (d) by \eqref{Eq6.8}. For (e), take $\chi_A=\chi_3\circ\alpha$, $\chi_A|_{\mathcal D_{7/2}}=1$, $\supp\chi_A\subset\mathcal D_4$ and $\chi_B:=1-\chi_A$. For $(\chi_AT)_{\rm fr}$ in the frames in (b), extended by zero in $\beta$, and $\chi_BT$ in Cartesian coordinates, (b), (c) and the Leibniz rule give, for $\gamma\in\{0,1\}^{j+3}$,
	\[\|\partial_{(\beta,\theta,z)}^\gamma(\chi_AT)_{\rm fr}\|_{L^2}+\|\partial_{(y,\zeta)}^\gamma(\chi_BT)\|_{L^2}\leq C^{j+3}\sum_{|m|\leq|\gamma|}\|\mathcal L_mT\|_{L^2},\]
	where $(\chi_AT)_{\rm fr}$ denotes the frame components in (b). Summing the bounds in Lemma \ref{LemA.2} gives
	\[\|T\|_{L^\infty}\leq C(\|(\chi_AT)_{\rm fr}\|_{L^\infty}+\|\chi_BT\|_{L^\infty})\leq C^{j+3}\sum_{|m|\leq j+3}\|\mathcal L_mT\|_{L^2}.\qedhere\]
\end{proof}

\begin{lemma}\label{Lem.6.12}
	Let the word norms be those of $\mathcal V_{\rm ax}$.
	\begin{enumerate}[label=(\alph*)]
		\item Let $T$ be supported in $\mathcal D_2\times\T^j$, and let $T_{\rm fr}$ denote its components in the frames of Lemma \ref{Lem.6.11}(b). For $k\geq0$ and $p=2,\infty$,
		\[\max_{|m|=k}\|\mathcal L_mT\|_{L^p}\asymp\max_{|\gamma|=k}\|\partial^\gamma T_{\rm fr}\|_{L^p}.
		\]
		Thus the word and coordinate Gevrey norms are comparable at the same radius, also in $L^2$. For axisymmetric fields the coordinate norm is taken in $(\beta,z)$.
		\item Suppose that $T$ on $\R^3$ is independent of $\zeta$ and $\mathcal L_{V_\theta}T=0$. If its Cartesian Gevrey-2 norm at radius $\varrho\leq1$ is at most $M$, then $\|T\|_{\mathcal A_{c\varrho}}\leq2M$. Here $c>0$ depends only on the cutoffs and the fixed tensor type. The same implication holds for the Cartesian $L^2$ norm and $\mathcal H_{c\varrho}$.
	\end{enumerate}
\end{lemma}
\begin{proof}
	Part (a) follows from Lemma \ref{Lem.6.11}(b), since $E,Q,E^{-1}$ are bounded on $\mathcal D_2$.

	For (b), put $\varrho_1:=\min(\varrho,\varrho_\chi)$ and $H_VT:=\mathcal L_VT-VT$. For $V\ne V_\theta$, the coefficients of $v\cdot\nabla_y+H_V$ have Cartesian Gevrey norms at $\varrho_\chi$ at most $A$, independently of the carriers. By Lemma \ref{Lem.6.5},
	\[\|\mathcal L_VT\|_{\mathcal N^{\rm cart}_{\varrho'}}\leq CA\varrho''(\varrho''-\varrho')^{-2}\|T\|_{\mathcal N^{\rm cart}_{\varrho''}}\quad(0<\varrho'<\varrho''\leq\varrho_1),
	\]
	where $\mathcal N^{\rm cart}=\mathcal A^{\rm cart}$ or $\mathcal H^{\rm cart}$. Applying this estimate over $k$ successive gaps $\varrho_1/(2k)$, we get
	\begin{equation}\label{Eq.word-radius-gap}
		\max_{V_1,\ldots,V_k\ne V_\theta}\|\mathcal L_{V_1}\cdots\mathcal L_{V_k}T\|_{L^p}
		\leq (CAk^2/\varrho_1)^kM\leq(C'/\varrho_1)^k(k!)^2M,\quad p=2,\infty.
	\end{equation}
	If $m$ contains $b$ copies of $V_\theta$, commute them to the right by Lemma \ref{Lem.6.11}(d). Since $\mathcal L_{V_\theta}T=0$, there are at most $k^b$ remaining words of length $k-b$, and
	\[\|\mathcal L_mT\|_{L^p}\leq k^b(C'/\varrho_1)^{k-b}((k-b)!)^2M\leq(C''/\varrho_1)^k(k!)^2M,
	\]
	where we used $k^b((k-b)!)^2\leq \mathrm e^k(k!)^2$. Take $c\leq\min(1,\varrho_\chi)/(2C'')$. Then
	\[\sum_{k\geq0}\frac{(c\varrho)^k}{(k!)^2}\max_{|m|=k}\|\mathcal L_mT\|_{L^p}
	\leq M\sum_{k\geq0}\left(\frac{C''c\varrho}{\varrho_1}\right)^k\leq2M.
	\]
	This proves (b) for both norms.
\end{proof}

\begin{corollary}[The mixed inverse near an axis]\label{Cor.6.13}
	For $n=3$ and $\mathcal V=\mathcal V_{\rm ax}$, under Proposition~\ref{Prop.6.7} and $0<e<\varrho_1/2$,
	\[
		\sum_{q=0}^2\|\partial_t^qw\|_{\mathcal A_{\varrho_1-e}}
			+\|\nabla_y\pi\|_{\mathcal A_{\varrho_1-e}}
			\le P^C\left(\frac{C(j+6)}e\right)^{C(j+3)}\|f\|_{\mathcal H_{\varrho_1}},
			\quad \varrho_1:=\varrho_0/P^C.
	\]
	The constants are independent of $m_1,\ldots,m_j$. For $\mathcal O$-equivariant coefficients and source we have $w\cdot e_\theta(y)=0$.
\end{corollary}
\begin{proof}
	By Lemma \ref{Lem.6.11}(e) and Definition \ref{Def.6.10},
	\[d_S=j+3,\quad C_S\leq C^{j+3},\quad |\mathcal V_{\rm ax}|=j+6,\quad
	C_S\left(\frac{C|\mathcal V_{\rm ax}|d_S}{e}\right)^{2d_S}\leq\left(\frac{C(j+6)}e\right)^{C(j+3)}.
	\]
	Insert these bounds into \eqref{Eq6.12}. The symmetry assertion follows from Corollary \ref{Cor.6.3}.
\end{proof}

We next estimate $G\circ\Phi$ in the Gevrey norms for $n=3$, $\mathcal V=\mathcal V_{\rm ax}$, where
\[\Phi(y,\zeta):=(y+S(y,\zeta),\zeta),\quad N_*:=3+\sum_{i=1}^j|m_i|.\]
For $m=(V_1,\ldots,V_k)$ and $V=(v,c,\omega)$, define
\[VT:=v\cdot\nabla_yT+c\cdot\partial_\zeta T,\quad V_m:=V_1\cdots V_k,\]
acting on Cartesian components. Set
\[\|T\|_{\mathcal A_\varrho^\circ}:=\sum_{k\geq0}\frac{\varrho^k}{(k!)^2}\max_{|m|=k}\sup_t\|V_mT(t)\|_{L^\infty},\quad \|T\|_{\mathcal H_\varrho^\circ}:=\sum_{k\geq0}\frac{\varrho^k}{(k!)^2}\max_{|m|=k}\sup_t\|V_mT(t)\|_{L^2}.\]
\begin{equation}\label{Eq.I-norm}
	\|T\|_{\mathcal I_\varrho}:=\|T\|_{\mathcal A_\varrho^\circ}+\|T\|_{\mathcal H_\varrho^\circ}.
\end{equation}
The proof of Lemma \ref{Lem.6.5} applies to $\mathcal A^\circ,\mathcal H^\circ,\mathcal I$. For a fixed Cartesian coefficient $H$, define
\[\|H\|_{\mathcal F,\varrho}:=\sum_{k\ge0}\frac{\varrho^k}{(k!)^2} \max_{|\gamma|=k}\|\partial^\gamma H\|_{L^\infty}.\]
We write $\mathcal F:=\{H\in C_b^\infty(\R^3):\nabla H=0\text{ on }\R^3\setminus\mathcal D_5\}$ and let $\mathcal F_{\rm rot}$ be the bounded Gevrey tensor fields invariant under rotations about the axis (with the tensor action on indices). We fix the tensor rank and define
\[\mathcal W:=\{v\cdot\nabla:(v,c,\omega)\in\mathcal V_{\rm ax}\}\cup\{\partial_1,\partial_2,\partial_3\}.\]
Take a Gevrey cutoff $\widetilde\chi$ satisfying $\widetilde\chi|_{\mathcal D_5}=1$. We fix $\varrho_\chi\in(0,1]$ and $A\geq1$ so that the bounded spatial fields in Definition \ref{Def.6.10}, $\widetilde\chi(e_3\times y)$, their gradients and the cutoffs used below have $\mathcal F,\varrho_\chi$ norms at most $A$.

\begin{lemma}\label{Lem.7.1}
	We take $\mathcal V=\mathcal V_{\rm ax}$ and use $\mathcal W$ defined before the lemma.
	\begin{enumerate}[label=(\alph*)]
		\item If $H\in\mathcal F$, $0<\varrho\le \varrho_\chi$ and $W_1,\ldots,W_p\in\mathcal W$, then $W_1\cdots W_pH\in\mathcal F$ and
		\[\|W_1\cdots W_pH\|_{L^\infty} \le(C_0/\varrho)^p(p!)^2\|H\|_{\mathcal F,\varrho}.\]
		In particular $\|H\|_{\mathcal A_{c_0\varrho}^\circ}\le2\|H\|_{\mathcal F,\varrho}$ with $c_0:=(2C_0)^{-1}$. The same bounds hold for $H\in\mathcal F_{\rm rot}$, with constants also allowed to depend on its fixed tensor rank.
		\item There are $\R^3$-valued functions $\kappa_V\in\mathcal F$ such that $\sum_V\|\kappa_V\|_{\mathcal F,\varrho_\chi}\le CA N_*$ and, on scalars,
		\begin{equation}\label{Eq7.1}
			\nabla_yG=\sum_{V\in\mathcal V_{\rm ax}}\kappa_VVG.
		\end{equation}
		\item For $0<\varrho\leq c_0\varrho_\chi$ and each fixed tensor type, we have
		\[\mathrm e^{-C_1\varrho}\|T\|_{\mathcal A_\varrho^\circ} \le\|T\|_{\mathcal A_\varrho}\le \mathrm e^{C_1\varrho}\|T\|_{\mathcal A_\varrho^\circ},\]
		with the same comparison between $\mathcal H_\varrho$ and $\mathcal H_\varrho^\circ$.
	\end{enumerate}
\end{lemma}
\begin{proof}
	For $H\in\mathcal F$, every $G=W_1\cdots W_lH$ satisfies $\nabla_yG=0$ off $\mathcal D_5$. Thus
	\[W_\theta G=\widetilde\chi(e_3\times y)\cdot\nabla_yG.
	\]
	All the coefficients are now bounded in $\mathcal F,\varrho_\chi$. The successive-gap estimate \eqref{Eq.word-radius-gap}, with $\varrho_l=\varrho(1-l/(2p))$, gives
	\[\|W_1\cdots W_pH\|_{L^\infty}\leq(C_0/\varrho)^p(p!)^2\|H\|_{\mathcal F,\varrho},\quad
	\|H\|_{\mathcal A_{c_0\varrho}^\circ}\leq\|H\|_{\mathcal F,\varrho}\sum_{p\geq0}2^{-p}=2\|H\|_{\mathcal F,\varrho}.
	\]
	For a rotation-invariant covariant tensor $H$ of rank $l$,
	\[(W_\theta H)[v_1,\ldots,v_l]=-\sum_{i=1}^l H[v_1,\ldots,\omega_\theta v_i,\ldots,v_l].
	\]
	Commute the $b$ rotations in a word to the right by Lemma \ref{Lem.6.11}(d). The remaining raw operators act componentwise, with bounded coefficients independent of $l$. Applying the successive-gap estimate \eqref{Eq.word-radius-gap} with no zero-order term, we obtain
	\begin{equation}\label{Eq.fixed-rotation-word}
		\|W_1\cdots W_pH\|_{L^\infty}\leq(p+l)^b(C_0/\varrho)^{p-b}((p-b)!)^2\|H\|_{\mathcal F,\varrho}.
	\end{equation}
	Thus $C_0$ in this bound is independent of $l$. Since $(p+l)^b((p-b)!)^2\leq C_l^p(p!)^2$, summation at a smaller fixed multiple of $\varrho$ proves (a) for $\mathcal F_{\rm rot}$.

	For (b), take $\chi_A,\chi_B$ from Lemma \ref{Lem.6.11}(e), and set
	\begin{align*}
		\kappa_{V_1}&:=\chi_Ae_3,\quad \kappa_{V_2}:=\chi_A y_h,\quad \kappa_{V_\theta}:=\chi_A\nabla\theta,\\
		\kappa_{Z_i}&:=\chi_A(m_{i,1}e_3+m_{i,2}y_h),\quad \kappa_{V_{[k]}}:=\chi_Be_k.
	\end{align*}
	On $\supp\chi_A\subset\mathcal D_4$ and $\supp\chi_B\subset\R^3\setminus\mathcal D_3$, Lemma \ref{Lem.6.11}(b), (c) gives
	\begin{align*}
		\sum_V\kappa_VVG
		&=\chi_A(e_3\otimes e_3+e_r\otimes e_r+e_\theta\otimes e_\theta)\nabla_yG+\chi_B\nabla_yG=\nabla_yG,\\
		\sum_V\|\kappa_V\|_{\mathcal F,\varrho_\chi}&\leq CA\left(1+\sum_i|m_i|\right)\leq CAN_*.
	\end{align*}

	For (c), write $n_V\star T:=\mathcal L_VT-VT$ and expand $\mathcal L_m=\prod_{i=1}^k(V_i+n_{V_i}\star)$ in its given order. If the zero-order factors occupy $i_1<\cdots<i_b$, the Leibniz rule gives terms
	\[(V_{m_{A_1}}n_{V_{i_1}})\star\cdots\star(V_{m_{A_b}}n_{V_{i_b}})\star V_{m_{A_0}}T,
	\]
	with
	\[\bigsqcup_{l=0}^b A_l=\{1,\ldots,k\}\setminus\{i_1,\ldots,i_b\},\quad
	\max(A_l\cup\{i_l\})=i_l\ (l\geq1),\quad t:=|A_0|,\quad q_l:=|A_l|.
	\]
	Put $\tau_t:=\max_{|m|=t}\sup_s\|V_mT(s)\|_{L^\infty}$ and $\nu_q:=\max_{|m|=q,V}\|V_m n_V\|_{L^\infty}$. After summing over the ordered size tuples, ordering the blocks by their maxima gives the factor $k!/(b!t!\prod_l(q_l+1)!)$. Since $t!\prod_l(q_l+1)!\leq k!$, we get
	\begin{equation}\label{Eq.rev11.word-comparison}
		\begin{aligned}
		\|T\|_{\mathcal A_\varrho}
		&\leq\sum_{b,t,q_1,\ldots,q_b\geq0}\frac{C^b}{b!}\frac{\varrho^t\tau_t}{(t!)^2}
		\prod_{l=1}^b\frac{\varrho^{q_l+1}\nu_{q_l}}{((q_l+1)!)^2}\\
		&=\|T\|_{\mathcal A_\varrho^\circ}\exp\left(C\sum_{q\geq0}\frac{\varrho^{q+1}\nu_q}{((q+1)!)^2}\right)
		\leq \mathrm e^{C_1\varrho}\|T\|_{\mathcal A_\varrho^\circ},
		\end{aligned}
	\end{equation}
	where the last bound follows from (a). Expand $V_m=\prod_i(\mathcal L_{V_i}-n_{V_i}\star)$ for the reverse inequality. The coefficients $n_V\star$ have bounded Lie derivatives by (a) and the Leibniz rule, so the same sum applies. Taking the factor containing $T$ in $L^2$ proves both comparisons in $\mathcal H$.
\end{proof}

\begin{lemma}\label{Lem.7.2}
	Let $\Phi:\mathcal Y\to\mathcal Y$ be smooth. Let $\mathcal E$ be a finite family of first-order differential operators with no zero-order term, and let $\mathcal C$ satisfy $E G\in\mathcal C$ for $E\in\mathcal E$, $G\in\mathcal C$. Assume that
	\begin{equation}\label{Eq7.2}
		V(G\circ\Phi)=\sum_{E\in\mathcal E}\theta_{VE}(EG)\circ\Phi \quad(G\in\mathcal C,\ V\in\mathcal V).
	\end{equation}
	For every word $m=(V_1,\ldots,V_k)$,
	\begin{equation}\label{Eq7.3}
		V_m(G\circ\Phi)=\sum_\pi\sum_{(E_B)_{B\in\pi}} \left(\prod_{B\in\pi}V_{m_{B\setminus\{\max B\}}} \theta_{V_{\max B},E_B}\right) (E_{B_1}\cdots E_{B_p}G)\circ\Phi,
	\end{equation}
	Here $\pi=\{B_1,\ldots,B_p\}$ ranges over partitions of $\{1,\ldots,k\}$ satisfying $\max B_1<\cdots<\max B_p$. For $p\geq0$ and $q\geq1$, define
	\[\gamma_p:=\max_{(E_1,\ldots,E_p)\in\mathcal E^p}\|E_1\cdots E_pG\|_{L^\infty},\quad \epsilon_q:=\max_{V\in\mathcal V,\,|m|=q-1}\sum_{E\in\mathcal E}\|V_m\theta_{VE}\|_{L^\infty}.\]
	For $K\in\mathbb Z_{\geq0}$,
	\begin{equation}\label{Eq7.4}
		\sum_{k=0}^K\frac{\varrho'^k}{(k!)^2}\max_{|m|=k}\|V_m(G\circ\Phi)\|_{L^\infty} \le\sum_{p=0}^K\frac{\gamma_p}{(p!)^2} \left(\sum_{q=1}^K\frac{\varrho'^q\epsilon_q}{(q!)^2}\right)^p.
	\end{equation}
	If $\Phi$ preserves measure, the same estimate holds with $L^2$ in the left side and in $\gamma_p$.
\end{lemma}
\begin{proof}
	We prove \eqref{Eq7.3} by induction, starting with \eqref{Eq7.2}. Given a partition $\pi$ of $\{2,\ldots,k\}$, the Leibniz rule and \eqref{Eq7.2} produce $(\pi\setminus\{B\})\cup\{B\cup\{1\}\}$ ($B\in\pi$) and $\pi\cup\{\{1\}\}$, respectively. Deleting $1$ recovers $\pi$, and $\max(B\cup\{1\})=\max B$. This proves \eqref{Eq7.3} with the indicated ordering. For $q_i\geq1$, $\sum_iq_i=k$, the count over ordered size tuples divided by $p!$ is $k!/(p!\prod_iq_i!)$. Since $k!\geq p!\prod_iq_i!$, the weighted sum of the bounds in \eqref{Eq7.3} is bounded by the right side of \eqref{Eq7.4}. For $k=p=0$ it is $\gamma_0$. The $L^2$ estimate uses $\|(E_{B_1}\cdots E_{B_p}G)\circ\Phi\|_{L^2}=\|E_{B_1}\cdots E_{B_p}G\|_{L^2}$.
\end{proof}
For the coefficient products in \eqref{Eq7.4}, the ordered Leibniz rule gives $\binom{q-1}{i}$ terms with $i$ derivatives on $a$. Since
\[\binom{q-1}{i}\frac{(i!)^2((q-i)!)^2}{(q!)^2}
=\frac{q-i}{q}\binom qi^{-1}\leq1\quad(0\leq i\leq q-1),
\]
we obtain, for $K\geq1$,
\begin{equation}\label{Eq7.5}
	\begin{split}
		\sum_{q=1}^K\frac{\varrho'^q}{(q!)^2}\max_{|m|=q-1}\|V_m(ab)\|_{L^\infty}
		&\le\left(\sum_{i=0}^{K-1}\frac{\varrho'^i}{(i!)^2}\max_{|m|=i}\|V_ma\|_{L^\infty}\right)\\
		&\quad\times\left(\sum_{q=1}^K\frac{\varrho'^q}{(q!)^2}\max_{|m|=q-1}\|V_mb\|_{L^\infty}\right).
	\end{split}
\end{equation}

\begin{proposition}\label{Prop.7.3}
	There are $c_2\in(0,1)$ and $C_2\geq1$, depending only on the fixed cutoff and tensor bounds, with the following property. Let $S:\mathcal Y\to\R^3$ be smooth and bounded, $\Phi_\lambda(y,\zeta):=(y+\lambda S(y,\zeta),\zeta)$ and $0<\varrho'<\varrho\leq1$. Assume
	\begin{equation}\label{Eq7.6}
		\varrho'+C_2\|S\|_{\mathcal A_{\varrho'}^\circ}\le c_2, \quad \varrho'+C_2N_*\|S\|_{\mathcal A_{\varrho'}^\circ}\le \varrho.
	\end{equation}
	If $\varrho'+C_2\|S\|_{\mathcal A_{\varrho'}^\circ}\leq c_2$, then for $H\in\mathcal F\cup\mathcal F_{\rm rot}$,
	\[\sup_{0\leq\lambda\leq1}\|H\circ\Phi_\lambda\|_{\mathcal A_{\varrho'}^\circ}\leq2\|H\|_{\mathcal F,\varrho_\chi}.\]
	If both inequalities in \eqref{Eq7.6} hold, then for every smooth componentwise field $G$,
	\[\|G\circ\Phi_1\|_{\mathcal A_{\varrho'}^\circ}\le\|G\|_{\mathcal A_\varrho^\circ}.\]
	If $\Phi_1$ preserves measure, $\|G\circ\Phi_1\|_{\mathcal H_{\varrho'}^\circ}\leq\|G\|_{\mathcal H_\varrho^\circ}$. The assertions also hold with a supremum over physical time in every derivative order, provided the corresponding norms on the right include that supremum.
\end{proposition}
\begin{proof}
	For $V=(v,c,\omega)$, we set $u_V^\lambda:=v+\lambda VS-v\circ\Phi_\lambda$. By the fundamental theorem of calculus,
	\begin{equation}\label{Eq7.7}
		u_V^\lambda=\lambda\left(VS-\int_0^1(\nabla v)\circ\Phi_{\sigma\lambda}\,S\dd\sigma\right).
	\end{equation}
	For a fixed $H$ on $\R^3$, the chain rule is
	\[V(H\circ\Phi_\lambda)=((v\cdot\nabla)H)\circ\Phi_\lambda +\sum_{k=1}^3(u_V^\lambda)_k(\partial_kH)\circ\Phi_\lambda .\]
	For $K\geq0$, we define
	\[u_K:=\sum_{q=1}^K\frac{\varrho'^q}{(q!)^2} \max_V\max_{|m|=q-1}\sup_{0\leq\lambda\leq1}\|V_mu_V^\lambda\|_{L^\infty} , \quad u_0:=0.\]
	Let $\mathscr H\subset\mathcal F\cup\mathcal F_{\rm rot}$ have uniform constants in Lemma \ref{Lem.7.1}\textup{(a)}. We define
	\[A_{\mathscr H}:=\sup_{H\in\mathscr H}\|H\|_{\mathcal F,\varrho_\chi}.\]
	In \eqref{Eq7.4} we use the bound $\varrho'+\sqrt3u_K$ for the coefficient sum and the order-$p$ derivative bound $A_{\mathscr H}(C_0/\varrho_\chi)^p(p!)^2$. If $\varrho'+\sqrt3u_K\leq c_0\varrho_\chi$, then
	\begin{equation}\label{Eq7.8}
		\begin{aligned}
			&\sum_{k=0}^K\frac{\varrho'^k}{(k!)^2}
				\max_{|m|=k}\sup_{H\in\mathscr H,\ 0\leq\lambda\leq1}
				\|V_m(H\circ\Phi_\lambda)\|_{L^\infty} \leq A_{\mathscr H}\sum_{p\geq0}
				\left(\frac{C_0(\varrho'+\sqrt3u_K)}{\varrho_\chi}\right)^p
				\leq 2A_{\mathscr H}.
		\end{aligned}
	\end{equation}
	Choose $c_2,C_2$ so that the first inequality in \eqref{Eq7.6} implies $\varrho'+\sqrt3(1+2A)\|S\|_{\mathcal A_{\varrho'}^\circ}\leq c_0\varrho_\chi$. We prove $u_K\leq(1+2A)\|S\|_{\mathcal A_{\varrho'}^\circ}$ by induction, starting with $u_0=0$. Under the bound for $u_{K-1}$, \eqref{Eq7.8} with $\mathscr H=\{\nabla v:V\in\mathcal V\}$ gives
	\[\sum_{l=0}^{K-1}\frac{(\varrho')^l}{(l!)^2}\max_{|m|=l}\sup_{V,\lambda}\|V_m((\nabla v)\circ\Phi_\lambda)\|_{L^\infty}\leq2A.\]
	By $V_m(VS)=V_{(m,V)}S$, \eqref{Eq7.7} and \eqref{Eq7.5},
	\[u_K\leq[S]_{\mathcal A_{\varrho'}^\circ}+2A\varrho'\|S\|_{\mathcal A_{\varrho'}^\circ}\leq(1+2A)\|S\|_{\mathcal A_{\varrho'}^\circ}.\]
	The induction uses derivatives of $S$ through order $K$ only. Letting $K\to\infty$ in \eqref{Eq7.8} with $\mathscr H=\{H\}$ gives $\sup_\lambda\|H\circ\Phi_\lambda\|_{\mathcal A_{\varrho'}^\circ}\leq2\|H\|_{\mathcal F,\varrho_\chi}$.

	For a general $G$ on $\mathcal Y$, \eqref{Eq7.1} yields
	\begin{equation}\label{Eq7.9}
		V(G\circ\Phi_1) =\sum_{V'\in\mathcal V_{\rm ax}} \left(\delta_{VV'}+(\kappa_{V'}\circ\Phi_1)\cdot u_V^1\right)(V'G)\circ\Phi_1.
	\end{equation}
	Set $\theta_{VV'}:=\delta_{VV'}+(\kappa_{V'}\circ\Phi_1)\cdot u_V^1$.
	By \eqref{Eq7.8} and Lemma \ref{Lem.7.1}(b), the coefficients in \eqref{Eq7.9} satisfy
	\[\sum_{V'}\sum_{l=0}^{K-1}\frac{(\varrho')^l}{(l!)^2}\max_{|m|=l}\sup_t\|V_m(\kappa_{V'}\circ\Phi_1)\|_{L^\infty}\leq CAN_* .\]
	Using \eqref{Eq7.5} and the definition of $\epsilon_q$ in Lemma \ref{Lem.7.2}, we obtain
	\begin{align*}
		\sum_{q=1}^K\frac{(\varrho')^q\epsilon_q}{(q!)^2}&\leq\varrho'+u_K\sum_{V'}\sum_{l=0}^{K-1}\frac{(\varrho')^l}{(l!)^2}\max_{|m|=l}\sup_t\|V_m(\kappa_{V'}\circ\Phi_1)\|_{L^\infty}\\
		&\leq\varrho'+CA(1+2A)N_*\|S\|_{\mathcal A_{\varrho'}^\circ}\leq\varrho
	\end{align*}
	by \eqref{Eq7.6}, for $C_2\geq CA(1+2A)$. Apply \eqref{Eq7.4} with $L^r=L^\infty$, or with $r=2$ when $\Phi_1$ preserves measure. We have
	\[
	\sum_{k=0}^K\frac{(\varrho')^k}{(k!)^2}\max_{|m|=k}\sup_t\|V_m(G\circ\Phi_1)\|_{L^r}
	\leq\sum_{k=0}^K\frac{\varrho^k}{(k!)^2}\max_{|m|=k}\sup_t\|V_mG\|_{L^r}.
	\]
	Letting $K\to\infty$ proves the $\mathcal A^\circ$ and $\mathcal H^\circ$ estimates.
\end{proof}

\begin{corollary}[Auxiliary flows]\label{Cor.7.4}
	Let $w,w_t,w_{tt}$ be continuous in physical time, smooth in $(y,\zeta)$ with bounded continuous spatial derivatives, and let $w$ be $C^2$ in $t$. Define $\Phi_\sigma,S$ by
	\[\partial_\sigma\Phi_\sigma=w\circ\Phi_\sigma,\quad \Phi_0=\id,\quad S(\sigma):=\Phi_\sigma-\id\quad(0\leq\sigma\leq1).\]
	Suppose $0<\varrho'<\varrho\leq c_2/2$ and
	\begin{equation}\label{Eq7.10}
		2C_2N_*\|w\|_{\mathcal A_\varrho^\circ}\le \varrho-\varrho',
	\end{equation}
	Then, for $0\leq\sigma\leq1$, $\|S(\sigma)\|_{\mathcal A_{\varrho'}^\circ}\leq\sigma\|w\|_{\mathcal A_\varrho^\circ}$. Proposition \ref{Prop.7.3} applies to $\Phi_\sigma$ with radii $\varrho', (\varrho+\varrho')/2$. If $\Div_yw=0$, then $\det D_y\Phi_\sigma=1$ and $\|S(\sigma)\|_{\mathcal I_{\varrho'}}\leq\sigma\|w\|_{\mathcal I_\varrho}$. Suppose in addition that
	\begin{equation}\label{Eq7.11}
		C_3N_*\big(\|w\|_{\mathcal A_\varrho^\circ}+\|w_t\|_{\mathcal A_\varrho^\circ}\big) \le(\varrho-\varrho')^2,
	\end{equation}
	then
	\[
		\|S_t(\sigma)\|_{\mathcal A_{\varrho'}^\circ}\le2\|w_t\|_{\mathcal A_\varrho^\circ},\quad
			\|S_{tt}(\sigma)\|_{\mathcal A_{\varrho'}^\circ}
			\le2\|w_{tt}\|_{\mathcal A_\varrho^\circ}+C\|w_t\|_{\mathcal A_\varrho^\circ}.
	\]
	If $\Div_yw=0$, the two inequalities for $S_t,S_{tt}$ hold also with $\mathcal I$ in place of $\mathcal A^\circ$.
\end{corollary}
\begin{proof}
	By $\partial_\sigma S=w\circ\Phi_\sigma$, for $m=(V_1,\ldots,V_k)$, $k\geq1$, we have
	\begin{align*}
		\partial_\sigma V_mS&=((\nabla_yw)\circ\Phi_\sigma)V_mS+H_m,\quad V_mS(0)=0,\\
		H_m&:=V_m(w\circ\Phi_\sigma)-((\nabla_yw)\circ\Phi_\sigma)V_mS.
	\end{align*}
	Indeed, the partition with one block in \eqref{Eq7.3} yields, by \eqref{Eq7.7}, \eqref{Eq7.9} and \eqref{Eq7.1},
	\[\sum_{V'}\big((\kappa_{V'}\circ\Phi_\sigma)\cdot V_mS\big)(V'w)\circ\Phi_\sigma=((\nabla_yw)\circ\Phi_\sigma)V_mS.\]
	In all products in $H_m$ the derivatives of $S$ have order at most $k-1$, since $V_mS$ comes only from $V_{(V_1,\ldots,V_{k-1})}(V_kS)$ in the one-block partition. By induction in $k$ and Gronwall's inequality the finite sums
	\[P_K[S(\sigma)]:=\sum_{k=0}^K\frac{(\varrho')^k}{(k!)^2}\max_{|m|=k}\sup_t\|V_mS(\sigma,t)\|_{L^\infty}\]
	are finite and continuous in $\sigma$. If $w=0$, $S=0$. For $w\ne0$, define
	\[\sigma_K:=\sup\{\sigma\in[0,1]:P_K[S(v)]\leq\|w\|_{\mathcal A_\varrho^\circ}\text{ for }0\leq v\leq\sigma\}.\]
	Since $S(0)=0$, $\sigma_K>0$. For $0\leq\sigma\leq\sigma_K$, \eqref{Eq7.10} permits the truncated estimates in the proof of Proposition \ref{Prop.7.3}. Thus
	\[P_K[S(\sigma)]\leq\int_0^\sigma P_K[w\circ\Phi_v]\dd v\leq\sigma\|w\|_{\mathcal A_\varrho^\circ}.\]
	If $\sigma_K<1$, $P_K[S(\sigma_K)]<\|w\|_{\mathcal A_\varrho^\circ}$, contradicting the definition of $\sigma_K$. Hence $\sigma_K=1$. Letting $K\to\infty$ and using \eqref{Eq7.10}, we obtain
	\[\varrho'+C_2N_*\|S\|_{\mathcal A_{\varrho'}^\circ}\leq(\varrho+\varrho')/2.\]
	If $\Div_yw=0$, then $\det D_y\Phi_v=1$ and Proposition \ref{Prop.7.3} gives
	\[\|S(\sigma)\|_{\mathcal H_{\varrho'}^\circ}\leq\int_0^\sigma\|w\circ\Phi_v\|_{\mathcal H_{\varrho'}^\circ}\dd v\leq\sigma\|w\|_{\mathcal H_\varrho^\circ}.\]

	Differentiating in physical time, we obtain
	\begin{align}
		\partial_\sigma S_t&=(\nabla_yw)\circ\Phi_\sigma S_t+w_t\circ\Phi_\sigma,\label{Eq.auxiliary-time1}\\
		\partial_\sigma S_{tt}&=(\nabla_yw)\circ\Phi_\sigma S_{tt}+w_{tt}\circ\Phi_\sigma
			+2(\nabla_yw_t)\circ\Phi_\sigma S_t
			+(\nabla_y^2w)\circ\Phi_\sigma[S_t,S_t].\label{Eq.auxiliary-time2}
	\end{align}
	By \eqref{Eq7.1}, with $\varrho_1:=(\varrho+\varrho')/2$,
	\[
		\|\nabla_y w\|_{\mathcal A_{\varrho_1}^\circ}\leq
			CN_*(\varrho-\varrho')^{-2}\|w\|_{\mathcal A_\varrho^\circ},\quad
			\|\nabla_y^2 w\|_{\mathcal A_{\varrho_1}^\circ}\leq
			CN_*^2(\varrho-\varrho')^{-4}\|w\|_{\mathcal A_\varrho^\circ}.
	\]
	Let $a:=CN_*(\varrho-\varrho')^{-2}\|w\|_{\mathcal A_\varrho^\circ}$ and $\mathcal N=\mathcal A^\circ$, or $\mathcal N=\mathcal H^\circ$ when $\Div_yw=0$. We use $\|ab\|_{\mathcal N}\leq\|a\|_{\mathcal A^\circ}\|b\|_{\mathcal N}$ in \eqref{Eq.auxiliary-time1} and first work with finite truncations of the series. By Proposition \ref{Prop.7.3}, the derivative bounds for $w$ and \eqref{Eq7.11},
	\[\|S_t(\sigma)\|_{\mathcal N_{\varrho'}} \leq \int_0^\sigma\big(a\|S_t(v)\|_{\mathcal N_{\varrho'}}+\|w_t\|_{\mathcal N_\varrho}\big)\dd v \leq 2\|w_t\|_{\mathcal N_\varrho}\]
	by Gronwall's inequality and \eqref{Eq7.11}. By the derivative estimates and \eqref{Eq7.11},
	\begin{align*}
		&\|2(\nabla_yw_t)\circ\Phi_\sigma S_t
			+(\nabla_y^2w)\circ\Phi_\sigma[S_t,S_t]\|_{\mathcal N_{\varrho'}}\\
		&\quad\leq
			C\left(\frac{N_*}{(\varrho-\varrho')^2}\|w_t\|_{\mathcal A_\varrho^\circ}
			+\frac{N_*^2}{(\varrho-\varrho')^4}\|w\|_{\mathcal A_\varrho^\circ}\|S_t\|_{\mathcal A_{\varrho'}^\circ}\right)
			\|S_t\|_{\mathcal N_{\varrho'}}
			\leq C\|w_t\|_{\mathcal N_\varrho}.
	\end{align*}
	Equation \eqref{Eq.auxiliary-time2} now implies $\|S_{tt}(\sigma)\|_{\mathcal N_{\varrho'}}\leq \mathrm e^a\big(\|w_{tt}\|_{\mathcal N_\varrho}+C\|w_t\|_{\mathcal N_\varrho}\big)$.
\end{proof}

By \eqref{Eq7.1} and \eqref{EqA.2}, for $0<\varrho'<\varrho''\leq c_0\varrho_\chi$ we have
\begin{equation}\label{Eq8.11}
	\|\nabla_yG\|_{\mathcal I_{\varrho'}} \leq\frac{CN_*}{(\varrho''-\varrho')^2}\|G\|_{\mathcal I_{\varrho''}}.
\end{equation}
The same estimate holds separately in $\mathcal A^\circ$ and $\mathcal H^\circ$.

\begin{lemma}\label{Lem.7.5}
	Under Corollary \ref{Cor.7.4} and \eqref{Eq7.11}, put $\mathfrak w:=N_*(\varrho-\varrho')^{-2}(\|w_t\|_{\mathcal A_\varrho^\circ}+\|w_{tt}\|_{\mathcal A_\varrho^\circ})$. We have
	\begin{equation}\label{Eq7.12}
		\sum_{q=0}^2\|\partial_t^q(G\circ\Phi_\sigma)\|_{\mathcal A_{\varrho'}^\circ} \le C(1+\mathfrak w)^2\sum_{q=0}^2\|\partial_t^qG\|_{\mathcal A_\varrho^\circ}.
	\end{equation}
	For divergence-free $w$, the same holds with $\mathcal I$ on both sides.
\end{lemma}
\begin{proof}
	By the chain rule,
	\begin{align}
		\partial_t(G\circ\Phi_\sigma)&=G_t\circ\Phi_\sigma+(\nabla_yG)\circ\Phi_\sigma S_t,\notag\\
		\partial_t^2(G\circ\Phi_\sigma)&=G_{tt}\circ\Phi_\sigma+2(\nabla_yG_t)\circ\Phi_\sigma S_t+(\nabla_y^2G)\circ\Phi_\sigma[S_t,S_t]\notag\\
		&\quad+(\nabla_yG)\circ\Phi_\sigma S_{tt}.\label{Eq.rev9.time-composition}
	\end{align}
	Set $\varrho_1:=(\varrho+\varrho')/2$, $D:=CN_*/(\varrho-\varrho')^2$, and take $\mathcal N=\mathcal A^\circ$, or $\mathcal N=\mathcal H^\circ$ if $\Div_yw=0$. By Proposition \ref{Prop.7.3}, \eqref{Eq8.11} and Corollary \ref{Cor.7.4},
	\begin{equation}\label{Eq.time-composition-input}
		\begin{aligned}
		\|(D_y^a\partial_t^bG)\circ\Phi_\sigma\|_{\mathcal N_{\varrho'}}
		&\leq D^a\|\partial_t^bG\|_{\mathcal N_\varrho}\quad(a+b\leq2),\\
		D\big(\|S_t\|_{\mathcal A^\circ_{\varrho'}}+\|S_{tt}\|_{\mathcal A^\circ_{\varrho'}}\big)&\leq C\mathfrak w.
		\end{aligned}
	\end{equation}
	Taking the factors $S_t,S_{tt}$ in $\mathcal A^\circ$, we get by \eqref{Eq.rev9.time-composition}, \eqref{Eq.time-composition-input} and Lemma \ref{Lem.6.5},
	\begin{align*}
		\sum_{q=0}^2\|\partial_t^q(G\circ\Phi_\sigma)\|_{\mathcal N_{\varrho'}}
		&\leq C(1+\mathfrak w+\mathfrak w^2)\sum_{q=0}^2\|\partial_t^qG\|_{\mathcal N_\varrho} C(1+\mathfrak w)^2\sum_{q=0}^2\|\partial_t^qG\|_{\mathcal N_\varrho}.
	\end{align*}
	This proves \eqref{Eq7.12}, and summing the two norms gives the $\mathcal I$ bound.
\end{proof}

\begin{remark}[Fields independent of some angles]\label{Rmk.7.6}
	By \eqref{Eq6.7} with $(\Psi,O,c)=(\id,I,se_i)$ and uniqueness, translation in $\zeta_i$ commutes with the mixed inverse whenever $Z_i(F,\widetilde\Pi)=0$. Hence
	\[Z_i(F,\widetilde\Pi,f)=0\quad\Longrightarrow\quad Z_i(w,\nabla_y\pi)=0.
	\]
	If $Z_iS=Z_iw=Z_iG=0$ for $i\in J_0\subset\{1,\ldots,j\}$, then $Z_i(Gw)=Z_i(G\circ\Phi_\sigma)=0$. The omitted offsets contribute zero to the words and to \eqref{Eq7.1}. Thus the word norms are unchanged, and in \eqref{Eq8.11} and Proposition \ref{Prop.7.3} we may use $3+\sum_{i\notin J_0}|m_i|$ in place of $N_*$.
\end{remark}

For $\Phi(y,\zeta)=(y+S(y,\zeta),\zeta)$, direct calculation gives
\[z_i\circ\Phi-z_i=m_{i,1}S_3+m_{i,2}\left(y_h\cdot S_h+\frac12|S_h|^2\right).
\]

\subsection{Newton iteration}\label{Subsec.newton}

To cancel the linear terms in \eqref{Eq8.3}, we solve \eqref{Eq6.1} with
\[f=-F^TE,\quad E=X_{tt}+G_p+\vartheta(\nabla U^\sharp)(X).
\]
The correction is given by Lemma \ref{Lem.8.3}. We estimate its residual in \eqref{Eq8.12} and sum the increments in Proposition \ref{Prop.8.5}.
Recall from Subsection \ref{Subsec.material-road} that
\[U^\sharp(Ox)=U^\sharp(x)\quad(O\in\mathcal O),\quad \partial_{x_3}U^\sharp=0,\quad U^\sharp|_{\{r\geq2\}}=1/(2r^2).
\]
Using the analytic bounds for $r\geq2$ and the Gevrey-2 cutoff bounds for $r\leq3$, we fix $\varrho_\chi>0$ smaller if necessary so that
\begin{equation}\label{Eq.force-cartesian-words}
	\max_{|\gamma|=k}\|\partial^\gamma\nabla^pU^\sharp\|_{L^\infty}\leq C_pC^k(k!)^2,\quad
	\|\nabla^pU^\sharp\|_{\mathcal F,\varrho_\chi}\leq C_p\quad(k\geq0,\ p\geq1).
\end{equation}
Here $C,\varrho_\chi$ are independent of $p$, by $(p+k)!\leq2^{p+k}p!k!$.

\begin{definition}\label{Def.8.1}
	We call $(X,G_p,\vartheta)$ on $[0,\tau]\times\R^3\times\T^j$ a Lagrangian triple if, with $Y:=X-y$, it satisfies (P1)-(P3):
	\begin{enumerate}[label=(P\arabic*)]
		\item The displacement $Y$ is $C^2$ in time and $\|Y\|_{L^\infty}\leq1/8$. The fields $Y,Y_t,Y_{tt},G_p$ are smooth in space and have finite $\mathcal I$ norms at a positive radius, and the series in \eqref{Eq6.10} converge on smaller radii with continuous time-dependent terms. The function $\vartheta$ is independent of time, supported in $\mathcal D_2\times\T^j$, and has finite $\mathcal I$ norm.
		\item On every fiber $X(t,\cdot)$ is a diffeomorphism of $\R^3$ and $\det F=1$, where $F:=\nabla_yX$.
		\item On every fiber the one-form $F^TG_p$ is closed.
	\end{enumerate}
	The residual is $E:=X_{tt}+G_p+\vartheta(\nabla U^\sharp)(X)$. The triple is an exact Lagrangian solution when $E=0$. We define
	\[\mathcal U_p:=(\nabla^pU^\sharp)(X),\quad g:=\nabla_y\vartheta,\quad \Pi:=(\nabla_yG_p)F^{-1},\quad \widetilde\Pi:=\Pi+\vartheta\mathcal U_2,\]
	and let $\mathcal C:=\{F,F_t,F_{tt},\widetilde\Pi,\vartheta,g,\mathcal U_1,\mathcal U_2,\mathcal U_3\}$.
\end{definition}
For $y\in\supp\vartheta\subset\mathcal D_2$, $r(X)\geq r(y)-1/8>\sqrt{12}-1/8>2$, so $U^\sharp(X)=U(X)$. Since $\Curl_y(F^TG_p)=0$, $\Pi=\Pi^T$. Differentiating $E=X_{tt}+G_p+\vartheta\mathcal U_1$ gives
\begin{equation}\label{Eq8.1}
	F_{tt}+\widetilde\Pi F=-\mathcal U_1\otimes g+\nabla_yE.
\end{equation}
For an invertible matrix $A$, the cofactor formula is
\begin{equation}\label{Eq.cofactor-inverse}
	(\det A)A^{-T}=\operatorname{cof}A.
\end{equation}
For $3\times3$ matrices, we define
\[\mathfrak c(A,B):=\tfrac12\big(\operatorname{cof}(A+B)-\operatorname{cof}A-\operatorname{cof}B\big).\]
By polarization of the cofactor polynomial, $\mathfrak c$ is symmetric bilinear, with $\mathfrak c(A,A)=\operatorname{cof}A$. For $\det A=\det B=1$, \eqref{Eq.cofactor-inverse} gives
\begin{equation}\label{Eq.cofactor-difference}
	B^{-T}-A^{-T}=\mathfrak c(B-A,B+A),\quad |B^{-T}-A^{-T}|\leq C(|A|+|B|)|B-A|.
\end{equation}
For invertible $B,\widehat B$, we use the identity
\begin{equation}\label{Eq.matrix-quotient-difference}
	\widehat A\widehat B^{-1}-AB^{-1}=\big(\widehat A-A-AB^{-1}(\widehat B-B)\big)\widehat B^{-1}.
\end{equation}

We now fix $c_2$ in Proposition \ref{Prop.7.3} for the force tensors. Its choice below depends only on $U^\sharp$ and the fixed cutoffs, and precedes the choice of $Y$ and $p$.

\begin{lemma}\label{Lem.8.2}
	Let $X=y+Y$ and assume
	\[0<\varrho\leq1,\quad \|Y\|_{L^\infty}\leq c_2/(4C_2),\quad [Y]_{\mathcal A_\varrho^\circ}\leq1.
	\]
	There is $c>0$, depending only on the fixed cutoffs, such that
	\[\|(\nabla^pU^\sharp)(X)\|_{\mathcal A_{\varrho'}^\circ}\leq C_p
	\quad(p\in\mathbb Z_{\geq1},\ 0<\varrho'\leq c\varrho).
	\]
	The radius is independent of $p$ and of the carriers; for a fixed finite list of orders the bound is the maximum of the corresponding $C_p$.
\end{lemma}
\begin{proof}
	Put $H:=\nabla^pU^\sharp$. By \eqref{Eq.force-cartesian-words}, $\|H\|_{\mathcal F,\varrho_\chi}\leq C_p$. If a word $W_1\cdots W_k$ contains $\ell$ rotations, \eqref{Eq.fixed-rotation-word} gives
	\begin{equation}\label{Eq.force-spatial-words}
		\|W_1\cdots W_kH\|_{L^\infty}
		\leq C_p(k+p+1)^\ell(C/\varrho_\chi)^{k-\ell}((k-\ell)!)^2
		\leq C_p(C')^k(k!)^2.
	\end{equation}
	Indeed,
	\[k+p+1\leq3k\quad(k\geq\max(1,p)),\qquad \frac{k^\ell(k-\ell)!}{k!}\leq \mathrm e^k.
	\]
	The finitely many orders $k<p$ are absorbed into $C_p$, so $C'$ in \eqref{Eq.force-spatial-words} is independent of $p$. Choose $c_2$ first and then $c\leq1$ so that
	\begin{equation}\label{Eq.force-composition-smallness}
		\frac{C'\sqrt3(1+2A)c_2}{4C_2}\leq\frac14,\quad
		c(1+C_2)\leq\frac{3c_2}4,\quad
		C'c\big(1+\sqrt3(1+2A)\big)\leq\frac14.
	\end{equation}
	For $0<\varrho'\leq c\varrho$, Lemma \ref{Lem.6.5} gives $[Y]_{\mathcal A_{\varrho'}^\circ}\leq c$. Hence, by \eqref{Eq.force-composition-smallness} and the estimate for $u_K$ in Proposition \ref{Prop.7.3} with $S=Y$,
	\begin{align*}
		\varrho'+C_2\|Y\|_{\mathcal A_{\varrho'}^\circ}
		&\leq c(1+C_2)+c_2/4\leq c_2,\\
		C'(\varrho'+\sqrt3u_K)
		&\leq C'\big(c+\sqrt3(1+2A)(c_2/(4C_2)+c)\big)\leq\frac12.
	\end{align*}
	Insert \eqref{Eq.force-spatial-words} into \eqref{Eq7.4}, using the coefficient sum $\varrho'+\sqrt3u_K$ as in \eqref{Eq7.8}. We obtain
	\[\sum_{k=0}^K\frac{(\varrho')^k}{(k!)^2}\max_{|m|=k}\sup_t\|V_m(H\circ X)\|_{L^\infty}
	\leq C_p\sum_{k=0}^K\big(C'(\varrho'+\sqrt3u_K)\big)^k\leq2C_p.
	\]
	Letting $K\to\infty$ proves the assertion with the fixed $c_2,c$ in \eqref{Eq.force-composition-smallness}.
\end{proof}

Let $V_w:=w\cdot\nabla_y$ at fixed $\zeta$ and let $\partial_\sigma\Phi_\sigma=w\circ\Phi_\sigma$, $\Phi_0=\id$. From $\partial_\sigma^k(G\circ\Phi_\sigma)=(V_w^kG)\circ\Phi_\sigma$, we obtain
\begin{equation}\label{Eq.flow-taylor}
	G\circ\Phi_\sigma =\sum_{k=0}^m\frac{\sigma^k}{k!}V_w^kG +\frac1{m!}\int_0^\sigma(\sigma-\lambda)^m (V_w^{m+1}G)\circ\Phi_\lambda\,\dd\lambda .
\end{equation}
For $\Phi:=\Phi_1$ and $m=1$, we write this as
\begin{equation}\label{Eq.flow-taylor2}
	G\circ\Phi=G+V_wG+R_w[G],\quad R_w[G]:=\int_0^1(1-\sigma)(V_w^2G)\circ\Phi_\sigma\dd\sigma .
\end{equation}

\begin{lemma}\label{Lem.8.3}
	Let $(X,G_p,\vartheta)$ be a Lagrangian triple and let $w$ satisfy the regularity assumptions in Corollary \ref{Cor.7.4}, with $\Div_yw=0$. Let $\Phi_\sigma$ solve $\partial_\sigma\Phi_\sigma=w\circ\Phi_\sigma$, $\Phi_0=\id$, and set
	\[\Phi:=\Phi_1,\quad S:=\Phi-\id,\quad G_\pi:=F^{-T}\nabla_y\pi,\quad (X^+,G_p^+,\vartheta^+):=(X\circ\Phi,(G_p+G_\pi)\circ\Phi,\vartheta).\]
	Then $(X^+,G_p^+,\vartheta^+)$ satisfies (P2), (P3), and
	\begin{equation}\label{Eq8.2}
		\begin{gathered}
			F^+=(F\circ\Phi)(I+\nabla_yS),\quad
				\mathcal U_p^+=\mathcal U_p\circ\Phi,\\
			\widetilde\Pi^+
				=\big(\widetilde\Pi+(\nabla_yG_\pi)F^{-1}\big)\circ\Phi
				-(\vartheta\circ\Phi-\vartheta)\mathcal U_2\circ\Phi.
		\end{gathered}
	\end{equation}
	Its residual satisfies
	\begin{equation}\label{Eq8.3}
		E^+=E+F^{-T}(Lw+\nabla_y\pi)+\mathcal N, \quad L:=L[F,\widetilde\Pi],
	\end{equation}
	where
	\begin{equation}\label{Eq8.5}
		\mathcal N:=(R_w[X])_{tt}+R_w[G_p]+\vartheta R_w[\mathcal U_1]+G_\pi\circ\Phi-G_\pi.
	\end{equation}
	If $w_t(0)=0$, then $X_t^+(0)=X_t(0)\circ\Phi(0)$. If $w(\tau)=0$, then $X^+(\tau)=X(\tau)$.
\end{lemma}
\begin{proof}
	Since $\Div_y w=0$, we have $\det D_y\Phi=1$. By \eqref{Eq.pressure-pullback} and $\Curl_y(F^TG_p)=0$,
	\[\det F^+=1,\quad \Curl_y((F^+)^TG_p^+)=0.\]
	By $F^+=(F\circ\Phi)D_y\Phi$ and $D_yG_p^+=D_y(G_p+G_\pi)\circ\Phi\,D_y\Phi$, we have $\Pi^+=(\Pi+(D_yG_\pi)F^{-1})\circ\Phi$. Together with $\mathcal U_p^+=\mathcal U_p\circ\Phi$ and $\vartheta^+=\vartheta$, this proves \eqref{Eq8.2}. By \eqref{Eq.flow-taylor2} with $(G,V_wG)=(X,Fw),(G_p,\Pi Fw),(\mathcal U_1,\mathcal U_2Fw)$,
	\[E^+-E=(Fw)_{tt}+\widetilde\Pi Fw+G_\pi+\mathcal N=F^{-T}(Lw+\nabla_y\pi)+\mathcal N,\]
	with $\mathcal N$ in \eqref{Eq8.5}. The endpoint identities follow from \eqref{Eq.Phi-lambda-eq} and the calculation in Subsection \ref{Subsec.correction-road}.
\end{proof}

By the chain rule,
\begin{align}
	V_w^2G_p&=(w\cdot\nabla_y)(\Pi Fw),\notag\\
	V_w^2\mathcal U_1&=\mathcal U_3[Fw,Fw]+\mathcal U_2[(w\cdot\nabla_y)(Fw)],\notag\\
	V_w\mathcal U_p&=\mathcal U_{p+1}[Fw]\quad(p\geq1).\label{Eq.newton-chain-rule}
\end{align}

\begin{proposition}\label{Prop.8.5}
	There are constants $C_*\ge1$ and $0<c_*\le\min(c_0\varrho_\chi,c_2/2)$, depending only on the fixed cutoffs, with the following property. Let $(X,G_p,\vartheta)$ be a Lagrangian triple on $[0,\tau]\times\R^3\times\T^j$, with $\|X-y\|_{L^\infty}\le3/32$ and $X_t(0)=v_{\rm in}\circ X(0)$ on every fiber, for a smooth vector field $v_{\rm in}$. Let $P\geq2$ and $0<\varrho_1\leq c_*$ satisfy \textup{(i)}-\textup{(iii)} below.
	\begin{enumerate}[label=(\roman*)]
		\item $\tau$, $\tau^{-1}$, $\|F^{-1}\|_{L^\infty}$, and $\|T\|_{\mathcal A_{\varrho_1}}$ for $T\in\mathcal C$ are at most $P$.
		\item \eqref{Eq6.4} holds with $1-2\kappa$ in place of $1-\kappa$, where $0<\kappa\leq1/2$ and $\kappa^{-1}\leq P$.
		\item The coefficients in \eqref{Eq.mixed-coefficients} satisfy
		\[(2P)^{C_{\rm lin}}\sum_{q=0}^2[C_q]_{\mathcal A_{\varrho_1}}\le\frac14.\]
	\end{enumerate}
	Let $E_0:=X_{tt}+G_p+\vartheta(\nabla U^\sharp)(X)$ and define
	\begin{equation}\label{Eq8.6}
		Q:=P^{C_*}\left(\frac{C_*(j+6)}{\varrho_1}\right)^{C_*(j+3)}.
	\end{equation}
	If $N_*\|E_0\|_{\mathcal I_{\varrho_1}}\le Q^{-C_*}$, there is an exact Lagrangian solution $(\widehat X,\widehat G_p,\vartheta)$ on the same interval, with $\widehat X(\tau)=X(\tau)$ and $\widehat X_t(0)=v_{\rm in}\circ\widehat X(0)$, such that
	\begin{equation}\label{Eq8.7}
		\sum_{q=0}^2\|\partial_t^q(\widehat X-X)\|_{\mathcal I_{\varrho_1/2}} +\|\widehat G_p-G_p\|_{\mathcal I_{\varrho_1/2}} \le Q^{C_*}\|E_0\|_{\mathcal I_{\varrho_1}},
	\end{equation}
	\begin{equation}\label{Eq8.8}
		\begin{split}
			&\sum_{q=0}^2\|\partial_t^q(\widehat F-F)\|_{\mathcal I_{\varrho_1/2}}
				+\|\widehat{\widetilde\Pi}-\widetilde\Pi\|_{\mathcal I_{\varrho_1/2}}
				+\sum_{p=1}^3\|\widehat{\mathcal U}_p-\mathcal U_p\|_{\mathcal I_{\varrho_1/2}}\le N_*Q^{C_*}\|E_0\|_{\mathcal I_{\varrho_1}}.
		\end{split}
	\end{equation}
	The same bounds apply to the sums of the corresponding increments of the Newton iterates. For the iterates and the corrected solution, $\|F^{-1}\|_{L^\infty}$ and the $\mathcal A_{\varrho_1/2}$ norms of the members of $\mathcal C$ are at most $2P$. They satisfy \eqref{Eq6.4} with right side $1-\kappa$ and \eqref{Eq6.14} with parameter $2P$. Equivariance of the original triple and initial velocity is preserved.
\end{proposition}

We apply Proposition \ref{Prop.8.5} by solving \eqref{Eq6.1} with the coefficients of the current iterate. At radius $\varrho\leq \varrho_1$, write $b:=\|E\|_{\mathcal I_\varrho}$, and take $0<e\leq\varrho/16$. For Lemma \ref{Lem.newton-residual} assume $\|F^{-1}\|_{L^\infty}\leq2P$, $\max_{T\in\mathcal C}\|T\|_{\mathcal A_\varrho}\leq2P$, and the bounds \eqref{Eq6.4} and \eqref{Eq6.14} with $\kappa$ and $2P$, respectively.

\begin{lemma}\label{Lem.newton-residual}
	We define $Q_e:=P^C\left(\frac{C(j+6)}e\right)^{C(j+3)}$ and assume
	\begin{equation}\label{Eq8.10}
		N_*Q_eb\leq ce^4 .
	\end{equation}
	Then the correction \eqref{Eq8.2} is defined and
	\begin{equation}\label{Eq8.12}
		\|E^+\|_{\mathcal I_{\varrho-8e}}\leq N_*Q_e^Cb^2.
	\end{equation}
\end{lemma}
\begin{proof}
	Put $B:=Q_eb$, $D:=CN_*e^{-2}$, and solve \eqref{Eq6.1} with $f:=-F^TE$. By Corollary \ref{Cor.6.13}, Remark \ref{Rmk.6.8} and Lemma \ref{Lem.7.1}(c),
	\begin{equation}\label{Eq8.9}
		\sum_{q=0}^2\|\partial_t^qw\|_{\mathcal I_{\varrho-e}}+\|G_\pi\|_{\mathcal I_{\varrho-e}}\leq Q_eb=B,
	\end{equation}
	where $G_\pi:=F^{-T}\nabla_y\pi$ and $F^{-T}$ is estimated by \eqref{Eq.cofactor-inverse}. By \eqref{Eq8.10}, the flow conditions \eqref{Eq7.10}, \eqref{Eq7.11} hold with radii $\varrho-e,\varrho-2e$. Corollary \ref{Cor.7.4} gives
	\[\sum_{q=0}^2\|\partial_t^qS(\sigma)\|_{\mathcal I_{\varrho-2e}}\leq CB,\quad DB\leq Cce^2\leq1.
	\]
	By \eqref{Eq.newton-chain-rule}, \eqref{Eq8.9} and \eqref{Eq8.11}, taking one factor $w$ or $G_\pi$ in $\mathcal I$ and the others in $\mathcal A^\circ$, we have
	\begin{equation}\label{Eq.newton-quadratic-terms}
		\begin{aligned}
		\sum_{q=0}^2\|\partial_t^qV_w(Fw)\|_{\mathcal I_{\varrho-3e}}
		&\leq P^CD\left(\sum_{q=0}^2\|\partial_t^qw\|_{\mathcal I_{\varrho-e}}\right)^2\leq P^CDB^2,\\
		\|V_w^2G_p\|_{\mathcal I_{\varrho-3e}}+\|V_w^2\mathcal U_1\|_{\mathcal I_{\varrho-3e}}
		+\|V_wG_\pi\|_{\mathcal I_{\varrho-3e}}&\leq P^CDB^2.
		\end{aligned}
	\end{equation}
	Lemma \ref{Lem.7.5} applies with radii $\varrho-3e,\varrho-8e$ and $\mathfrak w\leq CDB\leq C$. Since $E^+=\mathcal N$ by \eqref{Eq8.3}, we obtain from \eqref{Eq.flow-taylor}, \eqref{Eq.flow-taylor2}, \eqref{Eq8.5} and \eqref{Eq.newton-quadratic-terms},
	\begin{align*}
		\|E^+\|_{\mathcal I_{\varrho-8e}}
		&\leq\|(R_w[X])_{tt}\|_{\mathcal I_{\varrho-8e}}+\|R_w[G_p]\|_{\mathcal I_{\varrho-8e}}\\
		&\quad+\|\vartheta\|_{\mathcal A^\circ_{\varrho-8e}}\|R_w[\mathcal U_1]\|_{\mathcal I_{\varrho-8e}}
		+\|G_\pi\circ\Phi-G_\pi\|_{\mathcal I_{\varrho-8e}}\\
		&\leq P^CDB^2\leq N_*Q_e^Cb^2.\qedhere
	\end{align*}
\end{proof}

\begin{lemma}\label{Lem.newton-increments}
	Let $(X,G_p,\vartheta)$ be a Lagrangian triple, with $\|F^{-1}\|_{L^\infty}$ and $\max_{T\in\mathcal C}\|T\|_{\mathcal A_\varrho}$ at most $2P$. Take $0<e\leq\varrho/16$, $\varrho\leq c_*$, and a correction as in Lemma \ref{Lem.8.3} with
	\[\sum_{q=0}^2\|\partial_t^qw\|_{\mathcal I_{\varrho-e}}+\|G_\pi\|_{\mathcal I_{\varrho-e}}\leq B,\quad N_*B\leq ce^4.\]
	For $D:=CN_*e^{-2}$, we have
	\begin{equation}\label{Eq8.13}
		\begin{aligned}
			\sum_{q=0}^2\|\partial_t^q(X^+-X)\|_{\mathcal I_{\varrho-7e}}+\|G_p^+-G_p\|_{\mathcal I_{\varrho-7e}}&\leq P^CB,\quad
			\sum_{p=1}^2\|\mathcal U_p^+-\mathcal U_p\|_{\mathcal I_{\varrho-7e}}\leq P^CB,\\
			\sum_{q=0}^2\|\partial_t^q(F^+-F)\|_{\mathcal I_{\varrho-8e}}+\|\widetilde\Pi^+-\widetilde\Pi\|_{\mathcal I_{\varrho-8e}}+\sum_{p=1}^3\|\mathcal U_p^+-\mathcal U_p\|_{\mathcal I_{\varrho-8e}}&\leq P^CDB.
		\end{aligned}
	\end{equation}
	In particular, for the Newton correction in Lemma \ref{Lem.newton-residual}, $B=Q_eb$ and the first two bounds are at most $Q_e^Cb$ and the last is at most $N_*Q_e^Cb$.
\end{lemma}
\begin{proof}
	By \eqref{Eq.flow-taylor} with $m=0$ and \eqref{Eq.newton-chain-rule},
	\begin{equation}\label{Eq.newton-primary-increments}
		\begin{aligned}
		X^+-X&=\int_0^1(Fw)\circ\Phi_\sigma\dd\sigma,\\
		G_p^+-G_p&=\int_0^1(\Pi Fw)\circ\Phi_\sigma\dd\sigma+G_\pi\circ\Phi,\\
		\mathcal U_p^+-\mathcal U_p&=\int_0^1(\mathcal U_{p+1}[Fw])\circ\Phi_\sigma\dd\sigma.
		\end{aligned}
	\end{equation}
	The coefficient bounds give
	\[\sum_{q=0}^2\|\partial_t^q(Fw)\|_{\mathcal I_{\varrho-e}}
	+\|\Pi Fw\|_{\mathcal I_{\varrho-e}}+\|G_\pi\|_{\mathcal I_{\varrho-e}}
	+\sum_{p=1}^2\|\mathcal U_{p+1}[Fw]\|_{\mathcal I_{\varrho-e}}\leq P^CB.
	\]
	Since $N_*B\leq ce^4$, \eqref{Eq7.10}, \eqref{Eq7.11} hold with radii $\varrho-e,\varrho-7e$. Apply Proposition \ref{Prop.7.3} and Lemma \ref{Lem.7.5} to \eqref{Eq.newton-primary-increments}. This proves the first two bounds in \eqref{Eq8.13}. By \eqref{Eq8.11},
	\[\sum_{q=0}^2\|\partial_t^q(F^+-F)\|_{\mathcal I_{\varrho-8e}}
	\leq D\sum_{q=0}^2\|\partial_t^q(X^+-X)\|_{\mathcal I_{\varrho-7e}}\leq P^CDB.
	\]
	For $G\in\{\vartheta,\widetilde\Pi,\mathcal U_3\}$, use $w$ in $\mathcal I$ and $\nabla_yG$ in $\mathcal A^\circ$. By \eqref{Eq.flow-taylor}, Proposition \ref{Prop.7.3} and \eqref{Eq8.11},
	\begin{equation}\label{Eq.newton-coefficient-composition}
		\|G\circ\Phi-G\|_{\mathcal I_{\varrho-8e}}
		\leq\int_0^1\|((\nabla_yG)w)\circ\Phi_\sigma\|_{\mathcal I_{\varrho-8e}}\dd\sigma\leq P^CDB.
	\end{equation}
	Also $\|\nabla_yG_\pi\|_{\mathcal I_{\varrho-5e}}\leq DB$. Inserting this and \eqref{Eq.newton-coefficient-composition} into \eqref{Eq8.2}, we get
	\[\|\widetilde\Pi^+-\widetilde\Pi\|_{\mathcal I_{\varrho-8e}}
	\leq P^CDB.
	\]
	Together with \eqref{Eq.newton-coefficient-composition} for $G=\mathcal U_3$, this proves the last bound in \eqref{Eq8.13}.
\end{proof}

For $i\geq0$, we set
\[e_i:=\varrho_1 2^{-i-6},\quad \varrho^{(0)}:=\varrho_1,\quad \varrho^{(i+1)}:=\varrho^{(i)}-8e_i,\quad b_i:=\|E^{(i)}\|_{\mathcal I_{\varrho^{(i)}}},\quad x_i:=N_*b_i,\]
where $E^{(i)}:=X^{(i)}_{tt}+G_p^{(i)}+\vartheta(\nabla U^\sharp)(X^{(i)})$. In particular, $\varrho^{(i)}\downarrow3\varrho_1/4>\varrho_1/2$.

\begin{lemma}\label{Lem.newton-iteration-tail}
	Suppose the coefficient hypotheses of Lemma \ref{Lem.newton-residual} hold at the iterates $0,\ldots,i$. For $\varrho>0$, we define
	\begin{align*}
		\|\Delta C_i\|_{\mathcal I_\varrho}&:=\sum_{q=0}^2\|\partial_t^q(F^{(i+1)}-F^{(i)})\|_{\mathcal I_\varrho}+\|\widetilde\Pi^{(i+1)}-\widetilde\Pi^{(i)}\|_{\mathcal I_\varrho}+\sum_{p=1}^3\|\mathcal U_p^{(i+1)}-\mathcal U_p^{(i)}\|_{\mathcal I_\varrho}.
	\end{align*}
	Then
	\begin{equation}\label{Eq8.14}
		x_{i+1}\le A b_*^i x_i^2,\quad \|\Delta C_i\|_{\mathcal I_{\varrho^{(i+1)}}}\le A b_*^i x_i, \quad A:=Q^C,\quad b_*:=2^{C(j+3)}.
	\end{equation}
	Moreover,
	\[\sum_{q=0}^2\|\partial_t^q(X^{(i+1)}-X^{(i)})\|_{\mathcal I_{\varrho^{(i+1)}}}+\|G_p^{(i+1)}-G_p^{(i)}\|_{\mathcal I_{\varrho^{(i+1)}}}\leq N_*^{-1}Ab_*^ix_i,\]
	and $N_*Q_{e_{i+1}}b_{i+1}\leq ce_{i+1}^4$.
\end{lemma}
\begin{proof}
	By $e_i=\varrho_12^{-i-6}$, choose the exponents of $A,b_*$ such that $Q_{e_i}^C\leq Ab_*^i$ and $c^{-1}e_i^{-4}Q_{e_i}\leq Ab_*^i$. The initial smallness gives $c^{-1}e_0^{-4}Q_{e_0}x_0\leq Ax_0\leq1$. Applying \eqref{Eq8.12}, \eqref{Eq8.13} gives \eqref{Eq8.14} at the constructed steps. Let $\xi_i:=Ab_*^{i+1}x_i$. By \eqref{Eq8.14}, $\xi_{i+1}\leq\xi_i^2$; also $\xi_0\leq Ab_*Q^{-C_*}\leq1/4$ for sufficiently large $C_*$. In particular $\xi_l\leq\xi_0^{2^l}$ for $0\leq l\leq i+1$, and for $0\leq k\leq i$,
	\begin{equation}\label{Eq.newton-finite-tail}
		\sum_{l=k}^iAb_*^lx_l\leq b_*^{-1}\sum_{r\geq0}\xi_k^{2^r}\leq2Ab_*^kx_k.
	\end{equation}
	\[c^{-1}e_{i+1}^{-4}N_*Q_{e_{i+1}}b_{i+1}\leq Ab_*^{i+1}x_{i+1}=b_*^{-1}\xi_{i+1}\leq b_*^{-1}\xi_0^{2^{i+1}}\leq1.\qedhere\]
\end{proof}

\begin{lemma}\label{Lem.newton-admissibility}
	Under the hypotheses of Proposition \ref{Prop.8.5}, all iterates are defined and satisfy the coefficient hypotheses of Lemma \ref{Lem.newton-residual}. For $k\in\mathbb Z_{\geq0}$,
	\begin{equation}\label{Eq.mixed-tail}
		\sum_{i\ge k}\|\Delta C_i\|_{\mathcal I_{\varrho_\infty}} \le2Ab_*^kx_k,\quad \varrho_\infty:=3\varrho_1/4 .
	\end{equation}
	We also have
	\[\sum_{i\geq k}\left(\sum_{q=0}^2\|\partial_t^q(X^{(i+1)}-X^{(i)})\|_{\mathcal I_{\varrho_\infty}}+\|G_p^{(i+1)}-G_p^{(i)}\|_{\mathcal I_{\varrho_\infty}}\right)\leq2N_*^{-1}Ab_*^kx_k.\]
\end{lemma}
\begin{proof}
	Choose $C_*$ so that $2Ax_0\leq c(2P)^{-C_{\rm lin}-3}$. Since $\tau,\kappa^{-1}\leq P$, we may take $c$ small enough that
	\begin{equation}\label{Eq.newton-admissibility-budget}
		\frac{2Ax_0}{N_*}\leq\frac1{32},\quad CP(2Ax_0)\leq P,\quad
		\tau^2Ax_0\leq\kappa,\quad CP^2(2P)^{C_{\rm lin}}(2Ax_0)\leq\frac14.
	\end{equation}
	The assumptions (i)-(iii) of Proposition \ref{Prop.8.5} give the coefficient bounds at step $0$; the initial smallness \eqref{Eq8.10} was checked in Lemma \ref{Lem.newton-iteration-tail}. Suppose the iterates $0,\ldots,n-1$ are defined and satisfy Lemma \ref{Lem.newton-residual}. By \eqref{Eq.newton-finite-tail},
	\begin{equation}\label{Eq.style.newton-control}
		\begin{aligned}
		\max_{T\in\mathcal C}\|T_n-T_0\|_{\mathcal A_{\varrho^{(n)}}}
		&\leq\sum_{i<n}Ab_*^ix_i\leq2Ax_0,\\
		\|X_n-X_0\|_{L^\infty}&\leq N_*^{-1}\sum_{i<n}Ab_*^ix_i\leq2Ax_0/N_*.
		\end{aligned}
	\end{equation}
	Hence \eqref{Eq.newton-admissibility-budget}, \eqref{Eq.style.newton-control} and \eqref{Eq.cofactor-difference} give
	\begin{align*}
		\|X_n-y\|_{L^\infty}&\leq3/32+2Ax_0/N_*\leq1/8,\\
		\max_{T\in\mathcal C}\|T_n\|_{\mathcal A_{\varrho^{(n)}}}&\leq P+2Ax_0\leq2P,\\
		\|F_n^{-1}\|_{L^\infty}&\leq\|F_0^{-1}\|_{L^\infty}+CP\|F_n-F_0\|_{L^\infty}\leq2P.
	\end{align*}
	Here $\det F_n=\det F_0=1$ by Lemma \ref{Lem.8.3}. The same lemma preserves $X_{n,t}(0)=v_{\rm in}\circ X_n(0)$, so invertibility on each fiber gives
	\[\|M_n(0)\|_{L^\infty}=\|\nabla v_{\rm in}\|_{L^\infty}=\|M_0(0)\|_{L^\infty}.
	\]
	Using $|\lp(A)-\lp(B)|\leq|A-B|$ for symmetric matrices and \eqref{Eq.newton-admissibility-budget}, we have
	\begin{align*}
		&\tau\|M_n(0)\|_{L^\infty}+\sup_{y,\zeta}\int_0^\tau(\tau-t)\lp(\widetilde\Pi_n(t,y,\zeta))\dd t\\
		&\quad\leq1-2\kappa+\int_0^\tau(\tau-t)\|\widetilde\Pi_n(t)-\widetilde\Pi_0(t)\|_{L^\infty}\dd t\\
		&\quad\leq1-2\kappa+\tau^2Ax_0\leq1-\kappa.
	\end{align*}
	For $C_{q,n}$ in \eqref{Eq.mixed-coefficients}, the product estimate, Proposition \ref{Prop.8.5}(iii) and \eqref{Eq.style.newton-control} yield
	\begin{align*}
		(2P)^{C_{\rm lin}}\sum_{q=0}^2[C_{q,n}]_{\mathcal A_{\varrho^{(n)}}}
		&\leq\frac14+CP^2(2P)^{C_{\rm lin}}(2Ax_0)\leq\frac12.
	\end{align*}
	Together with the smallness at step $n$ in Lemma \ref{Lem.newton-iteration-tail}, these are the hypotheses of Lemma \ref{Lem.newton-residual}. This completes the induction.

	For $k<n$, \eqref{Eq.newton-finite-tail} gives
	\[\sum_{i=k}^{n-1}\|\Delta C_i\|_{\mathcal I_{\varrho^{(n)}}}
	\leq\sum_{i=k}^{n-1}Ab_*^ix_i\leq2Ab_*^kx_k,
	\]
	since $\varrho^{(i+1)}\geq\varrho^{(n)}$ for $i<n$. By Lemma \ref{Lem.newton-iteration-tail}, the position and pressure tails have the additional factor $N_*^{-1}$. Let $n\to\infty$ for the two asserted bounds at $\varrho_\infty$, and take $k=0$ for the increment sums in \eqref{Eq8.7}, \eqref{Eq8.8}.
\end{proof}

Let $s\in\mathbb Z_{\geq0}$ and let $Z$ be a smooth diffeomorphism of $\R^3$ with $|\det DZ|\geq a>0$ and $D^lZ\in L^\infty$ for $1\leq l\leq s$. By the change of variables and the chain rule,
\begin{equation}\label{Eq15.3}
	\|f\circ Z\|_{H^s}\leq C_sa^{-1/2}\left(1+\max_{1\leq l\leq s}\|D^lZ\|_{L^\infty}\right)^s\|f\|_{H^s}.
\end{equation}
For $s=0$ the maximum is zero; for a volume-preserving map we take $a=1$.
\begin{proof}[Proof of Proposition \ref{Prop.8.5}]
	Let $\varrho_{\rm in}>0$ be a radius for the initial fields in (P1). By Lemma \ref{Lem.newton-admissibility},
	\[
	\begin{aligned}
	&\sum_{i\geq0}\Big(\sum_{q=0}^2\|\partial_t^q(X^{(i+1)}-X^{(i)})\|_{\mathcal I_{\varrho_1/2}}+\|G_p^{(i+1)}-G_p^{(i)}\|_{\mathcal I_{\varrho_1/2}}\Big)
	\leq Q^{C_*}\|E_0\|_{\mathcal I_{\varrho_1}}.
	\end{aligned}
	\]
	Adding the initial fields, we obtain limits satisfying
	\[
	\begin{gathered}
	(X^{(i)}-y,X_t^{(i)},X_{tt}^{(i)},G_p^{(i)})\longrightarrow(X-y,X_t,X_{tt},G_p)
	\quad\text{in }\mathcal I_{\varrho_{\rm lim}},\\
	\varrho_{\rm lim}:=\tfrac12\min(\varrho_{\rm in},\varrho_1).
	\end{gathered}
	\]
	Integration in time identifies the derivative limits with $X_t,X_{tt}$; the bounds remain \eqref{Eq8.7}, \eqref{Eq8.8}. By \eqref{Eq8.11} and $x_i\to0$, at a smaller radius,
	\[\det D_yX=1,\quad \Curl_y((D_yX)^TG_p)=0,\quad X_{tt}+G_p+\vartheta\mathcal U_1=0.
	\]
	By \eqref{Eq7.1}, Lemma \ref{LemA.2} and the convergence in $\mathcal I_{\varrho_{\rm lim}}$, on each fiber the convergence holds in $C([0,\tau];H^s)$ for every $s\geq0$ (for $X$ we consider $X-y$). Lemmas \ref{Lem.15.3} and \ref{Lem.15.4}, applied on each fiber with potential $U^\sharp$, give a global inverse $Z:=X^{-1}$ and $C^\infty$ time regularity for $(u,\Theta,Q_p):=(X_t,\vartheta,G_p)\circ Z$. Differentiating $X\circ Z=x$, we have
	\begin{equation}\label{Eq.rev11.phase-pullback}
		\begin{aligned}
		\partial_{\zeta_i}Z&=-(F^{-1}\partial_{\zeta_i}X)\circ Z,\\
		\partial_{\zeta_i}(H\circ Z)&=(\partial_{\zeta_i}H-D_yH F^{-1}\partial_{\zeta_i}X)\circ Z.
		\end{aligned}
	\end{equation}
	For $H=X_t,\vartheta,G_p$, iterate \eqref{Eq.rev11.phase-pullback} using \eqref{Eq.cofactor-inverse}, \eqref{Eq15.3} and the Gevrey bounds. This gives the case $n=0$ of
	\[\partial_t^n\partial_\zeta^\beta(u,\Theta,Q_p)\in C([0,\tau];H^s)
	\quad(n,s\in\mathbb Z_{\geq0},\ \beta\in\mathbb Z_{\geq0}^j).
	\]
	For $n\geq1$, apply the induction of Lemma \ref{Lem.15.4} to \eqref{Eq.rev10.reconstruction-projection}, using $[\partial_{\zeta_i},\mathbb P]=0$. Finally, $X_t=u\circ X$ and $G_p=Q_p\circ X$ give the Lagrangian regularity.

	By Lemma \ref{Lem.8.3} and \eqref{Eq8.7},
	\[X(\tau)=\lim_{i\to\infty}X^{(i)}(\tau)=X^{(0)}(\tau),\quad X_t(0)=\lim_{i\to\infty}v_{\rm in}\circ X^{(i)}(0)=v_{\rm in}\circ X(0).\]
	For equivariant data, Corollary \ref{Cor.6.3} and uniqueness for \eqref{Eq.Phi-lambda-eq} give $\Phi_\sigma(Oy,\zeta)=O\Phi_\sigma(y,\zeta)$, so the limit is equivariant.
\end{proof}

\begin{remark}\label{Rmk.8.6}
	By the fundamental theorem of calculus,
	\begin{equation}\label{Eq.force-tensor-difference}
		(\nabla^pU^\sharp)(X+\delta X)-(\nabla^pU^\sharp)(X) =\int_0^1(\nabla^{p+1}U^\sharp)(X+\sigma\delta X)[\delta X]\,d\sigma
	\end{equation}
	If the displacements satisfy Lemma \ref{Lem.8.2}, this yields $\|(\nabla^p U^\sharp)(X+\delta X)-(\nabla^p U^\sharp)(X)\|_{\mathcal I_s}\leq C_{p+1}\|\delta X\|_{\mathcal I_s}$ at a common smaller radius $s$. We apply Lemma \ref{Lem.8.2} to the tensor of order $p+1$ at $X+\sigma\delta X$ and use the product bound in Lemma \ref{Lem.6.5}.
\end{remark}

\section{Construction of exact localized waves}\label{Sec.waves}

We construct the background solution and add a localized oscillation to $\vartheta$. Proposition \ref{Prop.4.1} determines the amplitude and direction of each subsequent oscillation.

\subsection{Localized approximate solutions}\label{Subsec.trial}

We start with $X(0)=\id$, $X_t(0)=P_Bu_b$ and $\vartheta=\vartheta_{\rm fl}$ in \eqref{Eq6.2}. By \eqref{Eq.road-fourier}, $\Div(P_Bu_b)=0$ and $(P_Bu_b)(Ox)=O(P_Bu_b)(x)$. By Plancherel's identity,
\begin{equation}\label{Eq.fourier-tail}
	\|\partial^\gamma P_Bu\|_{H^s}\leq(2B)^{|\gamma|}\|u\|_{H^s},\quad \|(1-P_B)u\|_{H^s}\leq B^{-L}\|u\|_{H^{s+L}} \quad(s,L\in\mathbb Z_{\geq0}).
\end{equation}
By \eqref{Eq.road-fourier}, $\supp\widehat{P_Bu}\subset\{|\xi|\leq2B\}$ and $\supp\widehat{(1-P_B)u}\subset\{|\xi|\geq B\}$. Let $\chi^\flat$ be a Gevrey-2 function of $|\beta-\alpha_0|^2$ satisfying $\chi^\flat|_{D_1}=1$, $\supp\chi^\flat\subset D_2$. For $\gamma_0\in(0,1]$, set
\begin{equation}\label{Eq9.1}
	\vartheta_{\rm fl}:=\gamma _0^2(\chi^\flat\circ\alpha)^2.
\end{equation}
For a translation-invariant Banach space $E$ and $\varrho>0$, we define
\[\|u\|_{\mathcal G_\varrho(E)}:=\sum_{k\geq0}\frac{\varrho^k}{(k!)^2} \max_{|\gamma|=k}\|\partial^\gamma u\|_E.\]
We take $\mathcal G_0(E):=E$. In the following we use $E=H^s(\R^3),C_b^s(\R^3),E_s$, where
\[E_s:=H^{s-1}(\R^3)\cap\dot H^{-1}(\R^3),\quad \|u\|_{E_s}:=\|u\|_{H^{s-1}}+\|u\|_{\dot H^{-1}}.\]
For $s\geq2$, by the Leibniz rule and Sobolev product estimates,
\begin{equation}\label{Eq9.2}
	\begin{aligned}
		\|uv\|_{\mathcal G_\varrho(H^s)}
		\leq C_s\|u\|_{\mathcal G_\varrho(H^s)}
			\|v\|_{\mathcal G_\varrho(H^s)},\quad
		\|\eta u\|_{\mathcal G_\varrho(H^s)}
		\leq C_s\|\eta\|_{\mathcal G_\varrho(C_b^s)}
			\|u\|_{\mathcal G_\varrho(H^s)}.
	\end{aligned}
\end{equation}
The constants in \eqref{Eq9.2} are independent of $\varrho$, by $\binom{k}{l}/(k!)^2\leq(l!)^{-2}((k-l)!)^{-2}$. The same Leibniz sum gives
\[\|uv\|_{\mathcal G_\varrho(L^2)}\leq\|u\|_{\mathcal G_\varrho(L^\infty)}\|v\|_{\mathcal G_\varrho(L^2)},\quad \|uv\|_{\mathcal G_\varrho(H^{s-1})}\leq C_s\|u\|_{\mathcal G_\varrho(H^{s-1})}\|v\|_{\mathcal G_\varrho(H^{s-1})}\quad(s\geq4).\]
For a bounded operator $T:E\to E'$ commuting with derivatives, we have
\[\|Tf\|_{\mathcal G_\varrho(E')}\leq\|T\|_{\mathcal B(E,E')}\|f\|_{\mathcal G_\varrho(E)}.\]
By \eqref{Eq.fourier-tail},
\begin{equation}\label{Eq9.3}
	\|P_Bu\|_{\mathcal G_\varrho(H^s)} \leq\sum_{k\geq0}\frac{(2B\varrho)^k}{(k!)^2}\|u\|_{H^s} \leq \mathrm e^{2B\varrho}\|u\|_{H^s}.
\end{equation}

\begin{lemma}\label{Lem.9.1}
	Let $u_b\in H^\infty_\sigma(\R^3)$ be axisymmetric without swirl and fix $s_1\in\mathbb Z_{\geq10}$. There exist $U_b>0$ and $C_b\geq2$, independent of $B\geq1$ and $\gamma_0\in(0,1]$, such that there is an exact Lagrangian solution $(X_B,G_{p,B},\vartheta_{\rm fl})$ on $[0,U_b]$ with
	\[X_B(0,y)=y,\quad \partial_tX_B(0,y)=P_Bu_b(y).\]
	The solution is $\mathcal O$-equivariant. For $Y_B:=X_B-y$,
	\[\|Y_B\|_{L^\infty}\leq1/16,\quad \|(Y_B,X_{B,t},X_{B,tt},G_{p,B})\|_{C_tH^{s_1}} +\max_{T\in\mathcal C\cup\{F_B^{-1},M_B\}}\|T\|_{L^\infty}\leq C_b.\]
	For any finite set of pairs $(n,s)\in\mathbb Z_{\geq0}^2$, the construction yields uniform $C_t^n H^s$ bounds on an interval independent of $B$ and $\gamma_0$.

	There exist constants $c_b,C>0$, independent of $B,\gamma_0$, such that
	\[\max_{T\in\mathcal C\cup\{F_B^{-1},M_B\}}[T]_{\mathcal A_{c_b/B}}\leq1,\quad \sum_{q=0}^2\|\partial_t^qY_B\|_{\mathcal I_{c_b/B}}+\|G_{p,B}\|_{\mathcal I_{c_b/B}}\leq C.\]
	The estimates hold for the word norms of $\mathcal V_{\rm ax}$ with arbitrary carriers.
\end{lemma}

Fix $s\geq4$. For the acceleration equation, we write $X:=y+Y$, $V:=X_t$, $F:=I+\nabla_yY$ and $J_X:=\det F$. Let
\[\mathcal E_s:=E_s\times \{\omega\in E_s^3:\Div\omega=0\}, \quad \mathcal L_YA:= \big(\Div_y(J_XF^{-1}A),\ \Curl_y(F^TA)\big).\]

\begin{lemma}\label{Lem.background-divcurl}
	For $\varrho\geq0$, if $\|Y\|_{\mathcal G_\varrho(H^s)}\leq c_s$ for a sufficiently small $c_s>0$, then $\mathcal L_Y$ has a bounded inverse from $\mathcal G_\varrho(\mathcal E_s)$ to $\mathcal G_\varrho(H^s)$ depending analytically on $Y$, with operator norm bounded independently of $\varrho$.
\end{lemma}
\begin{proof}
	By $J_XF^{-1}=(\operatorname{cof}F)^T$ and the Piola identity,
	\begin{equation}\label{Eq.style.piola-operator}
		\Div_y(J_XF^{-1}A)=J_X\tr((\nabla_yA)F^{-1}).
	\end{equation}
	In the curl, the second derivatives of $X$ cancel by symmetry of the mixed derivatives:
	\begin{equation}\label{Eq.style.curl-operator}
		\big(\Curl_y(F^TA)\big)_i=\sum_{j,k,l}\epsilon_{ijk}\partial_kX_l\,\partial_jA_l.
	\end{equation}
	Let $\eta_Y:=\|Y\|_{\mathcal G_\varrho(H^s)}$. By \eqref{Eq.style.piola-operator}, \eqref{Eq.style.curl-operator} and \eqref{Eq9.2},
	\[\|(\mathcal L_Y-\mathcal L_0)A\|_{\mathcal G_\varrho(H^{s-1})}\leq C_s(\eta_Y+\eta_Y^2)\|A\|_{\mathcal G_\varrho(H^s)}.\]
	Using $\|\Div W\|_{\dot H^{-1}}+\|\Curl W\|_{\dot H^{-1}}\leq2\|W\|_{L^2}$ and the product estimates, we also have
	\begin{align*}
		\|(\mathcal L_Y-\mathcal L_0)A\|_{\mathcal G_\varrho(\dot H^{-1})}&\leq2\|((J_XF^{-1})-I)A\|_{\mathcal G_\varrho(L^2)}+2\|(\nabla Y)^TA\|_{\mathcal G_\varrho(L^2)}\\
		&\leq C_s(\eta_Y+\eta_Y^2)\|A\|_{\mathcal G_\varrho(H^s)}.
	\end{align*}
	By \eqref{Eq.style.piola-operator} and \eqref{Eq.style.curl-operator}, $\mathcal L_Y$ depends polynomially on $\nabla Y$. Combining the estimates in $H^{s-1}$ and $\dot H^{-1}$, we have
	\begin{equation}\label{EqGeometry.BackgroundOperator}
		\|(\mathcal L_Y-\mathcal L_0)A\|_{\mathcal G_\varrho(\mathcal E_s)}\leq C_s(\eta_Y+\eta_Y^2)\|A\|_{\mathcal G_\varrho(H^s)}.
	\end{equation}
	At $Y=0$, the equations $\mathcal L_0A=(f,\omega)$ are $i\xi\cdot\widehat A=\widehat f$ and $i\xi\times\widehat A=\widehat\omega$. Using $\xi\cdot\widehat\omega=0$, for $\xi\ne0$ we obtain
	\begin{equation}\label{Eq.div-curl-fourier}
		\widehat A(\xi)=-i\frac{\xi\widehat f(\xi)-\xi\times\widehat\omega(\xi)}{|\xi|^2}.
	\end{equation}
	By \eqref{Eq.div-curl-fourier}, for $\xi\ne0$,
	\[(1+|\xi|^2)^s|\widehat A(\xi)|^2\leq C_s(|\xi|^{-2}+(1+|\xi|^2)^{s-1})(|\widehat f(\xi)|^2+|\widehat\omega(\xi)|^2).\]
	By Plancherel's identity and the definition of $\mathcal G_\varrho$,
	\[\|\partial^\gamma\mathcal L_0^{-1}(f,\omega)\|_{H^s}\leq C_s\|\partial^\gamma(f,\omega)\|_{\mathcal E_s},\quad \|\mathcal L_0^{-1}\|_{\mathcal B(\mathcal G_\varrho(\mathcal E_s),\mathcal G_\varrho(H^s))}\leq C_s.\]
	Choose $c_s$ so that $C_s(c_s+c_s^2)\leq1/2$. By \eqref{EqGeometry.BackgroundOperator},
	\begin{align}
		\mathcal L_Y^{-1}
		&=\sum_{k\geq0}\big(-\mathcal L_0^{-1}(\mathcal L_Y-\mathcal L_0)\big)^k
			\mathcal L_0^{-1},\notag\\
		\|\mathcal L_Y^{-1}\|_{\mathcal B(\mathcal G_\varrho(\mathcal E_s),\mathcal G_\varrho(H^s))}
		&\leq C_s\sum_{k\geq0}\big(C_s(\eta_Y+\eta_Y^2)\big)^k
			\leq2C_s .
			\label{Eq.rev16.background-neumann}
	\end{align}
	Since $\mathcal L_Y-\mathcal L_0$ is polynomial in $D_yY$, the convergent series \eqref{Eq.rev16.background-neumann} is analytic in $Y$.
\end{proof}

\begin{lemma}\label{Lem.background-Gevrey-data}
	Fix $s\geq4$ and the data in Lemma \ref{Lem.9.1}. For $M:=(\nabla_yV)F^{-1}$, define
	\begin{equation}\label{Eq9.4}
		A(Y,V):=\mathcal L_Y^{-1}\left(J_X(\tr(M^2)-(\tr M)^2),-\nabla_y\vartheta_{\rm fl}\times\nabla_y(U^\sharp\circ X)\right).
	\end{equation}
	There are $\varrho_0,U_b>0$, independent of $B\geq1$ and $0<\gamma_0\leq1$, for which the initial-value problem
	\begin{equation}\label{Eq9.5}
		Y_t=V,\quad V_t=A(Y,V),\quad (Y,V)|_{t=0}=(0,P_Bu_b)
	\end{equation}
	has a solution $(Y_B,V_B)$ on $[0,U_b]$, unique among local $H^s$ solutions. With $\varrho:=\min(\varrho_0,B^{-1})$ and $A_B:=A(Y_B,V_B)$, it satisfies
	\begin{equation}\label{EqGeometry.BackgroundGevrey}
		\sum_{k\geq0}\frac{(\varrho/2)^k}{(k!)^2}\max_{|\gamma|=k}\|\partial^\gamma(Y_B,V_B,A_B)\|_{C_tH^s}\leq C_s.
	\end{equation}
\end{lemma}
\begin{proof}
	Take $c_s$ small enough that $\|Y\|_{H^s}\leq c_s$ implies $\|D_yY\|_{L^\infty}<1/2$. By the contraction mapping theorem for $y=x-Y(y)$, $X=\id+Y$ is a diffeomorphism. Let $u:=V\circ X^{-1}$; then $(\nabla u)\circ X=M$ and
	\[\Div(u\cdot\nabla u-(\Div u)u)=\tr((\nabla u)^2)-(\Div u)^2.\]
	By the Piola identity and the product rule for the curl,
	\begin{align}\label{Eq.rev12.background-sources}
		J_X(\tr(M^2)-(\tr M)^2)&=\Div_y(J_XF^{-1}(MV-(\tr M)V)),\notag\\
		-\nabla_y\vartheta_{\rm fl}\times\nabla_y(U^\sharp\circ X)&=-\Curl_y(\vartheta_{\rm fl}F^T(\nabla U^\sharp)(y+Y)).
	\end{align}
	For $\|Y\|_{L^\infty}\leq1$, $r(y+Y)>2$ on $\supp\vartheta_{\rm fl}$, so $U^\sharp(y+Y)=U(y+Y)$ there. By the Gevrey bounds on $\vartheta_{\rm fl}$, the estimate $\|\nabla^{p+k+1}U\|_{L^\infty(r>2)}\leq C^{p+k+1}(p+k)!$ and $(p+k)!\leq2^{p+k}p!k!$, for some fixed $\varrho_0>0$,
	\[\max_{\phi\in\{\vartheta_{\rm fl},\partial_{y_i}\vartheta_{\rm fl}:1\leq i\leq3\}}\|\phi\nabla^{p+1}U\|_{\mathcal G_{\varrho_0}(C_b^s)}\leq C_s^{p+1}p!.\]
	For $0\leq\varrho\leq\varrho_0$ and $\eta_Y:=\|Y\|_{\mathcal G_\varrho(H^s)}\leq c_s$, Taylor expansion gives
	\begin{equation}\label{Eq.rev10.background-force}
		\vartheta_{\rm fl}(\nabla U^\sharp)(y+Y)=\sum_{p\geq0}\frac{\vartheta_{\rm fl}}{p!}(\nabla^{p+1}U)(y)[Y,\ldots,Y].
	\end{equation}
	By \eqref{Eq9.2} and compact support of the coefficient for $p=0$, for $\phi=\vartheta_{\rm fl}$ or a component of $\nabla_y\vartheta_{\rm fl}$,
	\[\frac1{p!}\|\phi(\nabla^{p+1}U)(y)[Y,\ldots,Y]\|_{\mathcal G_\varrho(H^s)}\leq C_s(C_s\eta_Y)^p\quad(p\geq0).\]
	Also, $J_X=\det(I+\nabla_yY)$ and $F^{-1}-I=\sum_{l\geq1}(-\nabla_yY)^l$, where the $l$th summand has $\mathcal G_\varrho(H^{s-1})$ norm at most $(C_s\eta_Y)^l$. For $C_s c_s\leq1/2$, these series give analytic dependence on $Y$ with bounds independent of $\varrho,\gamma_0$.

	Put $K_0:=2+\mathrm e^2\|u_b\|_{H^s}$ and suppose $\eta_Y\leq c_s$, $\|V\|_{\mathcal G_\varrho(H^s)}\leq2K_0$. Using the bounds for $F^{-1}$ and \eqref{Eq9.2}, \eqref{Eq.rev10.background-force}, we get
	\begin{align*}
		\|J_X(\tr(M^2)-(\tr M)^2)\|_{\mathcal G_\varrho(H^{s-1})}&\leq C_s\|M\|_{\mathcal G_\varrho(H^{s-1})}^2\leq C_s,\\
		\|\nabla_y\vartheta_{\rm fl}\times\nabla_y(U^\sharp\circ X)\|_{\mathcal G_\varrho(H^{s-1})}&\leq C_s(1+\|F-I\|_{\mathcal G_\varrho(H^{s-1})})\\
		&\quad\times\sum_{i=1}^3\|\partial_{y_i}\vartheta_{\rm fl}(\nabla U^\sharp)(y+Y)\|_{\mathcal G_\varrho(H^{s-1})}\leq C_s.
	\end{align*}
	By \eqref{Eq.rev12.background-sources} and the Fourier multiplier estimates $\|\Div W\|_{\dot H^{-1}}\leq\|W\|_{L^2}$, $\|\Curl W\|_{\dot H^{-1}}\leq\|W\|_{L^2}$, we get
	\begin{align*}
		\|J_X(\tr(M^2)-(\tr M)^2)\|_{\mathcal G_\varrho(\dot H^{-1})}&\leq\|J_XF^{-1}(MV-(\tr M)V)\|_{\mathcal G_\varrho(L^2)}\leq C_s,\\
		\|\nabla_y\vartheta_{\rm fl}\times\nabla_y(U^\sharp\circ X)\|_{\mathcal G_\varrho(\dot H^{-1})}&\leq\|\vartheta_{\rm fl}F^T(\nabla U^\sharp)(y+Y)\|_{\mathcal G_\varrho(L^2)}\leq C_s.
	\end{align*}
	After decreasing $c_s$, the series differentiated once in $(Y,V)$ converge, since $\sum_{l\geq1}l2^{1-l}<\infty$. Applying Lemma \ref{Lem.background-divcurl} to \eqref{Eq9.4} gives, uniformly in $0\leq\varrho\leq\varrho_0$ and $0<\gamma_0\leq1$,
	\begin{equation}\label{Eq.revision.background-lipschitz}
		\|A(Y,V)\|_{\mathcal G_\varrho(H^s)}+\|D_{(Y,V)}A(Y,V)\|_{\mathcal B(\mathcal G_\varrho(H^s)^2,\mathcal G_\varrho(H^s))}\leq C_s.
	\end{equation}
	Take $\varrho:=\min(\varrho_0,B^{-1})$. By \eqref{Eq9.3}, $\|P_Bu_b\|_{\mathcal G_\varrho(H^s)}\leq \mathrm e^2\|u_b\|_{H^s}=K_0-2$. Applying the Picard iteration to \eqref{Eq9.5} in $\mathcal G_\varrho(H^s)^2$ with \eqref{Eq.revision.background-lipschitz}, we find $U_b>0$ independent of $B,\gamma_0$, such that
	\[\sup_{0\leq t\leq U_b}\|(Y_B,V_B,A_B)(t)\|_{\mathcal G_\varrho(H^s)}\leq C_s.\]
	Uniqueness in $H^s$ follows by taking $\varrho=0$ in \eqref{Eq.revision.background-lipschitz}. In particular,
	\[\sum_{k\geq0}\frac{(\varrho/2)^k}{(k!)^2}\max_{|\gamma|=k}\|\partial^\gamma(Y_B,V_B,A_B)\|_{C_tH^s}\leq C_s\sum_{k\geq0}2^{-k}=2C_s.\]
	Differentiating \eqref{Eq9.5} and using the analyticity of $A$, we obtain
	\[
		(Y_B,V_B,A_B)\in\bigcap_{n\geq0}C^n([0,U_b];\mathcal G_\varrho(H^s))
		\subset\bigcap_{n,l\geq0}C^n([0,U_b];H^l),
	\]
	since $\varrho>0$.
\end{proof}

\begin{proof}[Proof of Lemma \ref{Lem.9.1}]
	Take $s=s_1+2$ in Lemma \ref{Lem.background-Gevrey-data} and define
	\[
		X_B:=y+Y_B,\qquad
		G_{p,B}:=-A_B-\vartheta_{\rm fl}(\nabla U^\sharp)(X_B).
	\]
	Omitting the index $B$, by \eqref{Eq9.4} and \eqref{Eq.style.piola-operator} we have
	\begin{align}
		\partial_t\tr M
		&=\tr((D_yA)F^{-1})-\tr(M^2)=-(\tr M)^2,\notag\\
		\tr M(0)&=\Div P_Bu_b=0,\qquad
		\partial_tJ_X=J_X\tr M,\qquad J_X(0)=1,\notag\\
		X_{tt}+G_p+\vartheta_{\rm fl}\mathcal U_1&=0,\qquad
		\Curl_y(F^TG_p)=0.
		\label{Eq.rev16.background-constraints}
	\end{align}
	Thus $\tr M=0$ and $J_X=1$. The bound $\|D_yY\|_{L^\infty}<1/2$ gives the diffeomorphism property. Decrease $U_b$ so that
	\[\|Y\|_{L^\infty}\leq U_b\|V\|_{L^\infty}\leq1/16.\]
	For $O\in\mathcal O$, put $(Y^O,V^O)(y):=O^T(Y,V)(Oy)$. The invariance of $U^\sharp,\vartheta_{\rm fl}$ and \eqref{Eq9.4} give
	\[
		A(Y^O,V^O)(y)=O^TA(Y,V)(Oy),\qquad
		(Y^O,V^O)|_{t=0}=(0,P_Bu_b).
	\]
	Uniqueness for \eqref{Eq9.5} yields $(Y^O,V^O)=(Y,V)$. Together with \eqref{Eq.rev16.background-constraints}, this proves exactness and equivariance.

	By \eqref{EqGeometry.BackgroundGevrey} and $H^{s_1}(\R^3)\hookrightarrow L^\infty(\R^3)$,
	\[\sum_{q=0}^2(\|\nabla_y^qY_B\|_{I_{\varrho/2}}+\|\nabla_y^qV_B\|_{I_{\varrho/2}}+\|\nabla_y^qA_B\|_{I_{\varrho/2}})\leq C_b.\]
	Fix $\varrho'_\chi>0$ with $\max_{1\leq p\leq3}\|\nabla^pU^\sharp\|_{A_{\varrho'_\chi}}<\infty$. For $\varrho'\leq c\varrho$, $c\leq1/2$ sufficiently small, Lemma \ref{LemA.4} gives
	\begin{align}
		\varrho'+\sum_{i=1}^3[Y_{B,i}]_{A_{\varrho'}}
		&\leq\varrho'+C\varrho'/\varrho\leq\varrho'_\chi,\notag\\
		\|\mathcal U_p\|_{A_{\varrho'}}
		&=\|(\nabla^pU^\sharp)(y+Y_B)\|_{A_{\varrho'}}
			\leq\|\nabla^pU^\sharp\|_{A_{\varrho'_\chi}}\leq C_p
			\quad(1\leq p\leq3).
			\label{Eq.rev16.background-force-composition}
	\end{align}
	By \eqref{Eq.rev16.background-force-composition}, Definition \ref{Def.8.1}, $F=I+D_yY_B$, $G_p=-A_B-\vartheta_{\rm fl}\mathcal U_1$ and \eqref{Eq.cofactor-inverse}, the remaining coefficients have bounded Cartesian Gevrey norms at radius $\varrho'$. Since $\partial_\zeta T=\mathcal L_{V_\theta}T=0$ for these coefficients and $Y_B,Y_{B,t},Y_{B,tt},G_{p,B}$, Lemmas \ref{Lem.6.12}(b) and \ref{Lem.7.1}(c) yield
	\[\max_{T\in\mathcal C\cup\{F_B^{-1},M_B\}}\|T\|_{\mathcal A_{c\varrho}}+\sum_{q=0}^2\|\partial_t^qY_B\|_{\mathcal I_{c\varrho}}+\|G_{p,B}\|_{\mathcal I_{c\varrho}}\leq C_b\]
	with $C_b$ independent of the carriers. Since $B\varrho=\min(B\varrho_0,1)\geq\min(\varrho_0,1)$, choose $c_b\leq c\min(\varrho_0,1)/C_b$. By Lemma \ref{Lem.6.5},
	\[\max_{T\in\mathcal C\cup\{F_B^{-1},M_B\}}[T]_{\mathcal A_{c_b/B}}\leq\frac{c_b}{Bc\varrho}\max_{T\in\mathcal C\cup\{F_B^{-1},M_B\}}[T]_{\mathcal A_{c\varrho}}\leq1.\qedhere\]
\end{proof}

We next construct the trial \eqref{Eq10.3} for an exact $\mathcal O$-equivariant Lagrangian solution $(X,G_p,\vartheta)$ on $\mathcal Y:=\R^3\times\T^j$. By \eqref{Eq9.1}, $\inf_{\mathcal D_1}(\vartheta_{\rm fl}+f)\geq\gamma_0^2/2$ if $\supp f\subset\mathcal D_1$ and $\|f\|_{L^\infty}\leq\gamma_0^2/2$. We use the generator \eqref{Eq.road-wave-generator} and the amplitudes in \eqref{Eq10.2}. For $N>1$ and $\zeta_+\in\T$, define
\[z_+:=\zeta_++Nn\cdot(\alpha(y)-\alpha_0),\quad \mathcal Y^+:=\mathcal Y\times\T,\quad R:=3+\sum_{i=1}^j|m_i|,\quad \epsilon:=N^{-1},\quad\mu:=R/N.\]
Use the family $\mathcal V^+:=\mathcal V_{\rm ax}$ with carriers $m_1,\ldots,m_j,Nn$. For $\partial_{\zeta_+}H=0$, the word norms of $H$ on $\mathcal Y$ and $\mathcal Y^+$ agree. For $p\in C^\infty(\T)$, we use
\[\|p\|_{A_\varrho(\T)}:=\sum_{k\geq0}\frac{\varrho^k}{(k!)^2}\|p^{(k)}\|_{L^\infty(\T)}.\]
By Lemma \ref{Lem.6.11}\textup{(b)}, on $\mathcal D_2$ we have $Z_+p(z_+)=p'(z_+)$ and $Vp(z_+)=0$ for $V\in\mathcal V^+\setminus\{Z_+\}$. Thus, for $\supp H\subset\mathcal D_1\times\T^{j+1}$,
\begin{equation}\label{EqGeometry.LocalProfileProduct}
	\|Hp(z_+)\|_{\mathcal A_\varrho}\le \|H\|_{\mathcal A_\varrho}\|p\|_{A_\varrho(\T)},\quad \|Hp(z_+)\|_{\mathcal H_\varrho}\le \|H\|_{\mathcal H_\varrho}\|p\|_{A_\varrho(\T)} .
\end{equation}
For $\supp H\subset\mathcal D_1\times\T^{j+1}$, $\supp\mathcal L_{m_A}H\subset\mathcal D_1\times\T^{j+1}$. On this set, by Lemma \ref{Lem.6.11}(b),
\[\mathcal L_{m_{A^c}}p(z_+)=\begin{cases}p^{(|A^c|)}(z_+)&m_{A^c}=(Z_+,\ldots,Z_+),\\0&\text{otherwise}.\end{cases}\]
By \eqref{Eq6.9} and Lemma \ref{Lem.6.5}, we obtain \eqref{EqGeometry.LocalProfileProduct}. The same proof applies to $V_m$ in place of $\mathcal L_m$. For a positive time weight $w$, apply the estimate to $H/w$, using $Vw=0$ for every generator $V$.

Let $\psi,\Psi$ satisfy $\Psi'=\psi$ and $\int_\T\psi\dd z=\int_\T\Psi\dd z=0$. Let $S_0\Subset D_1$, $S:=\alpha^{-1}(S_0)$, and let $b=b(y,\zeta)$ satisfy $\supp b\subset S\times\T^j$ and $b(Oy,\zeta)=b(y,\zeta)$ for $O\in\mathcal O$. By \eqref{Eq10.2}, the same symmetry holds for $c,q$, and $\supp c\cup\supp q\subset\supp b$. All label derivatives in \eqref{Eq.road-wave-generator} and \eqref{Eq10.3} are taken at fixed $(\zeta,\zeta_+)$. Since $e_\theta(y)\cdot\nabla_y(c\Psi)=0$ and $(\nabla_y\theta)(Oy)=(\det O)O(\nabla_y\theta)(y)$, we have
\[e_\theta(y)\cdot\upsilon(y)=0,\quad \upsilon(Oy,\zeta,\zeta_+)=O\upsilon(y,\zeta,\zeta_+)\quad(O\in\mathcal O).\]
Set $\upsilon^\beta:=(\upsilon_3,y_h\cdot\upsilon)$. By \eqref{Eq.road-wave-generator},
\begin{equation}\label{Eq10.4}
	\upsilon^\beta=\epsilon c\psi Jn+\epsilon^2\Psi J\nabla_\beta c,\quad \nabla_\beta c= \big((V_1+\nu^{(1)}\cdot Z)c,\ (V_2+\nu^{(2)}\cdot Z)c\big).
\end{equation}
By $\nabla_yz_+=N\boldsymbol n$ at fixed $(\zeta,\zeta_+)$, \eqref{Eq10.3} gives
\begin{equation}\label{Eq.wave-label-gradient}
	\nabla_y\vartheta^+-g=b\psi'\boldsymbol n+\epsilon\psi\nabla_yb .
\end{equation}

On $\mathcal D_2$, take $K,k,B,Z,q$ from \eqref{Eq10.2} and abbreviate $\psi=\psi(z_+)$, $\psi'=\psi'(z_+)$. Define
\begin{align*}
	F^*&:=F(I+c\psi'\boldsymbol l\otimes\boldsymbol n),\quad g^*:=g+b\psi'\boldsymbol n,\\
	M^*&:=F_t^*(F^*)^{-1},\quad \widetilde\Pi^*:=\widetilde\Pi+\psi'qk\otimes k.
\end{align*}
We extend $F^*-F$, $g^*-g$ and $\widetilde\Pi^*-\widetilde\Pi$ by zero outside $\mathcal D_2$. Since $\boldsymbol n\cdot\boldsymbol l=0$, we have
\begin{equation}\label{Eq.wave-rank-one}
	\det(I+c\psi'\boldsymbol l\otimes\boldsymbol n)=1,\quad (I+c\psi'\boldsymbol l\otimes\boldsymbol n)^{-1}=I-c\psi'\boldsymbol l\otimes\boldsymbol n.
\end{equation}
In particular, $\det F^*=1$ and $(F^*)^{-T}\boldsymbol n=k$. Since $\partial_t z_+=0$, by \eqref{Eq.wave-rank-one} and $B=b-c\boldsymbol l\cdot g$, we obtain
\begin{align}
	(F^*)^{-T}g^*&=F^{-T}g+\psi'Bk,\label{Eq.wave-rank-one-gradient}\\
	F_t^*(F^*)^{-1}&=M+\psi'c_t K\otimes k.\label{Eq.wave-rank-one-strain}
\end{align}
On $\mathcal D_2$, we write
\begin{align*}
	k^\flat&:=(e_3,e_r(X))^Tk,\quad \widehat k^\flat:=k^\flat/|k^\flat|,\quad \mathfrak B:=r(X)^{-3}B,\quad \mathfrak Z:=r(X)Z,\\
	\mathbf g^{\flat,*}&:=r(X)^{-3}(e_3,e_r(X))^T(F^*)^{-T}g^*,\quad M^{\flat,*}:=(e_3,e_r(X))^TM^*(e_3,e_r(X)).
\end{align*}
By \eqref{Eq3.11}, \eqref{Eq3.13}, \eqref{Eq.wave-rank-one-gradient} and \eqref{Eq.wave-rank-one-strain},
\begin{equation}\label{Eq5.6}
	\mathbf g^{\flat,*}=\mathbf g^\flat+\psi'\mathfrak B k^\flat,\quad M^{\flat,*}=M^\flat+\psi'\mathfrak Z J\widehat k^\flat\otimes\widehat k^\flat.
\end{equation}
The matrix $\widetilde\Pi^*-\widetilde\Pi=\psi'qk\otimes k$ has eigenvalues $0,0,\psi'Q$, where $Q=q|k|^2$.

\begin{lemma}\label{Lem.10.1}
	Let $\upsilon$ be an axisymmetric label field on $\mathcal Y^+$ with the regularity in Corollary~\ref{Cor.7.4}, without angular component, divergence free at fixed phases and supported in $S\times\T^{j+1}$. We define
	\begin{equation}\label{Eq.wave-auxiliary-size}
		e:=\sum_{q=0}^2\left( \|\partial_t^q\upsilon^\beta\|_{A_\varrho} +\sum_{i\leq j}\|m_i\cdot\partial_t^q\upsilon^\beta\|_{A_\varrho} +\|Nn\cdot\partial_t^q\upsilon^\beta\|_{A_\varrho}\right)
	\end{equation}
	in the coordinates $(\beta,\theta,z,z_+)$ on $\mathcal D_2\times\T^{j+1}$. Let $\partial_\tau\Phi^\tau=\upsilon\circ\Phi^\tau$, $\Phi^0=\id$. There exist constants $c,C>0$ depending only on the fixed cutoffs such that, if
	\[0<\varrho'<\varrho\leq c_0\varrho_\chi,\quad e\leq c(\varrho-\varrho')^4,\]
	then for $0\leq\tau\leq1$,
	\[\det D_y\Phi^\tau=1,\quad \Phi^\tau|_{\mathcal Y^+\setminus(S\times\T^{j+1})}=\id,\quad \Phi^\tau(S\times\T^{j+1})=S\times\T^{j+1}.\]
	For $\mathcal N\in\{\mathcal A,\mathcal I\}$ and every field $G$, we have
	\[\|G\circ\Phi^\tau\|_{\mathcal N_{\varrho'}}\leq C\|G\|_{\mathcal N_\varrho}.\]
	For time-dependent $G$, we have $\sum_{q=0}^2\|\partial_t^q(G\circ\Phi^\tau)\|_{\mathcal N_{\varrho'}}\leq C\sum_{q=0}^2\|\partial_t^qG\|_{\mathcal N_\varrho}$. For the coordinate displacement in $\xi=(\beta,\theta,z,z_+)$,
	\[\sum_{q=0}^2\sum_i\|\partial_t^q(\Phi^\tau-\id)_i\|_{A_{\varrho'}}\leq Ce.\]
\end{lemma}
\begin{proof}
	In the chart $\xi=(\beta,\theta,z,z_+)$, Lemma \ref{Lem.6.11}(b) and \eqref{Eq.road-phase-derivative} give
	\begin{equation}\label{Eq.wave-coordinate-vector}
		\upsilon\cdot\nabla_y|_{\zeta,\zeta_+}=w\cdot D_\xi,\qquad
		w:=\big(\upsilon^\beta,0,(m_i\cdot\upsilon^\beta)_{i\leq j},Nn\cdot\upsilon^\beta\big).
	\end{equation}
	By $\dd y\dd\zeta\dd\zeta_+=\dd\beta\dd\theta\dd z\dd z_+$,
	\begin{align*}
		\Div_\xi w&=\Div_y\upsilon=0,\\
		\partial_\tau\det D_\xi\Phi^\tau
		&=(\Div_\xi w)\circ\Phi^\tau\det D_\xi\Phi^\tau=0,\qquad
		\det D_y\Phi^\tau=\det D_\xi\Phi^\tau=1.
	\end{align*}
	Uniqueness for the flow gives
	\[
		\Phi^\tau|_{\mathcal Y^+\setminus(S\times\T^{j+1})}=\id,\qquad
		\Phi^\tau(S\times\T^{j+1})=S\times\T^{j+1}.
	\]
	By \eqref{Eq.wave-auxiliary-size} and \eqref{Eq.wave-coordinate-vector},
	\[\sum_{q=0}^2\sum_i\|\partial_t^qw_i\|_{A_\varrho}
		\leq2e\leq2c(\varrho-\varrho')^4.\]
	Apply Lemma \ref{LemA.5} in this chart and use Lemma \ref{Lem.6.11}(b) for the word derivatives. On the complement of $S\times\T^{j+1}$,
	\[
		\partial_t^qV_m(G\circ\Phi^\tau)=\partial_t^qV_mG
		\quad(0\leq q\leq2),\qquad
		\Phi^\tau-\id=0 .
	\]
	Adding these bounds to the chart estimates and applying Lemma \ref{Lem.7.1}(c) proves the assertions.
\end{proof}

The same proof applies to any closed $\Sigma\subset\mathcal D_1\times\T^{j+1}$ containing $\supp\upsilon$, since uniqueness gives
\begin{equation}\label{Eq.rev16.wave-flow-support}
	\Phi^\tau(\Sigma)=\Sigma,\qquad
	\Phi^\tau|_{\mathcal Y^+\setminus\Sigma}=\id .
\end{equation}
For the trial \eqref{Eq10.3}, we use \eqref{Eq.rev16.wave-flow-support} with $\Sigma=(\supp b)\times\T$; the choice allows $b=b(\beta,z)$.

Fix $0<\varrho\leq c_*$ and $0<\eta\leq1/8$. We impose the following bounds on the trial data:
\begin{equation}\label{Eq.trial-input-estimates}
	\max\left\{\max_{T\in\mathcal C\cup\{F^{-1},c,c_t,c_{tt},b,q\}}\|T\|_{\mathcal A_\varrho},\|\psi\|_{A_\varrho(\T)},\|\Psi\|_{A_\varrho(\T)},\varrho^{-1},|n|+|n|^{-1}\right\}\leq P,
\end{equation}
\begin{equation}\label{EqGeometry.TrialMargin}
	\|X-y\|_{L^\infty}\leq\frac18-\eta.
\end{equation}

\begin{proposition}\label{Prop.10.2}
	Assume \eqref{Eq.trial-input-estimates} and \eqref{EqGeometry.TrialMargin}. For $\mu P^C\leq c\eta$, the following statements hold at radius $\varrho/2$, with constants depending only on the fixed cutoffs.
	\begin{enumerate}
		\item[(i)] $(X^a,G_p^a,\vartheta^+)$ is an $\mathcal O$-equivariant Lagrangian triple on $[0,U]\times\mathcal Y^+$, and
		\[X^a(0)=X(0),\quad X_t^a(0)=X_t(0),\quad \|X^a-y\|_{L^\infty}\leq\frac18-\frac\eta2.\]
		In particular, $X_t^a(0)=v^{\rm in}\circ X^a(0)$ whenever the parent has this property.
		\item[(ii)] We define $F^*:=F(I+c\psi'\boldsymbol l\otimes\boldsymbol n)$. Then
		\begin{align}
			\sum_{l=0}^2\|\partial_t^l(X^a-X-\epsilon\psi cK)\|_{\mathcal I_{\varrho/2}}
			&\leq\epsilon\mu P^C,
			\label{Eq10.5}\\
			\|G_p^a-G_p-\epsilon\psi(\Pi cK+qk)\|_{\mathcal I_{\varrho/2}}
			&\leq\epsilon\mu P^C,
			\label{Eq10.6}\\
			\sum_{l=0}^2\|\partial_t^l(F^a-F^*)\|_{\mathcal A_{\varrho/2}}
			&\leq\mu P^C .
			\label{Eq10.7}
		\end{align}
		\item[(iii)] At $\varrho/2$,
		\begin{align}\label{Eq10.8}
			\|(F^a)^{-T}\nabla_y\vartheta^+-F^{-T}g-\psi'Bk\|_{\mathcal A}
			&\leq\mu P^C,\notag\\
			\|F_t^a(F^a)^{-1}-M-\psi'c_tK\otimes k\|_{\mathcal A}
			&\leq\mu P^C,\notag\\
			\|\Pi^a-\Pi-\psi'qk\otimes k\|_{\mathcal A}
				+\|\widetilde\Pi^a-\widetilde\Pi-\psi'qk\otimes k\|_{\mathcal A}
			&\leq\mu P^C.
		\end{align}
		Moreover, $\max_{1\leq p\leq3}\|\mathcal U_p^a-\mathcal U_p\|_{\mathcal A_{\varrho/2}}\leq\mu P^C$.
		\item[(iv)] For $E^a=X_{tt}^a+G_p^a+\vartheta^+\mathcal U_1^a$,
		\begin{equation}\label{Eq.local-trial-residual}
			\|E^a\|_{\mathcal I_{\varrho/2}}\leq\epsilon\mu P^C .
		\end{equation}
		\item[(v)] All increments and remainders in (ii)-(iv) are supported in $S\times\mathbb T^{j+1}$. The remainders in (iii) satisfy the same bounds in $\mathcal I_{\varrho/2}$.
	\end{enumerate}
	The constants are independent of $N,m_1,\ldots,m_j$ and $j$.
\end{proposition}

\begin{lemma}\label{Lem.trial-relabelled}
	Under the hypotheses of Proposition \ref{Prop.10.2}, its part \textup{(i)} and \eqref{Eq10.5}, \eqref{Eq10.7} hold. Moreover,
	\begin{equation}\label{Eq.trial-relabelled-pressure}
		\|G_p\circ\Phi-G_p-\epsilon\psi\Pi cK\|_{\mathcal I_{5\varrho/8}} \leq\epsilon\mu P^C.
	\end{equation}
\end{lemma}
\begin{proof}
	We first estimate $e$ in \eqref{Eq.wave-auxiliary-size}. By \eqref{Eq10.4}, \eqref{EqGeometry.LocalProfileProduct}, and the derivative estimate across a gap of size $\varrho/4$, we have
	\[
		\sum_{q=0}^2\|\partial_t^q\upsilon^\beta\|_{\mathcal A_{3\varrho/4}}
			\leq C\epsilon P^C,\quad
			\sum_{q=0}^2\sum_{i\leq j}
			\|m_i\cdot\partial_t^q\upsilon^\beta\|_{\mathcal A_{3\varrho/4}}
			\leq C\epsilon RP^C.
	\]
	The leading term in $Nn\cdot\upsilon^\beta$ vanishes, since $n\cdot Jn=0$. More precisely,
	\[Nn\cdot\upsilon^\beta=\epsilon\Psi\,n\cdot J\nabla_\beta c, \quad \sum_{q=0}^2\|Nn\cdot\partial_t^q\upsilon^\beta\|_{\mathcal A_{3\varrho/4}} \leq C\epsilon RP^C.\]
	As $\varrho^{-1}\leq P$, the smallness condition $\mu P^C\leq c\eta$ ensures $e\leq c'(\varrho/16)^4$. Apply Lemma \ref{Lem.10.1} at output radius $11\varrho/16$. The two constraints follow from \eqref{Eq10.3}, as in Subsection \ref{Subsec.correction-road}. By \eqref{Eq10.2}, $(\upsilon,\upsilon_t)(0)=(0,0)$, hence $(X^a,X_t^a)(0)=(X,X_t)(0)$. We use $V_\upsilon=w\cdot D_\xi$ from \eqref{Eq.wave-coordinate-vector}. By \eqref{Eq10.4} and \eqref{Eq8.11},
	\begin{align}
		V_\upsilon X=F\upsilon,\quad V_\upsilon G_p=\Pi F\upsilon,\quad
		F\upsilon-\epsilon\psi cK&=\epsilon^2\Psi F(\nabla\theta\times\nabla_yc),\notag\\
		\sum_{q=0}^2\|\partial_t^q(F\upsilon-\epsilon\psi cK)\|_{\mathcal A_{11\varrho/16}}
		&\leq C\epsilon^2RP^C=C\epsilon\mu P^C,\notag\\
		\sum_{q=0}^2\|\partial_t^q V_\upsilon(F\upsilon)\|_{\mathcal A_{11\varrho/16}}
			+\|V_\upsilon(\Pi F\upsilon)\|_{\mathcal A_{11\varrho/16}}
		&\leq C\mu P^C\cdot\epsilon P^C .\label{Eq.rev12.trial-taylor}
	\end{align}
	For $0\leq l\leq2$, we use
	\[\partial_t^l(F\upsilon)=\sum_{k=0}^l\binom lk
		(\partial_t^kF)\partial_t^{l-k}\upsilon.\]
	By \eqref{Eq.flow-taylor2}, \eqref{Eq.rev12.trial-taylor} and Lemma \ref{Lem.10.1},
	\begin{align*}
		\sum_{q=0}^2\|\partial_t^q(X^a-X-\epsilon\psi cK)\|_{\mathcal A_{5\varrho/8}}
		&\leq C\epsilon\mu P^C,\\
		\|G_p\circ\Phi-G_p-\epsilon\psi\Pi cK\|_{\mathcal A_{5\varrho/8}}
		&\leq C\epsilon\mu P^C.
	\end{align*}
	For $\supp f\subset S\times\T^{j+1}$, Lemma \ref{Lem.7.1}(c) gives
	\begin{equation}\label{Eq.rev16.wave-support-norm}
		\|V_mf\|_{L^2}\leq |S|^{1/2}\|V_mf\|_{L^\infty},
		\qquad \|f\|_{\mathcal I_\varrho}\leq C\|f\|_{\mathcal A_\varrho}
		\quad(0<\varrho\leq c_*).
	\end{equation}
	The first inequality also holds for $\mathcal L_m$. By \eqref{Eq.rev16.wave-flow-support}, both remainders have this support. Thus \eqref{Eq.rev16.wave-support-norm} proves \eqref{Eq10.5} at $5\varrho/8$ and \eqref{Eq.trial-relabelled-pressure}. It also gives
	\[
		\|X^a-y\|_{L^\infty}
		\leq\frac18-\eta+C\epsilon P^C
		\leq\frac18-\frac\eta2
	\]
	by \eqref{EqGeometry.TrialMargin}, proving (i).

	Let $E_X:=X^a-X-\epsilon\psi cK$. By $\nabla_yz_+=N\boldsymbol n$ and $\epsilon N=1$,
	\[
		F^a-F^*=\epsilon\psi D_y(cK)+D_yE_X .
	\]
	Since $\partial_{\zeta_+}(cK)=0$, \eqref{Eq8.11} and Remark \ref{Rmk.7.6} give
	\begin{align*}
		\sum_{q=0}^2\|\partial_t^q(F^a-F^*)\|_{\mathcal A_{9\varrho/16}}
		&\leq C\epsilon RP^C+
			CN_*\sum_{q=0}^2\|\partial_t^qE_X\|_{\mathcal I_{5\varrho/8}}P^C\\
		&\leq C\epsilon RP^C+CN_*\epsilon\mu P^C
			\leq C\mu P^C,
	\end{align*}
	where $N_*\leq CNP$ and \eqref{Eq10.5} at $5\varrho/8$ were used. This proves \eqref{Eq10.7}.
\end{proof}

\begin{proof}[Proof of Proposition \ref{Prop.10.2}]
	Lemma \ref{Lem.trial-relabelled} proves (i), \eqref{Eq10.5} and \eqref{Eq10.7}. For \eqref{Eq10.6}, use $\det F^*=1$ and $(F^*)^{-T}\boldsymbol n=k$ from \eqref{Eq.wave-rank-one}. By \eqref{Eq.cofactor-difference},
	\[(F^a)^{-1}-(F^*)^{-1}=O_{\mathcal A}(\mu P^C).\]
	It follows that
	\[(F^a)^{-T}\nabla_y(\epsilon^2q\Psi) =(F^a)^{-T}(\epsilon q\psi\boldsymbol n+\epsilon^2\Psi\nabla_yq) =\epsilon\psi qk+O_{\mathcal I}(\epsilon\mu P^C),\]
	which, together with \eqref{Eq.trial-relabelled-pressure}, proves \eqref{Eq10.6} at $9\varrho/16$.

	By \eqref{Eq.wave-label-gradient}, \eqref{Eq8.11} and \eqref{Eq.wave-rank-one-gradient},
	\begin{align*}
		\|\epsilon\psi\nabla_yb\|_{\mathcal A_{9\varrho/16}}&\leq C\epsilon RP^C,\\
		(F^a)^{-T}\nabla_y\vartheta^+
		&= (F^*)^{-T}(g+b\psi'\boldsymbol n)+O_{\mathcal A}(\mu P^C)
			=F^{-T}g+\psi'Bk+O_{\mathcal A}(\mu P^C).
	\end{align*}
	For $F_t^a(F^a)^{-1}$ use \eqref{Eq10.7} and \eqref{Eq.wave-rank-one-strain}. Differentiating \eqref{Eq10.6} at $\varrho/2$, we obtain
	\[\nabla_yG_p^a=\Pi F^*+\psi'qk\otimes\boldsymbol n +O_{\mathcal A}(\mu P^C),\]
	Hence $\Pi^a=\Pi+\psi'qk\otimes k+O_{\mathcal A}(\mu P^C)$. By $\mathcal U_p^a=\mathcal U_p\circ\Phi$, we have
	\[\mathcal U_p^a-\mathcal U_p=\int_0^1(V_\upsilon\mathcal U_p)\circ\Phi^\tau\dd\tau,\quad V_\upsilon\mathcal U_p=\begin{cases}\mathcal U_{p+1}[F\upsilon],&p=1,2,\\w\cdot D_\xi\mathcal U_3,&p=3.\end{cases}\]
	Using \eqref{Eq.wave-coordinate-vector}, the product and radius-gap estimates and Lemma \ref{Lem.10.1}, we obtain
	\[\max_{1\leq p\leq2}\|\mathcal U_p^a-\mathcal U_p\|_{\mathcal A_{\varrho/2}}\leq\epsilon P^C,\quad \|\mathcal U_3^a-\mathcal U_3\|_{\mathcal A_{\varrho/2}}\leq\mu P^C.\]
	Since $\vartheta^+-\vartheta=\epsilon b\psi$, we have
	\begin{align*}
		\|\widetilde\Pi^a-\widetilde\Pi-\psi'qk\otimes k\|_{\mathcal A_{\varrho/2}}&\leq\|\Pi^a-\Pi-\psi'qk\otimes k\|_{\mathcal A_{\varrho/2}}+\|\epsilon b\psi\mathcal U_2^a\|_{\mathcal A_{\varrho/2}}\\
		&\quad+\|\vartheta(\mathcal U_2^a-\mathcal U_2)\|_{\mathcal A_{\varrho/2}}\leq\mu P^C.
	\end{align*}
	To prove (iv), by \eqref{Eq.flow-taylor2} and \eqref{Eq.newton-chain-rule} with $w=\upsilon$,
	\[\mathcal U_1^a-\mathcal U_1-\epsilon\psi c\mathcal U_2K=\mathcal U_2(F\upsilon-\epsilon\psi cK)+R_\upsilon[\mathcal U_1].\]
	By \eqref{Eq.rev12.trial-taylor}, $\|F\upsilon\|_{\mathcal A}\leq\epsilon P^C$ and Lemma \ref{Lem.10.1}, the right side is bounded in $\mathcal I_{\varrho/2}$ by $C\epsilon\mu P^C$, since $V_\upsilon^2\mathcal U_1=\mathcal U_3[F\upsilon,F\upsilon]+\mathcal U_2V_\upsilon(F\upsilon)$ and $\epsilon\leq\mu$. Using \eqref{Eq10.5}, \eqref{Eq10.6} and $\vartheta^+=\vartheta+\epsilon b\psi$, we obtain
	\begin{equation}\label{Eq.rev11.trial-residual}
		E^a=\epsilon\psi\big((cK)_{tt}+\widetilde\Pi(cK)+b\mathcal U_1+qk\big)+O_{\mathcal I_{\varrho/2}}(\epsilon\mu P^C).
	\end{equation}
	The amplitude equation \eqref{Eq10.2} gives \eqref{Eq.local-trial-residual}. All remainders vanish outside $S\times\T^{j+1}$ by \eqref{Eq.rev16.wave-flow-support} and $\supp c\cup\supp q\subset\supp b$. Part (v) follows from \eqref{Eq.rev16.wave-support-norm}.
\end{proof}

\subsection{Construction of the first wave}\label{Subsec.seed}

We take the background $(X_B,G_{p,B},\vartheta_{\rm fl})$ from Lemma \ref{Lem.9.1} and construct $(X_0,G_{p,0},\vartheta_0)$ by Propositions \ref{Prop.10.2} and \ref{Prop.8.5}. We shall verify \eqref{Eq.road-comparison} with $(G,\nu,t_0)=(G_0,\nu_0,0)$ on $I_0$.

\noindent\textit{Coordinates near $(\beta,z)=(\alpha_0,0)$.}
Let $\xi:=(\beta-\alpha_0,z)$. We use the marked label and phases $\xi=0$ and the neighborhoods $\{\xi:|\xi_l|\leq h,\ 1\leq l\leq j+2\}$ with $0<h\leq2^{-4}$ in the chart on $\mathcal D_1\times\T^j$. We write
\[F^\flat:=D_\beta X^\flat,\quad \mathbf g:=r(X)^{-3}F^{-T}g.\]
We use $M^\flat,\Pi^\flat,\widetilde\Pi^\flat$ from \eqref{Eq.flat-matrices}.

\smallskip
\noindent\textit{Radius of the coefficient estimates.}
We define
\begin{equation}\label{Eq11.1}
	\mathcal C':=\mathcal C\cup\{F^{-1},M,X_{tt},G_p,Y,Y_t,Y_{tt}\}.
\end{equation}
We keep a radius $\ell\in(0,c_*]$ such that
\begin{equation}\label{Eq.coefficient-radius}
	[T]_{\mathcal A_\ell}\leq1\quad(T\in\mathcal C').
\end{equation}
We call this a coefficient radius. Higher force derivatives are bounded at a fixed fraction of this radius. Indeed, let
\[c_\sharp:=\min\left(\frac1{16},\frac{c_2}{4C_2}\right),\]
where $c_2,C_2$ are from Proposition \ref{Prop.7.3}. If $\|Y\|_{L^\infty}\leq c_\sharp$ and \eqref{Eq.coefficient-radius} holds, then Lemmas \ref{Lem.6.5}, \ref{Lem.7.1}(c) give for $0<\lambda\leq1$
\[[Y]_{\mathcal A^\circ_{\lambda\ell}} \le \lambda\|Y\|_{\mathcal A^\circ_\ell} \le \lambda \mathrm e^{C_1\ell}(1+c_\sharp).\]
Choose $\lambda$ independently of $\ell$ so that $\lambda \mathrm e^{C_1c_*}(1+c_\sharp)\leq1$. Then $[Y]_{\mathcal A^\circ_{\lambda\ell}}\leq1$. By Lemmas \ref{Lem.8.2} and \ref{Lem.7.1}(c), there exists a fixed $c>0$ such that for $p\geq1$,
\begin{equation}\label{Eq11.2}
	\|(\nabla^pU^\sharp)(X)\|_{\mathcal A_{c\ell}}\leq C_p .
\end{equation}
The constants depend only on the fixed cutoffs and on $p$.

\smallskip
\noindent\textit{Gradient scales and time intervals.}
We use $G_j$ in the comparison estimate \eqref{Eq.road-comparison} on $I_j$, and the summable sequence $2\alpha_j$ in the uniform upper bound \eqref{Eq11.5} for $\lp(\widetilde\Pi_j)$. For $0<\sigma<1$, set
\begin{equation}\label{Eq11.3}
	G_j:=\sigma^{-400(11/10)^j},\quad \alpha_j:=2^{-j-8},\quad \nu_0:=(\sigma,\sqrt{1-\sigma^2}),\quad t_0:=0.
\end{equation}
Here $\nu_0,t_0$ specify the direction and the start of the first comparison. At stage $j$, for the positive unit vector $\nu_j$, its tilt $\delta_j:=(\nu_j)_1$ and the time $t_j$, we define
\[L_j:=\frac3{\delta_j\sqrt{G_j(\nu_j)_2}},\quad I_j:=[t_j,t_j+L_j],\quad U_{j+1}:=t_j+L_j,\quad U_0:=L_0.\]
Enlarge the constant $C_b$ of Lemma~\ref{Lem.9.1} to bound $\|\nabla P_Bu_b\|_{L^\infty}$ and the background values of $F_B^{\pm1},X_{B,t},X_{B,tt},G_{p,B}$ uniformly in $B,\gamma _0$.

\smallskip
\noindent\textit{Profiles.}
In \eqref{Eq5.6} we require $\psi'(0)=1$, while in estimating the pressure Hessian we shall use $\lp(\psi'qk\otimes k)=(\psi'Q)^+\leq\max(Q^+,|Q|/m)$ if $-1/m\leq\psi'\leq1$. For $m\in\mathbb Z_{\geq1}$, we take
\begin{equation}\label{Eq11.4}
	\psi'(z):=\frac1m\left(\frac1{m+1} \left|\sum_{v=0}^m\mathrm e^{ivz}\right|^2-1\right),
\end{equation}
with $\Psi'=\psi$ and $\widehat\Psi(0)=\widehat\psi(0)=0$. Expanding the square in \eqref{Eq11.4}, we get
\begin{align}
	\frac1{m+1}\left|\sum_{v=0}^m\mathrm e^{ivz}\right|^2
	&=\sum_{|v|\leq m}\left(1-\frac{|v|}{m+1}\right)\mathrm e^{ivz},\notag\\
	\widehat{\psi'}(v)
	&=\frac1m\left(1-\frac{|v|}{m+1}\right)
		\mathbf1_{\{1\leq|v|\leq m\}},\notag\\
	\sum_{v\ne0}\widehat{\psi'}(v)
	&=\frac2m\sum_{v=1}^m\left(1-\frac v{m+1}\right)=1 .
		\label{Eq.rev16.profile-fourier}
\end{align}
By \eqref{Eq11.4} and \eqref{Eq.rev16.profile-fourier},
\[
	\psi'(0)=1,\qquad -1/m\leq\psi'\leq1,\qquad
	\|\partial_z^k\psi'\|_{L^\infty}
	\leq\sum_{v\ne0}|v|^k\widehat{\psi'}(v)\leq m^k .
\]
For $v\ne0$,
\[
	\widehat\psi(v)=\frac{\widehat{\psi'}(v)}{iv},\qquad
	\widehat\Psi(v)=\frac{\widehat{\psi'}(v)}{(iv)^2}.
\]
Hence, for $p\in\{\psi',\psi,\Psi\}$, $\widehat p(0)=0$ and $\sum_{v\ne0}|\widehat p(v)|\leq1$. For $\varrho\leq(2m)^{-1}$ this gives
\[
	\max_{p\in\{\psi',\psi,\Psi\}}\|p\|_{A_\varrho(\T)}
	\leq\sum_{k\geq0}\frac{(m\varrho)^k}{(k!)^2}\leq2 .
\]

\smallskip
\noindent\textit{Induction hypotheses.}
For $0\leq i\leq j$ let $m_i:=N_in_i$; at stage $j$ we retain $(\zeta_i)_{j-d_j+1\leq i\leq j}$ with $1\leq d_j\leq j+1$. We call stage $j$ accepted if $(X_j,G_{p,j},\vartheta_j)$ is an exact $\mathcal O$-equivariant Lagrangian solution on $[0,U_j]\times\R^3\times\T^{d_j}$ satisfying the following induction hypotheses.
\begin{enumerate}[label=\textup{(H\arabic*)}]
	\item $X_{j,t}(0)=v_j\circ X_j(0)$ on every fiber, where $v_j$ is smooth, $\mathcal O$-equivariant, divergence free, and $\|\nabla v_j\|_{L^\infty}\leq C_b$. Moreover,
	\[\|Y_j\|_{L^\infty}\leq c_\sharp(1-2^{-j-1}),\quad \|X_{j,t}\|_{L^\infty},\ \|X_{j,tt}\|_{L^\infty},\ \|G_{p,j}\|_{L^\infty} \leq2C_b-2^{-j}.\]
	We also require $\supp(\vartheta_j-\vartheta_{\rm fl})\subset\mathcal D_1\times\T^{d_j}$ and $\|\vartheta_j-\vartheta_{\rm fl}\|_{L^\infty}<\gamma_0^2/2$.
	\item $I_j\subset[0,U_j]$, and \eqref{Eq4.2} holds at the marker on $I_j$ with $(G,\nu,t_0)=(G_j,\nu_j,t_j)$.
	\item For every $i<j$, $\frac25\delta_i\leq\delta_{i+1}\leq\frac35\delta_i$, $0<t_{i+1}-t_i<0.7L_i$, and $L_{i+1}\leq L_i/8$.
	\item The full Cartesian matrix satisfies
	\begin{equation}\label{Eq11.5}
		\sup_{t,y,\zeta}\lp(\widetilde\Pi_j(t,y,\zeta)) \leq C_b+\frac1{64}+2\sum_{i<j}\alpha_i.
	\end{equation}
	\item Let $K_j:=1+\sup_{\mathcal D_2\times\T^{d_j}} (|F_j|+|F_j^{-1}|)$, with the time supremum included. Then
	\begin{equation}\label{Eq11.6}
		K_j\leq K_0(C_1+1)^j\frac{G_j}{G_0},\quad \|M_j\|_{L^\infty}+\|F_j^{-T}g_j\|_{L^\infty}\leq C_b'G_j,\quad \|\widetilde\Pi_j\|_{L^\infty}\leq C_b'G_j^2.
	\end{equation}
	Outside $\mathcal D_1\times\T^{d_j}$ we have $\max\{|F_j|,|F_j^{-1}|,|M_j|,|\widetilde\Pi_j|\}\leq2C_b-2^{-j}$. Here $C_1$ and $C_b'$ depend only on $C_b$ and the cutoffs.
\end{enumerate}

Since $\partial_\theta G_p=e_3\times G_p$, it follows from \eqref{Eq6.3} and \eqref{Eq6.2} that
\begin{align*}
	\widetilde\Pi e_\theta(X)
	&= \left(\frac{e_r(X)\cdot G_p}{r_X}-\frac{\vartheta}{r_X^4}\right)e_\theta(X)
		=-\frac{\partial_t^2r_X}{r_X}e_\theta(X),\\
	(q\psi'k\otimes k)e_\theta(X)&=0
\end{align*}
on $\mathcal D_1$. The last equality uses $k\cdot e_\theta(X)=0$. Hence
\[\lp(\widetilde\Pi+\psi'qk\otimes k) =\max\left\{\lp\big((\widetilde\Pi+\psi'qk\otimes k)^\flat\big), -\frac{\partial_t^2r_X}{r_X}\right\}.\]

\begin{lemma}\label{Lem.11.1}
	Given constants $C,c>0$, take $\sigma$ sufficiently small depending on these constants, $C_b,U_b,\tau$ and the cutoffs. Then $U_0<\min(U_b,\tau,1)$ and $U_0C_b\leq c_\sharp/4$. For every sequence with $\sigma(2/5)^j\leq\delta_j\leq\sigma(3/5)^j$ for all $j\ge0$, the following hold for every $j\ge0$.
	\begin{enumerate}[label=\textup{(\roman*)}]
		\item
		$\displaystyle U_0C_b+\frac12U_0^2 \left(C_b+\frac1{64}+2\sum_i\alpha_i\right)<\frac13,\quad C_b+U_0\left(C_b+\frac1{64}+2\sum_i\alpha_i\right) \leq\delta_j\sqrt{G_j}.$
		\item $C(G_j/G_{j+1})^{1/2}\leq c\delta_{j+1}^{12}$ and $\sum_{i\leq j}G_i\leq2G_j$.
		\item For $p_j:=C\sigma^{-C}2^{C(j+1)}(2+G_{j+1})^C$, one has $p_j^C\mathrm e^{-c/\sqrt{\delta_j}}\leq\alpha_j/8$.
	\end{enumerate}
\end{lemma}
\begin{proof}
	We define $a:=11/10$. Then $G_j=\sigma^{-400a^j}$, $a^j\geq1+j/10$, and $\sum_i\alpha_i=2^{-7}$. Since $U_0=3/(\sigma\sqrt{G_0(\nu_0)_2})\leq4\sigma^{199}$, the first assertions and the first part of (i) hold for small $\sigma$. Also
	\[\delta_j\sqrt{G_j}\geq \sigma^{1-200a^j}(2/5)^j \geq\sigma^{-199}\sigma^{-20j}(2/5)^j \geq\sigma^{-199}\]
	if $\sigma^{20}\leq2/5$. This proves the second part of (i). For (ii),
	\[(G_j/G_{j+1})^{1/2}=\sigma^{20a^j}\leq\sigma^{20+2j}, \quad \delta_{j+1}^{12}\geq\sigma^{12}(2/5)^{12(j+1)}.\]
	It is enough to require $\sigma^2\leq(2/5)^{12}$ and $C\sigma^8\leq c(2/5)^{12}$. The sum bound follows from $G_i/G_{i+1}\leq\sigma^{40}\leq1/2$. Finally $j+1\leq11a^j$, so
	\[\log(8p_j^C/\alpha_j)\leq C'a^j\log\sigma^{-1}.\]
	On the other hand, $c/\sqrt{\delta_j}\geq c\sigma^{-1/2}(5/3)^{j/2} \geq c\sigma^{-1/2}a^j$, because $\sqrt{5/3}>a$. For small $\sigma$, $c\sigma^{-1/2}\geq C'\log\sigma^{-1}$, proving (iii).
\end{proof}

For an accepted stage, $\|M_j(0)\|_{L^\infty}=\|\nabla v_j\|_{L^\infty}\leq C_b$. By Lemma \ref{Lem.11.1} and (H4), the left sides of \eqref{Eq6.4} and \eqref{Eq3.7} are at most $1/3$, and \eqref{Eq4.4} holds. We say that $h>0$ is a plateau halfwidth of $\chi$ if $\chi|_{\{\max_l|\xi_l|\leq h\}}=1$, with $\xi=(\beta-\alpha_0,z)$.

For the first oscillation take $(X_B,G_{p,B},\vartheta_{\rm fl})$ from Lemma \ref{Lem.9.1} on $[0,U_0]$. Then $\|X_B-y\|_{L^\infty}\leq U_0 C_b\leq c_\sharp/4$. Choose
\[n_0:=(-\sigma,-(\nu_0)_2/4),\quad b:=64G_0\chi_0,\]
where $\chi_0$ is a fixed Gevrey-2 function of $\alpha(y)$ satisfying $0\leq\chi_0\leq1$, $\supp\chi_0\subset\mathcal D_{1/2}$ and $\chi_0=1$ in a neighborhood of $y_0$. At $t=0$, $F_B=I$, $k=\boldsymbol n=n_{0,1}e_3+n_{0,2}r(y)e_r(y)$. In particular, at $y_0$, $k^\flat=-\nu_0$, $r(y_0)=4$, and $\mathfrak B k^\flat=r(y_0)^{-3}b(y_0)k^\flat=-G_0\nu_0$.

\begin{proposition}\label{Prop.11.2}
	Let $0<\gamma_0\leq1$ and let $\sigma>0$ be sufficiently small. There exists $C_\sigma$, depending only on $\sigma,C_b$ and the fixed cutoffs, with the following property. For $B\geq1$, choose $m:=\lceil2^{13}C_bG_0\rceil$, let $\psi$ be given by \eqref{Eq11.4}, and suppose that
	\begin{equation}
		N_0\geq\max\left\{C_\sigma B^{C_\sigma}, \frac{512G_0\|\psi\|_{L^\infty}}{\gamma _0^2}\right\}. \label{EqGeometry.SeedFrequency}
	\end{equation}
	Let $(X^a,G_p^a,\vartheta^+)$ be given by Proposition \ref{Prop.10.2} with background $(X_B,G_{p,B},\vartheta_{\rm fl})$, carrier $N_0n_0$, $b=64G_0\chi_0$ and profile $\psi$. The exact solution $(X_0,G_{p,0},\vartheta_0)$ obtained from Proposition \ref{Prop.8.5} satisfies (H1)-(H5) at $j=0$ on $[0,U_0]$, with $v_0:=P_Bu_b$, $d_0:=1$ and
	\[\vartheta _0:=\vartheta _{\rm fl}+N_0^{-1}64G_0\chi _0\psi(z_0).\]
	In (H2), $\delta_0^{10}$ can be replaced by $\sigma^{10}/2$. There exists a coefficient radius $\ell_0$ satisfying
	\[\log\ell _0^{-1}\leq C_\sigma(1+\log B),\]
	and the fields satisfy
	\begin{equation}\label{Eq.seed-background-increments}
		\sum_{q=0}^2\|\partial_t^q(X_0-X_B)\|_{\mathcal I_{\ell_0}} +\|G_{p,0}-G_{p,B}\|_{\mathcal I_{\ell_0}} \leq N_0^{-1}C_\sigma B^{C_\sigma}.
	\end{equation}
	Furthermore,
	\begin{equation}
		K_0\le C_b^*(1+\sigma^{-2}), \label{EqGeometry.SeedDeformation}
	\end{equation}
	where $C_b^*$ depends only on $C_b$ and the fixed cutoffs. In particular, the constant $C$ in the definition of $p_j$ can be fixed independently of $\sigma$ and $\gamma _0$ before $\sigma$ is decreased.
\end{proposition}

In the next three lemmas we use the data of Proposition \ref{Prop.11.2}.

\begin{lemma}\label{Lem.seed-trial}
	We denote $Q_1:=|k|^2q$ in \eqref{Eq10.2} for $b=1$. Then
	\begin{equation}
		-C_b\leq Q_1(t,y)\leq-1/100 \quad(0\leq t\leq U_0, y\in\operatorname{supp}\chi _0). \label{Eq11.7}
	\end{equation}
	The trial satisfies \eqref{Eq.trial-input-estimates} at $\varrho=c_\sigma/B$, with $P=C_\sigma B$, and $\|X^a-y\|_{L^\infty}\leq3/32$.
\end{lemma}
\begin{proof}
	On $\mathcal D_1$, $g=0$ by \eqref{Eq9.1}, so $B_1=1$ in \eqref{Eq3.4}. With $b=1$, \eqref{Eq10.2} becomes
	\begin{equation}\label{Eq.seed-ray}
		k_t=-M_B^Tk,\quad Z_t=-K\cdot \mathcal U_1,\quad c_t=\frac{Z}{|K|^2},\quad c(0)=Z(0)=0.
	\end{equation}
	By Lemma \ref{Lem.9.1} and \eqref{Eq.seed-ray},
	\[\max\{|k|,|k|^{-1},|K|,|K|^{-1},|c|,|c_t|,|c_{tt}|,|Q_1|\}\leq C(C_b)\quad(0\leq t\leq U_0).\] Since $F_B(0)=I$ and $\mathcal U_1(0)=-r(y)^{-3}e_r$,
	\[Q_1(0,y)=r(y)^{-3}k(0,y)\cdot e_r =n_{0,2}r(y)^{-2}\in[-1/50,-1/80] \quad(y\in\mathcal D_1)\]
	for small $\sigma$. By \eqref{Eq.seed-ray}, $(M_B)_t=F_{B,tt}F_B^{-1}-M_B^2$ and $(\mathcal U_1)_t=\mathcal U_2[X_{B,t}]$. Lemma \ref{Lem.9.1} therefore gives $|(Q_1)_t|\leq C_b$ from \eqref{Eq10.2}. For $\sigma$ small, $|Q_1(t,y)-Q_1(0,y)|\leq C_bU_0\leq1/400$ proves \eqref{Eq11.7}. To bound \eqref{Eq.seed-ray} in $\mathcal A_\varrho$, we use the bounds of Lemma \ref{Lem.9.1} at $c_b/B$ and write
	\[B_1=1,\quad Z_1(t)=-\int_0^tK\cdot \mathcal U_1\,dv,\quad \partial_tc_1=\frac{Z_1}{|K|^2},\quad c_1(t)=\int_0^t\frac{Z_1(v)}{|K(v)|^2}\,dv\]
	and
	\[Q_1=-k\cdot \mathcal U_1-2\partial_tc_1\,k\cdot M_BK .\]
	Decreasing $c_\sigma$ so that $[|K|^2]_{A_{c_\sigma/B}}\leq\inf|K|^2/2$ and $[|k|^2]_{A_{c_\sigma/B}}\leq\inf|k|^2/2$, we obtain by Lemma \ref{LemA.1}
	\[\||K|^{-2}\|_{A_{c_\sigma/B}}+\||k|^{-2}\|_{A_{c_\sigma/B}}\leq C_\sigma.\]
	For $b=64G_0\chi_0$, by linearity in \eqref{Eq10.2} and the product estimates, we have
	\[\max_{H\in\{b,c,c_t,c_{tt},q\}}\|H\|_{A_{c_\sigma/B}}\leq C_\sigma.\]
	By \eqref{Eq11.4}, $m\leq C_\sigma$ and
	\[\|\psi\|_{A_{(2m)^{-1}}(\T)},\ \|\Psi\|_{A_{(2m)^{-1}}(\T)}\leq2.\]
	Decreasing $c_\sigma$ further, take
	\[\varrho:=\frac{c_\sigma}{B},\quad P:=C_\sigma B.\]
	These bounds and Lemma \ref{Lem.9.1} give \eqref{Eq.trial-input-estimates}. Since $R=3$, for $N_0\geq C_\sigma B^{C_\sigma}$ we have
	\begin{equation}\label{Eq.rev16.seed-trial-margin}
		\|X_B-y\|_{L^\infty}\leq U_0C_b\leq\frac{c_\sharp}4\leq\frac1{64},
		\qquad \mu P^C\leq\frac{C_\sigma B^{C_\sigma}}{N_0}\leq\frac c{16},
	\end{equation}
	after increasing $C_\sigma$. Apply Proposition \ref{Prop.10.2} with $\eta=1/16$. By \eqref{Eq10.5} and \eqref{Eq.rev16.seed-trial-margin},
	\[
		\|X^a-y\|_{L^\infty}
		\leq\|X_B-y\|_{L^\infty}+N_0^{-1}C_\sigma B^{C_\sigma}
		<\frac3{32}.\qedhere
	\]
\end{proof}

\begin{lemma}\label{Lem.seed-correction}
	The trial of Lemma \ref{Lem.seed-trial} satisfies the hypotheses of Proposition \ref{Prop.8.5} at a radius $\varrho_1$ such that
	\[\varrho_1^{-1}\leq C_\sigma B^{C_\sigma}.\]
	For the corrected fields $(X_0,G_{p,0},\vartheta_0)$, we have
	\begin{align}\label{Eq.seed-correction}
		\sum_{q=0}^2\|\partial_t^q(X_0-X^a)\|_{\mathcal I_{\varrho_1/2}}
			+\|G_{p,0}-G_p^a\|_{\mathcal I_{\varrho_1/2}}
		&\leq N_0^{-2}C_\sigma B^{C_\sigma},\notag\\
		\sum_{q=0}^2\|\partial_t^q(F_0-F^a)\|_{\mathcal I_{\varrho_1/2}}
			+\|\widetilde\Pi_0-\widetilde\Pi^a\|_{\mathcal I_{\varrho_1/2}}
		&\leq N_0^{-1}C_\sigma B^{C_\sigma}.
	\end{align}
	In particular, \eqref{Eq11.5} holds for $j=0$.
\end{lemma}
\begin{proof}
	By \eqref{Eq11.7}, $Q=64G_0\chi_0Q_1\leq0$ and $|Q|\leq64C_bG_0$. Since $-1/m\leq\psi'\leq1$, the positive part of the largest eigenvalue of $q\psi'k\otimes k$ is at most $64C_bG_0/m\leq1/128$. Hence
	\[\lambda_{\max}^+(\widetilde\Pi_B+q\psi'k\otimes k) \leq C_b+1/128.\]
	By \eqref{Eq10.8}, $\|\widetilde\Pi^a-\widetilde\Pi_B-q\psi'k\otimes k\|_{L^\infty}\leq N_0^{-1}C_\sigma B^{C_\sigma}\leq1/128$, increasing the constant in \eqref{EqGeometry.SeedFrequency} if necessary. Since the trial preserves the initial Eulerian velocity $P_Bu_b$, Lemma~\ref{Lem.11.1}(i) bounds the trial's left side in \eqref{Eq6.4} by $1/3$. We may thus use $\kappa=1/4$ in Proposition~\ref{Prop.8.5}.

	At radius $\varrho/2$, \eqref{Eq10.7}, \eqref{Eq10.8} and \eqref{Eq.cofactor-inverse} bound the trial coefficients by a fixed power $P_{\rm N}$ of $P$, chosen also to bound $U_0^{\pm1}$ and $\kappa^{-1}$. By \eqref{Eq.rev14.working-radius}, take $\varrho_1=c\varrho P_{\rm N}^{-C}$. Thus the number $Q$ from Proposition~\ref{Prop.8.5} for $P_{\rm N},\varrho_1$ satisfies $Q\leq C_\sigma B^{C_\sigma}$. There is only one phase, and $N_*\leq C_\sigma N_0$. By Proposition~\ref{Prop.10.2}, we have
	\[N_*\|E^a\|_{\mathcal I_{\varrho_1}} \leq N_0^{-1}C_\sigma B^{C_\sigma}.\]
	The choice \eqref{EqGeometry.SeedFrequency}, with $C_\sigma$ sufficiently large, gives $N_*\|E^a\|_{\mathcal I_{\varrho_1}}\leq Q^{-C_*}$. For the exact solution from Proposition \ref{Prop.8.5}, \eqref{Eq8.7}, \eqref{Eq8.8}, $Q\leq C_\sigma B^{C_\sigma}$ and $\|E^a\|_{\mathcal I_{\varrho_1}}\leq N_0^{-2}C_\sigma B^{C_\sigma}$ give \eqref{Eq.seed-correction}.
	The estimates \eqref{Eq.seed-correction} also hold for the sums of the Newton increments by Proposition \ref{Prop.8.5}. By \eqref{Eq10.8} and \eqref{Eq.seed-correction},
	\[\|\widetilde\Pi_0-(\widetilde\Pi_B+q\psi'k\otimes k)\|_{L^\infty}
		\leq N_0^{-1}C_\sigma B^{C_\sigma}\leq 1/128\]
	for $C_\sigma$ sufficiently large in \eqref{EqGeometry.SeedFrequency}. Hence $\lp(\widetilde\Pi_0)\leq C_b+1/64$. By Propositions \ref{Prop.10.2} and \ref{Prop.8.5}, $X_{0,t}(0)=P_Bu_b\circ X_0(0)$.
\end{proof}

For $y\in\mathcal D_1$, $\max(|X-y|,|X_c-y|)\leq1/8$ and $\det F_c=\det F^*=1$, put $H(x):=r(x)^{-3}$. Since $r((1-\lambda)X+\lambda X_c)>3$ for $0\leq\lambda\leq1$, $|H(X_c)-H(X)|\leq C|X_c-X|$. If $|F_c|+|F^*|+|F_c^{-1}|+|(F^*)^{-1}|+|g_c|+|g^*|\leq P$, then by \eqref{Eq.cofactor-difference},
\begin{equation}\label{Eq.wave-gradient-difference}
	\begin{aligned}
		&|H(X_c)F_c^{-T}g_c-H(X)(F^*)^{-T}g^*|\leq C P^C\big(|X_c-X|+|F_c-F^*|+|g_c-g^*|\big).
	\end{aligned}
\end{equation}

\begin{lemma}\label{Lem.seed-comparison}
	For the solution of Proposition \ref{Prop.11.2}, the following estimate holds at $(y,\zeta)=(y_0,0)$ throughout $I_0=[0,U_0]$:
	\[\left|\frac{M_0^\flat}{\sqrt{G_0}}+\sqrt{G_0}t\,\sigma J\nu_0\otimes\nu_0\right|+\left|\frac{\mathbf g_0^\flat}{G_0}+\nu_0\right|\leq\sigma^{10}/2.\]
\end{lemma}
\begin{proof}
	At the marked label, Lemma \ref{Lem.9.1}, $g|_{\mathcal D_1}=0$ and the choice of $n_0,b$ give
	\[
		|M^\flat|\leq C_b,\quad \mathbf g^\flat=0,\qquad
		\mathfrak Z(0)=0,\quad
		\mathfrak B(0)=G_0,\quad
		\mathfrak B(0)k^\flat(0)=-G_0\nu_0 .
	\]
	For $\eta:=C_bG_0^{-1/2}$ and $s:=\sqrt{G_0}t$, we have
	\begin{equation}\label{Eq.rev16.seed-comparison-margin}
		\eta=C_b\sigma^{200}\leq c\sigma^3,\qquad
		\frac{C\eta}{\sigma^2}=CC_b\sigma^{198}\leq\frac{\sigma^{10}}4 .
	\end{equation}
	Apply the axisymmetric assertion of Lemma \ref{Lem.4.2} with $(G,\delta,t_0)=(G_0,\sigma,0)$. By \eqref{Eq5.6}, $\psi'(0)=1$ and \eqref{Eq.rev16.seed-comparison-margin},
	\[
		\left|\frac{M^{\flat,*}}{\sqrt{G_0}}+s\sigma J\nu_0\otimes\nu_0\right|
		+\left|\frac{\mathbf g^{\flat,*}}{G_0}+\nu_0\right|
		\leq\frac{\sigma^{10}}4 .
	\]
	By \eqref{Eq10.7}, \eqref{Eq10.8}, \eqref{Eq.wave-label-gradient}, \eqref{Eq.seed-correction} and \eqref{Eq.wave-gradient-difference},
	\begin{align*}
		&\left|\frac{\mathbf g_0^\flat}{G_0}+\nu_0\right|
			+\left|\frac{M_0^\flat}{\sqrt{G_0}}+s\sigma J\nu_0\otimes\nu_0\right|
		\leq\frac{\sigma^{10}}4
			+C_\sigma B^{C_\sigma}N_0^{-1}\leq\frac{\sigma^{10}}2 .
	\end{align*}
	We used \eqref{EqGeometry.SeedFrequency} with a sufficiently large $C_\sigma$. Since $I_0=[0,U_0]$, we obtain (H2).
\end{proof}

\begin{proof}[Proof of Proposition \ref{Prop.11.2}]
	By \eqref{Eq10.5}, \eqref{Eq10.6} and \eqref{Eq.seed-correction}, the trial, each iterate and the limit, with fields $(X_c,G_{p,c},\vartheta_0)$, satisfy
	\begin{align*}
		\|X_c-y\|_{L^\infty}&\leq \|X_B-y\|_{L^\infty}+N_0^{-1}C_\sigma B^{C_\sigma}
			\leq c_\sharp/2,\\
		\sum_{q=1}^2\|\partial_t^q(X_c-X_B)\|_{L^\infty}
			+\|G_{p,c}-G_{p,B}\|_{L^\infty}&\leq N_0^{-1}C_\sigma B^{C_\sigma}\leq1.
	\end{align*}
	By \eqref{EqGeometry.SeedFrequency} and $0\leq\chi_0\leq1$,
	\begin{equation}\label{Eq.rev16.seed-floor}
		\begin{gathered}
			\|\vartheta_0-\vartheta_{\rm fl}\|_{L^\infty}
			\leq\frac{64G_0\|\psi\|_{L^\infty}}{N_0}
			\leq\frac{\gamma_0^2}{8}<\frac{\gamma_0^2}{4},\quad
			\supp(\vartheta_0-\vartheta_{\rm fl})
			\subset(\supp\chi_0)\times\T .
		\end{gathered}
	\end{equation}
	These estimates prove (H1). The coefficient bounds are uniform for $0<\gamma_0\leq1$.

	For (H5), \eqref{Eq.seed-ray}, \eqref{Eq11.7} and $U_0<1$ give
	\begin{equation}\label{Eq.rev16.seed-ray-size}
		|\mathfrak Z|\leq C_bU_0G_0\leq C_bG_0,\qquad
		|Bk|\leq C_bG_0,\qquad |Q|\leq64C_bG_0 .
	\end{equation}
	By \eqref{Eq5.6}, \eqref{Eq10.8}, \eqref{Eq.seed-correction} and \eqref{Eq.rev16.seed-ray-size},
	\[
		\|M_0\|_{L^\infty}+\|F_0^{-T}g_0\|_{L^\infty}\leq C_b'G_0,
		\qquad
		\|\widetilde\Pi_0\|_{L^\infty}\leq C_b'G_0^2 .
	\]
	For the deformation, the bounds for the background coefficients and two integrations of the equation for $c$ yield
	\[|c|\leq C_bG_0U_0^2\leq C_b\sigma^{-2},\quad |F^*|\leq C_b(1+\sigma^{-2}).\]
	Put $A:=F^\flat\operatorname{diag}(1,r(y))$. On $\mathcal D_2$, \eqref{Eq.cartesian-F} and $\det F=1$ give
	\[\det A=r(y)/r_X,\quad 9/10\leq r_X/r(y)\leq11/10,\quad |A^{-1}|=|A|/|\det A|.\]
	Inverting the block matrix in \eqref{Eq.cartesian-F}, we get
	\begin{equation}\label{Eq.inverse-radius-comparison}
		|F^{-1}|\leq\max\{(r_X/r(y))|F|,r(y)/r_X\}\leq2|F|+2.
	\end{equation}
	For $F_0$ we use \eqref{Eq.inverse-radius-comparison} and $\|F_0-F^*\|_{L^\infty}\leq N_0^{-1}C_\sigma B^{C_\sigma}$ by \eqref{Eq10.7}, \eqref{Eq.seed-correction}. Hence
	\[K_0\leq C(1+\|F^*\|_{L^\infty(\mathcal D_2)}+N_0^{-1}C_\sigma B^{C_\sigma})\leq C_b^*(1+\sigma^{-2}).\]
	On $\R^3\setminus\mathcal D_1$, $F^*=F_B$, $M^*=M_B$, $\widetilde\Pi^*=\widetilde\Pi_B$. By \eqref{Eq.seed-correction}, \eqref{Eq10.7}, \eqref{Eq10.8} and \eqref{Eq.cofactor-difference},
	\[\max_{T\in\{F,F^{-1},M,\widetilde\Pi\}}\|T_0-T_B\|_{L^\infty(\R^3\setminus\mathcal D_1)}\leq N_0^{-1}C_\sigma B^{C_\sigma}\leq1\]
	for sufficiently large $C_\sigma$ in \eqref{EqGeometry.SeedFrequency}. Hence by Lemma \ref{Lem.9.1}, $\max_{T\in\{F,F^{-1},M,\widetilde\Pi\}}\|T_0\|_{L^\infty(\R^3\setminus\mathcal D_1)}\leq C_b+1\leq2C_b-1$. The constant $C_b'$ in (H5) is independent of $\sigma,B,\gamma_0$.

	By Lemma \ref{Lem.9.1}, Proposition \ref{Prop.8.5}, \eqref{Eq10.5}--\eqref{Eq10.8} and the product estimate, we have
	\[\max_{T\in\mathcal C'}\|T_0\|_{\mathcal A_{\varrho_1/2}}\leq C_\sigma B^{C_\sigma}.\]
	Choose $\ell_0=c_\sigma B^{-C_\sigma}$ below the plateau halfwidth of $\chi_0$ and with $2\ell_0C_\sigma B^{C_\sigma}\leq\varrho_1$. By Lemma \ref{Lem.6.5},
	\begin{equation}\label{Eq.rev16.seed-radius}
		\begin{gathered}
			\max_{T\in\mathcal C'}[T_0]_{\mathcal A_{\ell_0}}
			\leq\frac{2\ell_0}{\varrho_1}C_\sigma B^{C_\sigma}\leq1,\quad
			\log\ell_0^{-1}\leq C_\sigma(1+\log B).
		\end{gathered}
	\end{equation}
	This proves \eqref{Eq.coefficient-radius}. The increment estimate \eqref{Eq.seed-background-increments} follows by adding \eqref{Eq10.5}, \eqref{Eq10.6} and \eqref{Eq.seed-correction}. Finally, \eqref{EqGeometry.SeedDeformation} and \eqref{Eq11.6} give
	\[
		K_j\leq C_b^*(1+\sigma^{-2})(C_1+1)^jG_j/G_0\leq p_j
	\]
	after fixing a sufficiently large exponent in $p_j$, independently of $\sigma,\gamma_0$.
\end{proof}

\subsection{The inductive step}\label{Subsec.wave-step}

Fix a stage $(X_j,G_{p,j},\vartheta_j)$ satisfying (H1)-(H5), with coefficient radius $\ell_j$ as in \eqref{Eq.coefficient-radius}. We write
\[D_j:=\log\ell_j^{-1},\quad R:=3+\sum_{i=j-d_j+1}^j|m_i|.\]
We shall choose the new frequency so that $\mu P_j\leq\omega_{j+1}$, where
\begin{equation}\label{Eq.wave-tolerance}
	\omega_j:=c_*'2^{-j-20}\sigma^{20}(2/5)^{20j},
\end{equation}
with $0<c_*'\leq c_\sharp$. By \eqref{Eq4.5} and \eqref{Eq.road-next-size}, we choose $t_{j+1}$, $n_{j+1}$ and $b_{j+1}^\circ$. We then fix $\chi_{j+1}$, $\psi_{j+1}$, $\ell_w$ and $P_j$ independently of $N$.

\begin{proposition}\label{Prop.11.3}
	For small $\sigma$, let $(X_j,G_{p,j},\vartheta_j)$ satisfy (H1)-(H5) and let its coefficient radius $\ell_j$ be a plateau halfwidth of $\chi_j$. There exist $t_{j+1}$, a positive unit vector $\nu_{j+1}$, a direction $n_{j+1}$, a cutoff $\chi_{j+1}\geq0$, $b_{j+1}^\circ>0$ and a profile $\psi_{j+1}$. We can choose $P_j\geq1$ independently of the new frequency $N$, with
	\begin{equation}\label{Eq11.8}
		\log P_j\leq C(d_j+3)^C \big(D_j+\log p_j+j+1+\log(d_j+3)\big).
	\end{equation}
	For every $N$ satisfying $\mu P_j\leq\omega_{j+1}$ with $\mu:=R/N$, take the trial \eqref{Eq10.3} with carrier $Nn_{j+1}$, $b:=b_{j+1}^\circ\chi_{j+1}$ and $\psi:=\psi_{j+1}$. Proposition \ref{Prop.8.5} gives an exact $\mathcal O$-equivariant Lagrangian solution $(X^w,G_p^w,\vartheta^+)$ on $[0,U_{j+1}]\times\R^3\times\T^{d_j+1}$ satisfying the following properties.
	\begin{enumerate}[label=\textup{(\roman*)}]
		\item We have
		\[X_t^w(0)=v_j\circ X^w(0),\quad \max_{0\leq q\leq2}\|\partial_t^q(X^w-X_j)\|_{L^\infty},\ \|G_p^w-G_{p,j}\|_{L^\infty}\leq c_\sharp2^{-j-3}.\]
		Moreover $\vartheta^+:=\vartheta_j+N^{-1}b\psi_{j+1}(z_+)$ and $\supp(\vartheta^+-\vartheta_j)\subset(\supp\chi_{j+1})\times\T\subset\mathcal D_1\times\T^{d_j+1}$.
		\item It satisfies (H2) with $(G_{j+1},\nu_{j+1},t_{j+1})$, with error at most $\delta_{j+1}^{10}/2$, and (H3) holds for $i=j$.
		\item It satisfies the Hessian bound in \eqref{Eq11.5} with right side $C_b+1/64+2\sum_{i<j}\alpha_i+\alpha_j$, and (H5) for $j+1$, with a margin allowing a further unit change in \eqref{Eq11.6} and a further change $2^{-j-3}$ outside $\mathcal D_1$.
		\item Let $(X,G_p):=(X_j,G_{p,j})$ and $(X^w,G_p^w)$ be the new fields. With $\epsilon:=N^{-1}$, we define
		\begin{equation}\label{Eq.wave-primary-fields}
			X^*:=X+\epsilon\psi cK,\quad G_p^*:=G_p+\epsilon\psi(\Pi cK+qk).
		\end{equation}
		where $c,K,q,k$ are given by \eqref{Eq10.2}. Then
		\[\sum_{q=0}^2\|\partial_t^q(X^w-X^*)\|_{\mathcal I_{\ell_w}}+\|G_p^w-G_p^*\|_{\mathcal I_{\ell_w}}\leq N^{-1}\mu P_j.\]
		The fields $X^*-X,G_p^*-G_p$ are supported in $(\supp\chi_{j+1})\times\T$, and
		\[\sum_{q=0}^2\|\partial_t^q(X^*-X)\|_{\mathcal I_{\ell_w}} +\|G_p^*-G_p\|_{\mathcal I_{\ell_w}}\leq N^{-1}p_j^C .\]
		\item It has a predetermined coefficient radius $\ell_w$, independent of $N$ once the parent and the preceding choices are fixed, which is a plateau halfwidth of $\chi_{j+1}$, and
		\[\log\ell_w^{-1}\leq \max\{D_j,(j+4)\log2\}+C\log p_j+C\log(d_j+3).\]
	\end{enumerate}
\end{proposition}

In the following lemmas we assume the hypotheses of Proposition \ref{Prop.11.3}. We use $X,F,\Pi,M,g$ for the fields at stage $j$ and write $t_+:=t_{j+1}$, $U_+:=U_{j+1}$, $p:=p_j$ and $d:=d_j$. Before choosing $\chi_{j+1}$ we use $b=b_{j+1}^\circ$ in \eqref{Eq10.2}.

\begin{lemma}\label{Lem.wave-launch}
	There is a direction $n_{j+1}$ with $|n_{j+1}|+|n_{j+1}|^{-1}\leq5K_j$ for which the ray returns at $t_+\in(t_j+0.66L_j,t_j+0.67L_j)$. At the return, $\delta_{j+1}\in[2\delta_j/5,3\delta_j/5]$. There exists a constant $b_{j+1}^\circ>0$ such that $\mathfrak B(t_+,0)k(t_+,0)=-G_{j+1}\nu_{j+1}$.
\end{lemma}
\begin{proof}
	We define $n_{j+1}:=(F_j^\flat(t_j,y_0,0))^Te_1$, so $k(t_j,0)=e_1$ in $(z,r)$ coordinates. Equation \eqref{Eq.cartesian-F} and $r(y_0)=4$ yield, at $(t_j,y_0,0)$,
	\[|F_j^\flat|\leq |F_j|,\quad |(F_j^\flat)^{-1}|\leq4|F_j^{-1}|,\quad |n_{j+1}|+|n_{j+1}|^{-1}\leq5K_j .\]
	By Lemma \ref{Lem.11.1}(i) and (H4), we have \eqref{Eq3.7} and \eqref{Eq4.4}. Together with the comparison (H2), these allow us to apply Proposition \ref{Prop.4.1} on $[0,U_{j+1}]$. We define $t_{j+1}:=t_R$ and $\nu_{j+1}:=\nu_+$. Then
	\[\frac25\delta_j\leq\delta_{j+1}\leq\frac35\delta_j,\quad 0.66L_j<t_{j+1}-t_j<0.67L_j.\]
	To obtain $|\mathfrak B(t_+,0)k(t_+,0)|=G_{j+1}$, we define
	\[b_{j+1}^\circ:= \left.\frac{G_{j+1}}{|k|\,r(X)^{-3}B_1} \right|_{(t,\xi)=(t_{j+1},0)}.\]

	By Lemma \ref{Lem.3.3}, $b_{j+1}^\circ>0$. At $(t,\xi)=(t_{j+1},0)$, it follows from \eqref{Eq3.11} and \eqref{Eq4.5} that
	\begin{align*}
		\mathfrak Z=r(X)Z=0,\quad
		\mathfrak Bk=r(X)^{-3}b_{j+1}^\circ B_1|k|\frac{k}{|k|}
			=-G_{j+1}\nu_{j+1}.\qedhere
	\end{align*}
\end{proof}

\begin{lemma}\label{Lem.wave-local-ray}
	We define $\xi:=(\beta-\alpha_0,z)$ and $b_*:=d^{-2}$. There is $\varrho_2:=\ell_j/p_j^C$ such that
	\begin{equation}\label{Eq11.9}
		\sum_{k\geq0}\frac{\varrho_2^k}{(k!)^2}
			\max_{|\alpha|=k}\sup_{t,\xi}
			\left(\frac{|\partial_\xi^\alpha d|}{d}+\frac{|\partial_\xi^\alpha B_1|}{B_1}+\frac{|\partial_\xi^\alpha b_*|}{b_*}
			+\frac{|\partial_\xi^\alpha d_t|}{d}+\frac{|\partial_\xi^\alpha(B_1)_t|}{B_1}\right)
			\leq p_j^C.
	\end{equation}
	On $|\xi_l|\leq b_0$ for $1\leq l\leq d_j+2$, where $b_0:=\ell_j/((d_j+3)p_j^C)$ with a possibly larger $C$, we have
	\begin{equation}\label{Eq11.10}
		\frac12d(t,0)\leq d(t,\xi)\leq2d(t,0),\quad 4G_j\leq\beta_{\rm ray}(\xi)\leq52G_j.
	\end{equation}
\end{lemma}
\begin{proof}
	Using (H1), (H5), \eqref{Eq8.1} and $U_{j+1}\geq t_1\geq1.99/(\sigma\sqrt{G_0(\nu_0)_2})$, we can fix the exponent in $p_j$ so that
	\[\max_{T\in\mathcal C'}\|T\|_{L^\infty} +|n_{j+1}|+|n_{j+1}|^{-1}+U_{j+1}+U_{j+1}^{-1}\leq p_j\]
	on $\mathcal D_2\times\T^{d_j}$. By \eqref{Eq.cartesian-F} and \eqref{Eq.flat-matrices},
	\begin{align*}
		F_j^\flat&=(e_3,e_r(X_j))^T F_j(e_3,y_h/r(y)^2),\\
		(F_j^\flat)^{-1}&=(e_3,y_h)^T F_j^{-1}(e_3,e_r(X_j)).
	\end{align*}
	Lemma \ref{Lem.6.11}(b), the product estimate and \eqref{Eq.coefficient-radius} yield
	\[\|F_j^\flat\|_{A_{\ell_j}}+\|(F_j^\flat)^{-1}\|_{A_{\ell_j}} +\|M_j^\flat\|_{A_{\ell_j}}+\|\widetilde\Pi_j^\flat\|_{A_{\ell_j}} +\|r(X_j)^{\pm1}\|_{A_{\ell_j}}\leq C(p_j+1)^2.\]

	By Lemma~\ref{Lem.3.4}, we obtain \eqref{Eq11.9}. Taking $k=1$ in the sum, we have
	\[ |\partial_{\xi_l}\log d|+|\partial_{\xi_l}\log B_1|
		\leq p_j^C/\ell_j \quad(1\leq l\leq d_j+2). \]
	The components of $\boldsymbol l$ in the Stokes label frame are $Jn_{j+1}$. For $\beta_{\rm ray}=-g\cdot\boldsymbol l$, \eqref{Eq.coefficient-radius} therefore yields
	\[|\partial_{\xi_l}\beta_{\rm ray}|\leq \frac{p_j^C}{\ell_j}.\]
	The coefficient $\beta_{\rm ray}$ is independent of time. At the marker,
	\[\beta_{\rm ph}(t_j)=G_j\big((\nu_j)_2+O(\delta_j^{10})\big), \quad \beta_{\rm ray}=r(X(t_j))^2\beta_{\rm ph}(t_j)\in[8G_j,26G_j].\]
	For $|\xi_l|\leq b_0$, integrate $\partial_{\xi_l}\log d$ and $\partial_{\xi_l}\beta_{\rm ray}$ one coordinate at a time to get
	\[|\log d(t,\xi)-\log d(t,0)|+ |\beta_{\rm ray}(\xi)-\beta_{\rm ray}(0)| \leq C(d_j+2)b_0\,p_j^C/\ell_j .\]
	With $C$ in $b_0$ sufficiently large, the right side is at most $\min(\log2,4G_j)$. This proves \eqref{Eq11.10}.
\end{proof}

\begin{lemma}\label{Lem.wave-local-cutoff}
	There are a nonnegative cutoff $\chi_{j+1}$ supported in $\{\chi_j=1\}$ and a radius $\varrho'>0$ with
	\begin{equation}\label{Eq11.12}
		(\varrho')^{-1}\leq p_j^C\max(\ell_j^{-1},2^{j+4}).
	\end{equation}
	For $b=b_{j+1}^\circ\chi_{j+1}$ we have
	\[\|b\|_{A_{\varrho'}}+\|c\|_{A_{\varrho'}}+\|c_t\|_{A_{\varrho'}}+\|c_{tt}\|_{A_{\varrho'}} +\|Q\|_{A_{\varrho'}}+\|q\|_{A_{\varrho'}}\leq p_j^C .\]
	For $b=b_{j+1}^\circ$ and $\xi\in\supp\chi_{j+1}$ we have
	\begin{equation}\label{Eq11.11}
		|Q(t,\xi)-Q(t,0)|\leq\alpha_j/8 \quad(0\leq t\leq U_{j+1})
	\end{equation}
	Moreover, for every positive continuous time weight $w=w(t)$, the localized amplitudes satisfy
	\begin{equation}\label{Eq.wave-weighted-amplitudes}
		\sum_{T\in\{b,c,c_t,c_{tt},Q,q\}}\|T/w\|_{\mathcal I_{\varrho'}}
		\leq p_j^C\sup_{\substack{0\leq t\leq U_{j+1}\\ \xi\in\supp\chi_{j+1}}}
		\frac{b_{j+1}^\circ(1+d(t,\xi))}{w(t)}.
	\end{equation}
\end{lemma}
\begin{proof}
	For the constant launch $b_{j+1}^\circ$, the ray fields on this box are
	\[B=b_{j+1}^\circ B_1,\quad c=\frac{B-b_{j+1}^\circ}{\beta_{\rm ray}},\quad c_t=\frac{B_t}{\beta_{\rm ray}},\quad c_{tt}=-\frac{(K\cdot \mathcal U_1)B+2(K\cdot K_t)c_t}{|K|^2}.\]
	At the return, $b_{j+1}^\circ=G_{j+1}r(X)^2/d(t_{j+1},0)$. By \eqref{Eq11.10} and the second estimate in \eqref{Eq4.6},
	\begin{align*}
		B(t,\xi)&=\frac{b_{j+1}^\circ d(t,\xi)}{|K(t,\xi)|}
			\leq\frac{CG_{j+1}r(X(t_+,0))^2}{|K(t,\xi)|}\leq p_j^C,\\
		b_{j+1}^\circ&=B(0,\xi)\leq p_j^C,\\
		\|B\|_{A_{\varrho_2}}+\|B_t\|_{A_{\varrho_2}}
		&\leq \|B\|_{L^\infty}
			\sum_{k\geq0}\frac{\varrho_2^k}{(k!)^2}
			\max_{|\alpha|=k}\sup_{t,\xi}
			\left(\frac{|\partial_\xi^\alpha B_1|}{B_1}
			+\frac{|\partial_\xi^\alpha(B_1)_t|}{B_1}\right)
			\leq p_j^C.
	\end{align*}
	After decreasing $\varrho_2$ by a fixed power of $p_j$, we have $[\beta_{\rm ray}]_{A_{\varrho_2}}\leq1$. Since $\beta_{\rm ray}\geq4G_j\geq4$, Lemma \ref{LemA.1} bounds $1/\beta_{\rm ray}$ by one. Using the lower bounds for $|K|,|k|$ in Lemma \ref{LemA.1}, we bound the norms of $|K|^{-2},|k|^{-2}$ by $p_j^C$. Inserting these bounds in $c=(B-b_{j+1}^\circ)/\beta_{\rm ray}$ and \eqref{Eq10.2}, we obtain the $A_{\varrho_2}$ bounds by $p_j^C$ for $c,c_t,c_{tt},Q,q$.

	Choose $b_0':=b_0\alpha_j/p_j^{C'}$ with $C'$ sufficiently large. By $\max_l|\partial_{\xi_l}Q|\leq p_j^C/\ell_j$, for $\max_l|\xi_l|\leq b_0'$ we get
	\[|Q(t,\xi)-Q(t,0)|\leq\int_0^1\sum_{l=1}^{d_j+2}|\xi_l\partial_{\xi_l}Q(t,s\xi)|\dd s\leq(d_j+2)b_0'p_j^C/\ell_j\leq\alpha_j/8.\]
	To localize to this region, define
	\[b_1:=\tfrac12\min(b_0',2^{-j-4}),\quad S_{j+1}:=\{\xi:\max_l|\xi_l|\leq b_1\},\quad \chi_{j+1}(\xi):=\prod_{l=1}^{d_j+2}\chi_*(\xi_l/b_1),\]
	With $\chi_*$ from Lemma \ref{LemA.3}, extend the phase factors periodically. By the lemma, $0\leq\chi_{j+1}\leq1$, $\supp\chi_{j+1}\subset S_{j+1}$, $\chi_{j+1}=1$ for $\max_l|\xi_l|\leq b_1/2$ and $\|\chi_{j+1}\|_{A_{b_1/(2C_\chi)}}\leq2$. Since $b_1\leq\min(\ell_j,2^{-j-5})$, $S_{j+1}\subset\{\chi_j=1\}\cap(\mathcal D_1\times\T^{d_j})$ and \eqref{Eq11.11} holds.
	Take $\varrho':=\min(b_1/(2C_\chi),\varrho_2)$. Since $d_j+3+\alpha_j^{-1}\leq p_j^C$,
	\[
		(\varrho')^{-1}
		=\max\{2C_\chi/b_1,\varrho_2^{-1}\}
		\leq p_j^C\max(\ell_j^{-1},2^{j+4}),
	\]
	which is \eqref{Eq11.12}.

	By linearity in $b$,
	\[
		(B,c,Z,Q,q)
		=\chi_{j+1}(B,c,Z,Q,q)|_{b=b_{j+1}^\circ}.
	\]
	For a positive continuous $w=w(t)$, $\partial_\xi^\alpha(T/w)=(\partial_\xi^\alpha T)/w$. Hence \eqref{Eq11.9} and $B_1=d/|K|$ give, at the same radius $\varrho'$,
	\begin{align}
		\|B/w\|_{A_{\varrho'}}+\|B_t/w\|_{A_{\varrho'}}
		&\leq p_j^C
			\sup_{t,\,\xi\in\supp\chi_{j+1}}
			\frac{b_{j+1}^\circ d(t,\xi)}{w(t)},\notag\\
		\|b/w\|_{A_{\varrho'}}
		&\leq p_j^C\sup_t\frac{b_{j+1}^\circ}{w(t)},\notag\\
		\sum_{T\in\{c,c_t,c_{tt},Q,q\}}\|T/w\|_{A_{\varrho'}}
		&\leq p_j^C\big(\|B/w\|_{A_{\varrho'}}
			+\|B_t/w\|_{A_{\varrho'}}+\|b/w\|_{A_{\varrho'}}\big).
			\label{Eq.rev16.weighted-ray-products}
	\end{align}
	The last inequality follows from the formulas for $c,c_t,c_{tt}$ above, \eqref{Eq10.2}, and the bounds for $\beta_{\rm ray}^{-1},|K|^{-2},|k|^{-2}$. By Lemma \ref{Lem.6.12}(a) and \eqref{Eq.rev16.wave-support-norm} with $S=\mathcal D_1$, \eqref{Eq.rev16.weighted-ray-products} proves \eqref{Eq.wave-weighted-amplitudes}. Taking $w=1$ gives the unweighted bounds. Finally,
	\[
		\partial_{\zeta_+}\chi_{j+1}=0,\qquad
		\chi_{j+1}(Oy,\zeta)=\chi_{j+1}(y,\zeta)
	\]
	by the definition of $\chi_{j+1}$.
\end{proof}

\begin{lemma}\label{Lem.wave-principal-bounds}
	For $|\psi'|\leq1$, define
	\[F^*:=F+c\psi'K\otimes\boldsymbol n,\quad M^*:=M+\psi'c_tK\otimes k,\quad g^*:=g+b\psi'\boldsymbol n,\quad \widetilde\Pi^*:=\widetilde\Pi+\psi'qk\otimes k.\]
	Then $1+|F^*|+|(F^*)^{-1}|\leq CK_jG_{j+1}/G_j$ on $\mathcal D_2$, and
	\begin{align}
		\|M^*-M\|_{L^\infty}+\|(F^*)^{-T}g^*-F^{-T}g\|_{L^\infty}
		&\leq CG_{j+1},\label{Eq.wave-principal-strain}\\
		\|\widetilde\Pi^*\|_{L^\infty}&\leq \tfrac12 C_b'G_{j+1}^2.
		\label{Eq.wave-principal-hessian}
	\end{align}
\end{lemma}
\begin{proof}
	On $\mathcal D_2$, $|F^{-1}|\leq2|F|+2$ by \eqref{Eq.inverse-radius-comparison}. For the constant launch of Lemma \ref{Lem.wave-launch}, $|K|=|k|/r(X)$ yields
	\[|\mathfrak Bk|=b_{j+1}^\circ r(X)^{-2}d.\]
	By Lemma \ref{Lem.wave-launch}, $b_{j+1}^\circ=G_{j+1}r(X(t_+,0))^2/d(t_+,0)$. For $b=b_{j+1}^\circ\chi_{j+1}$ and $\xi\in\supp\chi_{j+1}$,
	\[|\mathfrak Bk|=\chi_{j+1}\frac{r(X(t_+,0))^2}{r(X(t,\xi))^2}\frac{d(t,\xi)}{d(t_+,0)}G_{j+1}\leq CG_{j+1}\]
	by \eqref{Eq4.6} and \eqref{Eq11.10}. At $t=0$, $B=b$. By the first estimate in \eqref{Eq4.6} and Lemma \ref{Lem.11.1}(iii),
	\begin{align}
		|b||k(0)|&\leq CG_{j+1}\mathrm e^{-c/\sqrt{\delta_j}},\notag\\
		|b||k(t)|
		&\leq|F(t)^{-T}F(0)^T|\,|b||k(0)|
			\leq CG_{j+1}K_j^2\mathrm e^{-c/\sqrt{\delta_j}}
			\leq CG_{j+1}.
			\label{Eq.rev16.wave-launch-bound}
	\end{align}
	Using $c=(B-b)/\beta_{\rm ray}$, $|K|=|k|/r(X)$, \eqref{Eq11.10} and \eqref{Eq.rev16.wave-launch-bound}, we obtain
	\begin{align*}
		|cK|&\leq\frac{(|B|+|b|)|k|}{\beta_{\rm ray}r(X)}
			\leq C G_{j+1}/G_j,\quad
		|F^*|\leq |F|+|cK||\boldsymbol n|
			\leq CK_jG_{j+1}/G_j .
	\end{align*}
	By \eqref{Eq.wave-rank-one} and \eqref{Eq.cartesian-F},
	\[
		\det F^*=1,\qquad
		F^*e_\theta(y)=Fe_\theta(y)=\frac{r(X)}{r(y)}e_\theta(X).
	\]
	The angular block and the determinant of the meridional block are unchanged. Thus \eqref{Eq.inverse-radius-comparison} gives
	\[
		1+|F^*|+|(F^*)^{-1}|
		\leq3+3|F^*|\leq CK_jG_{j+1}/G_j .
	\]
	We fix $C_1>C$, where $C$ depends only on the cutoffs and displacement bound. To obtain \eqref{Eq11.6} at the next stage it suffices to show
	\[K_{j+1}\leq K_j(1+C_1G_{j+1}/G_j),\]
	in view of \eqref{Eq11.6}.

	By \eqref{Eq10.2}, $Z(0)=0$ and $Z_t=r(X)^{-1}k_1\mathfrak B$. Thus
	\[|\mathfrak Z(t)|\leq r(X(t))\int_0^t r(X(v))^{-1}|k_1(v)\mathfrak B(v)|\dd v\leq CU_0G_{j+1}.\] By \eqref{Eq5.6}, \eqref{Eq.wave-rank-one-gradient},
	\begin{align*}
		\|M^*-M\|_{L^\infty}+\|(F^*)^{-T}g^*-F^{-T}g\|_{L^\infty}
		&\leq\|\psi'\|_{L^\infty}\big(\|\mathfrak Z\|_{L^\infty}+\|Bk\|_{L^\infty}\big)\leq CG_{j+1}.
	\end{align*}
	Also,
	\begin{equation}\label{Eq11.Q-bound}
		|Q| \leq |\mathfrak Bk|+2|\mathfrak Z||M_j| \leq C_Q(1+U_0 C_b'G_j)G_{j+1},
	\end{equation}
	where $C_Q$ is fixed independently of $j$. Since $G_j\geq1$ and $U_0\leq1$, it follows from \eqref{Eq11.Q-bound} that
	\begin{align*}
		\frac{\|\widetilde\Pi^*\|_{L^\infty}}{C_b'G_{j+1}^2}
		&\leq \left(\frac{G_j}{G_{j+1}}\right)^2
			+C_Q\big(1+(C_b')^{-1}\big)\frac{G_j}{G_{j+1}}\leq \frac12,
	\end{align*}
	for sufficiently small $\sigma$.
\end{proof}

\begin{lemma}\label{Lem.wave-upper-hessian}
	The degree $m$ in \eqref{Eq11.4} can be chosen with $m\leq p_j^C$ so that
	\begin{equation}\label{Eq.wave-principal-upper}
		\lp(\widetilde\Pi^*)\leq C_b+1/64+2\sum_{i<j}\alpha_i+\alpha_j/4.
	\end{equation}
\end{lemma}
\begin{proof}
	By \eqref{Eq4.6} and Lemma \ref{Lem.11.1}(iii), at the marked label and for $t\leq t_j+G_j^{-1/2}$, we have
	\begin{equation}\label{Eq11.wave-before-peak}
		|\mathfrak Bk|\leq CG_{j+1}\mathrm e^{-c/\sqrt{\delta_j}},\quad |\mathfrak Z|\leq CU_0G_{j+1}\mathrm e^{-c/\sqrt{\delta_j}},\quad |Q(t,0)|\leq p_j^C\mathrm e^{-c/\sqrt{\delta_j}}\leq\alpha_j/8.
	\end{equation}
	For $t\geq t_j+G_j^{-1/2}$, $Q(t,0)\leq0$ by \eqref{Eq4.7}. With \eqref{Eq11.11} this yields $Q^+\leq\alpha_j/4$ on $\supp\chi_{j+1}$. Let $m$ be the smallest element of $\mathbb Z_{\geq1}$ satisfying
	\[m\geq 8C_Q(1+U_0 C_b'G_j)G_{j+1}/\alpha_j+1 .\]
	By \eqref{Eq11.Q-bound}, $|Q|/m\leq\alpha_j/8$, and $m\leq p_j^C$. Since $0\leq\chi_{j+1}\leq1$, the bounds hold also for $Q$ after multiplying by $\chi_{j+1}$. By $\lp(\psi'qk\otimes k)=(\psi'Q)^+$,
	\begin{align*}
		(\psi'Q)^+
		&\leq
		\begin{cases}
			Q^+,&\psi'\geq0,\\
			|Q|/m,&\psi'<0,
		\end{cases}
			\quad
			\sup(\psi'Q)^+\leq\alpha_j/4 .
	\end{align*}
	By (H4) and subadditivity of $\lp$, this yields \eqref{Eq.wave-principal-upper}.
\end{proof}

\begin{lemma}\label{Lem.wave-next-comparison}
	The interval $I_{j+1}$ lies in $I_j$, and (H3) holds for $i=j$. At the marker, with $s:=\sqrt{G_{j+1}}(t-t_+)$ and the meridional components in \eqref{Eq5.6}, we have
	\begin{equation}\label{Eq.wave-next-principal}
		\left|\frac{M^{\flat,*}}{\sqrt{G_{j+1}}}+s\delta_{j+1}J\nu_{j+1}\otimes\nu_{j+1}\right|+\left|\frac{\mathbf g^{\flat,*}}{G_{j+1}}+\nu_{j+1}\right|\leq\frac{\delta_{j+1}^{10}}4 \quad(t\in I_{j+1}).
	\end{equation}
\end{lemma}
\begin{proof}
	By Lemma~\ref{Lem.11.1}(ii),
	\[L_{j+1}\leq3(G_j/G_{j+1})^{1/2}L_j\leq L_j/8.\]
	Consequently, by Lemma \ref{Lem.wave-launch}, we have $I_{j+1}\subset I_j$ and (H3). By (H2), on $I_{j+1}$ at $\xi=0$,
	\[|M_j^\flat|\leq4\sqrt{G_j},\quad |\mathbf g_j|\leq2G_j.\]
	By Lemma \ref{Lem.wave-launch}, $\mathfrak Z(t_+)=0$, $\mathfrak B(t_+)>0$ and $\mathfrak B(t_+)k^\flat(t_+)=-G_{j+1}\nu_{j+1}$. Apply Lemma \ref{Lem.road-after-return} with $(G,\nu,t_0)=(G_{j+1},\nu_{j+1},t_+)$ and $\eta=C(G_j/G_{j+1})^{1/2}$. Lemma \ref{Lem.11.1}(ii) gives $C\eta/\delta_{j+1}^2\leq\delta_{j+1}^{10}/4$. Since $\chi_{j+1}=\psi'(0)=1$ at the marker, \eqref{Eq5.6} gives \eqref{Eq.wave-next-principal}.
\end{proof}

For the degree $m$ in Lemma \ref{Lem.wave-upper-hessian}, we define
\begin{equation}
	\varrho_y:=c\min\{\varrho',\varrho_2,(2m)^{-1},c_*\}. \label{EqGeometry.WaveAuxiliaryRadius}
\end{equation}
The constant $c>0$ is fixed. By \eqref{Eq11.12}, the definition of $\varrho_2$ and the bound $m\leq p^C$,
\begin{equation}
	\log \varrho_y^{-1}\leq \max\{D_j,(j+4)\log2\}+C\log p+C\log(d+3). \label{EqGeometry.WaveRadiusCost}
\end{equation}
By \eqref{Eq.coefficient-radius}, Lemma \ref{Lem.wave-local-cutoff} and \eqref{Eq11.4},
\[\max_{T\in\mathcal C'\cup\{b,c,c_t,c_{tt},q\}}\|T\|_{\mathcal A_{\varrho_y}}\leq p^C, \quad \max_{\phi\in\{\psi,\psi',\Psi\}}\|\phi\|_{A_{\varrho_y}(\T)}\leq2.\]
In \eqref{EqGeometry.LocalProfileProduct} we multiply the geometric coefficients by a fixed cutoff equal to one on $\mathcal D_1$.

For a fixed large exponent $A$, we define
\begin{equation}
	\widetilde P:=p^A(1+\varrho_y^{-1}). \label{EqGeometry.WaveTrialBound}
\end{equation}

For the wave in Proposition \ref{Prop.11.3} we use $(X^*,G_p^*)$ of \eqref{Eq.wave-primary-fields} and define
\begin{align}
	F^*&:=F+c\psi'K\otimes\boldsymbol n,
	&\quad (F^*)^{-1}&=(I-c\psi'\boldsymbol l\otimes\boldsymbol n)F^{-1},
		\notag\\
	M^*&:=M+\psi'c_tK\otimes k,
	&\widetilde\Pi^*&:=\widetilde\Pi+\psi'qk\otimes k,
		\notag\\
	\vartheta^*&:=\vartheta+\epsilon b\psi,
	&g^*&:=g+b\psi'\boldsymbol n,
		\notag\\
	\mathcal U_p^*&:=\mathcal U_p\quad(1\leq p\leq3),
	&Y^*&:=Y+\epsilon\psi cK.
	\label{EqGeometry.WavePrincipalCoefficients}
\end{align}
We set
\[F_t^*:=\partial_tF^*,\quad F_{tt}^*:=\partial_t^2F^*,\quad Y_t^*:=\partial_tY^*,\quad Y_{tt}^*:=\partial_t^2Y^*,\quad X_{tt}^*:=\partial_t^2X^*.\]
For $T\in\mathcal C'$, we use $T^*$ given by \eqref{EqGeometry.WavePrincipalCoefficients} and the time derivative definitions above.

\begin{lemma}\label{Lem.wave-trial}
	If $\mu\widetilde P^C$ is sufficiently small, then the trial satisfies
	\begin{align}
		\|E^a\|_{\mathcal I_{\varrho_y/2}}&\leq\epsilon\mu\widetilde P^C,
			\notag\\
		\sum_{q=0}^2\|\partial_t^q(X^a-X^*)\|_{\mathcal I_{\varrho_y/2}}
			+\|G_p^a-G_p^*\|_{\mathcal I_{\varrho_y/2}}
		&\leq\epsilon\mu\widetilde P^C,
		\label{EqGeometry.WaveTrialErrors}
	\end{align}
	For every $T\in\mathcal C'$ it also satisfies
	\begin{equation}
		\|T^*\|_{\mathcal A_{\varrho_y/2}}\leq p^{C}, \quad \|T^a-T^*\|_{\mathcal A_{\varrho_y/2}} \leq\mu\widetilde P^{C} . \label{EqGeometry.WaveCoefficientSeparation}
	\end{equation}
\end{lemma}
\begin{proof}
	By \eqref{EqGeometry.WaveTrialBound}, $\varrho_y^{-1}\leq\widetilde P$. Since $\|Y_j\|_{L^\infty}\leq1/16$, Proposition \ref{Prop.10.2} applies with $\eta=1/16$. Thus \eqref{Eq10.5}, \eqref{Eq10.6} and \eqref{Eq.local-trial-residual} imply \eqref{EqGeometry.WaveTrialErrors}. For $F^*$ in \eqref{EqGeometry.WavePrincipalCoefficients}, we have
	\[D_yX^*-F^*=\epsilon\psi D_y(cK).\]
	For $T^*$ in \eqref{EqGeometry.WavePrincipalCoefficients}, we apply \eqref{EqGeometry.LocalProfileProduct} to each product with $\psi$ or $\psi'$. When differentiating in time we use
	\[K_t=MK,\quad K_{tt}=-\widetilde\Pi K+\beta_{\rm ray}\mathcal U_1 .\]
	By Proposition \ref{Prop.10.2}, the bounds for the principal fields and the errors in $F,F_t,F_{tt},M,\widetilde\Pi,\mathcal U_p$ hold. In addition, by \eqref{Eq.cofactor-difference},
	\[\|(F^a)^{-1}-(F^*)^{-1}\|_{\mathcal A_{\varrho_y/2}}\leq p^C\|F^a-F^*\|_{\mathcal A_{\varrho_y/2}}\leq\mu\widetilde P^C.\]
	Since $\partial_{\zeta_+}b=0$, in \eqref{Eq8.11} the frequency factor for $\nabla_yb$ is $R$. By \eqref{Eq.wave-label-gradient},
	\[\|g^a-g^*\|_{\mathcal A_{\varrho_y/2}}=\|\epsilon\psi\nabla_yb\|_{\mathcal A_{\varrho_y/2}}\leq C\epsilon R p^C\varrho_y^{-2}\leq\mu\widetilde P^C.\qedhere\]
\end{proof}

We apply \eqref{Eq.wave-gradient-difference} with $P=p_j^C$. By \eqref{Eq.wave-rank-one-gradient}, $H(X)(F^*)^{-T}g^*=\mathbf g+\psi'\mathfrak Bk$; for the velocity correction we take $(F^*,g^*)=(F,g)$.

Choose fixed exponents $A_1,A_2>0$, then $c_1>0$ small, and put
\begin{equation}\label{EqGeometry.WaveNewtonRadius}
	P:=p^{A_1},\quad \varrho_w:=c_1\varrho_yp^{-A_2}.
\end{equation}

\begin{lemma}\label{Lem.wave-newton-data}
	There exist choices of $A_1,A_2,c_1$ in \eqref{EqGeometry.WaveNewtonRadius} such that for $\mu\widetilde P^C$ sufficiently small, $(X^a,G_p^a,\vartheta^+)$ satisfies the hypotheses (i)-(iii) of Proposition \ref{Prop.8.5} with $\varrho_1=\varrho_w$ and $\kappa=1/4$.
\end{lemma}
\begin{proof}
	Choose $A_1$ so that $P/4$ bounds the principal fields in \eqref{EqGeometry.WaveCoefficientSeparation}, the inverse matrix and $U_{j+1}^{\pm1}$. In particular, $P$ depends on $p$ alone.

	We require
	\begin{equation}\label{EqGeometry.WaveCommutatorSmallness}
		\mu\widetilde P^C\leq c
	\end{equation}
	with the exponent sufficiently large. By \eqref{EqGeometry.WaveCoefficientSeparation}, $\max_{T\in\mathcal C}\|T^a\|_{\mathcal A_{\varrho_y/2}}\leq P$ and $\|(F^a)^{-1}\|_{L^\infty}\leq P$. In \eqref{Eq.rev14.working-radius} take $(\varrho_0,\varrho_1)=(\varrho_y/2,\varrho_w)$ and choose $A_2,c_1$ in \eqref{EqGeometry.WaveNewtonRadius} accordingly.
	Also, by \eqref{Eq.wave-principal-upper} and \eqref{EqGeometry.WaveCoefficientSeparation},
	\[\lp(\widetilde\Pi^a)\leq C_b+1/64+2\sum_{i<j}\alpha_i+\alpha_j/2.\]
	Since $X_t^a(0)=v_j\circ X^a(0)$, Lemma \ref{Lem.11.1}(i) bounds the left side of \eqref{Eq6.4} by $1/3$. Take $\kappa=1/4$ in Proposition \ref{Prop.8.5}. Finally, by \eqref{EqGeometry.WaveTrialErrors} and \eqref{EqGeometry.WavePrincipalCoefficients}, $\|X^a-y\|_{L^\infty}\leq\|X_j-y\|_{L^\infty}+\|X^a-X_j\|_{L^\infty}\leq1/16+C\epsilon p^C\leq3/32$ under the smallness condition on $N$ below.
\end{proof}

Let $Q$ be the number in Proposition~\ref{Prop.8.5} for $P,\varrho_w$ and $d+1$ phases, namely
\begin{equation}
	Q:=P^{C_*}\left(\frac{C_*(d+7)}{\varrho_w}\right)^{C_*(d+4)}. \label{EqGeometry.WaveNewtonCost}
\end{equation}
Before choosing $N$, we define
\begin{equation}
	P_j^{(0)} :=C\,p^{A_3}\widetilde P^{A_3}Q^{A_3}, \label{EqGeometry.WaveRawCost}
\end{equation}
where $A_3$ is fixed large enough to absorb the powers in \eqref{EqGeometry.WaveTrialErrors}, \eqref{EqGeometry.WaveCoefficientSeparation}, \eqref{EqGeometry.WaveCommutatorSmallness}, Proposition \ref{Prop.8.5}, \eqref{Eq.wave-gradient-difference}, and the strain estimate. The exponent also absorbs the constants in Lemmas \ref{Lem.wave-principal-bounds}-\ref{Lem.wave-next-comparison}. Since the parent, ray, cutoff and profile are fixed, $P_j^{(0)}$ is independent of $N$.

\begin{lemma}\label{Lem.wave-corrected-bounds}
	If $\mu P_j^{(0)}\leq\omega_{j+1}$, Proposition \ref{Prop.8.5} applies. For each iterate and for the limit $(X_c,G_{p,c},\vartheta_c)$, we have
	\begin{align}\label{Eq.wave-exact-primary}
		&\sum_{q=0}^2\|\partial_t^q(X_c-X^*)\|_{\mathcal I_{\varrho_w/2}}
			+\|G_{p,c}-G_p^*\|_{\mathcal I_{\varrho_w/2}}\leq N^{-1}\mu P_j^{(0)},\\
		\max_{T\in\mathcal C'}\|T_c-T^*\|_{\mathcal A_{\varrho_w/2}}
		&\leq\mu P_j^{(0)}.\label{Eq.wave-exact-coefficients}
	\end{align}
	and
	\begin{equation}\label{Eq.wave-corrected-gradient}
		\bigl\|r(X_c)^{-3}F_c^{-T}g_c-r(X)^{-3}(F^*)^{-T}g^*\bigr\|_{L^\infty(\mathcal D_1)} \leq\mu P_j^{(0)} .
	\end{equation}
\end{lemma}
\begin{proof}
	Suppose that $\mu P_j^{(0)}\leq\omega_{j+1}$. Then the trial smallness condition and \eqref{EqGeometry.WaveCommutatorSmallness} hold. Since $N_*\leq CNp^C$, \eqref{EqGeometry.WaveTrialErrors} yields
	\[N_*\|E^a\|_{\mathcal I_{\varrho_w}} \leq C\mu p^C\widetilde P^C\leq Q^{-C_*}.\]

	Let $(X_c,G_{p,c},\vartheta_c)$ be any Newton iterate or the limit from Proposition \ref{Prop.8.5}. By the sum of the bounds for the Newton increments in \eqref{Eq8.7}, \eqref{Eq8.8}, and the estimates \eqref{EqGeometry.WaveTrialErrors}, \eqref{EqGeometry.WaveCoefficientSeparation},
	\begin{align*}
		&\sum_{q=0}^2\|\partial_t^q(X_c-X^*)\|_{\mathcal I_{\varrho_w/2}}+\|G_{p,c}-G_p^*\|_{\mathcal I_{\varrho_w/2}}\\
		&\leq\epsilon\mu\widetilde P^C+Q^{C_*}\|E^a\|_{\mathcal I_{\varrho_w}}\leq N^{-1}\mu P_j^{(0)},\\
		\max_{T\in\mathcal C'}\|T_c-T^*\|_{\mathcal A_{\varrho_w/2}}&\leq\mu\widetilde P^C+Cp^C Q^{C_*}N_*\|E^a\|_{\mathcal I_{\varrho_w}}\leq\mu P_j^{(0)}.
	\end{align*}
	For the inverse matrix and $M$, apply \eqref{Eq.cofactor-difference}, \eqref{Eq.matrix-quotient-difference} to obtain
	\begin{align*}
		\|F_c^{-1}-(F^*)^{-1}\|_{\mathcal A_{\varrho_w/2}}&\leq p^C\|F_c-F^*\|_{\mathcal A_{\varrho_w/2}},\\
		\|M_c-M^*\|_{\mathcal A_{\varrho_w/2}}&\leq p^C\sum_{q=0}^1\|\partial_t^q(F_c-F^*)\|_{\mathcal A_{\varrho_w/2}}.
	\end{align*}
	Using \eqref{Eq.wave-gradient-difference} and the definition \eqref{EqGeometry.WaveRawCost}, we get \eqref{Eq.wave-corrected-gradient}. By Proposition \ref{Prop.8.5}, $X_{c,t}(0)=v_j\circ X_c(0)$ and $\vartheta_c=\vartheta_j+\epsilon b\psi(z_+)$.
\end{proof}

\begin{proof}[Proof of Proposition \ref{Prop.11.3}]
	Let $(X_c,G_{p,c},\vartheta_c)$ be the trial, a Newton iterate or the limit in Lemma \ref{Lem.wave-corrected-bounds}. By \eqref{Eq.wave-exact-primary} and \eqref{EqGeometry.WavePrincipalCoefficients},
	\begin{align}
		&\sum_{q=0}^2\|\partial_t^q(X_c-X)\|_{L^\infty}
			+\|G_{p,c}-G_p\|_{L^\infty}\notag\\
		&\quad\leq N^{-1}p^C+N^{-1}\mu P_j^{(0)}
			\leq2\omega_{j+1}\leq c_\sharp2^{-j-3}.
			\label{Eq.rev16.wave-primary-margin}
	\end{align}
	For the limit $(X^w,G_p^w,\vartheta^w)$, Lemma \ref{Lem.wave-corrected-bounds} also gives
	\[
		X_t^w(0)=v_j\circ X^w(0),\qquad
		\vartheta^w=\vartheta_j+N^{-1}b\psi_{j+1}(z_+).
	\]
	Together with \eqref{Eq.rev16.wave-primary-margin} and $\supp b\subset\supp\chi_{j+1}$, this proves (i). Assertion (iv) is \eqref{Eq.wave-exact-primary}.

	At the marker on $I_{j+1}$, we write $s:=\sqrt{G_{j+1}}(t-t_{j+1})$ and $(\mathbf g^w)^\flat:=(e_3,e_r(X^w))^T\mathbf g^w$. By \eqref{Eq.wave-next-principal}, \eqref{Eq.wave-exact-coefficients} and \eqref{Eq.wave-corrected-gradient},
	\begin{align*}
		&\left|\frac{(M^w)^\flat}{\sqrt{G_{j+1}}}
			+s\delta_{j+1}J\nu_{j+1}\otimes\nu_{j+1}\right|
			+\left|\frac{(\mathbf g^w)^\flat}{G_{j+1}}+\nu_{j+1}\right|\\
		&\quad\leq\frac{\delta_{j+1}^{10}}4
			+\mu P_j^{(0)}\big(G_{j+1}^{-1/2}+G_{j+1}^{-1}\big)
			\leq\frac{\delta_{j+1}^{10}}2
	\end{align*}
	by $\delta_{j+1}\geq\sigma(2/5)^{j+1}$ and \eqref{Eq.wave-tolerance}. For (iii), it follows from \eqref{Eq.wave-principal-upper} that
	\[\lp(\widetilde\Pi^w)\leq C_b+1/64+2\sum_{i<j}\alpha_i +\alpha_j/4+\mu P_j^{(0)}.\]
	Also, by Lemma \ref{Lem.wave-principal-bounds},
	\begin{align}
		\|M^w\|_{L^\infty}+\|(F^w)^{-T}g^w\|_{L^\infty}
		&\leq C_b'G_j+CG_{j+1}+1\leq C_b'G_{j+1}-1,\notag\\
		\|\widetilde\Pi^w\|_{L^\infty}
		&\leq C_b'G_{j+1}^2/2+1\leq C_b'G_{j+1}^2-1.\label{Eq11.absolute-hessian}
	\end{align}
	By \eqref{Eq.wave-exact-coefficients} and the choice of $P_j^{(0)},\omega_{j+1}$, the coefficient and product errors in (H5) are at most one. Lemma \ref{Lem.wave-principal-bounds} gives $K_{j+1}\leq K_j(1+C_1G_{j+1}/G_j)$ with the same tolerance. On the complement of $\mathcal D_1$ the leading increments vanish. By \eqref{Eq.wave-exact-coefficients} and the choice of $\omega_{j+1}$, the errors in (H5) there are at most $2^{-j-3}$.

	For the trial, all iterates, and the corrected solution, the fields in $\mathcal C'$ have $\mathcal A_{\varrho_w/2}$ norms at most $p^{C_4}$ for a fixed $C_4$. We define the coefficient radius
	\begin{equation}
		\ell_w:=c_2\varrho_w p^{-C_4-2}, \label{EqGeometry.WaveStoredRadius}
	\end{equation}
	For sufficiently small fixed $c_2$, Lemma \ref{Lem.6.5} yields $[T_c]_{\mathcal A_{\ell_w}}\leq(2\ell_w/\varrho_w)p^{C_4}\leq1$ for $T_c\in\mathcal C'$, and $\ell_w$ is smaller than the plateau halfwidth of $\chi_{j+1}$. By \eqref{EqGeometry.WaveRadiusCost},
	\[\log\ell_w^{-1} \leq\max\{D_j,(j+4)\log2\}+C\log p+C\log(d+3).\]
	Here $\ell_w=c_1c_2\varrho_yp^{-A_2-C_4-2}$ by \eqref{EqGeometry.WaveNewtonRadius} and \eqref{EqGeometry.WaveStoredRadius}.

	We also allow a factor $W_j\geq1$ chosen from the parent and the radius \eqref{EqGeometry.WaveStoredRadius}, provided
	\begin{equation}
		\log W_j\leq C(d+3)^C \big(D_j+\log p+j+1+\log(d+3)\big). \label{EqGeometry.WaveExtraAllowance}
	\end{equation}
	We define $P_j:=W_jP_j^{(0)}$ and require $\mu P_j\leq\omega_{j+1}$. For $W_j:=C(1+\ell_w^{-1})$, \eqref{EqGeometry.WaveExtraAllowance} holds. By \eqref{EqGeometry.WaveRadiusCost}, \eqref{EqGeometry.WaveNewtonRadius} and \eqref{EqGeometry.WaveNewtonCost},
	\[\log P_j\leq C(d+3)^C \big(D_j+\log p+j+1+\log(d+3)\big),\]
	which is \eqref{Eq11.8}. All the parameters entering $P_j=W_jP_j^{(0)}$ have been fixed independently of $N$.
\end{proof}

We shall change $v_j$ to $v_{j+1}$ by Lemma \ref{Lem.12.2}. The required bounds for this correction are \eqref{Eq.rev10.velocity-margin} with $j+1$ in place of $j$. The factor $W_j$ includes the trace loss in Lemma \ref{Lem.12.3}(a), whereas restriction cannot increase the $L^\infty$ bounds.

Once (H3) holds for all stages, $t_j$ increases to a limit $T$ and
\begin{equation}\label{Eq.rev16.cascade-tail}
	0<T-t_j
	=\sum_{i=j}^\infty(t_{i+1}-t_i)
	\leq0.7\sum_{i=j}^\infty L_i
	\leq0.7L_j\sum_{r\geq0}8^{-r}
	=\frac45L_j<L_j .
\end{equation}

\section{Construction of the infinite cascade}\label{Sec.sequence}

To construct the sequence in Proposition \ref{Prop.road-sequence}, we need
\[
	X_{j,t}(0)=P_{B_j}u_b\circ X_j(0),\qquad
	f_j:=(P_{B_j}-P_{B_{j-1}})u_b .
\]
The wave preserves the initial velocity $P_{B_{j-1}}u_b$. We first estimate the correction by $f_j$ in Lemma \ref{Lem.12.2}, and then choose $B_j,N_j,d_j$.

\subsection{Changing the initial velocity}\label{Subsec.change-velocity}

Let $(X,G_p,\vartheta)$ solve \eqref{Eq6.2} with $X_t(0)=v\circ X(0)$. Given a perturbation $f$ of the initial velocity, we shall construct $(\widehat X,\widehat G_p,\vartheta)$ satisfying \eqref{Eq6.2} and
\[\widehat X_t(0)=(v+f)\circ\widehat X(0),\quad \widehat X(U)=X(U).\]
We first estimate
\[\Xi:=X(0),\quad Z:=(D_y\Xi)^{-1}(f\circ\Xi),\quad F(0)Z=f\circ\Xi.\]

\begin{lemma}\label{Lem.12.1}
	Fix $0<\ell\leq c_0\varrho_\chi$ and $P\geq2$. Let $\Xi:=y+Y$ be smooth on $\R^3\times\T^j$, with $\Xi(\cdot,\zeta):\R^3\to\R^3$ a diffeomorphism for each $\zeta$. Assume
	\[[Y]_{\mathcal A^\circ_\ell}\leq P,\quad \det D_y\Xi=1,\quad \Xi(Oy,\zeta)=O\Xi(y,\zeta)\quad(O\in\mathcal O).\]
	Let $B\geq1$, $f\in H^4(\R^3;\R^3)$, $f(Ox)=Of(x)$ and $\supp\widehat f\subset\{|\xi|\leq B\}$. Put $\eta:=\|f\|_{H^4}$ and $F_0:=D_y\Xi$. There are constants $c,C>0$, depending only on the fixed cutoffs, such that
	\begin{equation}\label{Eq.rev16.pullback-bound}
		\|f\circ\Xi\|_{\mathcal I_\varrho}\leq C\eta
		\qquad\left(0<\varrho\leq\frac{c\ell}{B(P+2)}\right).
	\end{equation}
	If also $\|F_0^{-1}\|_{\mathcal A_\ell}\leq P$, then $Z:=F_0^{-1}(f\circ\Xi)$ satisfies, at these radii,
	\[
		\|Z\|_{\mathcal I_\varrho}\leq CP\eta,\qquad
		Z(Oy,\zeta)=OZ(y,\zeta),\qquad
		\Div_y Z=(\Div f)\circ\Xi .
	\]
\end{lemma}

\begin{proof}
	By Plancherel's identity and $H^2(\R^3)\hookrightarrow L^\infty(\R^3)$,
	\begin{align*}
		\max_{|\gamma|=p}
			(\|\partial^\gamma f\|_{L^2}+\|\partial^\gamma f\|_{L^\infty})
		&\leq C B^p\|f\|_{H^4}=CB^p\eta,\\
		\|q\circ\Xi\|_{L^2(\mathcal Y)}^2
		&=\int_{\T^j}\int_{\R^3}|q(\Xi(y,\zeta))|^2\dd y\dd\zeta
			=\|q\|_{L^2(\R^3)}^2 .
	\end{align*}
	The second identity uses $\det D_y\Xi=1$ and the normalized phase measure. For $V\ne V_\theta$, the chain rule is
	\[
		V(f\circ\Xi)=\sum_{i=1}^3(V\Xi_i)(\partial_i f)\circ\Xi .
	\]
	Thus Lemma \ref{Lem.7.2} applies with $\theta_{V,\partial_i}=V\Xi_i$. By $V_{(m',V)}\Xi=V_{m'}v+V_{(m',V)}Y$ and Lemma \ref{Lem.7.1}(a),
	\begin{equation}\label{Eq.rev16.pullback-budget}
		\begin{aligned}
			A_\varrho
			&:=\sum_{r\geq1}\frac{\varrho^r}{(r!)^2}
				\max_{\substack{|m|=r\\V_\theta\notin m}}
				\|V_m\Xi\|_{L^\infty}\leq C\varrho+[Y]_{\mathcal A^\circ_\varrho}
				\leq C(P+2)\varrho/\ell .
		\end{aligned}
	\end{equation}
	For $G:=f\circ\Xi$ and $\varrho\leq c\ell/(B(P+2))$, \eqref{Eq7.4} and \eqref{Eq.rev16.pullback-budget} give
	\[
		\sum_{k\geq0}\frac{\varrho^k}{(k!)^2}
			\max_{\substack{|m|=k\\V_\theta\notin m}}
			(\|V_mG\|_{L^2}+\|V_mG\|_{L^\infty})
		\leq C\eta \mathrm e^{CB A_\varrho}\leq C'\eta .
	\]
	Since $V_\theta G=\omega_\theta G$, the commutator argument of Lemma \ref{Lem.6.12}(b) yields
	\begin{align*}
		\|V_mG\|_{L^2}+\|V_mG\|_{L^\infty}
		&\leq C^{k+1}(k!)^2\varrho^{-k}\eta\quad(|m|=k),\\
		\|G\|_{\mathcal I_{\varrho/(2C)}}
		&\leq C\eta\sum_{k\geq0}2^{-k}\leq2C\eta .
	\end{align*}
	Decreasing $c$ by this fixed factor proves \eqref{Eq.rev16.pullback-bound}. By Lemma \ref{Lem.7.1}(c), \eqref{Eq.rev16.pullback-bound} and the Piola identity,
	\begin{align*}
		\|Z\|_{\mathcal I_\varrho}
		&\leq\|F_0^{-1}\|_{\mathcal A^\circ_\varrho}
			\|f\circ\Xi\|_{\mathcal I_\varrho}\leq CP\eta,\\
		\Div_yZ
		&=\Div_y(F_0^{-1}(f\circ\Xi))
			=\tr(F_0^{-1}((\nabla f)\circ\Xi)F_0)
			=(\Div f)\circ\Xi,\\
		Z(Oy,\zeta)
		&=OF_0(y,\zeta)^{-1}O^TOf(\Xi(y,\zeta))
			=OZ(y,\zeta).\qedhere
	\end{align*}
\end{proof}

\begin{lemma}\label{Lem.12.2}
	Let $(X,G_p,\vartheta)$ be an exact $\mathcal O$-equivariant Lagrangian solution on $[0,U]\times\R^3\times\T^j$ with $X_t(0)=v\circ X(0)$ and $\|X-y\|_{L^\infty}\leq1/16$. Suppose \eqref{Eq6.4} holds with $\tau=U$ and $\kappa=\kappa_0>0$. Take a coefficient radius $\ell$ and $P\geq2$ such that
	\[\max\{U,U^{-1},\kappa_0^{-1},\max_{T\in\mathcal C'}\|T\|_{L^\infty}\}\leq P.\]
	Let $f$ be divergence free and $\mathcal O$-equivariant, with $\supp\widehat f\subset\{|\xi|\leq B\}$, $B\geq1$, and $\eta:=\|f\|_{H^4}$. There is a fixed constant $C_0$ such that, with
	\begin{equation}\label{Eq.velocity-radius}
		b:=\frac{\ell}{C_0(1+B)P^{C_0}},\quad Q:=P^{C_0}\left(\frac{C_0(j+6)}b\right)^{C_0(j+3)},\quad R:=3+\sum_i|m_i|,
	\end{equation}
	the condition $RQ^{C_0}\eta\le c$ has the following consequences. There is an exact equivariant Lagrangian solution $(\widehat X,\widehat G_p,\vartheta)$ on the same interval and space such that
	\[\widehat X(U)=X(U),\quad \widehat X_t(0)=(v+f)\circ\widehat X(0).\]
	For $\ell':=b/C_0$, the solution satisfies \eqref{Eq.coefficient-radius} with $\ell=\ell'$ and
	\[\max_{T\in\mathcal C'}\|\widehat T\|_{L^\infty}\leq2P+1.\]
	At the radius $\ell'=b/C_0$, \eqref{Eq6.4} holds with $\kappa=\kappa_0/2$, and
	\begin{align*}
		\sum_{q=0}^2\|\partial_t^q(\widehat X-X)\|_{\mathcal I_{\ell'}}+\|\widehat G_p-G_p\|_{\mathcal I_{\ell'}}&\leq Q^{C_0}\eta,\\
		\sum_{q=0}^2\|\partial_t^q(\widehat F-F)\|_{\mathcal I_{\ell'}}+\|\widehat{\widetilde\Pi}-\widetilde\Pi\|_{\mathcal I_{\ell'}}+\|\widehat M-M\|_{\mathcal I_{\ell'}}&\leq RQ^{C_0}\eta.
	\end{align*}
	In particular, $\log(\ell')^{-1}\leq\log\ell^{-1}+\log(1+B)+C_0\log P+C_0$.
\end{lemma}

\begin{lemma}\label{Lem.velocity-trial}
	Under the hypotheses of Lemma \ref{Lem.12.2}, there exists $(X^a,G_p^a,\vartheta)$ such that $\det F^a=1$, $\Curl_y((F^a)^TG_p^a)=0$ and
	\[X^a(0)=X(0),\quad X_t^a(0)=(v+f)\circ X(0),\quad X^a(U)=X(U).\]
	Its residual $E^a:=X_{tt}^a+G_p^a+\vartheta\mathcal U_1^a$ and increments satisfy
	\begin{equation}\label{Eq.velocity-primary}
		\sum_{q=0}^2\|\partial_t^q(X^a-X)\|_{\mathcal I_{4b}} +\|G_p^a-G_p\|_{\mathcal I_{4b}}+\|E^a\|_{\mathcal I_{4b}}\le P^C\eta .
	\end{equation}
	\begin{equation}\label{Eq.velocity-coefficient-trial}
		\max_{T\in\mathcal C'}\|T^a-T\|_{\mathcal I_{2b}}\leq RP^Cb^{-2}\eta .
	\end{equation}
\end{lemma}
\begin{proof}
	By \eqref{Eq.coefficient-radius} and Lemma \ref{Lem.7.1}(c),
	\[
		\|F(0)^{-1}\|_{\mathcal A_\ell}\leq P+1,\qquad
		[X(0)-y]_{\mathcal A^\circ_\ell}\leq C(P+1).
	\]
	Choose $C_0$ in \eqref{Eq.velocity-radius} so that $16b\leq c\ell/(B(C(P+1)+2))$. Lemma \ref{Lem.12.1} gives
	\[
		\Xi:=X(0),\quad Z:=(D_y\Xi)^{-1}(f\circ\Xi),\qquad
		\Div_yZ=0,\quad \|Z\|_{\mathcal I_{16b}}\leq P^C\eta .
	\]
	Let $\partial_\sigma\Psi_\sigma=Z\circ\Psi_\sigma$, $\Psi_0=\id$, and set
	\[
		\gamma(t):=t(1-t/U),\quad w:=\gamma Z,\quad
		\Phi:=\Psi_{\gamma(t)},\quad
		(X^a,G_p^a):=(X,G_p)\circ\Phi .
	\]
	By Lemma \ref{Lem.8.3} with $G_\pi=0$,
	\[\det F^a=1,\qquad \Curl_y((F^a)^TG_p^a)=0.\]
	Also $\gamma(0)=\gamma(U)=0$ and $\gamma'(0)=1$, so
	\begin{align}
		\Phi(0)&=\Phi(U)=\id,\qquad \Phi_t(0)=Z,\notag\\
		X^a(0)&=\Xi,\qquad X^a(U)=X(U),\notag\\
		X_t^a(0)&=X_t(0)+F(0)Z=(v+f)\circ\Xi .
		\label{Eq.rev16.velocity-trial-endpoints}
	\end{align}
	Since $\sum_{q=0}^2|\gamma^{(q)}|\leq CP$, \eqref{Eq.velocity-radius} and $RQ^{C_0}\eta\leq c$ give
	\[
		R\sum_{q=0}^2\|\partial_t^qw\|_{\mathcal I_{16b}}
		\leq RP^C\eta\leq cb^4 .
	\]
	Apply Lemma \ref{Lem.newton-increments} with $(\varrho,e,N_*)=(16b,b,R)$. Its primary increment bound gives
	\begin{align*}
		&\sum_{q=0}^2\|\partial_t^q(X^a-X)\|_{\mathcal I_{4b}}
			+\|G_p^a-G_p\|_{\mathcal I_{4b}}
			+\|\mathcal U_1^a-\mathcal U_1\|_{\mathcal I_{4b}}
			\leq P^C\eta,\\
		\|E^a\|_{\mathcal I_{4b}}
		&=\|X_{tt}^a-X_{tt}+G_p^a-G_p
			+\vartheta(\mathcal U_1^a-\mathcal U_1)\|_{\mathcal I_{4b}}
			\leq P^C\eta .
	\end{align*}
	This proves \eqref{Eq.velocity-primary}. The coefficient estimate in \eqref{Eq8.13} gives \eqref{Eq.velocity-coefficient-trial} for $F,F_t,F_{tt},\widetilde\Pi,\mathcal U_1,\mathcal U_2,\mathcal U_3$. By \eqref{Eq.cofactor-difference} and \eqref{Eq.matrix-quotient-difference},
	\begin{align*}
		\|(F^a)^{-1}-F^{-1}\|_{\mathcal I_{2b}}
		&\leq P^C\|F^a-F\|_{\mathcal I_{2b}},\\
		\|M^a-M\|_{\mathcal I_{2b}}
		&\leq P^C\sum_{q=0}^1\|\partial_t^q(F^a-F)\|_{\mathcal I_{2b}}
			\leq RP^Cb^{-2}\eta .
	\end{align*}
	Finally, $\vartheta^a=\vartheta$, $g^a=g$, and \eqref{Eq.velocity-primary} bounds the remaining fields. This proves \eqref{Eq.velocity-coefficient-trial}.
\end{proof}

\begin{proof}[Proof of Lemma \ref{Lem.12.2}]
	Let $(X^a,G_p^a,\vartheta)$ be the trial in Lemma \ref{Lem.velocity-trial}. Take the radius $2b$, parameter $CP$ and $\kappa=\kappa_0/4$ in Proposition \ref{Prop.8.5}. By \eqref{Eq.velocity-coefficient-trial}, Lemma \ref{Lem.6.5} and \eqref{Eq.coefficient-radius},
	\[\max_{T\in\mathcal C'}\|T^a\|_{\mathcal A_{2b}}\leq CP,\quad \max_{T\in\mathcal C'}[T^a]_{\mathcal A_{2b}}\leq 2b/\ell+RP^Cb^{-2}\eta.\]
	By \eqref{Eq.mixed-coefficients}, for $C_0$ large in \eqref{Eq.velocity-radius} and $c$ small in $RQ^{C_0}\eta\leq c$,
	\[(2CP)^{C_{\rm lin}}\sum_{q=0}^2[C_q^a]_{\mathcal A_{2b}}\leq (2CP)^{C_{\rm lin}}P^C(2b/\ell+Rb^{-2}\eta)\leq\tfrac18+\tfrac18.\]
	Also, by \eqref{Eq.velocity-coefficient-trial} and the same smallness condition,
	\[U\|M^a(0)-M(0)\|_{L^\infty}+\frac{U^2}{2}\|\widetilde\Pi^a-\widetilde\Pi\|_{L^\infty}\leq\kappa_0/4,\]
	Thus \eqref{Eq6.4} holds for the trial with right side $1-2\kappa$. By $RQ^{C_0}\eta\leq c$,
	\[\|X^a-y\|_{L^\infty}\leq1/16+P^C\eta\leq3/32,\quad R\|E^a\|_{\mathcal I_{2b}}\leq RP^C\eta.\]
	Since $RP^C\eta\leq Q^{-C}$ for the required fixed $C$ in Proposition \ref{Prop.8.5}, the proposition applies. Combining \eqref{Eq8.7}, \eqref{Eq8.8}, \eqref{Eq.cofactor-difference} and \eqref{Eq.matrix-quotient-difference}, for the corrected solution and every intermediate iterate $(X_c,G_{p,c},\vartheta)$ we get
	\begin{align}\label{Eq.velocity-corrected}
		\sum_{q=0}^2\|\partial_t^q(X_c-X^a)\|_{\mathcal I_b}
			+\|G_{p,c}-G_p^a\|_{\mathcal I_b}
		&\leq Q^C\|E^a\|_{\mathcal I_{2b}}\leq Q^C\eta,\notag\\
		\max_{T\in\mathcal C'}\|T_c-T^a\|_{\mathcal I_b}
		&\leq RQ^C\|E^a\|_{\mathcal I_{2b}}\leq RQ^C\eta .
	\end{align}
	Proposition \ref{Prop.8.5} preserves the initial velocity and terminal position in \eqref{Eq.rev16.velocity-trial-endpoints}. By \eqref{Eq.velocity-corrected}, the increase in the left side of \eqref{Eq6.4} from the trial is at most
	\[U\|M_c(0)-M^a(0)\|_{L^\infty}+\frac{U^2}{2}\|\widetilde\Pi_c-\widetilde\Pi^a\|_{L^\infty} \leq (U+U^2/2)RQ^C\eta\leq\kappa_0/4 .\]
	Adding the two increases to $1-\kappa_0$, we obtain $1-\kappa_0/2$ in \eqref{Eq6.4}.

	We define $\ell':=b/C_0$. The initial coefficient radius, \eqref{Eq.velocity-coefficient-trial} and \eqref{Eq.velocity-corrected} yield
	\begin{align*}
		[T_c]_{\mathcal A_{\ell'}}
		&\leq\frac{\ell'}{\ell}[T]_{\mathcal A_\ell}
			+\|T_c-T^a\|_{\mathcal I_b}+\|T^a-T\|_{\mathcal I_b}\\
		&\leq\frac{\ell'}{\ell}+CRQ^C\eta\leq1\quad(T\in\mathcal C').
	\end{align*}
	This is \eqref{Eq.coefficient-radius} at $\ell'$. The bound on $\log(\ell')^{-1}$ follows from \eqref{Eq.velocity-radius}.
\end{proof}

 After constructing $(\widehat X,\widehat G_p,\vartheta)$, we may need to fix the oldest phase offset to zero. To apply Proposition \ref{Prop.11.3} again, we estimate $[\operatorname{Res}_1T]_{\widehat{\mathcal A}_{\widehat b}}$ for $T\in\mathcal C'$. For $j\geq1$, define
\begin{equation}\label{Eq.phase-restriction}
	(\operatorname{Res}_1G)(y,\zeta'):=G(y,0,\zeta'),\quad \zeta':=(\zeta_2,\ldots,\zeta_j),\quad L_1:=1+|m_{1,1}|+|m_{1,2}|.
\end{equation}
 We write $\widehat{\mathcal V}:=\mathcal V_{\rm ax}(m_2,\ldots,m_j)$ for the family in Definition \ref{Def.6.10} with carriers $m_2,\ldots,m_j$. In particular $z_1|_{\zeta_1=0}=m_1\cdot(\alpha(y)-\alpha_0)$.

\begin{lemma}\label{Lem.12.3}
	The restriction has the following properties.
	\begin{enumerate}
		\item[(a)] If $0<b\le1$, $0<\theta<1$, and $\widehat b:=\theta b/L_1$, then
		\[
			\|\operatorname{Res}_1G\|_{\widehat{\mathcal A}^\circ_{\widehat b}}
				\le\|G\|_{\mathcal A^\circ_b},\quad
				[\operatorname{Res}_1G]_{\widehat{\mathcal A}^\circ_{\widehat b}}
				\le\theta[G]_{\mathcal A^\circ_b},
		\]
		\[\|\operatorname{Res}_1G\|_{\widehat{\mathcal I}_{\widehat b}} \le C_\theta(1+b^{-1})\|G\|_{\mathcal I_b}.\]
		The first two inequalities also hold for the covariant word norms of each tensor type occurring in $\mathcal C'$.
		\item[(b)] Restriction commutes with label and time derivatives and with the following pointwise operations:
		\begin{equation}\label{Eq.rev16.restriction-algebra}
			\begin{gathered}
				[\Res_1,\nabla_y]=[\Res_1,\partial_t]=0,\qquad
				\Res_1(GH)=(\Res_1G)(\Res_1H),\\
				\Res_1(A^{-1})=(\Res_1A)^{-1},\qquad
				\Res_1(\det A)=\det(\Res_1A),\\
				\Res_1(\phi(G))=\phi(\Res_1G),
			\end{gathered}
		\end{equation}
		where the operations are defined. In particular, \eqref{Eq6.2}, \eqref{Eq.initial-velocity-condition} and $\mathcal O$-equivariance pass to $(\Res_1X,\Res_1G_p,\Res_1\vartheta)$. No $L^\infty$ bound or left side of \eqref{Eq6.4} increases.
		\item[(c)] Under the hypotheses of Proposition \ref{Prop.6.7}, for $f$ with finite $\mathcal I$ norm,
		\begin{equation}\label{Eq.rev16.restriction-inverse}
			\Res_1(\mathcal R[F,\widetilde\Pi]f)
			=\mathcal R[\Res_1F,\Res_1\widetilde\Pi](\Res_1f).
		\end{equation}
		The corresponding pressure gradient is $\Res_1\nabla_y\pi$.
		\item[(d)] Restriction commutes with the fiberwise flows and with every Newton correction in Proposition \ref{Prop.8.5}. It also commutes with the limit of the Newton sequence.
	\end{enumerate}
\end{lemma}

\begin{proof}
	For $l=1,2$,
	\begin{equation}\label{Eq.restriction-derivative}
		\widehat V_l\Res_1G=\Res_1((V_l+m_{1,l}Z_1)G).
	\end{equation}
	All other generators commute with restriction, with matched phase indices. By \eqref{Eq.restriction-derivative} and $[Z_1,V]=0$,
	\begin{align*}
		\max_{|m|=r}\|\widehat V_m\Res_1G\|_{L^\infty}
		&\leq L_1^r\max_{|m|=r}\|V_mG\|_{L^\infty},\\
		[\Res_1G]_{\widehat{\mathcal A}^\circ_{\widehat b}}
		&\leq\sum_{r\geq1}\frac{(\theta b)^r}{(r!)^2}
			\max_{|m|=r}\sup_t\|V_mG(t)\|_{L^\infty}
			\leq\theta[G]_{\mathcal A^\circ_b}.
	\end{align*}
	Including $r=0$ gives the full $\mathcal A^\circ$ bound. For the covariant norms, use
	\[
		\widehat{\mathcal L}_{V_l}\Res_1
		=\Res_1(\mathcal L_{V_l}+m_{1,l}Z_1)
	\]
	in the same sum.

	Let $\tau_r:=\max_{|m|=r}\sup_t\|V_mG(t)\|_{L^2_{y,\zeta}}$. Lemma \ref{LemA.2}(b), applied in $\zeta_1$ with the other variables in $L^2$, gives
	\[
		\|q|_{\zeta_1=0}\|_{L^2_{y,\zeta'}}
		\leq C(\|q\|_{L^2_{y,\zeta}}+\|Z_1q\|_{L^2_{y,\zeta}}).
	\]
	By \eqref{Eq.restriction-derivative} and \eqref{EqA.2} at radii $\theta b,b$,
	\begin{align}
		&\max_{|m|=r}\sup_t
			\|\widehat V_m\Res_1G(t)\|_{L^2_{y,\zeta'}}
		\leq CL_1^r(\tau_r+\tau_{r+1}),\notag\\
		&\|\Res_1G\|_{\widehat{\mathcal H}^\circ_{\widehat b}}
		\leq C\sum_{r\geq0}\frac{(\theta b)^r}{(r!)^2}
			(\tau_r+\tau_{r+1})\leq C\left(1+\frac4{b(1-\theta)^2}\right)
			\|G\|_{\mathcal H^\circ_b}.
			\label{Eq.rev16.restriction-L2}
	\end{align}
	Adding the $\mathcal A^\circ$ estimate proves (a). Evaluating \eqref{Eq6.2} and \eqref{Eq.initial-velocity-condition} at $\zeta_1=0$ proves (b), by \eqref{Eq.rev16.restriction-algebra}.

	For (c), \eqref{Eq6.11} and \eqref{Eq.rev16.restriction-L2} give
	\[
		\Res_1w\in C_t^2L^2,\qquad \Res_1\nabla_y\pi\in C_tL^2 .
	\]
	With $\widehat L:=L[\Res_1F,\Res_1\widetilde\Pi]$, \eqref{Eq6.1} and \eqref{Eq.rev16.restriction-algebra} imply
	\[
		\begin{gathered}
			\widehat L\Res_1w+\Res_1\nabla_y\pi=\Res_1f,\qquad
			\Div_y\Res_1w=0,\\
			\Curl_y(\Res_1\nabla_y\pi)=0,\qquad
			(\Res_1w)_t(0)=0,\quad\Res_1w(\tau)=0 .
		\end{gathered}
	\]
	Part (b) preserves \eqref{Eq6.4}. Uniqueness in Lemma \ref{Lem.6.1} now proves \eqref{Eq.rev16.restriction-inverse}.

	For the flow, we have
	\[
		\partial_\sigma(\Res_1\Phi_\sigma)
		=(\Res_1w)\circ(\Res_1\Phi_\sigma),\qquad
		\Res_1\Phi_0=\id .
	\]
	By uniqueness, \eqref{Eq.rev16.restriction-inverse} and \eqref{Eq8.2}, each Newton correction commutes with restriction. Let $\Delta_i$ denote the pair of increments in $(X,G_p)$ at step $i$. Taking $b=\varrho_\infty$ in (a) and Lemma \ref{Lem.newton-admissibility}, we get
	\[
		\sum_{i\geq k}\|\Res_1\Delta_i\|_{\widehat{\mathcal I}_{\widehat b}}
		\leq C_\theta(1+b^{-1})\sum_{i\geq k}\|\Delta_i\|_{\mathcal I_b}
		\xrightarrow{k\to\infty}0 .
	\]
	Therefore
	\[
		\Res_1\!\left(\lim_{i\to\infty}(X^{(i)},G_p^{(i)})\right)
		=\lim_{i\to\infty}\Res_1(X^{(i)},G_p^{(i)}).
	\]
	The smallness hypotheses of Proposition \ref{Prop.8.5} are imposed before restriction only.
\end{proof}

\begin{remark}\label{Rmk.12.4}
	Suppose $\chi|_{\{\max_l|\xi_l|\leq h\}}=1$. For $|\beta-\alpha_0|_{\ell^\infty}\leq h/L_1$ and $|z_i|\leq h/L_1$ for $i\geq2$, at $\zeta_1=0$,
	\[|z_1|=|m_1\cdot(\beta-\alpha_0)|\leq(|m_{1,1}|+|m_{1,2}|)h/L_1\leq h,\quad |z_i|\leq h\ (i\geq2).\]
	Hence $\Res_1\chi|_{\{\max_l|\widehat\xi_l|\leq h/L_1\}}=1$, where $\widehat\xi:=(\beta-\alpha_0,z_2,\ldots,z_j)$. Restriction also preserves the support inclusions and \eqref{Eq11.10}. Taking $\theta=1/2$ in Lemma \ref{Lem.12.3}(a), we have $\widehat b=b/(2L_1)$ and $\log\widehat b^{-1}=\log b^{-1}+\log(2L_1)$.
\end{remark}

\subsection{Inductive construction of the exact Lagrangian solutions}\label{Subsec.exact-sequence}

 At step $j$, we first apply Proposition \ref{Prop.11.3} and then Lemma \ref{Lem.12.2} with $f_j:=(P_{B_j}-P_{B_{j-1}})u_b$. We need to choose $N_j,B_j$ and $d_j$ such that
 \[\frac{R_{j-1}P_{j-1}}{N_j}\leq\omega_j,\quad RQ^{C_0}\|f_j\|_{H^4}\leq c,\quad d_j\to\infty.\]
 Here the dependence of $P_{j-1},Q$ on $d_{j-1}$ is given by \eqref{Eq11.8} and \eqref{Eq.velocity-radius}.

Fix an axisymmetric $u_b\in H^\infty_\sigma(\R^3)$ with $u_b^\theta=0$, $\tau>0$ and $\gamma_0\in(0,1]$. We define
\[q:=\frac65,\quad a:=\frac{11}{10}.\]
We define $S_j:=\Lambda q^j$ and $N_j:=\lceil \mathrm e^{S_j}\rceil$. Since $\log G_j=400a^j\log\sigma^{-1}$, $a<q$ implies $\log G_j=o(S_j)$. Since $q<\sqrt{5/3}$, we have $S_j(3/5)^{j/2}\to0$. Choose $s_0\in\mathbb Z_{\geq4}$ at least as large as the Sobolev orders in Lemma \ref{Lem.9.1}. We define
\[C_k:=\max\left\{1,\max_{1\le l\le k} \|u_b\|_{H^{s_0+2l^2}}\right\},\quad k\ge1.\]
We estimate the change in initial velocity between two cutoffs by \eqref{Eq.fourier-tail}.

We fix $\sigma$ so that Lemma \ref{Lem.11.1} and Propositions \ref{Prop.11.2} and \ref{Prop.11.3} apply. Write
\begin{equation}\label{Eq.log-wave-scales}
	H_j:=\log p_j+\log\omega_{j+1}^{-1}+\log\alpha_j^{-1}.
\end{equation}
By \eqref{Eq11.3}, \eqref{Eq.wave-tolerance} and the expression for $p_j$ in Lemma \ref{Lem.11.1}, the sequence $H_j$ is nondecreasing, $H_j\ge(j+8)\log2$, and $1\le H_j\le C_\sigma(j+2)a^j$.

In \eqref{EqGeometry.WaveExtraAllowance}, take $W_j:=C(1+\ell_w^{-1})$ with $\ell_w$ from \eqref{EqGeometry.WaveStoredRadius}. This accounts for the trace of the correction in Lemma \ref{Lem.12.3}(a). Indeed, $\log W_j\leq D_j+C(H_j+1)$ by Proposition \ref{Prop.11.3}(v).

Let $d_*\in\mathbb Z_{\geq1}$ and $k_*\in\mathbb Z_{\geq6}$.

\begin{lemma}\label{Lem.stage-bandwidths}
	Suppose $\log C_{k_*}\leq k_*\Lambda$. There are $k_j\in\mathbb Z_{\geq k_*}$ with $k_0=k_*$, $k_{j+1}-k_j\in\{0,1\}$, $k_j\to\infty$, and $\log C_{k_j}\leq k_jS_j$. For
	\[B_j:=\exp(S_j/k_j),\quad d_j:=\min\{j+1,d_*+\lfloor\log(k_j/k_*)\rfloor\},\]
	we have $B_j\uparrow\infty$, $d_j\to\infty$, $d_{j+1}-d_j\in\{0,1\}$, and $P_{B_j}u_b\to u_b$ in every $H^s$. Also,
	\[\|(P_{B_j}-P_{B_{j-1}})u_b\|_{H^{s_0}}\leq2\mathrm e^{-k_{j-1}S_{j-1}} \quad(j\geq1).\]
\end{lemma}

\begin{proof}
	Given $k_j$, we define $k_{j+1}:=k_j+1$ if
	\[\log C_{k_j+1}\le(k_j+1)S_{j+1},\]
and $k_{j+1}:=k_j$ otherwise. Induction gives $\log C_{k_j}\leq k_jS_j$. If the nondecreasing integer sequence $(k_j)$ were bounded, there would be $k'\geq k_*$ and $j_0$ with $k_j=k'$ for $j\geq j_0$. Since $(k'+1)\Lambda q^{j+1}\to\infty$, $\log C_{k'+1}\leq(k'+1)S_{j+1}$ for sufficiently large $j$. This would give $k_{j+1}=k'+1$, a contradiction. Hence $k_j\to\infty$. Since $k_j>5$ and $k_j\leq k_*+j$,
	\[\frac{S_{j+1}}{k_{j+1}}\geq\frac{qS_j}{k_j+1}>\frac{S_j}{k_j},\quad \frac{S_j}{k_j}\geq\frac{\Lambda q^j}{k_*+j}\to\infty.\]
	By \eqref{Eq.fourier-tail} with $L=2k_j^2$,
	\[\|u_b-P_{B_j}u_b\|_{H^{s_0}} \le C_{k_j}B_j^{-2k_j^2} \le\exp(k_jS_j-2k_jS_j)=\mathrm e^{-k_jS_j}.\]
	By $k_jS_j\geq k_{j-1}S_{j-1}$, we have
	\[\|(P_{B_j}-P_{B_{j-1}})u_b\|_{H^{s_0}}\leq \mathrm e^{-k_jS_j}+\mathrm e^{-k_{j-1}S_{j-1}}\leq2\mathrm e^{-k_{j-1}S_{j-1}}.\]
	By dominated convergence on the Fourier side, $P_{B_j}u_b\to u_b$ in $H^s$ for all $s\geq0$. Since $k_j\to\infty$ and $k_{j+1}-k_j\in\{0,1\}$, we have $d_j\to\infty$ and $d_{j+1}-d_j\in\{0,1\}$.
\end{proof}

We write $f_j:=(P_{B_j}-P_{B_{j-1}})u_b$ for $j\geq1$.

\begin{lemma}\label{Lem.13.1}
	Given $A_\flat\geq1$ and $0<\theta<1$, one can choose $d_*,k_*$ and $\Lambda_0$ in Lemma \ref{Lem.stage-bandwidths} so that the following holds for every $\Lambda\geq\Lambda_0$. Suppose $1\leq H_j\leq A_\flat(j+2)a^j$, $D_j\geq0$, $D_0\leq A_\flat(1+\log B_0)$, and
	\begin{equation}\label{Eq13.1}
		D_j\le D_{j-1}+A_\flat(H_j+1+\log B_j) +\mathbf1_j(A_\flat+S_{j-d_j}+H_{j-d_j}),
	\end{equation}
	where $\mathbf1_j:=\mathbf1_{\{d_{j-1}+1>d_j\}}$ and the last term is omitted if $\mathbf1_j=0$. Then
	\begin{align}
		A_\flat(d_j+4)^{A_\flat}
			(D_j+H_j+H_{j+1}+\log B_{j+1}+j+1)&\leq\theta S_j,\label{Eq13.2}\\
		(d_j+4)^p
			(D_j+H_j+H_{j+1}+\log B_{j+1}+S_jq^{-d_j}+j+1)&=o(S_j)\label{Eq13.3}
	\end{align}
	for every fixed $p\geq0$. The choice also satisfies $k_*\geq4A_\flat$ and
	\begin{equation}\label{Eq.stage-bandwidth-separation}
		k_{j-1}S_{j-1}\geq4A_\flat S_j\quad(j\geq1).
	\end{equation}
\end{lemma}

\begin{proof}
	We will take $k_*\geq4qA_\flat$ and $\log C_{k_*}\leq k_*\Lambda_0$, so \eqref{Eq.stage-bandwidth-separation} follows from $S_j=qS_{j-1}$. Each restriction removes the oldest retained index. Up to stage $j$ the removed indices are $0,\ldots,j-d_j$ if this set is nonempty. Therefore
	\[\sum_{l=0}^{j-d_j}S_l\le6S_jq^{-d_j}.\]
	Summing \eqref{Eq13.1}, and using $H_i\ge1$, we obtain
	\[D_j\le A_\flat(1+\log B_0) +2A_\flat\sum_{i\le j}(H_i+1) +A_\flat\sum_{i\le j}\log B_i +6S_jq^{-d_j}\mathbf1_{\{j\ge d_j\}}.\]
	Using $k_{j-r}\geq\max(k_*,k_j-r)$, we have
	\begin{align*}
		2A_\flat\sum_{i\le j}(H_i+1)&\leq CA_\flat^2(j+2)a^j,\\
		\frac1{S_j}\sum_{i\le j}\log B_i
		&=\sum_{r=0}^j\frac{q^{-r}}{k_{j-r}}
			\leq\frac{2}{k_j}\sum_{r\geq0}q^{-r}
			+\frac1{k_*}\sum_{r>k_j/2}q^{-r}\\
		&\leq6\left(\frac2{k_j}+\frac{q^{-k_j/2}}{k_*}\right).
	\end{align*}
	Also $\log B_{j+1}/S_j=q/k_{j+1}\le q/k_j$. Consequently, with a fixed constant depending polynomially on $A_\flat$, we have
	\begin{align}
		&\frac{D_j+H_j+H_{j+1}+\log B_{j+1}+j+1}{S_j}\notag\\
		&\quad\le
			\frac{CA_\flat^2(j+3)}{\Lambda}(a/q)^j
			+CA_\flat\left(\frac1{k_j}
			+\frac{q^{-k_j/2}}{k_*}
			+\frac{q^{-j}}{k_*}\right)
			+6q^{-d_j}\mathbf1_{\{j\ge d_j\}}.\label{Eq.accumulated-radii}
	\end{align}

	Multiply by $A_\flat(d_j+4)^{A_\flat}$. When $j\ge d_j$, the minimum defining $d_j$ is attained by its second entry, so $d_j\ge d_*$. Choose $d_*$ so that
	\[6A_\flat\sup_{d\ge d_*}(d+4)^{A_\flat}q^{-d}<\theta/3.\]
	For the middle terms use both $d_j\le j+1$ and $d_j\le d_*+\log(k_j/k_*)$. The bounds
	\[\sup_{x\ge1}\frac{(d_*+4+\log x)^{A_\flat}}x<\infty,\quad \sup_{k\ge1}(d_*+4+\log(1+k))^{A_\flat}q^{-k/2}<\infty,\]
	and $\sup_{j\geq0}(j+5)^{A_\flat}q^{-j}<\infty$ imply
	\[CA_\flat^2(d_j+4)^{A_\flat}\left(\frac1{k_j}+\frac{q^{-k_j/2}}{k_*}+\frac{q^{-j}}{k_*}\right)\leq\frac{C_{A_\flat,d_*}}{k_*}.\]
	We take $k_*$ sufficiently large so that $C_{A_\flat,d_*}/k_*<\theta/3$, also preserving the earlier requirement on $k_*$. Finally
	\[\sup_{j\ge0}(j+5)^{A_\flat+1}(a/q)^j<\infty\]
	by $a<q$. We choose $\Lambda_0$ so that
	\[\frac{CA_\flat^3}{\Lambda_0}\sup_{j\geq0}(j+5)^{A_\flat+1}(a/q)^j<\theta/3,\quad \log C_{k_*}\leq k_*\Lambda_0.\]
	Combining the estimates with \eqref{Eq.accumulated-radii}, we obtain \eqref{Eq13.2} for all $j\geq0$.

For fixed $p\geq0$, the bounds $d_j\leq j+1$, $a<q$, $d_j\leq d_*+\log(k_j/k_*)$, and $d_j,k_j\to\infty$ give
\begin{align*}
	(d_j+4)^p((j+3)(a/q)^j+q^{-j})&\to0,\\
	(d_j+4)^p(k_j^{-1}+q^{-k_j/2})+(d_j+4)^pq^{-d_j}&\to0.
\end{align*}
	Applying \eqref{Eq.accumulated-radii} with the preceding bounds yields \eqref{Eq13.3}.
\end{proof}

We use Proposition \ref{Prop.11.2} at $j=0$. For $j\geq1$, the wave, velocity correction and restriction are given by Proposition \ref{Prop.11.3} and Lemmas \ref{Lem.12.2}, \ref{Lem.12.3}, respectively. We shall verify \eqref{Eq13.1} at each step and apply Lemma \ref{Lem.13.1} to $D_j=\log\ell_j^{-1}$.

\begin{proposition}\label{Prop.13.2}
	Fix an axisymmetric $u_b\in H^\infty_\sigma(\R^3)$ without swirl, $\tau>0$ and $0<\gamma_0\leq1$. There are $d_*\in\mathbb Z_{\geq1}$, $k_*\in\mathbb Z_{\geq6}$ and $\Lambda>0$ such that, for
	\[
		N_j:=\lceil \mathrm e^{\Lambda q^j}\rceil,\qquad m_j:=N_jn_j,
		\qquad (d_j,B_j)\text{ as in Lemma \ref{Lem.stage-bandwidths}},
	\]
	there exist exact Lagrangian solutions $(X_j,G_{p,j},\vartheta_j)$ on $[0,U_j]\times\R^3\times\T^{d_j}$ satisfying (H1)-(H5) and the following properties.
	\begin{enumerate}
		\item[(i)] On each fiber,
		\[X_{j,t}(0)=P_{B_j}u_b\circ X_j(0),\quad \|X_j-y\|_{L^\infty}\leq c_\sharp,\quad \|\vartheta_j-\vartheta_{\rm fl}\|_{L^\infty}<\gamma_0^2/2,\]
		and $\supp(\vartheta_j-\vartheta_{\rm fl})\subset\mathcal D_1\times\T^{d_j}$.
		\item[(ii)] There is $0<T<U_0<\tau$ such that $t_j\uparrow T$ and $t_j<T<t_j+L_j\le U_j$.
		\item[(iii)] There exist $\ell_j>0$ satisfying \eqref{Eq.coefficient-radius} at level $j$ and $\chi_j|_{\{\max_l|\xi_l|\leq\ell_j\}}=1$. For $D_j:=\log\ell_j^{-1}$, we have $D_j\geq D_{j-1}$ for $j\geq1$ and \eqref{Eq13.1}, \eqref{Eq13.2}.
		\item[(iv)] On the common phase space and $0\leq t\leq U_j$, we have
		\begin{align}
			&\sum_{q=0}^2
				\|\partial_t^q(X_j-X_{j-1})\|_{L^\infty_{t,\zeta}(L^2_y\cap L^\infty_y)}
				+\|G_{p,j}-G_{p,j-1}\|_{L^\infty_{t,\zeta}(L^2_y\cap L^\infty_y)}\leq c_\sharp 2^{-j-1}.\label{Eq.stage-increments-all}
		\end{align}
		Proposition \ref{Prop.11.3}(iv) holds after restriction at radius $\ell_j$. For $(X_j^w,G_{p,j}^w)$ in Subsection \ref{Subsec.convergence-road}, denote the corresponding coefficients by $T_j^w$. Then
		\[
			\sum_{l=0}^2\|\partial_t^l(X_j-X_j^w)\|_{\mathcal I_{\ell_j}}
				+\|G_{p,j}-G_{p,j}^w\|_{\mathcal I_{\ell_j}}
				+\max_{T\in\mathcal C'}\|T_j-T_j^w\|_{\mathcal I_{\ell_j}}
				\leq \mathrm e^{-k_{j-1}S_{j-1}/2}.
		\]
		The parameters also satisfy
		\begin{equation}\label{Eq.stage-smallness}
			\mu_jP_{j-1}\le N_j^{-1/7}\quad(j\geq1).
		\end{equation}
	\end{enumerate}
\end{proposition}

\begin{lemma}\label{Lem.stage-multipliers}
	Assume \eqref{Eq13.1} through $j-1$ and put $(d,D):=(d_{j-1},D_{j-1})$. For each of $\log P_{j-1}$, $\log Q^{C_0}$, the logarithms of the trace factors in Lemma \ref{Lem.12.3}(a) and $C\log p_j$ in \eqref{Eq.wave-gradient-difference}, we have the upper bound
	\begin{equation}\label{Eq.stage-coefficient-cost}
		C_\#(d+5)^{C_\#} (D+H_{j-1}+H_j+\log B_j+j+1),
	\end{equation}
	with a constant $C_\#\geq2$.
\end{lemma}
\begin{proof}
	By \eqref{Eq11.8} and Proposition \ref{Prop.11.3}(v),
	\[\log P_{j-1}\leq C(d+3)^C(D+H_{j-1}+j+\log(d+3)),\quad \log\ell_w^{-1}\leq D+C(H_{j-1}+1).\]
	In \eqref{Eq.velocity-radius}, take $P\leq p_j^C$ and bandwidth $2B_j$. Then
	\[\log b^{-1}\leq D+C(H_{j-1}+H_j+\log B_j+1),\quad \log Q^{C_0}\leq C(d+5)(\log P+\log b^{-1}+\log(d+6)).\]
	The logarithms of the trace factors are at most $C+\log\ell_w^{-1}$ and $C+\log b^{-1}+\log C_0$, respectively, since $\ell'=b/C_0$. These bounds imply \eqref{Eq.stage-coefficient-cost} with $C_\#$ sufficiently large.
\end{proof}

Choose $A_\flat$ sufficiently large that it bounds all fixed initial constants, $H_j\le A_\flat(j+2)a^j$, and, for $d\in\mathbb Z_{\geq1}$,
\[C_\#(d+5)^{C_\#} \le A_\flat(d+4)^{A_\flat}.\]
 Increase $A_\flat$ to include the sum of the bounds \eqref{Eq.stage-coefficient-cost} for all the multipliers in Lemma \ref{Lem.stage-multipliers}. Applying Lemma \ref{Lem.13.1} with $\theta=1/100$ then gives a bound $\theta S_{j-1}$ for the sum of their logarithms, by \eqref{Eq13.2} at $j-1$.

We use the following condition in the induction at stage $j$.
\begin{equation}\label{Eq13.floor-amplitude}
	\|\vartheta_j-\vartheta_{\rm fl}\|_{L^\infty} \leq \frac{\gamma_0^2}{8}+\sum_{i=1}^j \mathrm e^{-S_i/2} <\frac{3\gamma_0^2}{8}, \quad \supp(\vartheta_j-\vartheta_{\rm fl}) \subset (\supp\chi_0)\times\T^{d_j}.
\end{equation}
The first stage satisfies these bounds.

\begin{lemma}\label{Lem.stage-wave}
	If stage $j-1$ satisfies (H1)--(H5), \eqref{Eq13.1} and \eqref{Eq13.floor-amplitude}, the wave at frequency $N_j$ exists by Proposition \ref{Prop.11.3}. It satisfies \eqref{Eq.stage-smallness} and  $\log\ell_w^{-1}\leq D_{j-1}+C(H_{j-1}+1)$.
\end{lemma}
\begin{proof}
	For $i\geq1$, $n_i=(F_{i-1}^\flat(t_{i-1},y_0,0))^Te_1$; by \eqref{Eq11.6}, $|n_i|\leq p_i$, including $i=0$. Since $S_{j-1}-S_i\geq(j-1-i)(q-1)\Lambda$ and $N_i=\lceil \mathrm e^{S_i}\rceil$,
	\[\sum_{i=0}^{j-1}N_i\leq 2\mathrm e^{S_{j-1}}\sum_{l\geq0}\mathrm e^{-l(q-1)\Lambda}\leq C\mathrm e^{S_{j-1}}.\]
	Thus $R_{j-1}\leq3+\mathrm e^{H_{j-1}}\sum_{i=0}^{j-1}N_i\leq C\mathrm e^{S_{j-1}+H_{j-1}}$. Since $S_{j-1}=(5/6)S_j$,
	\begin{equation}\label{Eq.stage-mu}
		\begin{gathered}\log R_{j-1}\leq S_{j-1}+H_{j-1}+C,\\ \mu_j:=R_{j-1}/N_j,\quad \log\mu_j\leq-S_j/6+H_{j-1}+C.\end{gathered}
	\end{equation}
	By \eqref{Eq11.8} and \eqref{Eq13.2}, $\log P_{j-1}\leq\theta S_{j-1}$. Using $H_{j-1}\leq\theta S_{j-1}$, we obtain for sufficiently large $\Lambda$
	\[\log(\mu_jP_{j-1})\leq-S_j/6+2\theta S_{j-1}+C\leq-(1/6-2\theta)S_j\leq-\log N_j/7,\]
	where $1/6-2\theta>1/7$ and $\log N_j=S_j+O(\mathrm e^{-S_j})$. Also $\log\omega_j^{-1}\leq H_{j-1}\leq\theta S_{j-1}\leq\log N_j/7$. Hence $\mu_jP_{j-1}\leq N_j^{-1/7}\leq\omega_j$. We apply Proposition \ref{Prop.11.3} with frequency $N_j$ and $v_{j-1}=P_{B_{j-1}}u_b$. The radius $\ell_w$ in \eqref{EqGeometry.WaveStoredRadius} satisfies
	\[\log\ell_w^{-1}\le D_{j-1}+C(H_{j-1}+1).\]
	Here the maximum in Proposition~\ref{Prop.11.3}(v) is covered by $H_{j-1}\ge(j+3)\log2$.
\end{proof}

\begin{lemma}\label{Lem.stage-velocity}
	Let the wave in Lemma \ref{Lem.stage-wave} have fields $X^w,G_p^w$ and coefficients $T^w$. Lemma \ref{Lem.12.2} yields a Lagrangian solution with $\widehat X_t(0)=(P_{B_j}u_b)\circ\widehat X(0)$ and
	\begin{align}\label{Eq.stage-increment-velocity}
		&\sum_{q=0}^2\|\partial_t^q(\widehat X-X^w)\|_{\mathcal I_{\ell'}}
			+\|\widehat G_p-G_p^w\|_{\mathcal I_{\ell'}}
			+\max_{T\in\mathcal C'}\|\widehat T-T^w\|_{\mathcal I_{\ell'}}\leq \mathrm e^{-k_{j-1}S_{j-1}/2},\\
		&\qquad\qquad\|\widehat{\mathbf g}-\mathbf g^w\|_{L^\infty(\mathcal D_1)}
		\leq \mathrm e^{-k_{j-1}S_{j-1}/2}.\notag
	\end{align}
\end{lemma}
\begin{proof}
	We apply Lemma \ref{Lem.12.2} with $f=f_j$ to the solution in Lemma \ref{Lem.stage-wave}. Here $\Div f_j=0$, $f_j(Ox)=Of_j(x)$ and $\supp\widehat f_j\subset\{|\xi|\leq2B_j\}$. By Lemma \ref{Lem.stage-bandwidths}, $\eta_j:=\|f_j\|_{H^{s_0}}\leq2\mathrm e^{-k_{j-1}S_{j-1}}$, and $\log R\leq S_j+H_j+C$. By the choice of $A_\flat$ in Lemma \ref{Lem.stage-multipliers}, the full multiplier including $Q^{C_0}$, the $M$ and gradient factors, and a possible trace is at most $\mathrm e^{\theta S_{j-1}}$. Thus
	\begin{equation}\label{Eq.stage-velocity-correction}
		R\eta_j\mathrm e^{\theta S_{j-1}}\leq 2\exp\{2S_j-k_{j-1}S_{j-1}\} \le \mathrm e^{-k_{j-1}S_{j-1}/2}.
	\end{equation}
	The last inequality follows from \eqref{Eq.stage-bandwidth-separation}, with $A_\flat\ge2$, after increasing $\Lambda$ to absorb $\log2$.

	By \eqref{Eq.velocity-primary}, \eqref{Eq.velocity-corrected} and \eqref{Eq.wave-gradient-difference} with $(X,F^*,g^*)=(X^w,F^w,g^w)$, the following estimates hold, with the multiplier for subsequent restriction included:
	\begin{align*}
		&\sum_{q=0}^2\|\partial_t^q(\widehat X-X^w)\|_{\mathcal I_{\ell'}}+\|\widehat G_p-G_p^w\|_{\mathcal I_{\ell'}}+\max_{T\in\mathcal C'}\|\widehat T-T^w\|_{\mathcal I_{\ell'}}\leq R\eta_j\mathrm e^{\theta S_{j-1}},\\
		&\|\widehat{\mathbf g}-\mathbf g^w\|_{L^\infty(\mathcal D_1)}\leq R\eta_j\mathrm e^{\theta S_{j-1}}.
	\end{align*}
	This proves \eqref{Eq.stage-increment-velocity} by \eqref{Eq.stage-velocity-correction}. Since $k_{j-1}S_{j-1}\geq4A_\flat S_j$ by \eqref{Eq.stage-bandwidth-separation}, and for any fixed $C>0$ we may ensure $2A_\flat S_j\geq CH_j$ by \eqref{Eq13.2} and the choice of parameters, we have
	\begin{equation}\label{Eq.rev10.velocity-margin}
		\mathrm e^{-k_{j-1}S_{j-1}/2}\leq \mathrm e^{-CH_j}\leq\min\{\alpha_{j-1},\delta_j^{10}/4,c_\sharp2^{-j-2},1,2^{-j-2}\}.
	\end{equation}
	The initial condition in (H1) follows from Lemma \ref{Lem.12.2} with $f=(P_{B_j}-P_{B_{j-1}})u_b$, and $\|\nabla P_{B_j}u_b\|_{L^\infty}\leq C_b$.
\end{proof}

\begin{lemma}\label{Lem.stage-acceptance}
	Under the hypotheses of Lemma \ref{Lem.stage-wave} at stage $j-1$, define $(X_j,G_{p,j},\vartheta_j)$ by restricting the solution of Lemma \ref{Lem.stage-velocity} to the $d_j$ retained offsets. Then (H1)-(H5), \eqref{Eq13.1} and \eqref{Eq13.floor-amplitude} hold at stage $j$.
\end{lemma}
\begin{proof}
	The velocity correction leaves $\vartheta$ unchanged. By \eqref{Eq10.3}, Lemma \ref{Lem.wave-local-cutoff} and \eqref{Eq.rev16.profile-fourier}, on the common phase space,
	\begin{align}
		\vartheta_j-\vartheta_{j-1}
		&=N_j^{-1}b_j\psi_j(z_j),\qquad
			\supp b_j\subset\supp\chi_j\subset\{\chi_{j-1}=1\},\notag\\
		\|\vartheta_j-\vartheta_{j-1}\|_{L^\infty}
		&\leq N_j^{-1}p_{j-1}^C\leq \mathrm e^{-S_j/2}.
			\label{Eq.rev16.accepted-scalar}
	\end{align}
	Summing \eqref{Eq.rev16.accepted-scalar} and using \eqref{Eq.rev16.seed-floor} gives \eqref{Eq13.floor-amplitude} and the scalar bound in (H1).

	By Lemma \ref{Lem.12.2} and Proposition \ref{Prop.11.3}(v),
	\[\log(\ell')^{-1}\leq D_{j-1}+A_\flat(H_j+1+\log B_j).\]
	When $d_{j-1}+1>d_j$, we restrict $\zeta_{j-d_j}=0$ and have
	\[\log L_1\leq S_{j-d_j}+H_{j-d_j}+C.\]
	Choose
	\[
		\ell_j:=\begin{cases}
			\ell'/(2L_1),&d_{j-1}+1>d_j,\\
			\ell',&d_{j-1}+1=d_j.
		\end{cases}
	\]
	By Lemma \ref{Lem.12.3}(a) and Remark \ref{Rmk.12.4},
	\[
		\max_{T\in\mathcal C'}[T_j]_{\mathcal A_{\ell_j}}\leq1,\qquad
		\chi_j|_{\{\max_l|\xi_l|\leq\ell_j\}}=1,\qquad
		\ell_j\leq\ell'\leq\ell_w\leq\ell_{j-1}.
	\]
	In particular $D_j\geq D_{j-1}$, and
	\[
		D_j\leq D_{j-1}+A_\flat(H_j+1+\log B_j)
			+\mathbf1_j(A_\flat+S_{j-d_j}+H_{j-d_j}),
	\]
	with the last term omitted when $\mathbf1_j=0$. This proves \eqref{Eq13.1}; Lemma \ref{Lem.13.1} then gives \eqref{Eq13.2} at stage $j$.

	For the remaining bounds, Proposition \ref{Prop.11.3} and \eqref{Eq.rev10.velocity-margin} give
	\begin{align*}
		\|X_j-y\|_{L^\infty}
		&\leq c_\sharp(1-2^{-j})+2c_\sharp2^{-j-2}
			=c_\sharp(1-2^{-j-1}),\\
		\sup_{t,y,\zeta}\lp(\widetilde\Pi_j)
		&\leq C_b+\frac1{64}+2\sum_{i<j-1}\alpha_i
			+\alpha_{j-1}+\alpha_{j-1}
			=C_b+\frac1{64}+2\sum_{i<j}\alpha_i .
	\end{align*}
	The other bounds in (H1)-(H5) follow from the corresponding margins in \eqref{Eq.rev10.velocity-margin}. Lemma \ref{Lem.12.3}(b) preserves these bounds, \eqref{Eq6.2} and \eqref{Eq.initial-velocity-condition}.
\end{proof}

\begin{lemma}\label{Lem.stage-increment}
	The solutions constructed in Lemma \ref{Lem.stage-acceptance} satisfy the increment estimates in Proposition \ref{Prop.13.2}(iv).
\end{lemma}
\begin{proof}
	For $f\in\{\partial_t^q(X_j^*-X_{j-1})\ (0\leq q\leq2),G_{p,j}^*-G_{p,j-1}\}$, Proposition \ref{Prop.11.3}(iv) yields $\supp f\subset\mathcal D_1\times\T^{d_j}$ after restriction. Hence
	\[\sup_\zeta\|f(\cdot,\zeta)\|_{L^2_y}\leq|\mathcal D_1|^{1/2}\|f\|_{L^\infty}.\]
	By Lemma \ref{Lem.12.3}(a), for an incoming radius $b$ we have $\|\Res_1 f\|_{\widehat{\mathcal A}^\circ_{b/(2L_1)}}\leq\|f\|_{\mathcal A^\circ_b}$. For the differences in \eqref{Eq.wave-exact-primary} and \eqref{Eq.stage-increment-velocity}, the restriction factor $C(1+\ell_w^{-1})$ in Lemma \ref{Lem.12.3}(a) is included in $P_{j-1}$ and \eqref{Eq.stage-coefficient-cost}, respectively (with the incoming radius of each restriction).

	By Lemma \ref{LemA.2} and \eqref{Eq13.2}, at the restricted radius,
	\[\sup_\zeta\|G(\cdot,\zeta)\|_{L^2_y}\leq(Cd_j/\ell_j)^{2d_j}\|G\|_{\mathcal I_{\ell_j}}\leq \mathrm e^{\theta S_j}\|G\|_{\mathcal I_{\ell_j}}.\]
	Using Proposition \ref{Prop.11.3}(iv), \eqref{Eq.stage-smallness} and \eqref{Eq.stage-increment-velocity} for the principal increment, the wave error and the change of initial velocity, respectively, we obtain after restriction
	\begin{align*}
	&\sum_{q=0}^2\|\partial_t^q(X_j-X_{j-1})\|_{L^\infty_{t,\zeta}(L^2_y\cap L^\infty_y)}+\|G_{p,j}-G_{p,j-1}\|_{L^\infty_{t,\zeta}(L^2_y\cap L^\infty_y)}\\
	&\quad\leq C N_j^{-1}p_{j-1}^C+C \mathrm e^{\theta S_j}N_j^{-1-1/7}+C \mathrm e^{\theta S_j-k_{j-1}S_{j-1}/2}\leq c_\sharp2^{-j-1},
	\end{align*}
	for $\Lambda$ sufficiently large, since $\log p_{j-1}\leq H_{j-1}$ and \eqref{Eq13.2}, \eqref{Eq.stage-bandwidth-separation} hold. This proves \eqref{Eq.stage-increments-all}.
\end{proof}

\begin{proof}[Proof of Proposition \ref{Prop.13.2}]
	At stage zero, $B_0=\mathrm e^{\Lambda/k_*}$. Since $k_*>4C_\sigma$, choose $\Lambda$ large enough that
	\begin{equation}\label{Eq.rev16.seed-frequency-choice}
		\begin{gathered}
			\log C_\sigma+C_\sigma\Lambda/k_*
				\leq\log C_\sigma+\Lambda/4\leq\Lambda,\quad
			\log\frac{512G_0\|\psi_0\|_{L^\infty}}{\gamma_0^2}\leq\Lambda .
		\end{gathered}
	\end{equation}
	All quantities except $\Lambda$ in these conditions have already been fixed. Since $q^j\geq1+j(q-1)$, we can also require
	\[
		\sum_{j\geq1}\mathrm e^{-S_j/2}
		\leq\frac{\mathrm e^{-q\Lambda/2}}{1-\mathrm e^{-(q-1)\Lambda/2}}
		<\frac{\gamma_0^2}{4}.
	\]
	By \eqref{Eq.rev16.seed-frequency-choice}, Proposition \ref{Prop.11.2} applies and gives the first stage with
	\[
		X_{0,t}(0)=P_{B_0}u_b\circ X_0(0),\qquad
		\|\vartheta_0-\vartheta_{\rm fl}\|_{L^\infty}\leq\gamma_0^2/8 .
	\]
	The radius $\ell_0$ lies below the plateau halfwidth of $\chi_0$, and \eqref{Eq.rev16.seed-radius} gives $D_0\leq C_\sigma(1+\log B_0)$.

	Lemma \ref{Lem.stage-acceptance} proves (i) and (iii) by induction, and Lemma \ref{Lem.stage-increment} proves (iv). Finally, (H3) and \eqref{Eq.rev16.cascade-tail} give
	\[
		t_j\uparrow T,\qquad 0<T-t_j<L_j,\qquad
		0<T<U_0<\tau ,
	\]
	which proves (ii).
\end{proof}

Since $k_j\to\infty$, \eqref{Eq.stage-velocity-correction} is $O(N_j^{-K})$ for every fixed $K$. Indeed,
\[\mathrm e^{-k_{j-1}S_{j-1}/2}=N_j^{-5k_{j-1}/12+o(1)} .\]
By \eqref{Eq13.3}, for fixed $p\geq0$,
\[\exp\!\left((d_j+4)^p(D_j+H_j+H_{j+1}+\log B_{j+1}+S_jq^{-d_j}+j+1)\right) =N_j^{o(1)}.\]
It follows from the upper bound in \eqref{Eq.stage-mu} that $\log R_{j-1}\leq S_{j-1}+o(S_j)$. Since the last angle is retained and $|n_{j-1}|\geq p_{j-1}^{-C}$ by \eqref{Eq11.6} and the formula for $n_{j-1}$, $R_{j-1}\geq N_{j-1}p_{j-1}^{-C}$. Hence
\begin{equation}\label{Eq.stage-mu-asymptotic}
	\log R_{j-1}=S_{j-1}+o(S_j),\quad \log\mu_j=-\tfrac16 S_j+o(S_j).
\end{equation}

\begin{proof}[Proof of Proposition~\ref{Prop.road-sequence}]
	For (i) and (ii) use Proposition \ref{Prop.13.2}\textup{(i), (ii)}, \eqref{Eq13.floor-amplitude}, and the bounds on $t_{j+1}-t_j$ and $\delta_{j+1}$ in Lemma \ref{Lem.wave-launch}. For (iii), with $H_*:=C_b+1/64+2\sum_{i\geq0}\alpha_i$, \eqref{Eq11.5} and Lemma \ref{Lem.11.1}\textup{(i)} yield
	\[\lp(\widetilde\Pi_j)\leq H_*,\quad U_0C_b+\tfrac12U_0^2H_*\leq\tfrac13 .\]
	By (H1), $\|X_{j,t}\|_{L^\infty}\leq2C_b$ and $\|M_j(0)\|_{L^\infty}\leq C_b$.

	At $t=t_j$, it follows from (H2) that $|\mathbf g_j(t_j,y_0)|\geq(1-\delta_j^{10})G_j$. For $i>j$, write $\mathfrak B_i,k^{(i)}$ for the fields $\mathfrak B,k$ in \eqref{Eq10.1}--\eqref{Eq10.2} for wave $i$. Since $\psi'=1$ at $(y_0,0)$, by \eqref{Eq10.8}, the leading term of $\mathbf g_i-\mathbf g_{i-1}$ there is $\mathfrak B_i k^{(i)}$. As $t_j\leq t_{i-1}$, it follows from \eqref{Eq11.wave-before-peak} that
	\[|\mathfrak B_i k^{(i)}|(t_j,y_0)\leq CG_i \mathrm e^{-c/\sqrt{\delta_{i-1}}}\leq 2^{-i}\]
	by Lemma \ref{Lem.11.1}(iii), increasing the fixed exponent of $p_{i-1}$ to bound $CG_i$ if needed. Define
	\[\mathbf g_i^w:=r(X_i^w)^{-3}(D_yX_i^w)^{-T}\nabla_y\vartheta_i,\]
	where $X_i^w$ is defined in Subsection \ref{Subsec.convergence-road}. By \eqref{Eq.wave-corrected-gradient}, \eqref{Eq.stage-velocity-correction} and \eqref{Eq.log-wave-scales}, at $(t_j,y_0,0)$,
	\begin{align*}
		|\mathbf g_i-\mathbf g_{i-1}|&\leq |\mathbf g_i-\mathbf g_i^w|+|\mathbf g_i^w-\mathbf g_{i-1}-\mathfrak B_i k^{(i)}|+|\mathfrak B_i k^{(i)}|\\
		&\leq \mathrm e^{-k_{i-1}S_{i-1}/2}+\mu_iP_{i-1}+2^{-i}\leq2\omega_i+2^{-i}.
	\end{align*}
	By \eqref{Eq.wave-tolerance}, $\sum_{i>j}|\mathbf g_i(t_j,y_0)-\mathbf g_{i-1}(t_j,y_0)|\leq1+C\sigma^{20}\leq2$, which is \eqref{Eq.road-peak-errors}.
\end{proof}

\section{High-order expansions in the phase variables}\label{Sec.expansion}

By \eqref{Eq10.5}, \eqref{Eq8.11} and \eqref{Eq.stage-mu-asymptotic},
\[\|D_y^s(X^a-X-\epsilon_h\psi cK)\|_{\mathcal I}\leq N_h^{s-7/6+o(1)}.\]
For $s\geq2$, we prove \eqref{Eq.road-summability} by the phase decomposition of Subsection \ref{Subsec.convergence-road}.

\subsection{Time weights}\label{Subsec.weights}

Fix $m\in\mathbb Z_{\geq0}$. By Lemma \ref{Lem.stage-bandwidths}, for large $J$ we have
\[h_0:=J-m,\quad \nu:=d_J,\quad \mathcal Y:=\R^3\times\T^\nu,\qquad d_{h_0-1}>m+2.\]
Apply \eqref{Eq.phase-restriction} to retain the offsets of stage $J$, and extend every level-$h$ field by $\partial_{\zeta_i}G_h=0$ for $i>h$. For the Newton iterates use the radius $\varrho_\infty$ of \eqref{Eq.mixed-tail}. Lemma \ref{Lem.12.3}(c), (d) commutes restriction with the inverse and the iteration; Remark \ref{Rmk.7.6} gives the corresponding assertion for extension.

At level $h$, we define
\[z_h:=\zeta_h+N_hn_h\cdot(\alpha(y)-\alpha_0),\quad \boldsymbol n_h:=\nabla_y(n_h\cdot\alpha(y)),\quad \epsilon_h:=N_h^{-1},\quad \mu_h:=R_{h-1}/N_h .\]
 Here $R_{h-1}:=3+\sum_{i=h-d_{h-1}}^{h-1}|m_i|$ before any further restriction. We use $\chi_h$ for the cutoff of wave $h$ on the common space, with $\partial_{\zeta_l}\chi_h=0$ for $l\geq h$ and $\chi_h(Oy,\zeta)=\chi_h(y,\zeta)$. By Proposition \ref{Prop.11.3},
\[\supp\chi_l\subset\supp\chi_h\subset\mathcal D_1\times\T^\nu \quad(l>h).\]
We write $\partial_z:=\partial_{\zeta_h}$, $P_{\rm av}^hf:=\int_\T f\dd\zeta_h$, and $\mathcal J_h:=\{i\leq h:\zeta_i\text{ is a phase offset on }\mathcal Y\}$. A field at level $h$ is independent of $\zeta_l$ for $l>h$. Since all angles with indices in $\mathcal J_h\setminus\{h\}$ were retained when adding wave $h$, we have
\begin{equation}\label{Eq.window-carrier-sum}
	N_*^{(h)}:=3+\sum_{i\in\mathcal J_h}|m_i|\leq R_{h-1}+N_h|n_h|.
\end{equation}
The same bound applies to the ordinary inverse terms by Remark~\ref{Rmk.7.6}.

Fix a finite $q_{\max}$. For $h_0-1\leq h\leq J$, choose $L_J\geq1$ bounding the logarithms of the reciprocal radii, the unweighted norms of the members of $\mathcal C'$, $\mathcal U_a$ ($1\leq a\leq q_{\max}+1$), the ray fields and the profiles, and the logarithms of $|n_h|^{\pm1}$, $\kappa^{-1}$ and $t_1^{-1}$. Since $0<t_1\leq\tau\leq U_h\leq U_0<1$, this also bounds the mixed-inverse time factors uniformly. For $t_1\leq\tau\leq U_h$, the coercivity condition \eqref{Eq6.4} follows from (H1), (H4) and Lemma \ref{Lem.11.1} for the accepted solutions, Lemma \ref{Lem.wave-newton-data} for the trial and Proposition \ref{Prop.8.5} for the Newton iterates and the corrected wave.

For two maps $X,\widehat X$, put
\[X_\lambda:=(1-\lambda)X+\lambda\widehat X,\quad D:=\max\{\|X-y\|_{\mathcal A^\circ_\varrho},\|\widehat X-y\|_{\mathcal A^\circ_\varrho}\}.\]
If $\max\{\|X-y\|_{L^\infty},\|\widehat X-y\|_{L^\infty}\}\leq c_\sharp$, then for $0\leq\lambda\leq1$,
\[\|X_\lambda-y\|_{L^\infty}\leq c_\sharp,\qquad [X_\lambda-y]_{\mathcal A^\circ_{\varrho/(1+D)}}\leq\frac{D}{1+D}\leq1.\]
Thus Lemma \ref{Lem.8.2} gives, for each fixed $p\geq1$,
\begin{equation}\label{Eq.expansion-interpolated-force}
\begin{aligned}
\sup_{0\leq\lambda\leq1}\|(\nabla^pU^\sharp)(X_\lambda)\|_{\mathcal A^\circ_{\varrho_*}}&\leq C_p,\qquad \varrho_*:=\frac{c\varrho}{1+D},\\
\log\varrho_*^{-1}&=\log\varrho^{-1}+\log(1+D)+\log c^{-1}.
\end{aligned}
\end{equation}
Here $D$ is bounded by \eqref{Eq.coefficient-radius} for accepted solutions and by \eqref{Eq.wave-exact-coefficients} at $\varrho_w/2$ for trial and corrected fields. There are at most $m+1$ further restrictions for $h_0\leq h\leq J$. At an incoming radius $b$, the radius after one restriction is $b/(2L_1)$ and the trace factor is $C(1+b^{-1})$, by Lemma \ref{Lem.12.3}(a) with $\theta=1/2$. In particular
\[\log(2L_1)\leq S_Jq^{-d_J}+H_J+C,\quad \log(C(1+b^{-1}))\leq C+\log b^{-1}.\]
The trace factors from Lemma \ref{LemA.2} are at most $\exp(C\nu^C(1+\log b^{-1}))$. By \eqref{Eq13.3}, $L_J$ can be chosen so that
\begin{equation}\label{Eq14.1}
	\nu^p L_J=o(\log N_J)\quad(J\to\infty) \quad\text{for every fixed }p\geq0 .
\end{equation}
We use bounds $P\geq2$ and radii $0<\varrho\leq1$ satisfying
\begin{equation}\label{Eq.expansion-scales}
	\log P+\log \varrho^{-1}\leq C\nu^C(L_J+1)
\end{equation}
for a fixed $C$ independent of $J$. In the estimates below, $P$ may increase and $\varrho$ may decrease subject to \eqref{Eq.expansion-scales}. By \eqref{Eq14.1}, $P,\varrho^{-1}=N_J^{o(1)}$. The factors in \eqref{Eq8.6}, \eqref{Eq6.11} and \eqref{Eq6.12} also satisfy \eqref{Eq.expansion-scales}.

By \eqref{Eq.stage-mu-asymptotic}, $\log R_{h-1}=S_{h-1}+o(S_J)$ uniformly for $h_0\leq h\leq J$. In particular, with $q=6/5$,
\[\log\mu_h=\left(-\tfrac16q^{-(J-h)}+o(1)\right)\log N_J .\]
Fix $0<\eta<q^{-m}/12$. Then for $h_0\leq h\leq J$ and for any fixed $C$ in \eqref{Eq.expansion-scales}, as $J$ increases,
\begin{equation}\label{Eq14.2}
	\mu_h\le N_J^{-2\eta},\quad \mu_hP\le N_J^{-\eta}.
\end{equation}
Also $\mu_h\ge N_J^{-1}$ for large $J$, since $R_{h-1}\ge1$ and $N_h\le N_J$.

Define $d_h^\circ(t):=(|K|B_1)(t,y_0,0)$ for the ray of wave $h$ in the solution at level $h-1$. Let $c_1:=c/2$, where $c$ is the constant in \eqref{Eq4.6}, and set
\begin{equation}\label{Eq14.3}
	w_h(t):=\mathrm e^{-c_1/\sqrt{\delta_{h-1}}} +\min\{1,d_h^\circ(t)/d_h^\circ(t_h)\}, \quad 0\le t\le U_h.
\end{equation}

The order-$k$ estimate in the proof of Lemma \ref{Lem.12.3}(a) also holds for relative derivatives: for $G>0$ and $G_*\in\{G,G_t\}$,
\[\max_{|m|=k}\sup_{t,\xi}\frac{|\widehat V_m\Res_1G_*|}{\Res_1G}\leq L_1^k\max_{|m|=k}\sup_{t,\xi}\frac{|V_mG_*|}{G}.\]
Summing at $\varrho_2/(2L_1)$ gives \eqref{Eq11.9} after restriction, at a radius satisfying \eqref{Eq.expansion-scales}.

For $w\in C([0,\tau];(0,\infty))$, define
\[\|T\|_{\mathcal N_\varrho[w]}:=\|T/w\|_{\mathcal N_\varrho}\qquad(\mathcal N=\mathcal A,\mathcal H,\mathcal I).\]
Since $Vw=0$, Lemma \ref{Lem.7.1}(c) gives
\[\mathcal L_m(T/w)=w^{-1}\mathcal L_mT,\quad V_m(T/w)=w^{-1}V_mT,\quad
\|T\|_{\mathcal I_\varrho[w]}\asymp\|T\|_{\mathcal A_\varrho[w]}+\|T\|_{\mathcal H_\varrho[w]}.\]
Here $\mathcal I$ retains the componentwise definition of Subsection \ref{Subsec.covariance}. We use $\mathcal A$ for coefficients and $\mathcal I$ for forces, displacements and pressure increments.

\begin{lemma}\label{Lem.14.1}
	For retained $h<l$ and $s\le t$ in the common time interval,
	\begin{equation}\label{Eq14.4}
		0<w_h\le2,\quad w_h(s)\le Cw_h(t),\quad w_l(t)\le Cw_h(t),\quad \sup_{t\le t_{h-1}}w_h(t)\le C\mathrm e^{-c_1/\sqrt{\delta_{h-1}}}.
	\end{equation}
	For each amplitude $T\in\{b,c,c_t,c_{tt},q\}$ at level $h$,
\[\supp T\subset\supp\chi_h,\qquad \partial_{\zeta_l}T=0\quad(l\geq h).\]
At a radius $\varrho_0$ satisfying \eqref{Eq.expansion-scales},
	\[\|\mathcal L_{\mathfrak m}T(t)\|_{L^\infty}\leq P(k!)^2\varrho_0^{-k}w_h(t)\quad(|\mathfrak m|=k),\quad \|T\|_{\mathcal I_{\varrho_0/2}[w_h]}\leq CP.\]
\end{lemma}
\begin{proof}
	By \eqref{Eq14.3}, $0<w_h\leq2$. Lemma \ref{Lem.3.3} with $\kappa\leq1/3$ gives $d_h^\circ(s)\leq(3/2)d_h^\circ(t)$ for $s\leq t$, so $w_h(s)\leq(3/2)w_h(t)$ and $w_h(t)\geq2/3$ for $t\geq t_h$. Moreover, by \eqref{Eq4.6},
	\[\sup_{t\leq t_{h-1}}w_h(t)\leq C\mathrm e^{-c_1/\sqrt{\delta_{h-1}}}.\]
	For $h<l$, $t_h\leq t_{l-1}$ and $\delta_{l-1}\leq\delta_{h-1}$. Hence
	\[w_l(t)\leq\begin{cases}C\mathrm e^{-c_1/\sqrt{\delta_{h-1}}}\leq Cw_h(t),&t\leq t_h,\\2\leq3w_h(t),&t\geq t_h.\end{cases}\]
	Estimate the amplitudes first on the original phase space of wave $h$. Restriction fixes $(y_0,0)$, so $d_h^\circ,b_h^\circ,w_h$ do not change. By \eqref{Eq11.10}, \eqref{Eq.road-next-size} and \eqref{Eq4.6},
	\[\frac{d_h^\circ(t)}2\leq d(t,\xi)\leq2d_h^\circ(t)\quad(\xi\in\supp\chi_h),\qquad \sup_t d_h^\circ(t)\leq Cd_h^\circ(t_h),\]
	\[b_h^\circ=\frac{G_hr(X_{h-1}(t_h,y_0,0))^2}{d_h^\circ(t_h)},\qquad d_h^\circ(0)\geq P^{-1}.\]
	Increasing $P$ subject to \eqref{Eq.expansion-scales}, we obtain
	\begin{equation}\label{Eq.expansion-amplitude-weight}
	\begin{aligned}
	 b_h^\circ&\leq P\mathrm e^{-c_1/\sqrt{\delta_{h-1}}},\\
	 b_h^\circ d(t,\xi)&\leq P\min\{1,d_h^\circ(t)/d_h^\circ(t_h)\}\quad(\xi\in\supp\chi_h),\\
	 \sup_{t,\xi\in\supp\chi_h}\frac{b_h^\circ(1+d(t,\xi))}{w_h(t)}&\leq P.
	\end{aligned}
	\end{equation}
	Apply \eqref{Eq.wave-weighted-amplitudes} with \eqref{Eq.expansion-amplitude-weight}, then restrict $T/w_h$ by Lemma \ref{Lem.12.3}(a). At a radius $\varrho_0$ satisfying \eqref{Eq.expansion-scales},
	\[\max_{T\in\{b,c,c_t,c_{tt},q\}}\|T/w_h\|_{\mathcal I_{\varrho_0}}\leq P.\]
	Lemma \ref{Lem.7.1}(c) and the order-$k$ term of the $\mathcal A_{\varrho_0}$ norm give the remaining assertions.
\end{proof}

 For $f$ at level $h$, we use $P_{\rm av}^i f:=\int_\T f\dd\zeta_i$ and the decomposition
\begin{equation}\label{Eq14.5}
	f_{\rm base}:=P_{\rm av}^{h_0}\cdots P_{\rm av}^hf,\quad f_i:=(1-P_{\rm av}^i)P_{\rm av}^{i+1}\cdots P_{\rm av}^hf, \quad f=f_{\rm base}+\sum_{i=h_0}^hf_i.
\end{equation}
In particular $\partial_{\zeta_i} f_{\rm base}=0$ for $h_0\leq i\leq h$, while $P_{\rm av}^i f_i=0$ and $\partial_{\zeta_l}f_i=0$ for $i<l\leq h$.

\begin{definition}\label{Def.14.2}
	For a field $f$ and numbers $a,e\geq0$, we use decompositions $f=f^m+f^e$ with $\|f^e\|_{\mathcal A_\varrho}\leq e$ and
	\begin{equation}\label{Eq.phase-weight-estimates}
		\|f^m_{\rm base}\|_{\mathcal A_\varrho}\leq Pa,\quad \supp f^m_i\subset \supp\chi_i,\quad \|f^m_i\|_{\mathcal A_\varrho[w_i]}\leq Pa \quad(h_0\leq i\leq h).
	\end{equation}
We say that $f$ has a representation with error $e$ and amplitude $a$ if the decomposition satisfies \eqref{Eq.phase-weight-estimates} and $\|f^e\|_{\mathcal A_\varrho}\leq e$, with $P,\varrho$ as in \eqref{Eq.expansion-scales}. For increment and source fields the norms are $\mathcal I$ in place of $\mathcal A$. For each time derivative we use a separate decomposition with the same weights. When $f$ is equivariant, require $f^m,f^e$ to be equivariant. Saying that $f$ satisfies \eqref{Eq.phase-weight-estimates} means that these bounds hold for $f$ itself, with $f^m=f$ and $f^e=0$.

	If $\supp f\subset\supp\chi_h$, $\partial_{\zeta_l}f=0$ for $l\geq h$ and $\|f\|_{\mathcal A_\varrho[w_h]}\leq Pa$, then $f$ satisfies \eqref{Eq.phase-weight-estimates} at level $h-1$. The same implication holds with $\mathcal I$.
\end{definition}

We define $\nabla_y^{\circ,h}:=\nabla_y-N_h\boldsymbol n_h\partial_{\zeta_h}$. On $\mathcal D_4$,
\begin{equation}\label{Eq14.6}
	\nabla_y^{\circ,h} G=e_3(V_1+\nu_\circ^{(1)}\cdot Z)G +y_h(V_2+\nu_\circ^{(2)}\cdot Z)G+\nabla\theta\,V_\theta G,
\end{equation}
where $\nu_\circ^{(l)}$ is $\nu^{(l)}$ with zero in its $h$th component.

\begin{lemma}\label{Lem.14.3}
	Assume the input fields satisfy \eqref{Eq.phase-weight-estimates}. The following outputs satisfy \eqref{Eq.phase-weight-estimates} at radii obeying \eqref{Eq.expansion-scales}.
	\begin{enumerate}[label=(\alph*)]
		\item A product of finitely many fields in $\mathcal A$ satisfies \eqref{Eq.phase-weight-estimates} in $\mathcal A$, with $a=\prod_l a_l$. If one factor is in $\mathcal I$, the output is estimated in $\mathcal I$.
		\item A generator, $\nabla_y/N_h$ and $\nabla_y^{\circ,h}/R_{h-1}$ yield \eqref{Eq.phase-weight-estimates} after decreasing $\varrho$. For an unstructured remainder, the last estimate requires the cutoff $\chi_A$ of Lemma \ref{Lem.6.11}(e), unless the remainder is supported in $\supp\chi_h$ or independent of $\zeta_h$.
		\item For $P_{\rm av}^i\cdots P_{\rm av}^hf$ use level $i-1$. The projections in \eqref{Eq14.5} and $\partial_z^{-1}f_h$ preserve the displayed support and weight bounds.
		\item Let $\supp v\subset\supp\chi_h$, $\partial_{\zeta_l}v=0$ for $l\geq h$, $\|v\|_{\mathcal A_\varrho[w_h]}\leq Pa_v$ and $\|\phi\|_{A_\varrho(\T)}\leq P$. Then $v\phi(z_h)$ satisfies \eqref{Eq.phase-weight-estimates} at level $h$ with amplitude $a_v$. If $f$ satisfies \eqref{Eq.phase-weight-estimates} at level at most $h$ with amplitude $a_f$, then
		\[\supp(vf)\subset\supp\chi_h,\quad \|vf\|_{\mathcal A_\varrho[w_h]}\leq Pa_va_f.\]
		If $\partial_{\zeta_l}f=0$ for $l\geq h$, then $\partial_{\zeta_l}(vf)=0$ for $l\geq h$. In the product estimates we may replace the norm of one factor and that of the product by $\mathcal I$.
	\end{enumerate}
	For a product containing a remainder $f^e$ of Definition \ref{Def.14.2}, we use unweighted estimates from Lemma \ref{Lem.6.5}.
\end{lemma}
\begin{proof}
	Suppose $\supp H\subset\supp\chi_l$, $\partial_{\zeta_i}H=0$ for $i>l$ and $\|H\|_{\mathcal A[w_l]}\leq Pa$. Since $\supp\chi_l\subset\supp\chi_i$ and $\partial_{\zeta_v}\chi_i=0$ for $v\geq i$ ($i\leq l$), by \eqref{Eq14.4} and \eqref{Eq14.5},
	\begin{equation}\label{Eq.rev14.weighted-projections}
		\supp H_i\subset\supp\chi_i,\quad \|H_i\|_{\mathcal A[w_i]}\leq C\|H\|_{\mathcal A[w_l]}\quad(h_0\leq i\leq l),\quad \|H_{\rm base}\|_{\mathcal A}\leq 2\|H\|_{\mathcal A[w_l]}.
	\end{equation}
	The same holds in $\mathcal I$. For (a), expand $\prod_{r=1}^n f_r$ by \eqref{Eq14.5}. A summand $H=\prod_{r=1}^n(f_r)_{i_r}$ with all $i_r={\rm base}$ is independent of the window phases. Otherwise choose $r_0$ with $i_{r_0}=l:=\max\{i_r:i_r\ne{\rm base}\}$. By $w_i\leq2$ and Lemma \ref{Lem.6.5},
	\begin{align*}
	\|H\|_{\mathcal A[w_l]}&\leq\|(f_{r_0})_l\|_{\mathcal A[w_l]}\prod_{r\ne r_0}\|(f_r)_{i_r}\|_{\mathcal A}\leq P\prod_r a_r,\\
	\supp H&\subset\supp\chi_l,\qquad \partial_{\zeta_i}H=0\quad(i>l).
	\end{align*}
	Apply \eqref{Eq.rev14.weighted-projections} to these summands. Taking one factor in $\mathcal I$ proves the corresponding product estimate there.

	For (b), $[V,P_{\rm av}^i]=0$ and derivatives preserve support. By \eqref{Eq8.11}, \eqref{Eq.window-carrier-sum} and Remark \ref{Rmk.7.6}, for $\mathcal N=\mathcal A,\mathcal I$ and $w\in\{1,w_i\}$,
	\begin{align*}
	\|\nabla_yG/N_h\|_{\mathcal N_{\varrho'}[w]}&\leq P(\varrho-\varrho')^{-2}\|G\|_{\mathcal N_\varrho[w]},\\
	\|\nabla_yG/R_{h-1}\|_{\mathcal N_{\varrho'}[w]}&\leq P(\varrho-\varrho')^{-2}\|G\|_{\mathcal N_\varrho[w]}\quad(Z_hG=0).
	\end{align*}
	For general $G$, use \eqref{Eq14.6}, Lemma \ref{Lem.6.11}(e) and $Vw=0$. After decreasing the radius,
	\begin{equation}\label{EqGeometry.WindowSlowDerivative}
	\|\chi_A\nabla_y^{\circ,h}G/R_{h-1}\|_{\mathcal N_{\varrho'}[w]}\leq P\|G\|_{\mathcal N_\varrho[w]}.
	\end{equation}
	For the main terms in \eqref{Eq14.5},
	\[Z_hf_{\rm base}=Z_hf_i=0\quad(i<h),\qquad \chi_A\nabla_y^{\circ,h}f_h=\nabla_y^{\circ,h}f_h.\]
	Moreover, since $\partial_{\zeta_i}\boldsymbol n_h=0$,
	\[[P_{\rm av}^i,\nabla_y^{\circ,h}]=0,\qquad \supp\nabla_y^{\circ,h}f_i\subset\supp\chi_i.\]
	These identities and \eqref{EqGeometry.WindowSlowDerivative} give (b). For an unstructured remainder, retain $\chi_A$ unless $Z_hG=0$ or $\supp G\subset\supp\chi_h$.

	For (c), \eqref{Eq14.5} gives
	\[P_{\rm av}^i\cdots P_{\rm av}^hf=f_{\rm base}+\sum_{l=h_0}^{i-1}f_l,\qquad P_{\rm av}^hf_h=0.\]
	Define $\partial_z^{-1}f_h$ by
	\[\partial_z(\partial_z^{-1}f_h)=f_h,\qquad P_{\rm av}^h\partial_z^{-1}f_h=0.\]
	Since $\partial_{\zeta_h}\chi_h=0$, its support remains in $\supp\chi_h$. Also $[V,\partial_z^{-1}]=0$ and $\|\partial_z^{-1}q\|_{L^p}\leq C\|q\|_{L^p}$ for $p=2,\infty$ and $P_{\rm av}^hq=0$, so
	\[\|\partial_z^{-1}f_h\|_{\mathcal I_\varrho[w_h]}\leq C\|f_h\|_{\mathcal I_\varrho[w_h]}.\]
	For averaging, use $\|P_{\rm av}^iq\|_{L^p}\leq\|q\|_{L^p}$, $[P_{\rm av}^i,V]=0$, and $\partial_{\zeta_v}\chi_i=0$ for $v\geq i$.

	For (d), by \eqref{EqGeometry.LocalProfileProduct},
	\[\|v\phi(z_h)\|_{\mathcal A_\varrho[w_h]}\leq CP^2 a_v,\quad \supp(v\phi(z_h))\subset\supp\chi_h,\quad \partial_{\zeta_l}(v\phi(z_h))=0\ (l>h).\]
	By \eqref{Eq.rev14.weighted-projections}, $v\phi(z_h)$ satisfies \eqref{Eq.phase-weight-estimates}. The result for $vf$ follows from
	\[\|vf\|_{\mathcal A_\varrho[w_h]}\leq\|v\|_{\mathcal A_\varrho[w_h]}\left(\|f_{\rm base}\|_{\mathcal A_\varrho}+2\sum_i\|f_i\|_{\mathcal A_\varrho[w_i]}\right)\leq Pa_va_f.\]
	If $\partial_{\zeta_l}f=0$ for $l\geq h$, then $\partial_{\zeta_l}(vf)=0$ since $\partial_{\zeta_l}v=0$.
\end{proof}

\paragraph{Estimates for $\vartheta$ and $g$.}
For $h_0\leq l\leq J$, $\partial_{\zeta_l}(\vartheta_{h_0-1},g_{h_0-1})=0$. By \eqref{Eq10.3} and \eqref{Eq.wave-label-gradient}, on the common phase space,
\begin{align*}
	\vartheta_h-\vartheta_{h-1}&=\epsilon_h b_h\psi_h(z_h),\quad
	g_h-g_{h-1}=b_h\psi_h'(z_h)\boldsymbol n_h+\mu_h\psi_h(z_h)\frac{\nabla_yb_h}{R_{h-1}}.
\end{align*}
By $\partial_{\zeta_h}b_h=0$, Lemma \ref{Lem.14.1}, \eqref{EqGeometry.WindowSlowDerivative} and \eqref{EqGeometry.LocalProfileProduct},
\begin{align*}
\|\nabla_yb_h/R_{h-1}\|_{\mathcal A[w_h]}&\leq P,\\
\|\vartheta_h-\vartheta_{h-1}\|_{\mathcal A[w_h]}+\|g_h-g_{h-1}\|_{\mathcal A[w_h]}&\leq P,\\
\supp(\vartheta_h-\vartheta_{h-1})\cup\supp(g_h-g_{h-1})&\subset\supp\chi_h.
\end{align*}
The corrections in Lemmas \ref{Lem.8.3}, \ref{Lem.12.2} preserve $\vartheta$, and $[\Res_1,\nabla_y]=0$. Thus \eqref{Eq14.5} and \eqref{Eq.rev14.weighted-projections} applied to the telescoping sum give
\begin{equation}\label{Eq.expansion-label-zero}
\begin{aligned}
(\vartheta_h,g_h)&=(\vartheta_{h_0-1},g_{h_0-1})+\sum_{l=h_0}^h(\vartheta_l-\vartheta_{l-1},g_l-g_{l-1}),\quad
\vartheta_h^e=g_h^e=0.
\end{aligned}
\end{equation}

\subsection{Expansion of the mixed inverse}\label{Subsec.inverse-expansion}

Restrict the accepted solution at level $h-1$ to $[0,\tau]$, where $\tau_{\min}:=t_1\leq\tau\leq U_h$. Put $\langle f\rangle:=P_{\rm av}^hf$, $S:=\supp\chi_h$ and $\boldsymbol n:=\boldsymbol n_h$. By \eqref{Eq.road-phase-derivative},
\[\nabla_yz_h=N_h\boldsymbol n_h,\qquad \nabla_y^{\circ,h}\psi(z_h)=0.\]
With the amplitudes in \eqref{Eq10.2}, define
\[F_*:=F(I+c\psi'\boldsymbol l\otimes\boldsymbol n),\quad\widetilde\Pi_*:=\widetilde\Pi+q\psi'k\otimes k,\quad L_*:=L[F_*,\widetilde\Pi_*].\]
By (H1), (H4) and Lemma \ref{Lem.11.1}(i), the left side of \eqref{Eq6.4} is at most $1/3$ for $(F,\widetilde\Pi)$. For invariant $\phi$, \eqref{Eq10.1} and the cross-product transformation law give
\[\boldsymbol n(Oy)=O\boldsymbol n(y),\quad \boldsymbol l(Oy)=O\boldsymbol l(y),\quad (\nabla_y\theta\times\nabla_y\phi)(Oy)=O(\nabla_y\theta\times\nabla_y\phi)(y).\]
In global estimates involving $\boldsymbol n,\boldsymbol l,\nabla_y\theta$ or $|\boldsymbol n|^{-2}\boldsymbol n$, we multiply the fields by a fixed $\mathcal O$-invariant cutoff equal to one on $\mathcal D_1$, supported in $\mathcal D_2$, and extend by zero.

 Take $V_0$ independent of $\zeta_h$ and put $V:=V_0+\boldsymbol l v_f$. By $\boldsymbol n\cdot\boldsymbol l=0$,
\begin{equation}\label{Eq.mixed-inverse-shear}
	F_*V=FV_0+KW,\quad W:=v_f+c\psi'(\boldsymbol n\cdot V_0).
\end{equation}
 By \eqref{Eq10.2} and \eqref{Eq.mixed-inverse-shear},
 \[\boldsymbol l\cdot L_*V=\boldsymbol l\cdot LV_0+(|K|^2W_t)_t+\beta_{\rm ray}(K\cdot\mathcal U_1)W.\]
 We solve the scalar problem for $W$ with right side $\boldsymbol l\cdot(f-\langle f\rangle)$, and determine $V_0$ from the mean equation in $\zeta_h$. To obtain a divergence-free field, we use $V_0+\epsilon_h\nabla_y\theta\times\nabla_y\partial_z^{-1}v_f$ instead of $V$.

\begin{lemma}\label{Lem.14.4}
	Let $f$ be an equivariant label force at level $h$, with finite $\mathcal I$ norm at a positive radius, and assume that $f-\langle f\rangle$ is supported in $S$. We define
	\[f_s:=\langle f\rangle-c\boldsymbol n\langle\psi'\boldsymbol l\cdot f\rangle, \quad f_f:=\boldsymbol l\cdot(f-\langle f\rangle).\]
	Let $V_0:=\mathcal R[F,\widetilde\Pi]f_s$ and $\nabla_y\pi_0:=f_s-LV_0$. We define $W$ by the scalar problem
	\begin{equation}\label{Eq14.7}
		(|K|^2W_t)_t+\beta_{\rm ray}(K\cdot\mathcal U_1)W=f_f,\quad W_t(0)=0,\quad W(\tau)=0.
	\end{equation}
	We define $v_f:=W-c\psi'(\boldsymbol n\cdot V_0)$, $V:=V_0+\boldsymbol l v_f$, and $\mathcal S f:=V+\epsilon_h\nabla\theta\times\nabla_y^{\circ,h}\partial_z^{-1}v_f$. The following identities hold.
	\begin{enumerate}[label=(\alph*)]
		\item $\mathcal S f=V_0+\epsilon_h\nabla\theta\times\nabla_y\partial_z^{-1}v_f$ is equivariant, divergence free, satisfies $(\mathcal S f)_t(0)=0$, and vanishes at $\tau$.
		\item $L_*V-f=-\nabla_y\pi_0+\boldsymbol n\partial_zp_f$, where
		\[p_f:=|\boldsymbol n|^{-2}\boldsymbol n\cdot\partial_z^{-1} (L_*V-f-\langle L_*V-f\rangle)\]
		is supported in $S$.
		\item For coefficients $F_c,\widetilde\Pi_c$ and $L_c:=L[F_c,\widetilde\Pi_c]$,
		\begin{equation}\label{Eq14.8}
			\begin{gathered}
				L_c\mathcal S f+\nabla_y(\pi_0-\epsilon_h p_f)=f+\mathcal Ef,\\
				\mathcal Ef:=(L_c-L_*)\mathcal S f
					+\epsilon_h L_*(\nabla\theta\times\nabla_y^{\circ,h}\partial_z^{-1}v_f)
					-\epsilon_h\nabla_y^{\circ,h} p_f.
			\end{gathered}
		\end{equation}
		\item If the current coefficients satisfy Lemma~\ref{Lem.6.1}, then $\mathcal R[F_c,\widetilde\Pi_c]f=\mathcal S f-\mathcal R[F_c,\widetilde\Pi_c]\mathcal Ef$.
	\end{enumerate}
\end{lemma}
\begin{proof}
	Since $K\cdot\mathcal U_1=-h(X_2)K_2$, \eqref{Eq14.7} and \eqref{Eq3.10} give
	\[\mathcal DW=-f_f,\qquad W(t)=-\int_0^\tau\mathcal G(t,s)f_f(s)\dd s.\]
	Using $\supp f_f\subset S$, $\langle f_f\rangle=0$, $\partial_{\zeta_h}\mathcal G=0$ and $\langle\psi'\rangle=0$, we obtain
	\[\supp W\cup\supp v_f\subset S,\qquad \langle W\rangle=\langle v_f\rangle=0.\]
	Uniqueness in the scalar and vector problems yields
	\[W(Oy)=W(y),\qquad v_f(Oy)=v_f(y).\]

	Put $\phi:=\partial_z^{-1}v_f$. Then $\supp\phi\subset S$ and $\nabla_y\phi=\nabla_y^{\circ,h}\phi+N_h\boldsymbol n_h v_f$. Since $\Curl_y\nabla_y\theta=0$ on $S$, \eqref{Eq10.1} gives
	\[\mathcal Sf=V_0+\epsilon_h\nabla_y\theta\times\nabla_y\phi,\quad \Div_y(\mathcal Sf)=0.\]
	By $c(0)=c_t(0)=W_t(0)=(V_0)_t(0)=0$ and $W(\tau)=V_0(\tau)=0$, we get $(v_f)_t(0)=v_f(\tau)=0$, hence $(\mathcal S f)_t(0)=\mathcal S f(\tau)=0$. By the transformation law for $\nabla_y\theta\times\nabla_y\phi$ before \eqref{Eq.mixed-inverse-shear}, $(\mathcal S f)(Oy)=O(\mathcal S f)(y)$.

	By \eqref{Eq.mixed-inverse-shear}, $k\cdot K=0$ and $k\cdot FV_0=\boldsymbol n\cdot V_0$, so
	\begin{align*}
		(F_*V)_{tt}+\widetilde\Pi_*F_*V&=(FV_0)_{tt}+\widetilde\Pi FV_0+(KW)_{tt}+\widetilde\Pi KW+q\psi'(\boldsymbol n\cdot V_0)k.
	\end{align*}
	By \eqref{Eq10.2} and \eqref{Eq14.7},
	\begin{align*}
		K\cdot((KW)_{tt}+\widetilde\Pi KW)&=|K|^2W_{tt}+2K\cdot K_t W_t+\beta_{\rm ray}(K\cdot\mathcal U_1)W=f_f,\\
		K\cdot((F_*V)_{tt}+\widetilde\Pi_*F_*V)&=K\cdot((FV_0)_{tt}+\widetilde\Pi FV_0)+f_f.
	\end{align*}
	Using $F_*^T=F^T+c\psi'\boldsymbol n\otimes K$, we obtain
	\begin{equation}\label{Eq14.8Lead}
		\begin{aligned}
			L_*V-f&=LV_0-f+F^T((KW)_{tt}+\widetilde\Pi KW)\\
			&\quad+\psi'\big(q\boldsymbol n\cdot V_0+cK\cdot((FV_0)_{tt}+\widetilde\Pi FV_0)+cf_f\big)\boldsymbol n.
		\end{aligned}
	\end{equation}
	Let $H:=F^T((KW)_{tt}+\widetilde\Pi KW)-(f-\langle f\rangle)$. By \eqref{Eq14.7}, $\boldsymbol l\cdot H=f_f-\boldsymbol l\cdot(f-\langle f\rangle)=0$. Equivariance yields $H\cdot e_\theta(y)=0$, hence
	\[\supp H\subset S,\quad H=|\boldsymbol n|^{-2}(\boldsymbol n\cdot H)\boldsymbol n\quad\text{on }S.\]
	Taking the average of \eqref{Eq14.8Lead} and using $\langle W\rangle=\langle\psi'\rangle=0$, $f_f=\boldsymbol l\cdot(f-\langle f\rangle)$, we obtain
	\[\langle L_*V-f\rangle=LV_0-\langle f\rangle+c\langle\psi'\boldsymbol l\cdot f\rangle\boldsymbol n=LV_0-f_s=-\nabla_y\pi_0.\]
	By \eqref{Eq14.8Lead} and $H=|\boldsymbol n|^{-2}(\boldsymbol n\cdot H)\boldsymbol n$, we have $\supp(L_*V-f-\langle L_*V-f\rangle)\subset S$ and $\boldsymbol n\partial_z p_f=L_*V-f+\nabla_y\pi_0$ by the definition of $p_f$. Since $\nabla_y(\epsilon_hp_f)=\epsilon_h\nabla_y^{\circ,h}p_f+\boldsymbol n\partial_zp_f$, substitution into $L_c\mathcal Sf+\nabla_y(\pi_0-\epsilon_h p_f)$ gives \eqref{Eq14.8}. At a smaller radius, the forces, displacements and pressure gradients are in $L^2$. Applying Lemma \ref{Lem.6.1} to \eqref{Eq14.8} with the conditions in (a) proves (d).
\end{proof}
\begin{lemma}\label{Lem.14.5}
	Let $w\in\{1,w_h\}$, $\supp f_f\subset S$ and $\|f_f\|_{\mathcal I_\varrho[w]}\leq a$, where $\varrho$ satisfies \eqref{Eq.expansion-scales}. Then there exists a smaller radius $\varrho'$ satisfying \eqref{Eq.expansion-scales} such that the solution $W$ of \eqref{Eq14.7} satisfies
	\[\sum_{l=0}^2\|\partial_t^l W\|_{\mathcal I_{\varrho'}[w]}\leq Pa\]
	uniformly in $\tau\in[\tau_{\min},U_h]$.
\end{lemma}
\begin{proof}
	After the radius reduction under restriction, \eqref{Eq11.9} gives the relative derivative bounds in Lemma \ref{Lem.3.5} at a radius $\varrho_*$ satisfying \eqref{Eq.expansion-scales}. By \eqref{Eq11.10}, on $S$ we have $d_h^\circ/2\leq d\leq2d_h^\circ$. For $t\leq s$, \eqref{Eq3.9} implies
	\[\frac{d_h^\circ(t)}{d_h^\circ(s)}\leq\tfrac32,\quad \frac{d_h^\circ(t)}{d_h^\circ(s)}\min\{1,d_h^\circ(s)/d_h^\circ(t_h)\}\leq\tfrac32\min\{1,d_h^\circ(t)/d_h^\circ(t_h)\}.\]
	For $t\leq s$, \eqref{Eq14.3} gives $d_h^\circ(t)w_h(s)\leq(3/2)d_h^\circ(s)w_h(t)$. For $s\leq t$, $d_h^\circ(s)\leq(3/2)d_h^\circ(t)$ and $w_h(s)\leq Cw_h(t)$. Thus for $w\in\{1,w_h\}$ and $\xi\in S$,
	\[\frac{d(\min(t,s),\xi)}{d(\max(t,s),\xi)}\frac{w(s)}{w(t)}\leq C.\]
	Combining with \eqref{Eq14.green-spatial} gives for $t\ne s$ and $|\alpha|=k$,
	\begin{equation}\label{Eq14.green-weight}
		\big(|\partial_\xi^\alpha\mathcal G(t,s;\xi)|+|\partial_\xi^\alpha\partial_t\mathcal G(t,s;\xi)|\big)w(s)\leq P(k!)^2\varrho_*^{-k}w(t).
	\end{equation}
	For $l=0,1$, the continuity $\mathcal G(t,t^-)=\mathcal G(t,t^+)$ in \eqref{Eq3.10} gives
	\[\frac{\partial_t^lW(t)}{w(t)}=-\int_0^\tau\frac{w(s)}{w(t)}\partial_t^l\mathcal G(t,s)\frac{f_f(s)}{w(s)}\dd s.\]
	For $\varrho'\leq\min(\varrho,\varrho_*/2)$, the Leibniz rule, Minkowski's inequality and Lemma \ref{Lem.6.12}(a) give
	\begin{equation}\label{Eq.expansion-Green-first}
	\sum_{l=0}^1\|\partial_t^lW\|_{\mathcal I_{\varrho'}[w]}
	\leq P\sum_{k\geq0}(\varrho'/\varrho_*)^k\|f_f\|_{\mathcal I_\varrho[w]}\leq Pa.
	\end{equation}
	On $S$, $|K|\geq P^{-1}$. Lemma \ref{LemA.1}, \eqref{Eq.coefficient-radius} and \eqref{Eq11.2} give, at a smaller admissible radius,
	\[\||K|^{-2}\|_A+\|K\cdot MK\|_A+\|\beta_{\rm ray}(K\cdot\mathcal U_1)\|_A\leq P.\]
	By \eqref{Eq14.7}, \eqref{Eq.expansion-Green-first} and Lemma \ref{Lem.14.3},
	\begin{align*}
	W_{tt}&=|K|^{-2}(f_f-2K\cdot MK\,W_t-\beta_{\rm ray}(K\cdot\mathcal U_1)W),\\
	\|W_{tt}\|_{\mathcal I_{\varrho'}[w]}&\leq P\left(\|f_f\|_{\mathcal I_\varrho[w]}+\|W_t\|_{\mathcal I_{\varrho'}[w]}+\|W\|_{\mathcal I_{\varrho'}[w]}\right)\leq Pa.\qedhere
	\end{align*}
\end{proof}

For $L_c:=L[F_c,\widetilde\Pi_c]$ in \eqref{Eq14.8}, we define
\begin{equation}\label{Eq14.9}
	\partial_t^l\Delta F:=\frac{\partial_t^l(F_c-F_*)}{\mu_h}\quad(0\leq l\leq2),\qquad
\Delta\widetilde\Pi:=\frac{\widetilde\Pi_c-\widetilde\Pi_*}{\mu_h}.
\end{equation}
Here $F_*,\widetilde\Pi_*$ refer to the same wave throughout the Newton iteration and the velocity correction. Using $F_c=F_*+\mu_h\Delta F$, $\widetilde\Pi_c=\widetilde\Pi_*+\mu_h\Delta\widetilde\Pi$, we have
\begin{equation}\label{Eq14.10}
	\begin{split}
		\mu_h^{-1}(L_c-L_*)v
			={}&\Delta F^T\big((F_cv)_{tt}+\widetilde\Pi_cF_cv\big)\\
		&+F_*^T\big((\Delta Fv)_{tt}
			+\Delta\widetilde\Pi F_cv+\widetilde\Pi_*\Delta Fv\big).
	\end{split}
\end{equation}

\begin{lemma}\label{Lem.14.6}
	Suppose $F,F_t,F_{tt},\widetilde\Pi,F_c,(F_c)_t,(F_c)_{tt},\widetilde\Pi_c$ and the fields in \eqref{Eq14.9} have representations in $\mathcal A$ with error $e_c$. For equivariant $g$ satisfying \eqref{Eq.phase-weight-estimates} in $\mathcal I$ at level $h-1$ with $a=1$, assume $\partial_t^l\mathcal R[F,\widetilde\Pi]g$, $0\leq l\leq2$, has a representation with error $e_o$ and amplitude at most $P$. Then for equivariant $f$ satisfying \eqref{Eq.phase-weight-estimates} with amplitude $a$ at level $h$, the following bounds hold at a smaller radius satisfying \eqref{Eq.expansion-scales}.
	\[
		\begin{array}{c|c|c}
			\text{field}&\text{amplitude}&\text{unweighted remainder}\\ \hline
				\mathcal S f,\ (\mathcal S f)_t,\ (\mathcal S f)_{tt}&Pa&P(e_c+e_o)a\\
			p_f&Pa&P(e_c+e_o)a\\
			\mathcal Ef&\mu_h Pa&\mu_h P(e_c+e_o)a .
		\end{array}
	\]
	The same bound as for $p_f$ holds for $\epsilon_h p_f$.
\end{lemma}
\begin{proof}
	By \eqref{Eq.phase-weight-estimates}, $\supp(f-\langle f\rangle)\subset S$. The formula for $f_s$ in Lemma \ref{Lem.14.4} and Lemma \ref{Lem.14.3}\textup{(c), (d)} yield
	\[\supp(f_s-\langle f\rangle)\subset S,\quad \partial_{\zeta_h} f_s=0,\quad \|f_s-\langle f\rangle\|_{\mathcal I[w_h]}\leq Pa.\]
	Thus $f_s$ satisfies \eqref{Eq.phase-weight-estimates} at level $h-1$. For $V_0:=\mathcal R[F,\widetilde\Pi]f_s$, the hypothesis implies $\sum_{l=0}^2\|\partial_t^l V_0-V_{0,m}^{(l)}\|_{\mathcal I_{\varrho'}}\leq Pe_oa$, where $V_{0,m}^{(l)}$ is the term satisfying \eqref{Eq.phase-weight-estimates}.

	For $f_f=(1-P_{\rm av}^h)(\boldsymbol l\cdot f)$, the hypotheses give $\supp f_f\subset S$ and $\|f_f\|_{\mathcal I[w_h]}\leq Pa$. By Lemmas \ref{Lem.14.4}, \ref{Lem.14.5},
	\[\supp W\subset S,\quad \langle W\rangle=0,\quad \sum_{l=0}^2\|\partial_t^lW\|_{\mathcal I[w_h]}\leq Pa.\]
	In the products supported in $S$, extend the coefficients $\boldsymbol l,\boldsymbol n,|\boldsymbol n|^{-2}\boldsymbol n,\nabla\theta$ by multiplication with $\chi_A$. By Lemma \ref{Lem.14.3}, the fields $\partial_t^l\mathcal S f$ for $0\leq l\leq2$, defined using
	\[v_f=W-c\psi'\boldsymbol n\cdot V_0,\quad \mathcal S f=V_0+\boldsymbol l v_f +\mu_h\nabla\theta\times(\nabla_y^{\circ,h}/R_{h-1})\partial_z^{-1}v_f\]
	have representations with amplitude $Pa$ and error at most $P(e_c+e_o)a$. In fact, for $0\leq l\leq2$,
	\[\partial_t^l v_f-(\partial_t^l v_f)^m =-\sum_{k=0}^l\binom lk\partial_t^k(c\psi')\boldsymbol n\cdot (\partial_t^{l-k}V_0-V_{0,m}^{(l-k)}).\]
	Since $\supp c\subset S$, the difference of $\partial_t^l v_f$ and its main term is supported in $S$. We can apply \eqref{EqGeometry.WindowSlowDerivative} to its periodic primitive.

	To estimate $p_f$, by \eqref{Eq14.8Lead} we write
	\begin{align*}
		L_*V-f-LV_0+\langle f\rangle&=F^T\big((KW)_{tt}+\widetilde\Pi KW\big)-(f-\langle f\rangle)\\
		&\quad+\psi'\big(q\boldsymbol n\cdot V_0
			+cK\cdot((FV_0)_{tt}+\widetilde\Pi FV_0)+c f_f\big)\boldsymbol n .
	\end{align*}
	Since $\supp W,\supp(f-\langle f\rangle),\supp c,\supp q\subset S$, the zero-mean primitive and its remainder are supported in $S$. Applying \eqref{EqGeometry.WindowSlowDerivative} to the primitive gives
	\[\|\nabla_y^{\circ,h}p_f^e/R_{h-1}\|_{\mathcal I_{\varrho'}} \leq P\|p_f^e\|_{\mathcal I_\varrho}\leq P(e_c+e_o)a .\]
	For $\mathcal Ef$ we write \eqref{Eq14.8} as
	\begin{align*}
		\frac{\mathcal Ef}{\mu_h}
		&=\frac{L_c-L_*}{\mu_h}\mathcal S f
			+L_*\bigl(\nabla_y\theta\times(\nabla_y^{\circ,h}/R_{h-1})
			\partial_z^{-1}v_f\bigr)
			-\nabla_y^{\circ,h}p_f/R_{h-1} .
	\end{align*}
	By \eqref{Eq14.10}, $(L_c-L_*)\mathcal S f/\mu_h$ has the required representation. We estimate the derivatives in $L_*(\nabla_y\theta\times(\nabla_y^{\circ,h}/R_{h-1})\partial_z^{-1}v_f)$ and $\nabla_y^{\circ,h}p_f/R_{h-1}$ on $\supp\chi_h$ by \eqref{EqGeometry.WindowSlowDerivative}. Thus the error in the representation of $\mathcal Ef/\mu_h$ is bounded by $P(e_c+e_o)a$.
\end{proof}

By Lemma \ref{Lem.14.6}, the main part of $\mathcal E f$ has an additional factor $\mu_h$. We use this estimate repeatedly in the inverse identity of Lemma \ref{Lem.14.4}(d). We denote $\mathcal R_c:=\mathcal R[F_c,\widetilde\Pi_c]$ and write $f=f_0^m+f_0^e$, with $f_0^m$ satisfying \eqref{Eq.phase-weight-estimates} in $\mathcal I$ and $f_0^e$ the error. For $v=0,\ldots,p-1$, write $-\mathcal Ef_v^m=f_{v+1}^m+f_{v+1}^e$ according to Lemma \ref{Lem.14.6}. Since $\mathcal R_cf_v^m=\mathcal S f_v^m+\mathcal R_cf_{v+1}^m+\mathcal R_cf_{v+1}^e$ by Lemma \ref{Lem.14.4}(d), we sum to obtain
\begin{equation}\label{Eq14.11}
	\mathcal R_cf=\sum_{v=0}^{p-1}\mathcal S f_v^m+\mathcal R_cf_p^m +\sum_{v=0}^p\mathcal R_cf_v^e.
\end{equation}
Lemma \ref{Lem.14.6} bounds the amplitude of $f_v^m$ by $(\mu_hP)^va$. Thus $f_p^m$ has amplitude at most $N_J^{-p\eta}a$ by \eqref{Eq14.2}. We estimate the last two terms in \eqref{Eq14.11}, with their first two time derivatives, by \eqref{Eq6.11} and \eqref{Eq6.12}. The pressure increment is
\begin{equation}\label{Eq14.12}
	G_\pi=F_c^{-T}(f-L_c\mathcal R_cf).
\end{equation}
For the Lagrangian triples used below, $\det F_c=1$, and we use \eqref{Eq.cofactor-inverse} in \eqref{Eq14.12}.

\begin{lemma}\label{Lem.14.7}
	Assume the hypotheses of Lemma \ref{Lem.14.6} and $\det F_c=1$. Assume \eqref{Eq6.4} for $F_c,\widetilde\Pi_c$ and
	\[
		\max\{\tau,\tau^{-1},\kappa^{-1},\|F_c^{-1}\|_{L^\infty},\|F_c\|_{\mathcal A_\varrho},
			\|(F_c)_t\|_{\mathcal A_\varrho},\|(F_c)_{tt}\|_{\mathcal A_\varrho},
			\|\widetilde\Pi_c\|_{\mathcal A_\varrho}\}\leq P
	\]
	with \eqref{Eq.expansion-scales}. Let $A'>0$, $p\eta>A'+4$ and $e_c,e_o\leq N_J^{-A'-4}$. For equivariant $f$ satisfying \eqref{Eq.phase-weight-estimates} in $\mathcal I$ with amplitude $a$, the fields $\partial_t^l\mathcal R_cf$, $0\leq l\leq2$, and $G_\pi$ have representations with error $aN_J^{-A'}$ and amplitude at most $Pa$, uniformly in $\tau\in[\tau_{\min},U_h]$.
\end{lemma}
\begin{proof}
	Use \eqref{Eq6.11}, \eqref{Eq6.12} for the inverse terms in \eqref{Eq14.11}, at successively smaller radii (by Lemma \ref{Lem.6.5}, \eqref{Eq6.14} holds at $\varrho/P^C$). By Lemma \ref{Lem.14.6}, for $0\leq q\leq2$,
	\[V_q:=\sum_{v=0}^{p-1}(\partial_t^q\mathcal S f_v^m)^m\]
	satisfies \eqref{Eq.phase-weight-estimates} with amplitude at most $Pa$. At a smaller radius $\varrho'$,
	\begin{align*}
		\sum_{q=0}^2\|\partial_t^q\mathcal R_cf-V_q\|_{\mathcal I_{\varrho'}}
		&\leq P^p(e_c+e_o)a+PN_J^{-p\eta}a\leq aN_J^{-A'-1}.
	\end{align*}
	Here $P=N_J^{o(1)}$ and $p\eta>A'+4$. In \eqref{Eq14.12} replace $F_c^{-T},C_q$ by their main parts and $\partial_t^q\mathcal R_cf$ by $V_q$. Denote the resulting expression by $G_{\pi,m}$. By Lemma \ref{Lem.14.3}, $G_{\pi,m}$ satisfies \eqref{Eq.phase-weight-estimates}. At a smaller radius $\varrho''$ with \eqref{Eq.expansion-scales},
	\[\|G_\pi-G_{\pi,m}\|_{\mathcal I_{\varrho''}} \leq Pa(e_c+N_J^{-A'-1})\leq aN_J^{-A'}.\qedhere\]
\end{proof}

\subsection{Expansion of the corrected solutions}\label{Subsec.iterate-expansion}

We subtract the terms of size $\epsilon_h$ in \eqref{Eq10.5} and \eqref{Eq10.6}, and divide the resulting differences by $\epsilon_h\mu_h$. We define
\begin{equation}\label{Eq14.13}
	U_X:=\frac{X^a-X-\epsilon_h\psi cK}{\epsilon_h\mu_h},\quad U_G:=\frac{G_p^a-G_p-\epsilon_h\psi(\Pi cK+qk)}{\epsilon_h\mu_h}, \quad \Pi=\widetilde\Pi-\vartheta\mathcal U_2.
\end{equation}

\begin{lemma}\label{Lem.14.8}
	Fix $q_{\rm ord}\in\mathbb Z_{\geq3}$ and $p\in\mathbb Z_{\geq1}$. Suppose that $F,F_t,F_{tt},\widetilde\Pi$ and $\mathcal U_a$, $1\le a\le q_{\rm ord}+p+3$, of the parent have coefficient representations with error $e$. Assume the ordinary coefficient and ray bounds of Subsections \ref{Subsec.trial} and \ref{Subsec.wave-step}. Then the normalized discrepancies $U_X,U_G$ in \eqref{Eq14.13}, with two time derivatives of $U_X$, have representations in $\mathcal I$ with $a=1$ in \eqref{Eq.phase-weight-estimates} and error
	\begin{equation}\label{invrev:trial-error}
		P\big(e+(\mu_h P)^p\big).
	\end{equation}
	The same error holds in $\mathcal A$ for $F^a,F_t^a,F_{tt}^a,\widetilde\Pi^a,\mathcal U_a^a$ for $1\leq a\leq q_{\rm ord}$, and for \eqref{Eq14.9}, and in $\mathcal I$ for $E^a/(\epsilon_h\mu_h)$. The estimates hold at a smaller radius satisfying \eqref{Eq.expansion-scales}, with $C$ depending on $p,q_{\rm ord},m$.
\end{lemma}

The following calculations use the hypotheses of Lemma \ref{Lem.14.8}.
Write
\[\frac{\upsilon}{\epsilon_h}=v_0+\mu_h v_1, \quad v_0:=c\psi\boldsymbol l, \quad v_1:=\Psi\nabla\theta\times\frac{\nabla_y^{\circ,h} c}{R_{h-1}},\]
and
\[\mathcal V_0:=\mu_h^{-1}\upsilon\cdot\nabla_y =(v_0+\mu_h v_1)\cdot\frac{\nabla_y^{\circ,h}}{R_{h-1}} +(\boldsymbol n\cdot v_1)\partial_z.\]
In the identity for $\mathcal V_0$, we have used $\boldsymbol n\cdot v_0=c\psi\,\boldsymbol n\cdot\boldsymbol l=0$. By Lemma \ref{Lem.14.3}\textup{(d)}, for $0\leq l\leq2$ and $i\in\{0,1\}$, $\supp\partial_t^lv_i\subset\supp\chi_h$ and $\|\partial_t^lv_i\|_{\mathcal A_\varrho[w_h]}\leq P$. Since $v_0+\mu_h v_1=\chi_A(v_0+\mu_h v_1)$, by \eqref{EqGeometry.WindowSlowDerivative}, after decreasing $\varrho$ we obtain
\[\|\mathcal V_0 f^e\|_{\mathcal I_{\varrho'}}\leq P\|f^e\|_{\mathcal I_\varrho}.\]
Applying the same calculation with the weighted norms, we obtain \eqref{Eq.phase-weight-estimates} for $\mathcal V_0 f^m$. For $T=c,q,cK,\Pi cK+qk$, the factors $c,q$ ensure $\supp T,\supp T^e\subset\supp\chi_h$, so \eqref{EqGeometry.WindowSlowDerivative} applies to $\nabla_y^{\circ,h} T/R_{h-1}$ and $\nabla_y^{\circ,h}T^e/R_{h-1}$.

We record a consequence of \eqref{Eq.flow-taylor} for use in the trial construction and Newton iteration. Suppose $V_w=\lambda L$ and $V_wG=\epsilon H$, where $\epsilon,\lambda>0$ are independent of $t$, and let $\Phi_\sigma$ be the flow of $w$. For $m\in\mathbb Z_{\geq0}$, applying \eqref{Eq.flow-taylor} to $G$ through order $m+1$ and to $Q$ through order $m$, we obtain
\begin{equation}\label{Eq.scaled-flow-taylor}
	\begin{aligned}
		(G+\epsilon Q)\circ\Phi_1-G&=\epsilon\sum_{l=0}^m\lambda^l\left(\frac{L^lH}{(l+1)!}+\frac{L^lQ}{l!}\right)+\mathcal R,\\
		\mathcal R&:=\epsilon\lambda^{m+1}\int_0^1\left(\frac{(1-\sigma)^{m+1}}{(m+1)!}L^{m+1}H+\frac{(1-\sigma)^m}{m!}L^{m+1}Q\right)\circ\Phi_\sigma\dd\sigma.
	\end{aligned}
\end{equation}

For $1\leq l\leq q_{\rm ord}$, we also define
\begin{equation}\label{Eq.trial-force-discrepancy}
	U_l^{\mathcal U}:=\frac{\mathcal U_l^a-\mathcal U_l-\epsilon_h\psi c\mathcal U_{l+1}[K]}{\epsilon_h\mu_h}.
\end{equation}

\begin{lemma}\label{Lem.trial-discrepancies}
	The quantities $U_X,(U_X)_t,(U_X)_{tt},U_G,U_l^{\mathcal U}$ ($1\leq l\leq q_{\rm ord}$) and $(F^a-F_*)/\mu_h$ with its first two time derivatives have representations with error \eqref{invrev:trial-error}.
\end{lemma}
\begin{proof}
	In \eqref{Eq.scaled-flow-taylor}, take $\lambda=\mu_h$, $\epsilon=\epsilon_h$, $L=\mathcal V_0$, $m=p+1$ and $Q=0$. For
	\[(G,T)=(X,F),\quad (G_p,\Pi F),\quad (\mathcal U_l,\mathcal U_{l+1}F),\quad 1\leq l\leq q_{\rm ord},\]
	where $(\mathcal U_{l+1}F)v:=\mathcal U_{l+1}[Fv]$, let
	\[H_T:=T(v_0+\mu_hv_1),\quad \mathcal T(T):=Tv_1+\sum_{k=2}^{p+2}\frac{\mu_h^{k-2}}{k!}\mathcal V_0^{k-1}H_T.\]
	By $V_\upsilon G=\epsilon_hH_T$, \eqref{Eq.scaled-flow-taylor} gives
	\begin{equation}\label{Eq.trial-common-Taylor}
		\begin{aligned}
		\frac{G\circ\Phi_1-G-\epsilon_hTv_0}{\epsilon_h\mu_h}&=\mathcal T(T)+\rho_T,\\
		\rho_T&:=\frac{\mu_h^{p+1}}{(p+2)!}\int_0^1(1-\sigma)^{p+2}(\mathcal V_0^{p+2}H_T)\circ\Phi_\sigma\dd\sigma.
		\end{aligned}
	\end{equation}
	The bounds for $\mathcal V_0$ preceding \eqref{Eq.scaled-flow-taylor}, with $p+2$ radius gaps, give
	\[\supp(\mathcal V_0^rH_T)\subset\supp\chi_h\quad(0\leq r\leq p+2),\qquad
\|\mathcal V_0^{p+2}H_T\|_{\mathcal I}\leq P^{p+3}.\]
	For $T=\mathcal U_{l+1}F$, \eqref{Eq.newton-chain-rule} uses force tensors only through order $(l+1)+(p+2)\leq q_{\rm ord}+p+3$. For $T=F$, the Leibniz rule gives the same bound with two time derivatives. By Lemma \ref{Lem.10.1} and \eqref{Eq.trial-common-Taylor},
	\begin{equation}\label{Eq.expansion-trial-remainder}
	\sum_{a=0}^2\|\partial_t^a\rho_F\|_{\mathcal I}+\|\rho_{\Pi F}\|_{\mathcal I}
	+\max_{1\leq l\leq q_{\rm ord}}\|\rho_{\mathcal U_{l+1}F}\|_{\mathcal I}\leq P(\mu_hP)^p.
	\end{equation}
	Lemma \ref{Lem.14.3} bounds the finite-sum errors by $Pe$, including two time derivatives for $T=F$. Together with \eqref{Eq.expansion-trial-remainder}, this gives the claimed errors in
	\begin{equation}\label{invrev:ux-expansion}
		U_X=\mathcal T(F)+\rho_F,\qquad U_l^{\mathcal U}=\mathcal T(\mathcal U_{l+1}F)+\rho_{\mathcal U_{l+1}F}.
	\end{equation}
	Differentiating \eqref{Eq14.13}, we obtain
	\begin{equation}\label{Eq14.14}
		\frac{F^a-F_*}{\mu_h}=\frac{\nabla_yU_X}{N_h}+\psi\frac{\nabla_y^{\circ,h}(cK)}{R_{h-1}}.
	\end{equation}
	Thus Lemma \ref{Lem.14.3} gives the representations of $F^a,(F^a-F_*)/\mu_h$ and their first two time derivatives. By \eqref{Eq10.3},
	\begin{equation}\label{Eq.trial-pressure-expansion}
		U_G=\mathcal T(\Pi F)+\rho_{\Pi F}+q\psi\frac{(F^a)^{-T}-F_*^{-T}}{\mu_h}\boldsymbol n+(F^a)^{-T}\Psi\frac{\nabla_y^{\circ,h}q}{R_{h-1}}.
	\end{equation}
	By \eqref{Eq.cofactor-difference},
	\[\frac{(F^a)^{-T}-F_*^{-T}}{\mu_h}=\mathfrak c\left(\frac{F^a-F_*}{\mu_h},F^a+F_*\right).
	\]
	Using \eqref{Eq14.14}, \eqref{EqGeometry.WindowSlowDerivative} and Lemma \ref{Lem.14.3} in \eqref{Eq.trial-pressure-expansion} proves the assertion for $U_G$.
\end{proof}

\begin{proof}[Proof of Lemma \ref{Lem.14.8}]
	By Lemma \ref{Lem.trial-discrepancies}, it remains to estimate the force tensors, the normalized Hessian difference and the residual. Equation \eqref{Eq.trial-force-discrepancy} gives
	\begin{equation}\label{Eq.trial-force-increment}
		\frac{\mathcal U_l^a-\mathcal U_l}{\mu_h}=\frac{\psi c\mathcal U_{l+1}[K]+\mu_hU_l^{\mathcal U}}{R_{h-1}}\quad(1\leq l\leq q_{\rm ord}).
	\end{equation}
	Hence both $\mathcal U_l^a$ and $(\mathcal U_l^a-\mathcal U_l)/\mu_h$ have representations with error \eqref{invrev:trial-error}.

	Put $H_1:=\Pi cK+qk$ and $\Pi_*:=\Pi+q\psi'k\otimes k$. Since $\Pi_*F_*=\Pi F+\psi'H_1\otimes\boldsymbol n$, differentiating \eqref{Eq14.13} and using \eqref{Eq.matrix-quotient-difference}, we obtain
	\begin{equation}\label{Eq14.15}
		\frac{\Pi^a-\Pi_*}{\mu_h}=\left(\frac{\nabla_yU_G}{N_h}+\psi\frac{\nabla_y^{\circ,h}H_1}{R_{h-1}}-\Pi_*\frac{F^a-F_*}{\mu_h}\right)(F^a)^{-1}.
	\end{equation}
	Moreover,
	\begin{equation}\label{Eq14.16}
		\frac{\widetilde\Pi^a-\widetilde\Pi_*}{\mu_h}=\frac{\Pi^a-\Pi_*}{\mu_h}+\frac{b\psi}{R_{h-1}}\mathcal U_2^a+\vartheta\frac{\mathcal U_2^a-\mathcal U_2}{\mu_h}.
	\end{equation}
	By \eqref{Eq14.14}-\eqref{Eq14.16}, \eqref{Eq.trial-force-increment} and Lemma \ref{Lem.14.3}, the normalized Hessian difference has the required representation.

	Substitute \eqref{Eq14.13}, \eqref{Eq.trial-force-discrepancy} with $l=1$, and $\vartheta^+-\vartheta=\epsilon_h b\psi$ into $E^a=X_{tt}^a+G_p^a+\vartheta^+\mathcal U_1^a$. The parent equation and \eqref{Eq10.2} cancel the terms of orders one and $\epsilon_h$. Thus
	\begin{equation}\label{Eq14.17}
		\frac{E^a}{\epsilon_h\mu_h}=(U_X)_{tt}+U_G+\vartheta U_1^{\mathcal U}+\frac{b\psi}{R_{h-1}}\left(\psi c\mathcal U_2[K]+\mu_hU_1^{\mathcal U}\right).
	\end{equation}
	Lemma \ref{Lem.trial-discrepancies} and Lemma \ref{Lem.14.3} give \eqref{invrev:trial-error} for \eqref{Eq14.17}. This proves Lemma \ref{Lem.14.8}.
\end{proof}

Fix $h$. On the original phase space, choose $P_i\geq1$ and define
\[s_0:=\epsilon_h\mu_hP_0,\quad s_{i+1}:=N_hP_is_i^2,\quad P_i\geq N_*Q_{e_i}^C/N_h.\]
By \eqref{EqGeometry.WaveTrialErrors} and \eqref{Eq8.12}, we may choose $P_0$ so that $\|E_0\|_{\mathcal I_{\varrho^{(0)}}}\leq s_0$; then $\|E_i\|_{\mathcal I_{\varrho^{(i)}}}\leq s_i$ for every $i$. For fixed $i$, the restriction estimate of Lemma \ref{Lem.12.3} gives $\|E_i/s_i\|_{\mathcal I}\leq P$ at a radius satisfying \eqref{Eq.expansion-scales}; $P_i$ also satisfies the bound for $P$ in \eqref{Eq.expansion-scales}. Iterating $N_hs_{i+1}=P_i(N_hs_i)^2$, we obtain
\[N_hs_i=(\mu_hP_0)^{2^i}\prod_{r=0}^{i-1}P_r^{2^{i-1-r}}.\]
In particular, for each fixed $i$,
\begin{equation}\label{Eq14.18}
	N_hs_i\leq P\mu_h^{2^i},\quad N_hs_i/\mu_h\leq P.
\end{equation}
Define the normalized correcting fields by
\[w_i:=-\mathcal R[F_i,\widetilde\Pi_i](F_i^TE_i),\quad v_i:=w_i/s_i,\quad g_{\pi,i}:=G_{\pi,i}/s_i.\]
For $-F_i^TE_i/s_i=f^m+f^e$ as in Definition \ref{Def.14.2}, we have
\[v_i=\mathcal R[F_i,\widetilde\Pi_i]f^m+\mathcal R[F_i,\widetilde\Pi_i]f^e.\]
We estimate the first inverse term by Lemma \ref{Lem.14.7}, the second by \eqref{Eq6.11}, \eqref{Eq6.12}, and $g_{\pi,i}$ by \eqref{Eq14.12}.
\begin{lemma}\label{Lem.14.9}
	Fix $q\geq3$ and $p\geq1$. Suppose at iterate $i$ the coefficient fields through order $q+p+3$ and the normalized differences in \eqref{Eq14.9} have representations with error $e_c$. Suppose $E_i/s_i$ has a representation in $\mathcal I$ with error $e_E$, and each of $v_i,\partial_tv_i,\partial_t^2v_i,g_{\pi,i}$ has a representation in $\mathcal I$ with error $e_v$. Assume that the amplitudes satisfy \eqref{Eq.phase-weight-estimates} with admissible bounds. At iterate $i+1$, the coefficients through order $q$, the normalized differences in \eqref{Eq14.9} and $E_{i+1}/s_{i+1}$ have representations with errors bounded by
	\begin{equation}\label{invrev:newton-transfer-error}
		P\left(e_c+e_E+e_v+(N_hs_iP)^p\right).
	\end{equation}
	The same conclusion holds for $(X^{(i+1)}-X^{(i)})/s_i$, with two time derivatives, and $(G_p^{(i+1)}-G_p^{(i)})/s_i$. The bounds hold at a smaller radius satisfying \eqref{Eq.expansion-scales}.
\end{lemma}

The following lemmas use the hypotheses of Lemma \ref{Lem.14.9}.

\begin{lemma}\label{Lem.iterate-Taylor}
	We define $L:=v_i\cdot(\nabla_y/N_h)$ and take $(G^{(i)},H,Q)$ from
	\[(X^{(i)},Fv_i,0),\quad (G_p^{(i)},\Pi Fv_i,g_{\pi,i}),\quad (\mathcal U_a^{(i)},\mathcal U_{a+1}^{(i)}[Fv_i],0),\quad 1\leq a\leq q,\]
	where $F,\Pi$ are evaluated at iterate $i$. Then
	\begin{equation}\label{Eq.iterate-Taylor}
		G^{(i+1)}-G^{(i)} =s_i\sum_{l=0}^{p}(N_hs_i)^l\left(\frac{L^lH}{(l+1)!} +\frac{L^lQ}{l!}\right)+\rho_G .
	\end{equation}
	For $G^{(i)}=X^{(i)},G_p^{(i)},\mathcal U_a^{(i)}$, respectively, denote $\rho_G$ in \eqref{Eq.iterate-Taylor} by $\rho_1,\rho_2,\rho_{3,a}$. Then
	\begin{equation}\label{Eq.iterate-Taylor-remainder}
		\sum_{a=0}^2\|\partial_t^a\rho_1\|_{\mathcal I} +\|\rho_2\|_{\mathcal I} +\max_{1\le a\le q}\|\rho_{3,a}\|_{\mathcal I} \leq N_hs_i^2P(N_hs_iP)^p.
	\end{equation}
\end{lemma}
\begin{proof}
	Since $V_{w_i}=N_hs_iL$ and $V_{w_i}G^{(i)}=s_iH$, take $(\epsilon,\lambda,m)=(s_i,N_hs_i,p)$ in \eqref{Eq.scaled-flow-taylor}. This gives \eqref{Eq.iterate-Taylor}. Lemma \ref{Lem.14.3}(b), with $p+1$ radius gaps, and the Leibniz rule yield
	\begin{equation}\label{Eq.expansion-iterate-composition}
	\begin{aligned}
	&\|L^{p+1}H\|_{\mathcal I}+\|L^{p+1}Q\|_{\mathcal I}
	+\sum_{a=1}^2\|\partial_t^a L^{p+1}(Fv_i)\|_{\mathcal I}\leq P^{p+2},\\
	&N_*^{(h)}\sum_{a=0}^2\|\partial_t^aw_i\|_{\mathcal A}\leq PN_hs_i\leq P^2\mu_h^{2^i},
	\end{aligned}
	\end{equation}
	where the second line follows from \eqref{Eq14.18}. Thus Proposition \ref{Prop.7.3} and Lemma \ref{Lem.7.5} apply at smaller admissible radii. Inserting \eqref{Eq.expansion-iterate-composition} into the remainder of \eqref{Eq.scaled-flow-taylor}, we get \eqref{Eq.iterate-Taylor-remainder} from
	\[s_i(N_hs_i)^{p+1}P^{p+2}=N_hs_i^2P^2(N_hs_iP)^p,\]
	with $P$ increased by a fixed power.
\end{proof}

\begin{lemma}\label{Lem.iterate-residual}
	The normalized residual $E_{i+1}/s_{i+1}$ has a representation in $\mathcal I$ with error \eqref{invrev:newton-transfer-error}.
\end{lemma}
\begin{proof}
	By \eqref{Eq6.1} and $w_i=s_iv_i$, $E_i+s_i((Fv_i)_{tt}+\widetilde\Pi Fv_i+g_{\pi,i})=0$. Thus \eqref{Eq.iterate-Taylor} in the residual formula \eqref{Eq8.3} gives
	\begin{equation}\label{Eq14.19}\begin{aligned}
			\frac{E_{i+1}}{N_hs_i^2}
			&=\partial_t^2\sum_{k=2}^{p+1}\frac{(N_hs_i)^{k-2}}{k!}L^{k-1}(Fv_i)\\
			&\quad+\sum_{k=2}^{p+1}\frac{(N_hs_i)^{k-2}}{k!}
				\left(L^{k-1}(\Pi Fv_i)+\vartheta L^{k-1}(\mathcal U_2[Fv_i])\right)\\
			&\quad+\sum_{k=1}^{p}\frac{(N_hs_i)^{k-1}}{k!}L^kg_{\pi,i}+\rho_4,
				\quad \|\rho_4\|_{\mathcal I}\le P(N_hs_iP)^p.
		\end{aligned}\end{equation}
	Since $s_{i+1}=N_hP_i s_i^2$ with $P_i\geq1$, it suffices to estimate \eqref{Eq14.19}. For the force terms, the Leibniz rule and \eqref{Eq.newton-chain-rule} with $w=v_i/N_h$ give $L\mathcal U_a=N_h^{-1}\mathcal U_{a+1}[Fv_i]$. Thus all tensors required at output order $q$ have order at most $q+p+3$. Lemma \ref{Lem.14.3} and the bound for $\rho_4$ give \eqref{invrev:newton-transfer-error}.
\end{proof}

\begin{proof}[Proof of Lemma \ref{Lem.14.9}]
	Define
	\[A_i:=s_i^{-1}(X^{(i+1)}-X^{(i)}),\quad B_i:=s_i^{-1}(G_p^{(i+1)}-G_p^{(i)}),\quad H_i:=s_i^{-1}(\mathcal U_2^{(i+1)}-\mathcal U_2^{(i)}).\]
	By \eqref{Eq.iterate-Taylor}, \eqref{Eq.iterate-Taylor-remainder} and Lemma \ref{Lem.14.3},
	\begin{equation}\label{Eq.expansion-primary-error}
	\begin{aligned}
	&\sum_{a=0}^2\|(\partial_t^aA_i)^e\|_{\mathcal I}+\|B_i^e\|_{\mathcal I}+\|H_i^e\|_{\mathcal I}\\
	&\leq P(e_c+e_v)+s_i^{-1}\left(\sum_{a=0}^2\|\partial_t^a\rho_1\|_{\mathcal I}+\|\rho_2\|_{\mathcal I}+\max_{1\leq a\leq q}\|\rho_{3,a}\|_{\mathcal I}\right)\\
	&\leq P\big(e_c+e_v+(N_hs_iP)^p\big),
	\end{aligned}
	\end{equation}
	where $N_hs_i\leq P\mu_h^{2^i}\leq1$ by \eqref{Eq14.18}. Differentiating the definition of $A_i$ gives
	\[\partial_t^a(F^{(i+1)}-F^{(i)})=N_hs_i\frac{\nabla_y\partial_t^a A_i}{N_h}\quad(0\leq a\leq2).\]
	For the force tensors use \eqref{Eq.iterate-Taylor} with $G=\mathcal U_l^{(i)}$. For $\Pi$, by \eqref{Eq.matrix-quotient-difference},
	\[\Pi^{(i+1)}-\Pi^{(i)}=N_hs_i\left(\frac{\nabla_y B_i}{N_h}-\Pi^{(i)}\frac{\nabla_y A_i}{N_h}\right)(F^{(i+1)})^{-1}.\]
	Since $(F^{(i+1)})^{-1}=(\operatorname{cof}F^{(i+1)})^T$, the normalized differences at iterate $i+1$ satisfy
	\begin{align*}
		\frac{\partial_t^a(F^{(i+1)}-F_*)}{\mu_h}&=\frac{\partial_t^a(F^{(i)}-F_*)}{\mu_h}+\frac{N_hs_i}{\mu_h}\frac{\nabla_y\partial_t^a A_i}{N_h}\quad(0\leq a\leq2),\\
		\frac{\widetilde\Pi^{(i+1)}-\widetilde\Pi_*}{\mu_h}&=\frac{\widetilde\Pi^{(i)}-\widetilde\Pi_*}{\mu_h}+\frac{N_hs_i}{\mu_h}\left(\frac{\nabla_y B_i}{N_h}-\Pi^{(i)}\frac{\nabla_y A_i}{N_h}\right)(F^{(i+1)})^{-1}+\frac{s_i}{\mu_h}\vartheta H_i.
	\end{align*}
	By \eqref{Eq14.18}, $N_hs_i/\mu_h+s_i/\mu_h\leq P$, and the ratios are independent of time. By \eqref{Eq.expansion-primary-error} and Lemma \ref{Lem.14.3}, these formulas give error $P(e_c+e_v+(N_hs_iP)^p)$ for \eqref{Eq14.9} and its required time derivatives. Equations \eqref{Eq.iterate-Taylor}, \eqref{Eq.iterate-Taylor-remainder} give the other coefficients. Lemma \ref{Lem.iterate-residual} then proves \eqref{invrev:newton-transfer-error}.
\end{proof}

 To pass to the exact wave, we use the tail estimate \eqref{Eq.mixed-tail}. We also need estimates for the inverse when the coefficients are changed from $(F^w,\widetilde\Pi^w)$ to $(\widehat F,\widehat{\widetilde\Pi})$ by Lemma \ref{Lem.12.2}.

\begin{lemma}\label{Lem.14.10}
	Let two Lagrangian triples satisfy Lemma \ref{Lem.6.1} on the same space and interval. Let $P$ bound all the quantities in that lemma, for both triples, and the $\mathcal A_\varrho$ norms of $F,F_t,F_{tt},\widetilde\Pi,\widehat F,\widehat F_t,\widehat F_{tt},\widehat{\widetilde\Pi}$. Assume \eqref{Eq.expansion-scales} and define
	\[\delta:=\max\left\{\max_{0\leq q\leq2}\|\partial_t^q(\widehat F-F)\|_{\mathcal A_\varrho},\|\widehat{\widetilde\Pi}-\widetilde\Pi\|_{\mathcal A_\varrho}\right\}.
	\]
	Then, at a smaller radius satisfying \eqref{Eq.expansion-scales},
	\[\sum_{q=0}^2\|\partial_t^q(\widehat{\mathcal R}f-\mathcal Rf)\|_{\mathcal I}+\|\widehat G_\pi-G_\pi\|_{\mathcal I}\leq P\delta\|f\|_{\mathcal I_\varrho},
	\]
	where $G_\pi,\widehat G_\pi$ are defined by \eqref{Eq14.12} for the same source $f$.
\end{lemma}
\begin{proof}
	Put $L:=L[F,\widetilde\Pi]$ and $\widehat L:=L[\widehat F,\widehat{\widetilde\Pi}]$. By \eqref{Eq.mixed-coefficients}, $\max_{0\leq q\leq2}\|\widehat C_q-C_q\|_{\mathcal A_\varrho}\leq P\delta$. Apply \eqref{Eq6.11}, \eqref{Eq6.12} twice to the resolvent identity \eqref{Eq.mixed-resolvent}, at radii $\varrho'<\varrho''<\varrho$ satisfying \eqref{Eq6.14}. We obtain
	\begin{equation}\label{Eq.expansion-inverse-difference}
	\sum_{l=0}^2\|\partial_t^l(\widehat{\mathcal R}f-\mathcal Rf)\|_{\mathcal I_{\varrho'}}
	\leq P\sum_{l=0}^2\|\widehat C_l-C_l\|_{\mathcal A_\varrho}\|\partial_t^l\mathcal Rf\|_{\mathcal I_{\varrho''}}
	\leq P\delta\|f\|_{\mathcal I_\varrho}.
	\end{equation}
	By \eqref{Eq14.12},
	\begin{align*}
	\widehat G_\pi-G_\pi
	&=(\widehat F^{-T}-F^{-T})(f-L\mathcal Rf)+\widehat F^{-T}\big((L-\widehat L)\mathcal Rf+\widehat L(\mathcal R-\widehat{\mathcal R})f\big).
	\end{align*}
	Use \eqref{Eq.cofactor-difference}, \eqref{Eq.expansion-inverse-difference} and Lemma \ref{Lem.6.5} to obtain
	\begin{align*}
	\|\widehat G_\pi-G_\pi\|_{\mathcal I_{\varrho'}}
	&\leq P\|\widehat F^{-T}-F^{-T}\|_{\mathcal A_\varrho}\|f\|_{\mathcal I_\varrho}\\
	&\quad+P\sum_{l=0}^2\Big(\|\widehat C_l-C_l\|_{\mathcal A_\varrho}\|\partial_t^l\mathcal Rf\|_{\mathcal I_{\varrho''}}
	+\|\partial_t^l(\widehat{\mathcal R}-\mathcal R)f\|_{\mathcal I_{\varrho'}}\Big)\\
	&\leq P\delta\|f\|_{\mathcal I_\varrho}.
	\end{align*}
\end{proof}

At level $h$, let $(X^w,G_p^w)$ be the exact wave and $(\widehat X,\widehat G_p)$ the fields from Lemma \ref{Lem.12.2}. By \eqref{Eq.force-tensor-difference} and \eqref{Eq.expansion-interpolated-force}, for each fixed $q$ we have
\[\max_{1\leq a\leq q}\|\widehat{\mathcal U}_a-\mathcal U_a^w\|_{\mathcal I}\leq P\|\widehat X-X^w\|_{\mathcal I}
\]
at a smaller admissible radius. By \eqref{Eq.stage-velocity-correction}, $k_{h-1}\to\infty$, and Lemma \ref{Lem.14.10}, for every fixed $A'>0$ and inputs of amplitude one, on the common phase space of Subsection \ref{Subsec.weights},
\begin{equation}\label{Eq.rev13.velocity-expansion-error}
	\begin{aligned}
		&\max_{T\in\mathcal C'}\|\widehat T-T^w\|_{\mathcal I}+\max_{1\leq a\leq q}\|\widehat{\mathcal U}_a-\mathcal U_a^w\|_{\mathcal I}\\
		&\quad+\sum_{l=0}^2\|\partial_t^l(\widehat{\mathcal R}-\mathcal R^w)f\|_{\mathcal I}+\|\widehat G_\pi-G_\pi^w\|_{\mathcal I}\leq N_J^{-A'}.
	\end{aligned}
\end{equation}
for sufficiently large $J$. In Definition \ref{Def.14.2} these increments contribute only to $f^e$.

\begin{proposition}\label{Prop.14.11}
	Fix $m,K\in\mathbb Z_{\geq0}$, $q\in\mathbb Z_{\geq3}$, $B>0$ and $C_{\rm in}>0$. For sufficiently large $J$, the following statements hold on the common space of Subsection \ref{Subsec.weights}, at radii satisfying \eqref{Eq.expansion-scales}.
	\begin{enumerate}[label=\textup{(\roman*)}]
		\item For the accepted solutions, trials, Newton iterates $0\leq i\leq K$ and corrected waves, the fields
		\[F,F_t,F_{tt},\widetilde\Pi,\mathcal U_1,\ldots,\mathcal U_q\]
		and the normalized differences in \eqref{Eq14.9} satisfy Definition \ref{Def.14.2} with error $N_J^{-B}$. For $\vartheta,g$, use \eqref{Eq.expansion-label-zero}. The remaining coefficients follow by Lemma \ref{Lem.14.3} from
	\[(F^{-1})^T=\operatorname{cof}F,\qquad M=F_tF^{-1},\qquad \Pi=\widetilde\Pi-\vartheta\mathcal U_2.\]
		\item The normalized trial and Newton residuals, $U_X,U_G$, and the normalized corrections and increments through index $K$ have representations in $\mathcal I$ of accuracy $N_J^{-B}$, with the time derivatives specified in Lemmas \ref{Lem.14.8} and \ref{Lem.14.9}.
		\item For each of these Lagrangian triples at level $h$ and every $\tau\in[\tau_{\min},U_h]$, let $f$ be equivariant and satisfy \eqref{Eq.phase-weight-estimates} in $\mathcal I$ with $a\geq0$. Suppose
	\begin{equation}\label{Eq.expansion-input-class}
	\log(P_f/\varrho_f)\leq D_{\rm in},\qquad D_{\rm in}:=C_{\rm in}\nu^{C_{\rm in}}(L_J+1).
	\end{equation}
	Then $\partial_t^l\mathcal R f$ ($0\leq l\leq2$) and $G_\pi$ have representations of amplitude $Pa$, with
	\begin{equation}\label{Eq.expansion-inverse-accuracy}
	\max\left\{\max_{0\leq l\leq2}\|(\partial_t^l\mathcal Rf)^e\|_{\mathcal I},\|G_\pi^e\|_{\mathcal I}\right\}\leq aN_J^{-B}.
	\end{equation}
	\end{enumerate}
	The constants, radii and lower threshold for $J$ depend only on $m,K,q,B,C_{\rm in}$ and the bounds in Subsection \ref{Subsec.weights}, uniformly in $f,a,\tau$.
\end{proposition}

We induct on $h-h_0=0,\ldots,m$, proving the assertions for each fixed $(k,q,B,C_{\rm in})$. Put $\mathcal R_i:=\mathcal R[F_i,\widetilde\Pi_i]$ and
\[T_i:=\{\partial_t^lF_i,\partial_t^l\Delta F_i\ (0\leq l\leq2),\ \widetilde\Pi_i,\Delta\widetilde\Pi_i,\ \mathcal U_a^{(i)}\ (1\leq a\leq q),\ E_i/s_i\},\]
with the fixed reference fields of \eqref{Eq14.9}. The order of proof is
\begin{equation}\label{invrev:node-order}
\begin{aligned}
&\text{parent coefficients and inverse}\ \Longrightarrow\ T_0\ \Longrightarrow\ \mathcal R_0,\\
&(T_i,\mathcal R_i)\ \Longrightarrow\ (v_i,g_{\pi,i})\ \Longrightarrow\ T_{i+1}\ \Longrightarrow\ \mathcal R_{i+1}\quad(0\leq i<k).
\end{aligned}
\end{equation}
Every inverse expansion uses the parent inverse; the ordinary inverse bounds and coercivity follow already from Proposition \ref{Prop.8.5}. We use $\tau\in[\tau_{\min},U_h]$ for inverse estimates and $\tau=U_h$ for corrections. All larger orders and accuracies requested below are fixed before $J$. Their largest tensor order is $q_{\max}$ in Subsection \ref{Subsec.weights}; the radii may depend on these orders.

\begin{lemma}\label{Lem.finite-Newton-expansion}
	Suppose the coefficient and inverse assertions of Proposition \ref{Prop.14.11} hold for the accepted solution at level $h-1$, for every fixed accuracy, tensor order and input class. Then for every fixed $k,q,B,C_{\rm in}$, the fields in $T_i$, the inverse $\mathcal R_i$ ($0\leq i\leq k$), and the normalized primary increments ($i<k$) satisfy the corresponding assertions with error $N_J^{-B}$.
\end{lemma}
\begin{proof}
	For the output $(q,B,C_{\rm in})$, choose
	\begin{equation}\label{Eq.expansion-requests}
	 p\eta>B+16,\qquad q':=q+p+3,\qquad e_*:=N_J^{-B-16},\qquad A':=B+4.
	\end{equation}
	Use the parent coefficient estimates through order $q'$ and the parent inverse estimates for the input classes in Lemma \ref{Lem.14.7}, with error $e_*$. For $i=0$, Lemma \ref{Lem.14.8} and \eqref{Eq14.2} give
	\begin{align*}
	&e_c+\|(E_0/s_0)^e\|_{\mathcal I}+\sum_{l=0}^2\|(\partial_t^lU_X)^e\|_{\mathcal I}+\|U_G^e\|_{\mathcal I}\leq P\big(e_*+(\mu_hP)^p\big)\leq N_J^{-B-14},
	\end{align*}
	where $e_c$ bounds the coefficient errors, including \eqref{Eq14.9}, and $s_0\geq\epsilon_h\mu_h$. Hence
	\[e_c,e_o\leq N_J^{-A'-4},\qquad p\eta>A'+4,\]
	so Lemma \ref{Lem.14.7} gives \eqref{Eq.expansion-inverse-accuracy} for $\mathcal R_0$, with $B+4$ in place of $B$.

	For $i\to i+1$, use the assertions at $i$ through order $q'$ and with error $e_*$. Lemma \ref{Lem.14.3} gives
	\[f:=-F_i^TE_i/s_i=f^m+f^e,\qquad \|f^e\|_{\mathcal I}\leq Pe_*,\qquad v_i=\mathcal R_if^m+\mathcal R_if^e.\]
	Apply \eqref{Eq.expansion-inverse-accuracy} at $i$ to $f^m$, \eqref{Eq6.11}, \eqref{Eq6.12} to $f^e$, and \eqref{Eq14.12} to the pressure increment. Then
	\begin{equation}\label{Eq.expansion-correction-error}
	 e_v:=\sum_{l=0}^2\|(\partial_t^lv_i)^e\|_{\mathcal I}+\|g_{\pi,i}^e\|_{\mathcal I}
	\leq P^2e_*\leq N_J^{-B-14}.
	\end{equation}
	Since $(N_hs_iP)^p\leq N_J^{-p\eta}$ by \eqref{Eq14.18}, \eqref{Eq14.2}, Lemma \ref{Lem.14.9}, \eqref{Eq.expansion-primary-error} and \eqref{Eq.expansion-correction-error} yield
	\begin{equation}\label{Eq.expansion-next-errors}
	\begin{aligned}
	&\max_{T\in T_{i+1}\setminus\{E_{i+1}/s_{i+1}\}}\|T^e\|_{\mathcal A}
	+\|(E_{i+1}/s_{i+1})^e\|_{\mathcal I}+\sum_{l=0}^2\|(\partial_t^l A_i)^e\|_{\mathcal I}+\|B_i^e\|_{\mathcal I}\\
	&\qquad\qquad\leq P\big(e_*+e_v+N_J^{-p\eta}\big)\leq N_J^{-B-12}.
	\end{aligned}
	\end{equation}
	Use \eqref{Eq.expansion-next-errors} and the parent inverse error $e_o\leq e_*$ in Lemma \ref{Lem.14.7}, with $A'$ from \eqref{Eq.expansion-requests}. This proves the assertion for $\mathcal R_{i+1}$ and completes \eqref{invrev:node-order}.
\end{proof}

\begin{lemma}\label{Lem.exact-wave-expansion}
	Under the hypothesis of Lemma \ref{Lem.finite-Newton-expansion}, the corrected wave and the accepted solution satisfy the coefficient and inverse assertions of Proposition \ref{Prop.14.11}.
\end{lemma}
\begin{proof}
	Fix $B,q,C_{\rm in}$ and choose $2^k\eta>B+12$. By Lemma \ref{Lem.newton-admissibility}, \eqref{Eq.force-tensor-difference} and \eqref{Eq.expansion-interpolated-force} through order $q+1$, followed by Lemma \ref{Lem.12.3}(a),
	\begin{equation}\label{Eq.expansion-tail-estimates}
	\begin{aligned}
	&\sum_{l=0}^2\|\partial_t^l(F^w-F^{(k)})\|_{\mathcal I}+\|\widetilde\Pi^w-\widetilde\Pi^{(k)}\|_{\mathcal I}\leq Px_k,\\
	&\sum_{l=0}^2\|\partial_t^l(X^w-X^{(k)})\|_{\mathcal I}+\|G_p^w-G_p^{(k)}\|_{\mathcal I}+\max_{1\leq a\leq q}\|\mathcal U_a^w-\mathcal U_a^{(k)}\|_{\mathcal I}\leq PN_*^{-1}x_k,\\
	&x_k\leq(P\mu_h)^{2^k}\leq N_J^{-2^k\eta},\qquad P\mu_h^{-1}x_k\leq N_J^{-B-10}.
	\end{aligned}
	\end{equation}
	The last line follows from \eqref{Eq8.14}, \eqref{Eq14.2} and the trial residual bound; the tail and trace factors satisfy \eqref{Eq.expansion-scales}. Apply Lemma \ref{Lem.finite-Newton-expansion} with accuracy $N_J^{-B-12}$ and Lemma \ref{Lem.14.10}. By \eqref{Eq.expansion-tail-estimates}, the coefficient errors, including \eqref{Eq14.9}, and the amplitude-one inverse error for the exact wave are bounded by
	\[P\big(N_J^{-B-12}+\mu_h^{-1}x_k\big)\leq N_J^{-B-8}.\]
	For the accepted solution, use \eqref{Eq.rev13.velocity-expansion-error} with $A'>B+16$. Since $\mu_h^{-1}\leq N_J$, its error is at most
	\[N_J^{-B-8}+\mu_h^{-1}N_J^{-A'}\leq N_J^{-B-8}+N_J^{1-A'}\leq N_J^{-B}.\]
\end{proof}

\begin{proof}[Proof of Proposition \ref{Prop.14.11}]
	At level $h_0-1$, every coefficient $T$ and source $f$ are independent of $\zeta_{h_0},\ldots,\zeta_J$. By Remark \ref{Rmk.7.6},
	\[Z_lT=Z_l\mathcal Rf=Z_lG_\pi=0\quad(h_0\leq l\leq J),\qquad T^m=T,\quad T^e=0.\]
	The inverse bounds follow from \eqref{Eq6.11}, \eqref{Eq6.12}, also with zero error. Lemmas \ref{Lem.finite-Newton-expansion}, \ref{Lem.exact-wave-expansion} prove the steps $h=h_0,\ldots,J$; take $k\geq K+1$ for the increments.

	For the radii, by \eqref{Eq.rev14.working-radius} choose
	\[\varrho_0:=\min(\varrho_f,\varrho_c),\qquad \varrho_{\rm inv}:=\varrho_0/P^C,\qquad e:=\varrho_{\rm inv}/4.\]
	Then \eqref{Eq6.14} holds at $\varrho_{\rm inv}$. Apply \eqref{Eq6.11}, \eqref{Eq6.12} there; products and derivatives use fixed fractions of the resulting radius. Corollary \ref{Cor.6.13} and Lemma \ref{Lem.14.3} give, for each operation in \eqref{invrev:node-order},
	\begin{equation}\label{Eq.expansion-radius-propagation}
	\log P_{\rm out}+\log\varrho_{\rm out}^{-1}\leq C\nu^C\bigl(1+\log P_{\rm in}+\log\varrho_{\rm in}^{-1}\bigr).
	\end{equation}
	For a fixed output, \eqref{invrev:node-order}, \eqref{Eq.expansion-requests} require finitely many derivatives and applications of Lemma \ref{Lem.14.6}. Their total number $n$ and largest tensor order $q_{\max}$ are independent of $J,f,a,\tau$. With $D_{\rm in}$ from \eqref{Eq.expansion-input-class}, put
	\begin{equation}\label{Eq.expansion-input-propagation}
	\begin{aligned}
	D_0&:=2D_{\rm in}+C\nu^C(L_J+1),\qquad D_{r+1}:=C\nu^C(1+D_r),\\
	\log P_r+\log\varrho_r^{-1}&\leq D_r\leq(2C\nu^C)^r(D_0+1)\leq C_r\nu^{C_r}(L_J+1)\quad(0\leq r\leq n).
	\end{aligned}
	\end{equation}
	The initial choices $\varrho_f=\mathrm e^{-D_{\rm in}}$, $P_f=\mathrm e^{D_{\rm in}}$ cover all inputs in \eqref{Eq.expansion-input-class}. Formula \eqref{Eq.expansion-input-propagation} fixes a class $C_r$ for every source to which an earlier inverse is applied. Choose those earlier estimates first, and then take $J\geq\max_{r\leq n}J_0^{(r)}$, where $J_0^{(r)}$ is the threshold for the $r$th estimate. The constants $C_r$, thresholds and radii are independent of $f,a,\tau$. Linearity gives the result for $a>0$ by applying it to $f/a$; for $a=0$, \eqref{Eq.phase-weight-estimates} gives $f=0$.
\end{proof}

\section{Smooth convergence}\label{Sec.convergence}

We prove \eqref{Eq.road-summability} by the decomposition in Subsection \ref{Subsec.convergence-road}, the weights \eqref{Eq14.4} and the trace estimate below.

\subsection{Sobolev convergence}\label{Subsec.summable}

\begin{lemma}\label{Lem.15.1}
	Let $\mathcal Y:=\R^3\times\T^\nu$ with the family $\mathcal V_{\rm ax}$ for carriers $m_1,\ldots,m_\nu$. Suppose $J\subset\{1,\ldots,\nu\}$, $Z_iG=0$ for $i\in J$, and $\|G\|_{\mathcal H^\circ_\varrho}<\infty$ for $0<\varrho\leq c_0\varrho_\chi$. Then for every $s\in\mathbb Z_{\geq0}$,
	\begin{equation}\label{Eq15.1}
		\|G(\cdot,0)\|_{H^s(\mathbb R^3)} \le\left(\frac{C(\nu+s+3)}\varrho\right)^{C(\nu+s+3)} (N_*^J)^s\|G\|_{\mathcal H^\circ_\varrho},\quad N_*^J:=3+\sum_{i\notin J}|m_i|.
	\end{equation}
	Moreover, $G(\cdot,0)\in C_tH^s$. For a positive time weight $w$, the same estimate holds for $G/w$ whenever $\|G\|_{\mathcal H^\circ_\varrho[w]}<\infty$.
\end{lemma}

\begin{proof}
	By Remark \ref{Rmk.7.6} and \eqref{Eq8.11}, for $s\geq1$ and $\varrho_l:=\varrho(1-l/(4s))$,
	\begin{equation}\label{Eq.rev16.trace-derivatives}
		\|\nabla_y^lG\|_{\mathcal H^\circ_{3\varrho/4}}
		\leq\|\nabla_y^lG\|_{\mathcal H^\circ_{\varrho_l}}
		\leq\left(\frac{CN_*^Js^2}{\varrho^2}\right)^l\|G\|_{\mathcal H^\circ_\varrho}
		\quad(0\leq l\leq s).
	\end{equation}
	For $s=0$, use monotonicity in $\varrho$. Lemma \ref{LemA.2}(b) and \eqref{Eq.rev16.trace-derivatives} give
	\[
		\|\nabla_y^lG(\cdot,0)\|_{L^2}
		\leq\left(\frac{C(\nu+1)}\varrho\right)^{2\nu}
		\left(\frac{CN_*^J(s+1)^2}{\varrho^2}\right)^l\|G\|_{\mathcal H^\circ_\varrho},
	\]
	which proves \eqref{Eq15.1} after summing over $0\leq l\leq s$. The finite-order trace estimate in Lemma \ref{LemA.2}(b) also gives
	\[
		\|G(t,\cdot,0)-G(t',\cdot,0)\|_{H^s}
		\leq C_{s,\nu}\sum_{|\alpha|\leq s}\sum_{\beta\in\{0,1\}^{\nu}}
		\|\partial_y^\alpha Z^\beta(G(t)-G(t'))\|_{L^2}\longrightarrow0
	\]
	as $t'\to t$, by the time-continuity convention after \eqref{Eq6.10} and \eqref{Eq7.1}. Finally,
	\[\partial_y^\alpha Z^\beta(G/w)=w^{-1}\partial_y^\alpha Z^\beta G;\]
	apply \eqref{Eq15.1} to $G/w$.
\end{proof}

Fix $s\in\mathbb Z_{\geq0}$ and $0<S<T$. Choose $m\in\mathbb Z_{\geq0}$ with
\begin{equation}\label{Eq.rev16.window-parameters}
	q=6/5,\qquad \kappa_s:=\tfrac16-sq^{-(m+1)}>0,\qquad A:=s+4.
\end{equation}
In Proposition \ref{Prop.14.11}, take $J=j$, $N=N_j$ and $j-m\leq h\leq j$. By \eqref{Eq14.1}, \eqref{Eq.expansion-scales} and \eqref{Eq15.1}, all norm and trace factors are $N^{o(1)}$.

\begin{lemma}\label{Lem.window-decomposition}
	Let $\mathsf X\in\{X,X_t,X_{tt},G_p\}$ and let $\mathsf X^w,\mathsf X^*$ be as defined in Subsection \ref{Subsec.convergence-road}. We compare the fields after restricting and extending to the common phase space of Subsection \ref{Subsec.weights}. Define
	\begin{align*}
		\Delta_j^{\rm pr}&:=\mathsf X^*-\mathsf X_{j-1},&
			\Delta_j^{\rm ord}&:=\mathsf X^w-\mathsf X^*,&
			\Delta_j^{\rm res}&:=\mathsf X_j-\mathsf X^w .
	\end{align*}
	Then $\|\Delta_j^{\rm pr}\|_{\mathcal I[w_j]}\leq N^{-1}P$. There exist $V_{\rm base},V_h,\mathcal R_j$ such that
	\begin{equation}\label{Eq15.2}
		\begin{gathered}
			\Delta_j^{\rm ord}=V_{\rm base}+\sum_{h=j-m}^jV_h+\mathcal R_j,\\
			\|V_{\rm base}\|_{\mathcal I}+\sum_{h=j-m}^j\|V_h\|_{\mathcal I[w_h]}
				\le N^{-7/6+o(1)},\quad
				\|\mathcal R_j\|_{\mathcal I}\le N^{-A}.
		\end{gathered}
	\end{equation}
	$V_{\rm base}$ is independent of $\zeta_{j-m},\ldots,\zeta_j$, and
	\begin{equation}\label{Eq.summability-res-velocity}
		\|\Delta_j^{\rm res}\|_{\mathcal I}\leq N^{o(1)}\mathrm e^{-k_{j-1}S_{j-1}/2}.
	\end{equation}
\end{lemma}
\begin{proof}
	We define $K:=F_{j-1}\boldsymbol l_j$ and $k:=F_{j-1}^{-T}\boldsymbol n_j$ with the vectors of \eqref{Eq10.1} for $n=n_j$. By Lemmas \ref{Lem.14.1} and \ref{Lem.14.3}\textup{(d)},
	\begin{align*}
		&\sum_{q=0}^2\|\partial_t^q(\epsilon_j\psi_j c_jK)\|_{\mathcal I[w_j]}
			+\|\epsilon_j\psi_j(\Pi_{j-1}c_jK+q_j k)\|_{\mathcal I[w_j]}
			\leq N^{-1}P .
	\end{align*}
	Consequently $\|\Delta_j^{\rm pr}\|_{\mathcal I[w_j]}\leq N^{-1}P$. Define $\mathsf X^{(i)}$ from $(X_j^{(i)},G_{p,j}^{(i)})$ in the same way as $\mathsf X^w$, and put
	\[U:=\frac{\mathsf X^a-\mathsf X^*}{\epsilon_j\mu_j}.\]
	Thus $U$ is $U_X,(U_X)_t,(U_X)_{tt}$ or $U_G$ in \eqref{Eq14.13}. Let $\eta$ be as in \eqref{Eq14.2} and choose a fixed $i_0$ with $2^{i_0}\eta>A+12$. By Proposition \ref{Prop.14.11}\textup{(ii)} with $(B,q,K)=(A+4,3,i_0)$, the main parts of $U$ and $(\mathsf X^{(i+1)}-\mathsf X^{(i)})/s_i$, $i<i_0$, satisfy \eqref{Eq.phase-weight-estimates} with amplitude one and errors at most $N^{-A-4}$.

	By \eqref{Eq14.18}, $s_i\leq\epsilon_j\mu_jP$ for fixed $i$. The Newton tail \eqref{Eq.mixed-tail}, followed by restriction using Lemma \ref{Lem.12.3}(a), gives
	\begin{equation}\label{Eq.window-Newton-tail}
		\|\mathsf X^w-\mathsf X^{(i_0)}\|_{\mathcal I}
		\leq P(P\mu_j)^{2^{i_0}}\leq PN^{-2^{i_0}\eta}\leq N^{-A-3}.
	\end{equation}
	By \eqref{Eq14.1}, the restriction factors are $N^{o(1)}$. Set
	\begin{equation}\label{Eq.rev16.window-main}
		V:=\epsilon_j\mu_j U_{\rm main}
		+\sum_{i<i_0}s_i\left(\frac{\mathsf X^{(i+1)}-\mathsf X^{(i)}}{s_i}\right)_{\rm main},
		\qquad \mathcal R_j:=\Delta_j^{\rm ord}-V.
	\end{equation}
	Take the projections $V_{\rm base},V_h$ in \eqref{Eq14.5}. By \eqref{Eq14.18}, \eqref{Eq.stage-mu-asymptotic} and \eqref{Eq.rev16.window-main},
	\[
		\|V_{\rm base}\|_{\mathcal I}+\sum_{h=j-m}^j\|V_h\|_{\mathcal I[w_h]}
		\leq P\left(\epsilon_j\mu_j+\sum_{i<i_0}s_i\right)\leq N^{-7/6+o(1)}.
	\]
	Moreover,
	\begin{align*}
		&\mathcal R_j=\mathsf X^w-\mathsf X^{(i_0)}+\epsilon_j\mu_j(U-U_{\rm main})+\sum_{i<i_0}s_i\left[\frac{\mathsf X^{(i+1)}-\mathsf X^{(i)}}{s_i}
		-\left(\frac{\mathsf X^{(i+1)}-\mathsf X^{(i)}}{s_i}\right)_{\rm main}\right],\\
		&\qquad\qquad\|\mathcal R_j\|_{\mathcal I}\leq N^{-A-3}+N^{-A-4}\left(\epsilon_j\mu_j+\sum_{i<i_0}s_i\right)\leq N^{-A}
	\end{align*}
	by \eqref{Eq.window-Newton-tail}. This proves \eqref{Eq15.2}; \eqref{Eq.stage-increment-velocity} and Lemma \ref{Lem.12.3}(a) give \eqref{Eq.summability-res-velocity}.
\end{proof}

\begin{lemma}\label{Lem.window-Sobolev}
	For $\mathsf X=X,X_t,X_{tt},G_p$, at $\zeta=0$ and for sufficiently large $j$,
	\[\|\mathsf X_j-\mathsf X_{j-1}\|_{C([0,S];H^s)}\leq C(N_j^{-1-\kappa_s/2}+N_j^{-3}).\]
\end{lemma}
\begin{proof}
	By \eqref{Eq.stage-mu-asymptotic} and \eqref{Eq.road-frequencies},
	\begin{equation}\label{Eq.rev16.window-carriers}
		\begin{aligned}
		3+\sum_{i\in\mathcal J_j,\ i\leq j-m-1}|m_i|\leq N_{j-m-1}^{1+o(1)}=N_j^{q^{-(m+1)}+o(1)},\quad
		3+\sum_{i\in\mathcal J_j}|m_i|\leq N_j^{1+o(1)}.
		\end{aligned}
	\end{equation}
	Since $Z_iV_{\rm base}=0$ for $j-m\leq i\leq j$, \eqref{Eq15.1}, \eqref{Eq15.2} and \eqref{Eq.rev16.window-carriers} give, for some $\xi_j\to0$, 
	\begin{align}
		\|\Delta_j^{\rm ord}(t)\|_{H^s}
		&\le N^{-7/6+sq^{-(m+1)}+\xi_j}
			+N^{-7/6+s+\xi_j}\sum_{h=j-m}^jw_h(t)
			+N^{-A+s+\xi_j},\notag\\
		\|\Delta_j^{\rm pr}(t)\|_{H^s}
		&\le N^{-1+s+\xi_j}w_j(t).
		\label{Eq.convergence-sobolev}
	\end{align}
	By \eqref{Eq.rev16.window-parameters}, for $\xi_j\leq\min(\kappa_s/2,1)$,
	\[N^{-7/6+sq^{-(m+1)}+\xi_j}\leq N^{-1-\kappa_s/2},\quad N^{-A+s+\xi_j}\leq N^{-3}.\]

	For sufficiently large $j$, $S\leq t_{j-m-2}$. By \eqref{Eq14.4} and $\delta_l\leq\sigma(3/5)^l$, for each fixed $A_0>0$,
	\begin{equation}\label{Eq.rev14.early-weights}
		\max_{j-m\leq h\leq j}\sup_{t\leq S}w_h(t)\leq C\exp\{-c_1\sigma^{-1/2}(5/3)^{(j-m-1)/2}\}\leq N_j^{-A_0}
	\end{equation}
	for large $j$, since $\sqrt{5/3}>q$. Take $A_0=s+4$ in \eqref{Eq.rev14.early-weights}. By \eqref{Eq.convergence-sobolev},
	\begin{align*}
		&\sup_{0\leq t\leq S}\big(\|\Delta_j^{\rm ord}(t,\cdot,0)\|_{H^s}+\|\Delta_j^{\rm pr}(t,\cdot,0)\|_{H^s}\big)\\
		&\leq N^{-1-\kappa_s/2}+(m+1)N^{-31/6+\xi_j}+N^{-3}+N^{-5+\xi_j}\\
		&\leq C(N^{-1-\kappa_s/2}+N^{-3}).
	\end{align*}
	By \eqref{Eq.summability-res-velocity} and \eqref{Eq15.1}, $\|\Delta_j^{\rm res}(\cdot,0)\|_{C([0,S];H^s)}\leq N^{s-5k_{j-1}/12+\xi_j+o(1)}\leq N^{-3}$ since $k_{j-1}\to\infty$. Since $\mathsf X_j-\mathsf X_{j-1}=\Delta_j^{\rm pr}+\Delta_j^{\rm ord}+\Delta_j^{\rm res}$, the desired estimate follows.
\end{proof}

\begin{proof}[Proof of Proposition \ref{Prop.15.2}]
	By Lemma \ref{Lem.9.1} and \eqref{Eq.seed-background-increments}, at the coefficient radius $\ell_0$,
	\[\sum_{a=0}^2\|\partial_t^a(X_0-y)\|_{\mathcal I_{\ell_0}}+\|G_{p,0}\|_{\mathcal I_{\ell_0}}<\infty.\]
	By \eqref{Eq15.1}, at $\zeta=0$ we have
	\[X_0-y,X_{0,t},X_{0,tt},G_{p,0}\in C([0,U_0];H^s),\quad \vartheta_0=\vartheta_{\rm fl}+N_0^{-1}64G_0\chi_0\psi_0(z_0)\in C_c^\infty(\R^3).\]
	By Lemma \ref{Lem.window-Sobolev},
	\[\sum_{j\geq1}\left(\sum_{a=0}^2\|\partial_t^a(X_j-X_{j-1})\|_{C([0,S];H^s)}+\|G_{p,j}-G_{p,j-1}\|_{C([0,S];H^s)}\right)<\infty.\]
	It remains to sum $\vartheta_j-\vartheta_{j-1}=N_j^{-1}b_j\psi_j(z_j)$. By $\partial_tb_j=0$, Lemma \ref{Lem.14.1} and \eqref{Eq.rev14.early-weights} with $A_0=s+4$, $\|b_j\|_{\mathcal I}\leq Pw_j(0)\leq PN_j^{-s-4}$. Applying \eqref{EqGeometry.LocalProfileProduct} and \eqref{Eq15.1},
	\[\|(\vartheta_j-\vartheta_{j-1})(\cdot,0)\|_{H^s}\leq N_j^{-1+s+o(1)}\|b_j\|_{\mathcal I}\leq N_j^{-5+o(1)}\leq N_j^{-3}.\]
	Summation proves \eqref{Eq.road-summability}; the continuity in time at $\zeta=0$ is given by Lemma \ref{Lem.15.1}.
\end{proof}

\subsection{Eulerian reconstruction}\label{Subsec.reconstruction}

We now recover the Eulerian solution from Proposition \ref{Prop.15.2}. In particular, for $s\geq0$ we need convergence in $C([0,S];H^s)$ of
\[X_{j,t}\circ X_j^{-1},\quad G_{p,j}\circ X_j^{-1},\quad \vartheta_j\circ X_j^{-1}.\]
We prove the required estimates on the inverse maps and compositions in the following lemma.

\begin{lemma}\label{Lem.15.3}
	Let $I$ be a compact interval. Suppose that $X_j(t,y)=y+Y_j(t,y)$ are volume-preserving diffeomorphisms of $\mathbb R^3$, and $Y_j\to Y$ in $C(I;H^s(\mathbb R^3))$ for all $s\in\mathbb Z_{\geq0}$.
	\begin{enumerate}
		\item[(a)] For $X:=y+Y$, each $X(t)$ is a smooth volume-preserving diffeomorphism. The map $(t,x)\mapsto X^{-1}(t,x)$ is continuous, and for $k\geq1$,
		\[\sup_{t\in I}\|D_x^kX^{-1}(t)\|_{L^\infty}<\infty,\quad \lim_{j\to\infty}\sup_{t\in I}\sum_{l=0}^k\|D_x^l(X_j^{-1}(t)-X^{-1}(t))\|_{L^\infty}=0.\]
		\item[(b)] Let $f_j\to f$ in $C(I;H^s)$ for all $s\geq0$. Then $f\circ X^{-1},f\circ X\in C(I;H^s)$ and
		\[\lim_{j\to\infty}\big(\|f_j\circ X_j^{-1}-f\circ X^{-1}\|_{C(I;H^s)}+\|f_j\circ X_j-f\circ X\|_{C(I;H^s)}\big)=0.\]
	\end{enumerate}
\end{lemma}

\begin{proof}
	By Sobolev embedding, $Y_j\to Y$ in $C(I;C_b^k)$ for all $k\geq0$. Put
	\[F_j:=D_yX_j,\quad F:=D_yX,\quad Z_j:=X_j^{-1},\quad A_j:=(\operatorname{cof}F_j)^T,\quad A:=(\operatorname{cof}F)^T.\]
	By \eqref{Eq.cofactor-inverse},
	\begin{equation}\label{Eq.rev16.inverse-cofactor}
		\det F=\lim_j\det F_j=1,\quad D_xZ_j=A_j\circ Z_j,\quad
		\sup_j\|D_xZ_j\|_{L^\infty(I\times\R^3)}\leq C.
	\end{equation}
	Passing to the limit in $|y-y'|\leq C|X_j(t,y)-X_j(t,y')|$ gives
	\begin{equation}\label{Eq.limit-injectivity}
		|y-y'|\leq C|X(t,y)-X(t,y')|.
	\end{equation}
	Also, by \eqref{Eq.rev16.inverse-cofactor},
	\begin{equation}\label{Eq.rev16.inverse-zero}
		\begin{gathered}
		\|Z_j-Z_l\|_{L^\infty}\leq C\|Y_j-Y_l\|_{L^\infty}\longrightarrow0,\qquad
		Z_j\longrightarrow Z\quad\text{uniformly},\\
		Z\circ X=X\circ Z=\id,\qquad Z=X^{-1},\qquad D_xZ=A\circ Z.
		\end{gathered}
	\end{equation}
	Here $Z_j-\id$ is uniformly bounded. Thus $X(t)$ is a smooth volume-preserving diffeomorphism. The cofactor formula gives
	\[\|A_j-A\|_{C(I;C_b^k)}\longrightarrow0\quad(k\geq0).\]
	Differentiating \eqref{Eq.rev16.inverse-cofactor} and \eqref{Eq.rev16.inverse-zero}, we obtain for $k\geq2$
	\[
		\|D_x^kZ_j\|_{L^\infty}
		\leq C_k\|A_j\|_{C_b^{k-1}}(1+\|D_xZ_j\|_{C_b^{k-2}})^{k-1},
	\]
	and the same bound for $Z$. Induction gives uniform bounds for all derivatives. The difference estimates are
	\begin{equation}\label{Eq.rev16.inverse-difference}
		\begin{aligned}
		\|D_xZ_j-D_xZ\|_{L^\infty}
		&\leq\|A_j-A\|_{L^\infty}+\|D_yA\|_{L^\infty}\|Z_j-Z\|_{L^\infty}\longrightarrow0,\\
		\|D_x^kZ_j-D_x^kZ\|_{L^\infty}
		&\leq C_k\big(\|A_j-A\|_{C_b^{k-1}}+\|Z_j-Z\|_{C_b^{k-1}}\big)\longrightarrow0
		\quad(k\geq2).
		\end{aligned}
	\end{equation}
	The constants use the uniform bounds above and $\|A\|_{C_b^k}$. For time continuity, \eqref{Eq.limit-injectivity} gives
	\[|Z(t,x)-Z(t',x')|\leq C\big(|x-x'|+\|Y(t)-Y(t')\|_{L^\infty}\big).\]
	Apply \eqref{Eq.rev16.inverse-difference} to $(Z(t'),A(t'))$ and $(Z(t),A(t))$:
	\[\|D_x^kZ(t')-D_x^kZ(t)\|_{L^\infty}\longrightarrow0\quad(t'\to t,\ k\geq1).\]
	This proves (a).

	For (b), take $(Z_j,Z)=(X_j,X)$ or $(X_j^{-1},X^{-1})$ and $Z_\lambda:=Z+\lambda(Z_j-Z)$, $0\leq\lambda\leq1$. For large $j$, (a) gives
	\begin{equation}\label{Eq.rev16.composition-path}
		\begin{gathered}
		Z_\lambda\circ Z^{-1}=\id+\lambda(Z_j-Z)\circ Z^{-1},\qquad
		\|D((Z_j-Z)\circ Z^{-1})\|_{L^\infty}\leq\tfrac12,\\
		|\det DZ_\lambda|\geq2^{-3},\qquad
		\sup_{j,t,\lambda}\|D^kZ_\lambda(t)\|_{L^\infty}<\infty\quad(k\geq1).
		\end{gathered}
	\end{equation}
	The first line gives a global inverse by contraction. By \eqref{Eq15.3} and \eqref{Eq.rev16.composition-path},
	\begin{equation}\label{Eq.rev16.composition-difference}
		\begin{aligned}
		\|f_j\circ Z_j-f\circ Z\|_{H^s}
		&\leq C_s\|f_j-f\|_{H^s}
		+\int_0^1\|(\nabla f)\circ Z_\lambda\cdot(Z_j-Z)\|_{H^s}\dd\lambda\\
		&\leq C_s\big(\|f_j-f\|_{H^s}+\|Z_j-Z\|_{C_b^s}\|f\|_{H^{s+1}}\big)
		\longrightarrow0
		\end{aligned}
	\end{equation}
	uniformly in $t$, for integer $s\geq0$. Applying \eqref{Eq.rev16.composition-difference} to $(f(t'),Z(t'))$ and $(f(t),Z(t))$ proves time continuity. For real $s\geq0$, use the estimate at any integer larger than $s$.
\end{proof}

\begin{lemma}\label{Lem.15.4}
	Let $I:=[0,S]$ and $X:=y+Y$ have the properties of Lemma~\ref{Lem.15.3}(a). Suppose that $Y,Y_t,Y_{tt},G_p\in C(I;H^s(\mathbb R^3))$ for every $s$, with the indicated actual time derivatives, and $\vartheta\in C_c^\infty(\mathbb R^3)$ is independent of time. Let $V$ be independent of time, with $\|D_x^k\nabla V\|_{L^\infty}<\infty$ for every $k\geq0$, and assume
	\begin{equation}\label{Eq15.4}
		X_{tt}+G_p=-\vartheta(\nabla V)(X),\quad \operatorname{curl}_y(F^TG_p)=0.
	\end{equation}
	Set
	\[u:=X_t\circ X^{-1},\quad \Theta:=\vartheta\circ X^{-1},\quad Q:=G_p\circ X^{-1}.\]
	Then $(u,\Theta,Q)\in C^n(I;H^s)$ for all $n\in\mathbb Z_{\geq0}$ and $s\geq0$. There is a smooth pressure $p$ with $Q=\nabla p$ such that
	\begin{equation}\label{Eq15.5}
		u_t+u\cdot\nabla u+\nabla p=-\Theta\nabla V,\quad \Theta_t+u\cdot\nabla\Theta=0,\quad \operatorname{div}u=0.
	\end{equation}
\end{lemma}

\begin{proof}
	By Lemma \ref{Lem.15.3}(b), $(u,\Theta,Q)\in C(I;H^s)$ for all $s\geq0$. The identities in Subsection \ref{Subsec.material-road} give $Q=\nabla p$ and \eqref{Eq15.5}, in integral form in each $H^s$. Set $f:=u\cdot\nabla u+\Theta\nabla V$. Applying the Leray projection gives
	\begin{equation}\label{Eq.rev10.reconstruction-projection}
		u_t=-\mathbb P f,\quad Q=-(1-\mathbb P)f,\quad \Theta_t=-u\cdot\nabla\Theta.
	\end{equation}
	For $(u,\Theta)\in C^n(I;H^s)$ for every $s$, the Leibniz rule gives
	\begin{align*}
		\partial_t^nf
		&=\sum_{a=0}^n\binom na\partial_t^au\cdot\nabla\partial_t^{n-a}u
		+(\partial_t^n\Theta)\nabla V\in C(I;H^s),\\
		\partial_t^n(u\cdot\nabla\Theta)
		&=\sum_{a=0}^n\binom na\partial_t^au\cdot\nabla\partial_t^{n-a}\Theta\in C(I;H^s).
	\end{align*}
	Thus \eqref{Eq.rev10.reconstruction-projection} yields
	\[(u,\Theta)\in C^{n+1}(I;H^s),\qquad Q\in C^n(I;H^s)\quad(s\geq0).\]
	Induction proves the regularity. Finally,
	\[p(t,x):=\int_0^1Q(t,\sigma x)\cdot x\dd\sigma,\qquad \nabla p=Q.\qedhere\]
\end{proof}

\begin{proof}[Proof of Lemma \ref{Lem.main-limit}]
	Fix $0<S<T$. By \eqref{Eq.road-summability}, in $C([0,S];H^s)$ for all $s\in\mathbb Z_{\geq0}$ we have
	\begin{equation}\label{Eq.main-limit-convergence}
		X_j-y\to Y,\quad X_{j,t}\to V,\quad X_{j,tt}\to A,\quad G_{p,j}\to G_p,\quad \vartheta_j\to\vartheta
	\end{equation}
	By integrating $\partial_t(X_j-y)=X_{j,t}$ and $\partial_tX_{j,t}=X_{j,tt}$ over $[0,t]$ and passing to the limit in \eqref{Eq.main-limit-convergence},
	\[Y(t)=Y(0)+\int_0^t V(s)\dd s,\quad V(t)=V(0)+\int_0^t A(s)\dd s .\]
	We define $X:=y+Y$ and $F:=D_yX$. By Sobolev embedding and \eqref{Eq.main-limit-convergence}, $F_j\to F$ and $G_{p,j}\to G_p$ in $C([0,S];C_b^1)$, and
	\begin{align*}
		&\|\vartheta_j(\nabla U^\sharp)(X_j)-\vartheta(\nabla U^\sharp)(X)\|_{L^\infty}\\
		&\quad\leq\|\nabla U^\sharp\|_{L^\infty}\|\vartheta_j-\vartheta\|_{L^\infty}
			+\|\vartheta\|_{L^\infty}\|\nabla^2U^\sharp\|_{L^\infty}\|X_j-X\|_{L^\infty}\longrightarrow0 .
	\end{align*}
	We can therefore pass to the limit in \eqref{Eq6.2}. For $O\in\mathcal O$, $X(Oy)=OX(y)$, $G_p(Oy)=OG_p(y)$ and $\vartheta(Oy)=\vartheta(y)$ by uniform convergence. As a consequence of the same convergence, we have $\|X-y\|_{L^\infty}\leq c_\sharp$ and $\|\vartheta-\vartheta_{\rm fl}\|_{L^\infty}\leq3\gamma_0^2/8$. In particular $\vartheta\in C_c^\infty$ since all $\vartheta_j-\vartheta_{\rm fl}$ are supported in the same compact subset of $\mathcal D_1$.

	By Lemma \ref{Lem.15.3}(a), $X(t)$ is a volume-preserving diffeomorphism for $t\in[0,S]$. Since $P_{B_j}u_b\to u_b$ in every $H^s$, it follows from Lemma \ref{Lem.15.3}(b) that
	\[X_t(0)=\lim_{j\to\infty}P_{B_j}u_b\circ X_j(0)=u_b\circ X(0).\]
	By Lemma \ref{Lem.15.4} with $V=U^\sharp$, we obtain \eqref{Eq15.7} and the regularity of $v,\Theta,\nabla q$. The limits for different $S$ agree on their common intervals by \eqref{Eq.main-limit-convergence}.
\end{proof}

\appendix
\section{Gevrey-2 calculus}\label{SecA}

We use \eqref{Eq.coordinate-gevrey}, with $\|\partial^\alpha G\|_{L^\infty}$ replaced by $\sup_t\|\partial^\alpha G(t)\|_{L^\infty}$ for time-dependent fields. For a fixed tensor contraction of norm at most one, Lemma \ref{Lem.6.5} with $\mathcal V=\{\partial_{\xi_i}\}$ gives, also at every truncation order $K$, 
\begin{equation}\label{Eq.coordinate-products}
	\|fg\|_{A_\varrho}\leq\|f\|_{A_\varrho}\|g\|_{A_\varrho},\quad \|fg\|_{H_\varrho}\leq\|f\|_{A_\varrho}\|g\|_{H_\varrho}.
\end{equation}

\begin{lemma}\label{LemA.1}
	Let $\mathcal V$ be smooth vector fields on a manifold $Y$, and let $O\subset Y$, $\Omega\subset\R^N$ be open. Assume
	\begin{equation}\label{Eq.rev16.analytic-data}
		\begin{gathered}
		f=(f_1,\ldots,f_N)\in C^\infty(O;\Omega),\quad f(O)\subset K\subset\Omega,\quad \phi\in C^\infty(\Omega),\\
		\sup_{x\in K}|\partial^\alpha\phi(x)|\leq M|\alpha|!\varrho_0^{-|\alpha|}
		\quad(\alpha\in\mathbb Z_{\geq0}^N),\qquad
		[f]_{\mathcal A_\varrho^\circ}:=\sum_{i=1}^N[f_i]_{\mathcal A_\varrho^\circ}.
		\end{gathered}
	\end{equation}
	Then $\|\phi\circ f\|_{\mathcal A_\varrho^\circ}\leq M\exp([f]_{\mathcal A_\varrho^\circ}/\varrho_0)$, also in coordinate norms. In particular, for real $f$ with $0<m\leq f\leq M_f$ and $|\gamma|\leq1$,
	\[
		\begin{aligned}
			\|f^\gamma\|_{\mathcal A_\varrho^\circ}
			&\le\max(m^\gamma,M_f^\gamma)
				\exp\bigl([f]_{\mathcal A_\varrho^\circ}/m\bigr),\\
			\|\log f\|_{\mathcal A_\varrho^\circ}
			&\le\max(|\log m|,|\log M_f|)
				+\exp\bigl([f]_{\mathcal A_\varrho^\circ}/m\bigr).
		\end{aligned}
	\]
\end{lemma}

\begin{proof}
	For $V\in\mathcal V$,
	\[V(\phi\circ f)=\sum_i(Vf_i)(\partial_i\phi)\circ f.\]
	In Lemma \ref{Lem.7.2}, take $\theta_{V,\partial_i}:=Vf_i$ and $\gamma_p:=\max_{|\alpha|=p}\sup_{x\in K}|\partial^\alpha\phi(x)|$. Then
	\begin{equation}\label{Eq.rev16.analytic-chain}
		\sum_{q=1}^L\frac{\varrho^q\epsilon_q}{(q!)^2}
		\leq\sum_{i=1}^N\sum_{q=1}^L\frac{\varrho^q}{(q!)^2}\max_{|m|=q}\|V_mf_i\|_{L^\infty}
		\leq[f]_{\mathcal A_\varrho^\circ}.
	\end{equation}
	By \eqref{Eq7.4}, \eqref{Eq.rev16.analytic-data} and \eqref{Eq.rev16.analytic-chain}, letting $L\to\infty$, 
	\begin{equation}\label{Eq.rev10.analytic-composition}
		\|\phi\circ f\|_{\mathcal A_\varrho^\circ}\leq\sum_{p\geq0}\frac{\gamma_p}{(p!)^2}[f]_{\mathcal A_\varrho^\circ}^p\leq M\exp([f]_{\mathcal A_\varrho^\circ}/\varrho_0).
	\end{equation}
	For $x\in[m,M_f]$, $|\gamma|\leq1$ and $p\geq1$,
	\[|(x^\gamma)^{(p)}|\leq p!m^{-p}\max(m^\gamma,M_f^\gamma),\quad |(\log x)^{(p)}|=(p-1)!x^{-p}\leq p!m^{-p}.\]
	Apply \eqref{Eq.rev10.analytic-composition} with $\varrho_0=m$, using $\max(|\log m|,|\log M_f|)$ for the term of order zero in the logarithm estimate. For the coordinate estimates take $\mathcal V=\{\partial_{\xi_i}\}$.
\end{proof}

We construct the Gevrey-2 cutoff for Lemma \ref{Lem.wave-local-cutoff}.

\begin{lemma}\label{LemA.3}
	There exist an absolute constant $C_\chi$ and a function $\chi_*\in C^\infty(\R)$ such that $0\le\chi_*\le1$, $\chi_*=1$ on $[-1/2,1/2]$, $\chi_*=0$ outside $[-1,1]$, and
	\[\|\chi_*^{(k)}\|_{L^\infty}\le C_\chi^k(k!)^2 \quad(k\ge0).\]
	For $h_1,\ldots,h_d\in(0,1/4]$, we define
	\[\chi(\xi):=\prod_{i=1}^d\chi_*(\xi_i/h_i).\]
	Then $\supp\chi\subset\prod_{i=1}^d[-h_i,h_i]$, $\chi|_{\prod_{i=1}^d[-h_i/2,h_i/2]}=1$, and $\|\chi\|_{A_\varrho}\leq2$ for $\varrho:=\min_i h_i/(2C_\chi)$. In the periodic coordinates we extend the factors periodically.
\end{lemma}

\begin{proof}
	We define $\phi(x):=\mathrm e^{-1/x}$ for $x>0$ and $\phi(x):=0$ for $x\le0$. For $x>0$ and $|z-x|\le x/2$, we have
	\[\operatorname{Re}(1/z) =\frac{\operatorname{Re}z}{|z|^2} \ge\frac2{9x}.\]
	By Cauchy's estimate, we have
	\begin{align*}
		|\phi^{(k)}(x)|
		\le k!(2/x)^k\mathrm e^{-2/(9x)}\xrightarrow[x\downarrow0]{}0,\qquad
		\sup_{x>0}|\phi^{(k)}(x)|
		\le9^kk!\sup_{u>0}u^k\mathrm e^{-u}\le9^k(k!)^2 .
	\end{align*}
	Thus $\phi$ is smooth. The function $\eta(x):=\phi(x)\phi(1-x)$ is supported in $[0,1]$ and is positive inside. By the Leibniz rule, we have
	\[\|\eta^{(k)}\|_{L^\infty} \le 9^k\sum_{l=0}^k\binom{k}{l}(l!)^2((k-l)!)^2 \le18^k(k!)^2 .\]
	Define
	\[\chi_s(x):=\frac{\int_{-\infty}^x\eta(v)\dd v}{\int_\R\eta(v)\dd v}, \quad \chi_*(x):=\chi_s(2x+2)\chi_s(2-2x).\]
	For $k\geq1$,
	\[\|\chi_s^{(k)}\|_{L^\infty} =\frac{\|\eta^{(k-1)}\|_{L^\infty}}{\int_{\R}\eta(v)\dd v} \le C^k(k!)^2.\]
	By $\chi_s|_{(-\infty,0]}=0$, $\chi_s|_{[1,\infty)}=1$ and the definition of $\chi_*$, we have $0\leq\chi_*\leq1$, $\supp\chi_*\subset[-1,1]$ and $\chi_*|_{[-1/2,1/2]}=1$. The Leibniz rule gives
	\[\|\chi_*^{(k)}\|_{L^\infty}\leq2^k\sum_{l=0}^k\binom kl\|\chi_s^{(l)}\|_{L^\infty}\|\chi_s^{(k-l)}\|_{L^\infty}\leq C_\chi^k(k!)^2.\]
	For $\chi=\prod_{i=1}^d\chi_*(\xi_i/h_i)$, we obtain
	\begin{align*}
		|\partial^\alpha\chi|&=\prod_{i=1}^dh_i^{-\alpha_i}|\chi_*^{(\alpha_i)}(\xi_i/h_i)|\leq(C_\chi/\min_i h_i)^{|\alpha|}(|\alpha|!)^2,\\
		\|\chi\|_{A_\varrho}&\leq\sum_{k\geq0}(C_\chi\varrho/\min_i h_i)^k\leq2\quad(\varrho\leq\min_i h_i/(2C_\chi)).
	\end{align*}
	For $\xi_i\in\T$, use
	\[
		\chi_i(\xi_i):=\sum_{l\in\mathbb Z}\chi_*((\xi_i+2\pi l)/h_i),\qquad
		\|\chi_i^{(k)}\|_{L^\infty}\leq(C_\chi/h_i)^k(k!)^2.
	\]
	The supports are disjoint because $2h_i<2\pi$; the preceding product estimate applies.
\end{proof}

\begin{lemma}\label{LemA.2}
	Let $\mathcal Y=\R^n\times\T^j$. There exists an absolute constant $C>0$ such that the following hold.
	\begin{enumerate}[label=\textup{(\alph*)}]
		\item If $\partial^\beta f\in L^2(\mathcal Y)$ for all $\beta\in\{0,1\}^{n+j}$, then
		\[\|f\|_{L^\infty(\mathcal Y)}\leq C^{n+j}\sum_{\beta\in\{0,1\}^{n+j}}\|\partial^\beta f\|_{L^2(\mathcal Y)}.\]
		\item If $\partial_\zeta^\beta G\in L^2(\mathcal Y)$ for all $\beta\in\{0,1\}^j$, then after changing the representative, $G\in C(\T^j;L^2(\R^n))$ and
		\[\sup_{\zeta\in\T^j}\|G(\cdot,\zeta)\|_{L^2(\R^n)}\leq C^j\sum_{\beta\in\{0,1\}^j}\|\partial_\zeta^\beta G\|_{L^2(\mathcal Y)}.\]
		If $Z_1,\ldots,Z_j$ belong to the generator family, with $Z_i=\partial_{\zeta_i}$, then for $0<\varrho\leq1$,
		\[\|G(\cdot,0)\|_{L^2(\R^n)}\leq\begin{cases}(Cj/\varrho)^{2j}\|G\|_{\mathcal H_\varrho^\circ},&j\geq1,\\\|G\|_{\mathcal H_\varrho^\circ},&j=0.\end{cases}\]
		If $G\in L^\infty(\mathcal Y)$, then $\|G(\cdot,0)\|_{L^\infty(\R^n)}\leq\|G\|_{L^\infty(\mathcal Y)}$.
	\end{enumerate}
\end{lemma}

\begin{proof}
	For the Fourier transform in $y$ and Fourier series in $\zeta$, put
	\[W(\xi,k):=\prod_{i=1}^n(1+\xi_i^2)\prod_{i=1}^j(1+k_i^2),\quad (\xi,k)\in\R^n\times\mathbb Z^j.\]
	For a Hilbert space $E$, the Cauchy-Schwarz inequality and Plancherel's identity give
	\begin{equation}\label{Eq.rev16.Hilbert-Fourier}
		\begin{aligned}
		\sum_{k\in\mathbb Z^j}\int_{\R^n}\|\widehat f(\xi,k)\|_E\dd\xi
		&\leq\left(\sum_k\int W^{-1}\dd\xi\right)^{1/2}
		\left(\sum_k\int W\|\widehat f\|_E^2\dd\xi\right)^{1/2}\\
		&\leq C^{n+j}\left(\sum_{\beta\in\{0,1\}^{n+j}}\|\partial^\beta f\|_{L^2(E)}^2\right)^{1/2}<\infty,
		\end{aligned}
	\end{equation}
	since $\int_\R(1+\xi^2)^{-1}\dd\xi=\pi$ and $\sum_{l\in\mathbb Z}(1+l^2)^{-1}<\infty$. Fourier inversion gives
	\[\|f\|_{L^\infty(E)}\leq C^n\sum_k\int\|\widehat f(\xi,k)\|_E\dd\xi.\]
	Taking $E=\R$ proves (a). For (b), apply \eqref{Eq.rev16.Hilbert-Fourier} on $\T^j$ with $E=L^2(\R^n)$:
	\[
		\sum_k\|\widehat G(k)\|_{L^2(\R^n)}
		\leq C^j\sum_{\beta\in\{0,1\}^j}\|\partial_\zeta^\beta G\|_{L^2(\mathcal Y)},\qquad
		G(\cdot,\zeta)=\sum_k\widehat G(k)\mathrm e^{ik\cdot\zeta}\in C(\T^j;L^2).
	\]
	If $G\in L^\infty$, choose $\zeta_l\to0$ from the full-measure set of bounded fibers. Then
	\[G(\cdot,\zeta_l)\to G(\cdot,0)\text{ in }L^2,\qquad
		\|G(\cdot,0)\|_{L^\infty}\leq\liminf_l\|G(\cdot,\zeta_l)\|_{L^\infty}\leq\|G\|_{L^\infty(\mathcal Y)}.\]
	Finally, for $j\geq1$, $\beta\in\{0,1\}^j$ and $0<\varrho\leq1$,
	\[\|Z^\beta G\|_{L^2}\leq(j!)^2\varrho^{-j}\|G\|_{\mathcal H_\varrho^\circ}.\]
	The first estimate in (b) yields
	\[\|G(\cdot,0)\|_{L^2}\leq(2C)^j(j!)^2\varrho^{-j}\|G\|_{\mathcal H_\varrho^\circ}
		\leq(C'j/\varrho)^{2j}\|G\|_{\mathcal H_\varrho^\circ}.\]
	For $j=0$, the assertion follows from the order-zero term.
\end{proof}

\begin{lemma}\label{LemA.4}
	Let $S:O\to\R^{n+j}$ be smooth. Suppose $\Phi:=\id+S$, with the last $j$ components interpreted modulo their periods, maps $O$ into $O$. If $0<\varrho'<\varrho$ and
	\begin{equation}\label{EqA.3}
		\varrho'+\sum_{i=1}^{n+j}[S_i]_{A_{\varrho'}}\le \varrho,
	\end{equation}
	then
	\[\|G\circ\Phi\|_{A_{\varrho'}}\le\|G\|_{A_\varrho}.\]
	If $\Phi$ is injective and measure-preserving, the same estimate holds with $H$ in place of $A$. If \eqref{EqA.3} holds for the positive-order series truncated at order $K$, the corresponding conclusions hold with the series on the left truncated at $K$.
\end{lemma}

\begin{proof}
	By the chain rule, we have
	\[\partial_i(G\circ\Phi) =\sum_l(\delta_{il}+\partial_iS_l) (\partial_lG)\circ\Phi.\]
	For $\theta_{\partial_i,\partial_l}:=\delta_{il}+\partial_iS_l$ in Lemma \ref{Lem.7.2},
	\[\epsilon_q\leq\mathbf1_{\{q=1\}}+\sum_l\max_{|\alpha|=q}\|\partial^\alpha S_l\|_{L^\infty}.\]
	Under the truncated condition in \eqref{EqA.3},
	\[\sum_{q=1}^K\frac{(\varrho')^q\epsilon_q}{(q!)^2}\leq\varrho'+\sum_l\sum_{q=1}^K\frac{(\varrho')^q}{(q!)^2}\max_{|\alpha|=q}\|\partial^\alpha S_l\|_{L^\infty}\leq\varrho.\]
	By \eqref{Eq7.4}, $P_{K,\varrho'}[G\circ\Phi]\leq P_{K,\varrho}[G]$. For injective measure-preserving $\Phi$, apply the $L^2$ argument of Lemma \ref{Lem.7.2}, using $\|(\partial^\alpha G)\circ\Phi\|_{L^2(O)}\leq\|\partial^\alpha G\|_{L^2(O)}$ since $\Phi(O)\subset O$. Let $K\to\infty$.
\end{proof}

For $w=(w_1,\ldots,w_{n+j})$, define
\[|||w|||_\varrho:=\sum_{i=1}^{n+j}\|w_i\|_{A_\varrho}.\]
We use $t$ for physical time and $\tau$ for the auxiliary flow parameter.
\begin{lemma}\label{LemA.5}
	Let $w=w(t,\xi)$ be $C^2$ in $t\in[0,U]$, with $w,w_t,w_{tt}$ smooth in $\xi\in O$ and all spatial derivatives bounded and continuous. For $0<\varrho'<\varrho\leq1$, let
	\begin{equation}\label{Eq.rev16.coordinate-flow}
		\partial_\tau\Phi_\tau=w\circ\Phi_\tau,\quad \Phi_0=\id,\quad
		S(\tau):=\Phi_\tau-\id,\quad\Phi_\tau(O)\subset O\quad(0\leq\tau\leq1).
	\end{equation}
	\begin{enumerate}[label=\textup{(\alph*)}]
		\item If $|||w|||_\varrho\le(\varrho-\varrho')/2$, then
		\begin{equation}\label{Eq.rev16.coordinate-flow-size}
			|||S(\tau)|||_{\varrho'}\leq\tau|||w|||_\varrho,\qquad
			\varrho'+\sum_i[S_i(\tau)]_{A_{\varrho'}}\leq\frac{\varrho+\varrho'}2.
		\end{equation}
		\item There is an absolute $c>0$ such that, if
		\[|||w|||_\varrho+|||w_t|||_\varrho\le c(\varrho-\varrho')^4,\]
		then
		\[|||S_t(\tau)|||_{\varrho'}\le2|||w_t|||_\varrho, \quad |||S_{tt}(\tau)|||_{\varrho'} \le2|||w_{tt}|||_\varrho+C|||w_t|||_\varrho.\]
		\item Under the hypotheses in (b), let $G=G(t,\xi)$. Then
		\[
			\sum_{q=0}^2\|\partial_t^q(G\circ\Phi_\tau)\|_{A_{\varrho'}}
				\le C\bigl(1+(\varrho-\varrho')^{-2}e_t\bigr)^2
				\sum_{q=0}^2\|\partial_t^qG\|_{A_\varrho},
				\quad e_t:=|||w_t|||_\varrho+|||w_{tt}|||_\varrho.
		\]
		The same holds with $H$ on both sides if $w$ is divergence-free in the coordinate variables.
	\end{enumerate}
\end{lemma}

\begin{proof}
	By \eqref{Eq.rev16.coordinate-flow},
	\[S(\tau)=\int_0^\tau w\circ\Phi_\sigma\dd\sigma,\qquad
		M_K(\tau):=\sum_iP_{K,\varrho'}[S_i(\tau)].\]
	While $M_K\leq|||w|||_\varrho$, Lemma \ref{LemA.4} gives
	\begin{equation}\label{Eq.rev16.coordinate-truncation}
		\varrho'+M_K\leq\frac{\varrho+\varrho'}2,
		\qquad M_K(\tau)\leq\tau|||w|||_\varrho.
	\end{equation}
	At a first equality time $\tau_*<1$, \eqref{Eq.rev16.coordinate-truncation} would give
	\[|||w|||_\varrho=M_K(\tau_*)\leq\tau_*|||w|||_\varrho<|||w|||_\varrho\quad(|||w|||_\varrho>0).\]
	Thus \eqref{Eq.rev16.coordinate-truncation} holds on $[0,1]$. Let $K\to\infty$ to obtain \eqref{Eq.rev16.coordinate-flow-size}; if $|||w|||_\varrho=0$, then $S=0$.

	Put $D:=C(\varrho-\varrho')^{-2}$ and $\varrho_1:=(\varrho+\varrho')/2$. By \eqref{EqA.2},
	\begin{equation}\label{Eq.rev16.coordinate-derivatives}
		\begin{aligned}
		&\sup_i|||\partial_iw|||_{\varrho_1}\leq D|||w|||_\varrho,\qquad
		\sup_i|||\partial_iw_t|||_{\varrho_1}\leq D|||w_t|||_\varrho,\\ 
		&\qquad\qquad\sup_{i,k}|||\partial_i\partial_kw|||_{\varrho_1}\leq D^2|||w|||_\varrho.
		\end{aligned}
	\end{equation}
	Apply \eqref{Eq.auxiliary-time1}, \eqref{Eq.auxiliary-time2}, Lemma \ref{LemA.4} and \eqref{Eq.rev16.coordinate-derivatives} to
	\[M_{q,K}(\tau):=\sum_iP_{K,\varrho'}[\partial_t^qS_i(\tau)]\quad(q=1,2).\]
	We obtain
	\begin{align*}
		M_{1,K}(\tau)&\leq\int_0^\tau\big(|||w_t|||_\varrho+D|||w|||_\varrho M_{1,K}(\sigma)\big)\dd\sigma,\\
		M_{2,K}(\tau)&\leq\int_0^\tau\big(|||w_{tt}|||_\varrho
		+2D|||w_t|||_\varrho M_{1,K}(\sigma)+D^2|||w|||_\varrho M_{1,K}(\sigma)^2
		+D|||w|||_\varrho M_{2,K}(\sigma)\big)\dd\sigma.
	\end{align*}
	By Gronwall's inequality and $|||w|||_\varrho+|||w_t|||_\varrho\leq c(\varrho-\varrho')^4$,
	\begin{align*}
		M_{1,K}&\leq \mathrm e^{D|||w|||_\varrho}|||w_t|||_\varrho\leq2|||w_t|||_\varrho,\\
		M_{2,K}&\leq2\big(|||w_{tt}|||_\varrho+CD|||w_t|||_\varrho^2
		+CD^2|||w|||_\varrho|||w_t|||_\varrho^2\big)\leq2|||w_{tt}|||_\varrho+C|||w_t|||_\varrho.
	\end{align*}
	Let $K\to\infty$ to obtain (b).

	For (c), use the chain rule \eqref{Eq.rev9.time-composition} and Lemma \ref{LemA.4}. With $\mathcal B=A$ or $H$ (the latter when $\Div w=0$),
	\begin{align*}
		\|\partial_t^2(G\circ\Phi_\tau)\|_{\mathcal B_{\varrho'}}
		&\leq C\big(\|G_{tt}\|_{\mathcal B_\varrho}
		+D|||S_t|||_{\varrho'}\|G_t\|_{\mathcal B_\varrho}+(D|||S_{tt}|||_{\varrho'}+D^2|||S_t|||_{\varrho'}^2)\|G\|_{\mathcal B_\varrho}\big).
	\end{align*}
	Together with the order-zero and order-one estimates from Lemma \ref{LemA.4} and the chain rule, (b) gives (c). All constants are independent of $n+j$ by the component sums in \eqref{Eq.rev16.coordinate-derivatives}.
\end{proof}

\section*{Acknowledgments}

F. Shao acknowledges support from the China National Postdoctoral Program for Innovative Talents (BX2026005). Z. Zhang acknowledges partial support from the National Natural Science Foundation of China (12288101).

\section*{Disclosure of AI assistance}

Starting from the work of Chen, Hou and Xiang \cite{CHX}, we first established the blow-up result for the 2-D inviscid Boussinesq equations with arbitrarily prescribed initial velocity in our companion paper \cite{Prescribed}. The key new idea (allowing the initial Lagrangian map $X(0)$ to vary while prescribing the initial Eulerian velocity through $X_t(0)=v_0\circ X(0)$) was proposed by the authors during discussions with ChatGPT (OpenAI) in its chat (extra high) mode. Once the Boussinesq result was established, the remaining difficulties in extending the construction to the axisymmetric Euler equations were essentially technical, rather than conceptual. With the assistance of Claude (Anthropic), we obtain the proof of the main theorem of the present paper. The initial drafts of Sections 1 and 2 were written by the authors themselves. Claude assisted in preparing the initial draft of the subsequent sections. ChatGPT assisted in checking and refining the mathematical proofs and played a substantial role in improving the exposition and polishing the language throughout the manuscript. The authors take full responsibility for the mathematical content of this paper.

\raggedbottom

\end{document}